%% file: manuscript.tex
\documentclass[aop,preprint]{imsart}
\RequirePackage{amsthm,amsmath,amsfonts,amssymb}
\RequirePackage[numbers]{natbib}
\RequirePackage[hidelinks]{hyperref}

\usepackage{graphicx,longtable,array}
\DeclareFontShape{OMX}{cmex}{m}{n}{<->cmex10}{}
\DeclareMathSizes{8}{8}{5}{5}
\DeclareMathSizes{9}{9}{5}{5}
\DeclareMathSizes{10}{10}{8}{5}
\DeclareMathSizes{10.95}{10.95}{8}{5}
\DeclareMathSizes{12}{12}{8}{5}
\DeclareFontFamily{U}{euf}{}
\DeclareFontShape{U}{euf}{m}{n}{<->eufm10}{}
\startlocaldefs
\newtheorem{theorem}{Theorem}[section]
\newtheorem{lemma}[theorem]{Lemma}
\newtheorem{proposition}[theorem]{Proposition}
\newtheorem{corollary}[theorem]{Corollary}
\newtheorem{step}[theorem]{Lemma}
\endlocaldefs
\input{cross_document_labels.tex}
\input{print_layout.tex}
\newcommand{\supref}[1]{\OtherType{#1}~\OtherNumber{#1}}
\begin{document}
\begin{frontmatter}
\title{Universality and Scaling Limits of Random Walks in Dynamically Resampled Heavy-Tailed Resistance Environments}
\runtitle{Ordinary-renewal resistance environments}
\begin{aug}
  \PrintAuthor{Tsan Hsun Weng}
\end{aug}
\begin{abstract}
We study a walk on the integer line whose edge resistances are replaced
at independent renewal times. Both resistances and lifetimes have
infinite mean, with tail indices $\alpha,\beta\in(0,1)$. The environment
and the conditional path law have a joint scaling limit from age zero.
Its spatial exponent $\alpha/(1+\alpha)$ determines the dimensions
of the image and graph. The lifetime index is absent from this exponent
but can be recovered from a correction to the annealed second moments
of the increments. Uniqueness of a Brownian clock with time-dependent
resistances connects the microscopic walk to the limiting law.
\end{abstract}
\end{frontmatter}
\makeatletter
% Separate headings from proofs in the expert-reading edition.
\renewcommand\section{\@startsection{section}{1}{\z@}{-2.5ex plus -.4ex}{1ex}
   {\normalfont\bfseries\raggedright}}
\renewcommand\subsection{\@startsection{subsection}{2}{\z@}{-2ex plus -.3ex}{.6ex}
   {\normalfont\itshape\raggedright}}
\makeatother
\AfterAbstract

\section{Introduction}\label{sec:main}

Consider a walk on the integer line. A large edge resistance can delay the
walk for as long as that resistance stays in place. On each edge an
ordinary renewal process decides when to draw a new resistance. The
renewal processes continue to run while the walk is elsewhere. All start
at age zero.

Two questions arise when both the resistance and the time between
renewals have infinite mean. Does a single scaling limit describe the
walk from age zero? If so, does that limit remember how often the
resistances were replaced? These questions concern different features
of the law.

The resistance index governs the distance travelled. The lifetime
index governs a correction that can be detected using the annealed
law of the increments. Theorems~\ref{th:mainall}--\ref{th:betatracer}
give the convergence, geometric consequences and recovery formula,
respectively. We first specify the normalization shared by the
three assertions.

\subsection*{Model and principal results}
\phantomsection\addcontentsline{toc}{subsection}{Model and principal results}
\hypertarget{nt:M:83}{}\label{nt:M:83}Index edge $[i,i+1]$ by $i\in\mathbb Z$. On this edge the $j$th
interarrival time is $W_{ij}>0$ and the corresponding resistance is
$1\le R_{ij}<\infty$, for $j\ge0$. The two arrays are independent.
Within each array the entries are independent copies of a common
finite random variable, denoted by $W$ and $R$, respectively. Assume
\[
   \mathbb P(R>r)\sim r^{-\alpha}L_R(r),\qquad
   \mathbb P(W>u)\sim u^{-\beta}L_W(u),
          \qquad 0<\alpha,\beta<1 ,
\]
where the two functions are positive and slowly varying at infinity.
These hypotheses allow atoms in either distribution.

\hypertarget{nt:M:96}{}\label{nt:M:96}In microscopic time the renewal epochs are $S_{i0}=0$ and
$S_{ij}=\sum_{k=0}^{j-1}W_{ik}$ for $j\ge1$. Define
$R_i(\tau)=R_{ij}$ for $S_{ij}\le\tau<S_{i,j+1}$. Given the
complete microscopic history $\omega$, the walk $X$ starts at zero. At
time $\tau$ it jumps from $i$ to $i+1$ at rate $R_i(\tau)^{-1}$
and from $i$ to $i-1$ at rate $R_{i-1}(\tau)^{-1}$. The rate bound
two gives a conservative walk by thinning a rate-two Poisson process.
The epochs have no finite accumulation point: choose $d>0$ with
$\mathbb P(W>d)>0$ \hspace*{2sp}and apply independence to the infinitely many
waits on each of the countably many edges.\kern-2sp

\hypertarget{nt:M:107}{}\label{nt:M:107}Choose a nondecreasing resistance scale $a_n$\hypertarget{nt:M:exact-01}{}\label{nt:M:exact-01} such that
$n\mathbb P(R>a_n)\to1$, and set $T_n=na_n$. The normalization preceding \supref{lem:scloud} constructs this scale by monotone inversion. Multiplying the
scale by a factor tending to one preserves these normalizations.

\hypertarget{nt:M:131}{}\label{nt:M:131}Across $n$ static edges the characteristic
total resistance is $a_n$, regularly varying with exponent $1/\alpha$.
The traversal-time scale $T_n=n a_n$ suggests the displacement exponent
$\gamma=\alpha/(1+\alpha)$. The supplementary remark on the static
traversal scale (p.~\otherpage{rem:static-scale}) gives the derivation.
For evolving resistances the short-gate estimates start in
Section~\ref{sec:paid-full}.

\hypertarget{nt:M:145}{}\label{nt:M:145}On the spatial mesh $1/n$ record every interval by its position,
forward birth, lifetime and height:
\[
   \Xi_n=\sum_{i\in\mathbb Z}\sum_{j\ge0}
      \delta_{((i+1/2)/n,S_{ij}/T_n,W_{ij}/T_n,R_{ij}/a_n)} .
\]
The midpoint is the location of the corresponding dual site. Recording left endpoints instead would shift each edge mark
to the left by $1/(2n)$.
For a continuous compactly supported test the error is bounded by its
modulus of continuity at $1/(2n)$ times the number of marks in a fixed
enlargement of its support. These counts are tight by \supref{lem:scloud},
so either convention gives the same vague limit.
On a compact set of coordinates the birth times are bounded,
lifetimes are bounded away from zero and only finitely many edges
occur, so this point measure is locally finite. Write $\Xi$ for the
Poisson random measure on $\mathbb R\times[0,\infty)\times(0,\infty)^2$
with intensity
\begin{equation}\label{eq:soup}
    dx\,\frac{b^{\beta-1}\,db}{\Gamma(\beta)\Gamma(1-\beta)}
            \,\beta l^{-1-\beta}\,dl\,\alpha r^{-1-\alpha}\,dr .
\end{equation}
Write $c_\beta=[\Gamma(\beta)\Gamma(1-\beta)]^{-1}$ for the birth normalizer. Here a point $(x,b,l,r)$ lives at $x$ from forward age $b$ to $b+l$.
We use the vague topology on point measures.

\hypertarget{nt:M:169}{}\label{nt:M:169}Let $\Pi_n$ be the law of $u_{\mathrm f}\mapsto X(T_nu_{\mathrm f})/n$
given $\omega$. It is a random probability on the local Skorokhod
$J_1$ path space. Probabilities on that space carry the weak topology.

\begin{theorem}[Joint convergence of the environment and conditional path law]\label{th:mainall}
For every fixed pair $(\alpha,\beta)\in(0,1)^2$ there is a measurable
kernel $\xi\mapsto\Pi(\xi)$ such that the full sequence satisfies
\[
    (\Xi_n,\Pi_n)\ \Longrightarrow\ (\Xi,\Pi(\Xi)).
\]
The kernel is determined up to the law of $\Xi$ by the untrimmed dual
clock and entrance from age zero. It gives full mass to continuous
conservative paths almost surely. The joint convergence includes any
fixed finite number of walkers sampled independently conditional on
their environment.

\hypertarget{nt:M:185}{}\label{nt:M:185}To obtain the same kernel by lifetime cutoffs, hold a restarted path at
zero up to a fixed age $a_{\rm ent}>0$. First take the row limit with a fixed
positive lifetime cutoff. Next decrease the cutoff to zero on the
common limiting cloud. Finally let $a_{\rm ent}\downarrow0$.

\hypertarget{nt:M:190}{}\label{nt:M:190}For rational $0<s<t$, write $D_n(s,t)$ for the unscaled displacement
of a fresh walker started at zero at $sT_n$ and observed at $tT_n$.
Write $D_{n,\delta}(s,t)$ for the displacement after setting the
resistance to one on each interval of lifetime less than $\delta T_n$.
Then
\begin{equation}\label{eq:goaldisp}
 \lim_{\delta\downarrow0}\limsup_{n\to\infty}
 \frac{\mathbb E D_{n,\delta}(s,t)^2-\mathbb E D_n(s,t)^2}{n^2}=0 .
\end{equation}
The normalized kernel depends only on the two indices.
\end{theorem}

\hypertarget{nt:M:202}{}\label{nt:M:202}Write $Z$ for a tracer whose path law is the mean of $\Pi(\Xi)$.
For a set $E$ of times write $\dim_{\rm H}E$ for its Hausdorff dimension.

\begin{theorem}[Self-similarity, increment regularity and path dimensions]\label{th:pathgeometry}
Let $\gamma=\alpha/(1+\alpha)$. For every $c>0$,
$(Z_{ct})_{t\ge0}$ has the law of $(c^\gamma Z_t)_{t\ge0}$.
For each deterministic $0\le s<t$, the law of $Z_t-Z_s$ has a
Lebesgue density bounded by $C(t-s)^{-\gamma}$. Its conditional
density given the cloud exists almost surely and its squared $L^2$
norm has expectation at most $C(t-s)^{-\gamma}$.

Fix a nonempty deterministic Borel set $E$ in a bounded time interval
and write $d_E=\dim_{\rm H}E$\hypertarget{nt:M:exact-02}{}\label{nt:M:exact-02}. Almost surely,
\[
 \dim_{\rm H} Z(E)=\min\{1,d_E/\gamma\},\qquad
 \dim_{\rm H}\{(t,Z_t):t\in E\}
     =\min\{d_E/\gamma,d_E+1-\gamma\}.
\]
In particular the graph has dimension $2-\gamma$ on every nondegenerate
time interval simultaneously, almost surely. The constants in the
density bounds are finite for each fixed pair of indices and are
independent of $s,t$.
\end{theorem}

\hypertarget{nt:M:226}{}\label{nt:M:226}\begin{theorem}[Identification from annealed increment second moments]\label{th:betatracer}
Let $Z$ have the annealed law of Theorem~\ref{th:mainall} and set
$\gamma=\alpha/(1+\alpha)$. Denote by $Z^{\rm frz}$ the normalized
static barrier tracer: its reversed dual uses the atoms of a Poisson
measure of intensity $dx\,\alpha r^{-1-\alpha}dr$ with Brownian
local-time weight $r/2$. Put $m_2=\mathbb E[(Z^{\rm frz}_1)^2]$.
For elapsed log age $w\ge0$ and frequency $\zeta>0$ define $K_Z$
by the nonnegative extended integral below. Its value is finite
for $\zeta>2\gamma$.
\begin{align*}
 \mathcal V(w)&=\mathbb E[(Z_{\exp(w)}-Z_1)^2],
 &K_Z(\zeta)&=\frac{\zeta^2}{2}\int_0^\infty e^{-\zeta w}\mathcal V(w)\,dw,\\
 c_{\rm frz}&=m_2\Gamma(1+2\gamma)/2,
 &K_0(\zeta)&=c_{\rm frz}\zeta^{1-2\gamma}.
\end{align*}
For each fixed $(\alpha,\beta)\in(0,1)^2$ there are $0<c<C<\infty$
and $\zeta_0>0$, depending only on this pair in the stated
normalization, for which
\[
 c\zeta^{\beta-1}\le K_Z(\zeta)/K_0(\zeta)-1
       \le C\zeta^{\beta-1},\qquad \zeta\ge\zeta_0 .
\]
The increment moments determine $\gamma$, then $\alpha=\gamma/(1-\gamma)$,
$c_{\rm frz}$ and $\beta$ through the limits
\begin{align*}
 1-2\gamma&=\lim_{\zeta\to\infty}\frac{\log K_Z(\zeta)}{\log\zeta},
 &c_{\rm frz}&=\lim_{\zeta\to\infty}\zeta^{2\gamma-1}K_Z(\zeta),\\
 \beta&=1+\lim_{\zeta\to\infty}
    \frac{\log(K_Z(\zeta)/K_0(\zeta)-1)}{\log\zeta}.
\end{align*}
\end{theorem}
\subsection*{Why the clock has to be identified}
\phantomsection\addcontentsline{toc}{subsection}{Why the clock has to be identified}
Physical time determines which resistances are active at a visit.
The active resistances determine how much physical time elapses
during that visit. To construct the reverse motion one must solve
both requirements on the same Brownian path. In a fixed resistance
field the active measure is already given. A visit-indexed waiting
rule would miss the renewals that occur while the walker is
elsewhere \cite{BAT15}.

\hypertarget{nt:M:267}{}\label{nt:M:267}Fix forward ages $0<s<t$ and a deterministic dual starting location $z$.
In the reverse walk, elapsed calendar time $v\in[0,t-s]$ corresponds to
forward age $t-v$. Let $B$ be Brownian motion from $z$, independent
of $\Xi$. Its operational time is $q$; its local time is normalized by
$\int f(x)L_q^x\,dx=\int_0^q f(B_y)\,dy$ for bounded measurable $f$.
Put $H=t-s$. For an interval born at forward age $b_{\mathrm f,j}$
with lifetime $l_j$, its activity indicator in this calendar is
\[
 \chi_j(v)=
 \begin{cases}
 {\bf1}_{\{t-b_{\mathrm f,j}-l_j\le v<t-b_{\mathrm f,j}\}},&0\le v<H,\\
 {\bf1}_{\{b_{\mathrm f,j}\le s<b_{\mathrm f,j}+l_j\}},& v\ge H .
 \end{cases}
\]
The first line is right-continuous as reverse time increases.
The second uses the forward right-continuous snapshot at $s$ for
the entire frozen continuation. The distinction matters when a
microscopic edge renews exactly at $sT_n$. The dual clock $A$ must solve\hypertarget{nt:M:exact-03}{}\label{nt:M:exact-03}
\begin{equation}\label{eq:rawfull}
 A(q)=\frac12\sum_j r_j\int_0^q\chi_j(A(y))\,dL_y^{x_j},
       \qquad Y_v=B_{A^{-1}(v)} .
\end{equation}
The natural-scale motion $Y$ lives at the cuts separating adjacent
vertices of the microscopic forward walk. Section~\ref{sec:squaretransfer}
recovers forward transition probabilities by asking on which side
of a starting vertex the reversed motion ends.

The unknown clock occurs inside every indicator in \eqref{eq:rawfull}.
A solution is a continuous nondecreasing function, finite on compact
operational intervals, starting at zero and satisfying the equation at
every reading. Competitors may use the entire Brownian path. In fact
finiteness of the right side on compacts already gives continuity:
each term is an atomless positive measure in $y$, its sum is locally
finite, and a countable sum of atomless measures is atomless.
For each fixed window and start, Theorem~\ref{th:newborn} proves
uniqueness on an event of full joint probability. Prescribed countable
families can be treated on one event. Corollary~\ref{cor:reversezero}
identifies the terminal reading when the reverse calendar reaches
forward age zero.

Summing a gross budget illustrates the obstruction. In a bounded spatial
interval and a compact birth interval inside $(0,\infty)$, the intensity
integral for the contribution $\min(l,r)$ from $0<l<1$ is proportional to
\[
 \int_0^1 l^{-1-\beta}
 \left(\alpha\int_0^l r^{-\alpha}\,dr+
              \alpha l\int_l^\infty r^{-1-\alpha}\,dr\right)dl
       =\frac1{1-\alpha}\int_0^1 l^{-\alpha-\beta}\,dl .
\]
When $\alpha+\beta\ge1$ even the Poisson sum is infinite almost surely.
Indeed $1-e^{-z}\ge(1-e^{-1})z$ for $0\le z\le1$, so the Poisson
Laplace functional gives zero for the expectation of the exponential
of the negative sum. The divergence does not determine the amount of
time a path actually spends at these barriers.

\subsection*{Relation to existing methods}
\phantomsection\addcontentsline{toc}{subsection}{Relation to existing methods}

Static resistance walks and singular diffusions already exhibit the
spatial scale $\gamma$ \cite{KK84,FIN02,Fag12,CKS25}. The
space--time ergodic conductance results of \cite{B19,BP23} require
stationary time shifts. Ordinary renewal starts at a designated age;
its probability of covering a window changes if both endpoints are
moved forward by the same amount. Related constant-speed models and
null-recurrent trap dynamics have different generators or site
dynamics \cite{CS26,FG26}.

\hypertarget{nt:M:334}{}\label{nt:M:334}The evolving mass is also singular in time. Write
$m_{u_{\mathrm f}}=\sum_j r_j{\bf1}_{\{b_{\mathrm f,j}\le u_{\mathrm f}<b_{\mathrm f,j}+l_j\}}
\delta_{x_j}$ for the active resistance measure at forward age $u_{\mathrm f}$.
At each fixed positive age the mass on a compact spatial interval is
finite almost surely by the snapshot calculation in \supref{lem:scloud}. Take a smooth compactly supported $f$ equal to one on a
nonempty interval. In each compact calendar interval of positive
length inside $(0,\infty)$, restrict births to its middle third and
lifetimes to less than one third of its length. The integral of
$l^{-1-\beta}$ over those lifetimes diverges. For each integer $M$
there are almost surely gates there of height greater than $M$ where
$f=1$. Each is active for positive time. Consequently
$u_{\mathrm f}\mapsto\int f^2\,dm_{u_{\mathrm f}}$ has infinite
essential supremum on the block. This prevents direct application of
the tested-form regularity in \cite{Par20}. Loss of the mass at an
individual site also prevents uniform equivalence of the time slices
as used in \cite{KS18}. Time changes by time-dependent multipliers
of a fixed generator are treated under other temporal hypotheses in
\cite{DGPR21}.

The potential comparison uses familiar tools from martingale theory
\cite{Lowther08,JP23,BLU26}. Howitt and Warren \cite{HW09} use
collision local times to describe interacting coordinates of stochastic
flows. Here the lagged collision estimate bounds the error of inserting
one time-dependent mass. Frozen-to-dynamic frequency comparisons
likewise have a history in hopping models \cite{DRN85}. Harrison and
Zwanzig \cite{HZ85} obtain a shifted static response in an
effective-medium treatment of bond rates fluctuating between two
values. The present two-sided response bound is derived for the
annealed tracer in the specified renewal environment. Its proof uses
the full distribution of refresh rates and the projection of the
frozen minimizer onto the slowly refreshing types.

\section*{Dependencies and terminology}
\phantomsection\addcontentsline{toc}{section}{Dependencies and terminology}
\begin{center}
 \includegraphics[width=.97\linewidth]{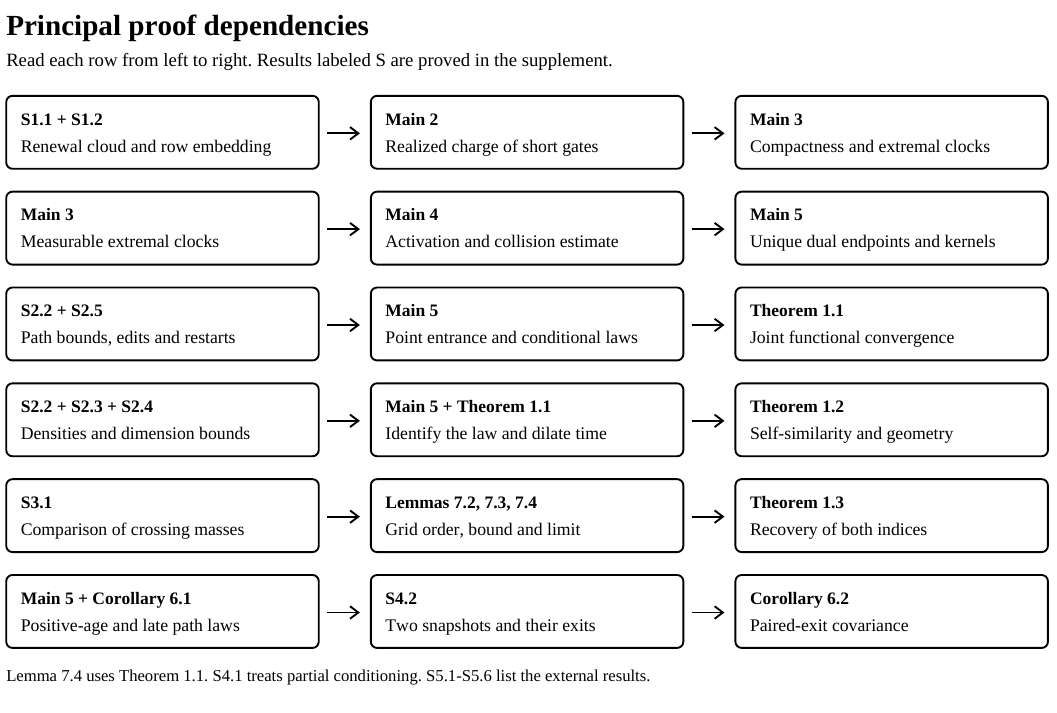}
\end{center}
\noindent The arrows record the principal implications. Supplementary
numbers begin with S. In particular the positive-window clock
construction precedes the forward path law. The calculation of two
exit directions uses a single-restart limit already proved in
Section~\ref{sec:laterestarts}.

\subsection*{Terms used in the clock proofs}
\begin{description}
\item[Cloud.] The Poisson configuration $\Xi$ of renewal intervals
in \eqref{eq:soup}; $\xi$ denotes a realization.
\item[Gate.] One interval $(x,b_{\mathrm f},l,r)$ of the cloud, or
its microscopic counterpart, carrying the fixed resistance $r$ over
its lifetime.
\item[Persistent gate.] A gate active throughout the specified
observation window. Its contribution is available at every physical
time in that window.
\item[Charge.] The term of \eqref{eq:rawfull} contributed by a
single gate during the operational interval under consideration.
\item[Payment.] A lower bound on the advance of the clock forced
by a persistent gate. In particular a local-time increment
$\Delta L$ at such a site requires a payment $r\Delta L/2$.
\item[Witness.] A persistent gate selected in a specified spatial
cell whose height meets the resistance threshold used in a crossing
estimate.
\end{description}

\hypertarget{nt:M:397}{}\label{nt:M:397}\noindent\textit{Time and constants.}
Microscopic physical time is $\tau$; forward macroscopic age is
$u_{\rm f}=\tau/T_n$. Reverse elapsed time $v$ corresponds to
forward age $t-v$ on $0\le v\le H=t-s$. Brownian operational time
$q$ corresponds to $v=A(q)$. Elapsed log age $w$ corresponds to
forward age $\exp(w)$ when observations start at age one.

\hypertarget{nt:M:404}{}\label{nt:M:404}For random variables and events we write $\mathbb P$ for probability,
$\mathbb E$ for expectation and $\mathcal L$ for law. An indicator is
$\mathbf1_F$ and a unit point mass is $\delta_x$. The gamma function
is $\Gamma$. We write $\Longrightarrow$ for weak convergence\hypertarget{nt:M:exact-04}{}\label{nt:M:exact-04},
$f\sim g$ for $f/g\to1$, and $f\asymp g$ for bounds above and below
by positive multiples. The operations $\wedge,\vee$ take a minimum
and maximum, and $\lfloor x\rfloor,\lceil x\rceil$ give the lower and
upper integer parts\hypertarget{nt:M:exact-05}{}\label{nt:M:exact-05}. For each fixed environmental realization,
$\mathcal F_q$ denotes the usual augmented filtration\hypertarget{nt:M:exact-06}{}\label{nt:M:exact-06} of the Brownian
driver up to operational time $q$; $\mathcal F_\sigma$ denotes its
stopped sigma-field at a Brownian stopping time $\sigma$.

Constants are local to the statement in which they occur. In row
estimates the fixed laws of $R,W$, their slowly varying factors
and the normalization sequence may affect the threshold for large
$n$ or large microscopic times. A bound for a fixed index pair
does not imply uniformity as either index approaches the boundary.
Positive-age window constants may depend on both endpoints. Box
constants may depend on the two absorbing endpoints. Dependence
on an auxiliary cut, a moment order, a probability tolerance or a
chosen power loss is given in the relevant estimate. We suppress
these fixed inputs when describing variation in the row, lifetime
band, resistance height or inserted mark.

\section{Persistent barriers and short-lived gates}
\label{sec:paid-full}
The charge from a short-lived gate depends on the Brownian local time
accumulated while the interval is active. A path can select unusually
large resistances in the cells it visits. We control that selection
by first bounding the path's spatial range using barriers present
throughout the window, then estimating the largest sum over every
cell it might visit.

\emph{Proof roadmap.}
Lemma~\ref{step:persistent-aperture} uses a persistent gate in each
spatial cell to control the range and the local-time maximum during a
short interval. Lemma~\ref{step:renewal-cell} controls the largest
cell sum without assuming independence of the renewals on one edge.
Lemma~\ref{step:lifetime-band} applies those two estimates on
different time scales. Theorem~\ref{th:paidfull} sums the resulting
dyadic bounds, including the lowest lattice band.

\hypertarget{nt:M:446}{}\label{nt:M:446}Fix $0<s<t$, $H=t-s$, and a bounded interval $I$.
Use elapsed reverse time from $t$ to $s$, Brownian motion $B$ started in
$\overline I$, and its occupation-density local time $L^x$. Stop the
driver on hitting an endpoint, at operational time $\rho$. Write
$r=R/a_n$, and $l=W/T_n$. We also use forward windows
$[B_n,B_n+HT_n]$ in unscaled units, with deterministic $B_n/T_n\to\infty$.
The estimates below refer to charge before absorption and before the end
of the physical window. After the window ends, the contribution of the frozen snapshot is estimated in Corollary~\ref{cor:fullpaid}.

Unless a formula gives a numerical constant, a local bound in this
section may depend on the indices, the two microscopic laws and
their chosen normalizations, the fixed window, and the size of the
box. Bounds prescribed with a moment or a failure exponent may also
depend on that exponent and on the auxiliary power losses chosen
below. For a late sequence, the first admissible row can depend on
the sequence: persistence eventually has a fixed positive lower
bound. The estimates state explicitly when they are uniform in the
remaining row, starting site, scale or truncation. The corresponding
Poisson constants use the indices and the window in place of the
microscopic laws.

\hypertarget{nt:M:467}{}\label{nt:M:467}In the Poisson model keep all persistent gates and any additional measurable
mark truncation for which a clock has been constructed. In a row one
may lower the resistance of nonpersistent intervals, including resetting
them to one, while retaining the persistent site masses. If gate $j$ is
retained with mass $\widetilde r_j\le r_j$, its charge is
$\tfrac12\widetilde r_j\int \chi_j(A)\,dL^{x_j}$ on the specified horizon.

\hypertarget{nt:M:474}{}\label{nt:M:474}For a nondecreasing continuous solution, work on an operational
segment $[q_1,q_2]$ before absorption. If $\mu_j$ is the positive
Stieltjes measure charged by gate $j$, then $\mu_j\le dA$ there.
For continuous nondecreasing $A$, the image of $dA|_{[q_1,q_2]}$
under $A$ is Lebesgue measure on $[A(q_1),A(q_2)]$. Indeed the preimage
of a level has zero $dA$ mass, and the preimage of an open interval
of levels has mass equal to its length clipped to the attained
range. Before freezing, $\mu_j$ is supported on the preimage
of an interval of levels of length $l_j$. Its total there is at most
$l_j$, and all charges together on the window total at most $H$.
This argument allows flat portions in the row clock.

\hypertarget{nt:M:486}{}\label{nt:M:486}Write $\bar F(r)=\mathbb P(R>r)$, $\bar G(y)=\mathbb P(W>y)$ and
$U_{\rm ren}=\sum_{j\ge0}\mathcal L(S_j)$\hypertarget{nt:M:exact-07}{}\label{nt:M:exact-07}, including the renewal at zero.

\hypertarget{nt:M:489}{}\label{nt:M:489}The persistent clock at operational reading $q$ is $P_{\rm per}(q)=\tfrac12\sum_{\rm persistent}rL^x_{q\wedge\rho}$.
It satisfies $dP_{\rm per}\le dA$ before absorption on every retained system.
Persistent gates also belong to the terminal snapshot.

\subsection*{Persistent barriers and Brownian local time}
\phantomsection\addcontentsline{toc}{subsection}{Persistent barriers and Brownian local time}

\hypertarget{nt:M:496}{}\label{nt:M:496}The persistent clock depends on the environment and Brownian motion
alone. Its hitting readings are stopping times even if an admissible
competitor for the full clock anticipates the Brownian path. In
the next lemma $q_1,q_2$ denote Brownian operational times and $u$ is
a width on the persistent clock.

\hypertarget{nt:M:502}{}\label{nt:M:502}\begin{step}[Brownian motion on a persistent-clock interval]
\label{step:persistent-aperture}
Fix $0<\varepsilon_0<\gamma/4$, $M_{\rm per}<\infty$ and $m>0$. For sufficiently small
$u>0$ there is an event of probability at least $1-Cu^m$ on which
every $0\le q_1\le q_2\le\rho$ with $P_{\rm per}(q_2)\le M_{\rm per}$ and
$P_{\rm per}(q_2)-P_{\rm per}(q_1)\le u$ satisfies
\[
 \operatorname{diam} B([q_1,q_2])\le C u^{\gamma-2\varepsilon_0},\qquad
 \sup_x(L_{q_2}^x-L_{q_1}^x)\le C u^{\gamma-3\varepsilon_0}.
\]
This holds for the Poisson cloud and uniformly for sufficiently
large rows with $uT_n\ge1$, at fixed positive age or at the indicated
late ages. The probability estimate is uniform in the Brownian
starting position in $\overline I$.
\end{step}

\begin{proof}

\hypertarget{nt:M:520}{}\label{nt:M:520}\emph{A witness in each spatial cell.}
In this proof \(u\) is a width in persistent-clock levels. All
stopping readings below are in Brownian operational time. On one
edge, exactly one interval contains the left endpoint \(sT_n\). It
lasts past \(tT_n\) with probability
\[
\begin{aligned}
 p_{{\rm cov},n}
 &=\int_{[0,s]}\frac{\bar G(T_n(t-z))}{\bar G(T_n)}
                      \,\bar G(T_n)U_{\rm ren}(T_n\,dz)\\
 &\longrightarrow p_{\rm cov}(s,t)
 =c_\beta\int_0^s z^{\beta-1}(t-z)^{-\beta}\,dz>0 .
\end{aligned}
\]
Here \(c_\beta=[\Gamma(\beta)\Gamma(1-\beta)]^{-1}\).
The future wait at a renewal is independent of its birth time.
The renewal-measure convergence in supplementary \supref{lem:scloud}
and uniform tail convergence for \(t-z\in[t-s,t]\) give the limit.

\hypertarget{nt:M:539}{}\label{nt:M:539}For the late window, \(B_n+HT_n\le (1+\varepsilon)B_n\) eventually.
Applying the preceding renewal integral to the larger interval $[B_n,(1+\varepsilon)B_n]$ with scale \(B_n\) bounds the lower limit of
persistence by \(p_{\rm cov}(1,1+\varepsilon)\uparrow1\). Thus on every
row in question persistence has probability at least some \(p_0>0\).
Conditional on the schedule, the resistance of the covering interval
has the original mark law. In the cloud, integrating \eqref{eq:soup}
over \(0<b\le s,\ l>t-b\) gives the persistent intensity
\(p_{\rm cov}(s,t)\,dx\,\alpha r^{-1-\alpha}dr\).

\hypertarget{nt:M:548}{}\label{nt:M:548}Put \(d_{\rm cell}=u^{\gamma-\varepsilon_0}\). An eligible witness is a persistent gate of mass
\(r>K u/d_{\rm cell}\) in the middle half of a complete mesh cell of length
\(d_{\rm cell}\) inside \(I\). The choice of the fixed \(K\) will follow from
the Brownian crossing estimate. In the cloud the mean number of
witnesses in a given middle half is
\(\tfrac12 p_{\rm cov}(s,t)K^{-\alpha}d_{\rm cell}^{1+\alpha}u^{-\alpha}\).

\hypertarget{nt:M:555}{}\label{nt:M:555}In the rows \(n\ge cT_n^{\gamma-\varepsilon_0/2}\) for large \(n\), by inversion
of \(T_n\). As \(T_n\ge 1/u\), \(n d_{\rm cell}\ge c u^{-\varepsilon_0/2}\); the middle half
has length \(d_{\rm cell}/2\) and therefore contains at least
\(n d_{\rm cell}/2-1\) lattice midpoints. For small \(u\) this is at
least \(c' n d_{\rm cell}\). Put \(x=Ku/d_{\rm cell}<1\). Above a fixed
unscaled threshold for \(a_n x\), lower Potter bounds give
\(n\bar F(a_n x)\ge c x^{-\alpha+\kappa_R}\) for \(0<\kappa_R<\alpha\).
Below that threshold \(\bar F(a_n x)\) is bounded below by its
positive value at the threshold.

\hypertarget{nt:M:564}{}\label{nt:M:564}Multiplying the row success probabilities by the number of
candidate sites, the mean number of eligible witnesses per cell is at least
\[
 c_K\min\{n d_{\rm cell},\; d_{\rm cell}^{1+\alpha-\kappa_R}u^{-\alpha+\kappa_R}\}.
\]
The second expression inside the minimum is \(u\) to the power
\(-(1+\alpha)\varepsilon_0+\kappa_R(1-\gamma+\varepsilon_0)\), since
\(\gamma(1+\alpha)=\alpha\). Choose \(\kappa_R\) so that this power is
negative. In both models the mean count is then at least
\(c u^{-\eta}\) for some \(\eta>0\)\hypertarget{nt:M:exact-08}{}\label{nt:M:exact-08}. Independence across row sites,
or the Poisson void probability, bounds the chance that any complete
cell has no witness by \(C_I d_{\rm cell}^{-1}\exp(-c u^{-\eta})\). On the
complement choose one witness per cell measurably, for example the
leftmost gate meeting the threshold.

\hypertarget{nt:M:579}{}\label{nt:M:579}\emph{A crossing probability at stopping readings.}
Condition on a witnessing environment. Its persistent mass is finite
in \(I\), since \(\int(1\wedge r)\alpha r^{-1-\alpha}dr<\infty\)
in the cloud and there are finitely many grid sites in a row.
Consequently the local-time sum for \(P_{\rm per}\) converges uniformly on
operational compacts, and \(P_{\rm per}\) is continuous and Brownian-adapted.
Set \(\sigma(0)=0\) and
\(\sigma(c)=\rho\wedge\inf\{q:P_{\rm per}(q)\ge c\}\) for \(c>0\).
For \(j=0,\ldots,\lfloor M_{\rm per}/u\rfloor\) the readings
\(\sigma(ju)\) and \(\sigma((j+3)u)\) are stopping times. Between
them the increment of \(P_{\rm per}\) is at most \(3u\), even if absorption
prevents attainment of the upper level.

\hypertarget{nt:M:592}{}\label{nt:M:592}The relevant test is one-sided. For Brownian motion started at zero
let \(\tau_d\) be its first hit of \(d>0\). Take \(f\) constant on
\((-\infty,0]\), linear on \([0,d]\), with \(f(d)=1\) and derivative
jump \(2\lambda f(0)\) at zero. The slope is \(2\lambda f(0)\), so
\(f(0)=(1+2d\lambda)^{-1}\). It\^o--Tanaka makes
\(e^{-\lambda L^0}f(B)\) stopped at \(\tau_d\) a bounded martingale.
Since \(\tau_d<\infty\) almost surely, \(L_{\tau_d}^0\) is exponential
of mean \(2d\). A rightward passage through a witness of mass \(r\)
and then through the point \(d=d_{\rm cell}/5\) to its right therefore requires
\[
 \tfrac12 r L^0_{\tau_d}\le3u,\qquad
 \mathbb P\{L_{\tau_d}^0\le 6u/r\}
 =1-\exp[-3u/(rd)]\le 15u/(r d_{\rm cell})\le15/K .
\]
Take \(K\ge30\). Reflecting the Brownian path about the witness changes a leftward passage into this rightward passage and preserves its local-time law. The two-sided local time used for the grid embedding in
supplementary \supref{lem:sembed} has mean equal to the exit radius.

Start at \(\sigma(ju)\) and condition on the path up to this reading.
List the chosen witnesses of the complete cells to its right. On the
\emph{full} post-reading Brownian path, stop first at each witness
\(x\) and next at \(x+d_{\rm cell}/5\). The target lies in its cell and precedes
the next witness. The segments are chronologically disjoint, even
with backtracking. Strong Markov at the consecutive witness hits
gives independent copies of the preceding exponential variable.
Crossing \(J\) whole cells to the right inside the stopped bracket
requires all \(J\) tests to succeed on this full path. No conditioning
on the success of the stopped crossing enters their distribution.
Allowing for the starting cell and the two partial end cells yields
\[
 \mathbb P\!\left\{\sup_{\sigma(ju)\le v\le\sigma((j+3)u)}
   |B_v-B_{\sigma(ju)}|>(J+3)d_{\rm cell}\ \bigm|\ \mathcal F_{\sigma(ju)}\right\}
 \le 2\,2^{-J}.
\]
The two directions are combined by a union bound.

\hypertarget{nt:M:627}{}\label{nt:M:627}Choose \(J=\lceil u^{-\varepsilon_0}\rceil\). Summing over \(O_{M_{\rm per}}(u^{-1})\)
brackets and adding the missing-witness probability gives a
simultaneous diameter bound \(D_u=C u^{\gamma-2\varepsilon_0}\) except on an
event of probability \(O_m(u^m)\) for every \(m\). On this range
event each bracket ends before the fresh full Brownian motion, measured
from its start, exits \((-2D_u,2D_u)\).

\hypertarget{nt:M:634}{}\label{nt:M:634}\emph{Moments of the maximum local time.}
Let \(\tau_{\rm exit}\) be the exit reading from \((-1,1)\). For
each interval \(E\subset[-1,1]\), its occupation time and moments satisfy
\[
 \begin{aligned}
 O_E&=\int_0^{\tau_{\rm exit}}\mathbf1_E(B_v)\,dv,\\
 \sup_z\mathbb E_z O_E&\le C |E|,\qquad
 \sup_z\mathbb E_z O_E^p\le p!(C|E|)^p,\quad p=1,2,\ldots .
 \end{aligned}
\]
For the first inequality, the killed Green kernel from \(z\) to \(y\)
is \((1+\min(z,y))(1-\max(z,y))\), bounded on the square. Its
zero boundary values and derivative drop of two at \(y\) give the
occupation identity by It\^o's formula, initially against continuous tests. Indeed,
at $\tau_{\rm exit}\wedge N$ the stopped-square identity gives
$\mathbb E_z(\tau_{\rm exit}\wedge N)
=\mathbb E_z B_{\tau_{\rm exit}\wedge N}^2-z^2\le1-z^2$.
Monotone convergence proves integrability of the exit reading. As
the stopped positions converge to a boundary point and have modulus
at most one, bounded convergence gives equality
$\mathbb E_z\tau_{\rm exit}=1-z^2$. Approximate the interval indicator to get the
estimate. For the second inequality, order the \(p\) integration
times and apply the first inequality to the last one conditionally
on its predecessor, iterating \(p\) times.

In the Tanaka difference \(L_{\tau_{\rm exit}}^x-L_{\tau_{\rm exit}}^y\) the endpoint terms
are bounded by \(2|x-y|\), and the martingale bracket is at most
\(4O_{[x,y]}\) for \(x<y\). The martingale moment inequality and the
last display imply, for \(0<y-x\le1\),
\[
 \sup_z\mathbb E_z|L_{\tau_{\rm exit}}^x-L_{\tau_{\rm exit}}^y|^{2p}\le C_p|y-x|^p .
\]
Tanaka at one fixed \(x\), with bracket bounded by \(\tau_{\rm exit}\), gives
all moments there by the occupation estimate for \(E=(-1,1)\).

\hypertarget{nt:M:669}{}\label{nt:M:669}On the spatial mesh of width \(2^{-i}\) there are \(O(2^i)\)
neighbor increments. The \(L^{2p}\) norm of their maximum is
at most \(C_p2^{-i(p-1)/(2p)}\). For \(p>1\) this is summable in
\(i\). Approximating each \(x\) by successive dyadic points and
using continuity proves \(\mathbb E(\sup_x L_{\tau_{\rm exit}}^x)^{p_{\rm LT}}<\infty\)
for every \(0<p_{\rm LT}<\infty\). Brownian scaling multiplies this maximum
by \(2D_u\) on exit from the enlarged bracket radius. Without
conditioning on the range event, Markov's inequality therefore bounds
the probability of any excessive local-time increment \emph{on} that
event by
\[
 C_{p_{\rm LT},M_{\rm per}}u^{-1}
 \left(\frac{2D_u}{u^{\gamma-3\varepsilon_0}}\right)^{p_{\rm LT}}
 \le C'_{p_{\rm LT},M_{\rm per}}u^{\varepsilon_0 p_{\rm LT}-1}.
\]
Choose \(p_{\rm LT}>(m+1)/\varepsilon_0\) and include the earlier failures.

Take two readings $q_1,q_2$ satisfying the hypotheses. Their common
bracket is given by
\[
 j=\lfloor P_{\rm per}(q_1)/u\rfloor,\qquad
 \sigma(ju)\le q_1\le q_2\le\sigma((j+3)u).
\]
Indeed $P_{\rm per}(q_2)\le P_{\rm per}(q_1)+u<(j+3)u$. The strict margin at the upper level
includes an entire plateau in a row clock. This proves both estimates
for all readings at once. For clocks started at calendar level zero
one may use \(M_{\rm per}=H\) until the end of the physical window, by
\(dP_{\rm per}\le dA\).

\end{proof}

\subsection*{Realized charge on lifetime bands}
\phantomsection\addcontentsline{toc}{subsection}{Realized charge on lifetime bands}

\hypertarget{nt:M:703}{}\label{nt:M:703}Fix $0<a_{\rm blk}<1$ and $0<\varepsilon_0<\gamma/4$. For a lifetime band with upper
endpoint $u$ define the larger time block $V_{\rm blk}$, its spatial width
$d_{\rm blk}$, and the local-time bound $h_{\rm LT}$ by
\[
       V_{\rm blk}=u^{a_{\rm blk}},\qquad d_{\rm blk}=V_{\rm blk}^{\gamma-2\varepsilon_0},\qquad h_{\rm LT}=u^{\gamma-3\varepsilon_0}.
\]
Use the band $\mathcal B_u=(u/2,u]$ in the cloud and in rows with
$uT_n\ge2$. In a row with $1\le uT_n<2$ use $\mathcal B_u=(0,u]$,
so arbitrarily short waits belong to the last band. Set
\[
 w_{\rm gate}=\mathbf1_{\{l\in\mathcal B_u\}}\min\{1,C_0 rh_{\rm LT}/u\},
 \qquad p_{\rm band}=\mathbb P(W/T_n\in\mathcal B_u)
\]
in the row formula, using the same weight of $(l,r)$ in the cloud.
Choose $C_0$ to cover the constant in Lemma~\ref{step:persistent-aperture}.
Divide $I$ into cells of width $d_{\rm blk}$ (truncating at its endpoints).
For births in a calendar block $J$, let $M_J$ be the largest sum
of $w_{\rm gate}$ over any one such cell. Only original gates enter $M_J$.

Several eligible births on one edge can depend on the same renewal
history. Revealing a wait at its birth leaves an ordinary renewal
process starting at its death. This controls every same-edge term
in an exponential moment before taking the maximum over cells.

\hypertarget{nt:M:727}{}\label{nt:M:727}\begin{step}[The largest cell sum in a birth block]
\label{step:renewal-cell}
If $J$ has length at most $V_{\rm blk}$ in scaled units, put
$D_{\rm succ}=U_{\rm ren}([0,V_{\rm blk} T_n])p_{\rm band}$. Uniformly over\hypertarget{nt:M:exact-09}{}\label{nt:M:exact-09} the location of $J$,
\[
 \mathbb E M_J\le C_I n d_{\rm blk}\,U_{\rm ren}(T_n J)\mathbb E w_{\rm gate}+
                     C_I(1+D_{\rm succ})\log(2/d_{\rm blk}).                         \tag{P1}\label{eq:cell-maximum}
\]
In the cloud one may replace the first term by a constant times the
largest expected cell sum and set $D_{\rm succ}=0$.
\end{step}

\begin{proof}

\hypertarget{nt:M:741}{}\label{nt:M:741}On one edge let $Y_J=\sum_{S_i/T_n\in J}w_{{\rm gate},i}$. Freshness at each
renewal gives $\mathbb E Y_J=U_{\rm ren}(T_n J)\mathbb E w_{\rm gate}$. After revealing the
birth, lifetime and mark of a specified renewal in $T_n J$, the expected
sum of weights of its successors still in $T_n J$ is at most
$D_{\rm succ}=U_{\rm ren}([0,V_{\rm blk} T_n])p_{\rm band}$: restart at the revealed death, including the
fresh initial birth, and allow a full further $V_{\rm blk} T_n$. If death already
exceeds the block endpoint this sum is zero.

\hypertarget{nt:M:749}{}\label{nt:M:749}Let \(M_j\) be the expected sum of products \(w_{{\rm gate},i_1}\cdots w_{{\rm gate},i_j}\)
over \(i_1<\cdots<i_j\) born in \(T_n J\). For a deterministic earlier
tuple reveal through the death at \(i_{j-1}\). Its product and all
its birth restrictions are now known. The conditional expectation
of the sum over final indices is at most \(D_{\rm succ}\). Tonelli gives
\(M_j\le D_{\rm succ} M_{j-1}\) for \(j\ge2\), starting from \(M_1=\mathbb E Y_J\).
This is the only place where dependence of births on the same edge
enters the maximum estimate.

Set \(\lambda=[4(1+D_{\rm succ})]^{-1}\). Since \(0\le w_{{\rm gate},i}\le1\),
\(e^{\lambda w_{{\rm gate},i}}-1\le 2\lambda w_{{\rm gate},i}\). Expanding the product over
births and then applying monotone convergence from finite lists gives
\[
 \mathbb E e^{\lambda Y_J}
 \le 1+\sum_{j\ge1}(2\lambda)^j M_j
 \le 1+\frac{2\lambda\mathbb E Y_J}{1-2\lambda D_{\rm succ}},\qquad
 \log\mathbb E e^{\lambda Y_J}\le4\lambda\mathbb E Y_J .
\]

\hypertarget{nt:M:768}{}\label{nt:M:768}Write \(S_C\) for the sum on cell \(C\) and \(\#\mathcal C\) for the
number of cells. Since $a_{\rm blk}(\gamma-2\varepsilon_0)
<\gamma-\varepsilon_0$ and $u<1$, the block cell is at least as
wide as the witness cell. There are at most \(C n d_{\rm blk}\) sites per cell because
\(n d_{\rm blk}\ge n d_{\rm cell}\ge c u^{-\varepsilon_0/2}\), and
\(\#\mathcal C\le C_I/d_{\rm blk}\). Independence of edge histories gives
\(\log\mathbb E e^{\lambda S_C}
 \le4\lambda C n d_{\rm blk} U_{\rm ren}(T_n J)\mathbb E w_{\rm gate}\). Jensen's inequality
and \(e^{\lambda\max_C S_C}\le\sum_C e^{\lambda S_C}\) now give
\[
 \mathbb E M_J
 \le \max_C\lambda^{-1}\log\mathbb E e^{\lambda S_C}
      +\lambda^{-1}\log\#\mathcal C .
\]
This proves \eqref{eq:cell-maximum} with \(\lambda^{-1}=4(1+D_{\rm succ})\). In the cloud,
\(\log\mathbb E e^{\lambda S_C}=\int_C(e^{\lambda w_{\rm gate}}-1)\,d\nu
 \le2\lambda\mathbb E S_C\) at \(\lambda=1/2\), where \(\nu\)
is the intensity restricted to the birth block and lifetime band.
The height integral of \(w_{\rm gate}\) is finite since \(\alpha<1\).
Truncation and monotone convergence permit the Laplace calculation
when the cell contains infinitely many small marks.

\end{proof}

The interval's physical lifetime and its attainable local time give
two bounds on its charge. The larger time block $V_{\rm blk}$ limits the
number of spatial cells from which a trajectory can collect those
charges. We use the preceding two lemmas at these different scales.

\hypertarget{nt:M:797}{}\label{nt:M:797}\begin{step}[Integrated charge of one lifetime band]
\label{step:lifetime-band}
Write $Q_u$ for the charge up to absorption or the end of the
window from gates with $l\in\mathcal B_u$. For every fixed $m>0$
and $0<\varepsilon_{\rm tail}<\min(1-\alpha,1-\beta)$ there is a common nonnegative
upper bound for $Q_u$ over retained systems for the same input,
with expectation at most
\[
 C\big\{d_{\rm blk} u^{1-\beta-\varepsilon_{\rm tail}}(u/h_{\rm LT})^{-\alpha-\varepsilon_{\rm tail}}
       +(u/V_{\rm blk})^{1-\beta-\varepsilon_{\rm tail}}\log(2/d_{\rm blk})+u^m\big\}.               \tag{P2}\label{eq:band-charge}
\]
The estimate holds for small $u$ uniformly for large rows with
$uT_n\ge1$, including at the indicated late ages. For the Poisson
cloud set $\varepsilon_{\rm tail}=0$ and use $(u/V_{\rm blk})\log(2/d_{\rm blk})$ for the middle term.
\end{step}

\begin{proof}

Use Lemma~\ref{step:persistent-aperture} twice, first with
persistent-clock width \(u\), then with width \(2V_{\rm blk}\), in both
cases through level \(H\). The second failure bound is
\(O(V_{\rm blk}^{m'})=O(u^m)\) if \(a_{\rm blk}m'\ge m\). Before freezing, the
operational preimage of a gate's active calendar span is an
interval up to endpoint conventions. Its closure has \(A\)-increment
at most \(u\), hence \(P_{\rm per}\)-increment at most \(u\). Its local-time
charge is at most \(C r h_{\rm LT}\). Domination by \(dA\) also bounds that
charge by the lifetime. The smaller bound is \(u w_{\rm gate}\) after choosing
\(C_0\) once.

Partition the forward birth range from one band length before the
window to its right endpoint into disjoint blocks \(J\) of width
at most \(V_{\rm blk}\), including endpoints exactly once. Each gate born in
\(J\) can contribute only in \((J+[0,u])\) intersected with the
observation window. In either time orientation that is a calendar
span of width at most \(2V_{\rm blk}\). The second aperture estimate confines
its operational Brownian range to diameter \(C d_{\rm blk}\). Thus a fixed
number of adjacent \(d_{\rm blk}\)-cells suffices for all charges from \(J\),
regardless of which cells the path selects. There are \(O_H(V_{\rm blk}^{-1})\)
such blocks. On the common good event \(Q_u\le Cu\sum_J M_J\).

\emph{Renewal counts on a translated block.}
For \(z\ge0\) the event \(S_j\le z\) requires every one of its \(j\)
waits to be at most \(z\). Summing the geometric bound gives
\(U_{\rm ren}([0,z])\le1/\bar G(z)\). For the union \(E=\bigcup_J T_n J\), of
unscaled width at most \((H+1)T_n\), use the first renewal in the
union. Conditional on its existence and location, this renewal
contributes one and its successors form a fresh renewal sequence
observed for at most \((H+1)T_n\). Consequently
\[
 \sum_J U_{\rm ren}(T_n J)=U_{\rm ren}(E)\le U_{\rm ren}([0,(H+1)T_n])\le C_H/\bar G(T_n).
\]
This bound is independent of the translation of \(E\).

\emph{Bounds down to the last microscopic band.}
For \(1\le y\le z\), Potter's inequality away from the microscopic
range, enlarged over bounded \(y\), gives
\(\bar G(y/2)/\bar G(z)\le C_{\varepsilon_{\rm tail}}(z/y)^{\beta+\varepsilon_{\rm tail}}\).
Indeed if \(1\le y\le y_0\), the numerator is at most one and
\(1/\bar G(z)\le C(1+z)^{\beta+\varepsilon_{\rm tail}}\le C'(z/y)^{\beta+\varepsilon_{\rm tail}}\).
This last bound is valid for numerator one throughout \(1\le y<2\).

Use \(y=uT_n\). For a regular band,
\(p_{\rm band}\le\bar G(y/2)\); in the bottom band \(1\le y<2\) use
\(p_{\rm band}\le1\). Applying the preceding bound with \(z=T_n\) and
then \(z=V_{\rm blk} T_n\), respectively, gives
\[
\begin{aligned}
 \frac{p_{\rm band}}{\bar G(T_n)}
 &\le C u^{-\beta-\varepsilon_{\rm tail}},\\
 D_{\rm succ}=U_{\rm ren}([0,V_{\rm blk} T_n])p_{\rm band}
 &\le \frac{p_{\rm band}}{\bar G(V_{\rm blk} T_n)}
 \le C(V_{\rm blk}/u)^{\beta+\varepsilon_{\rm tail}} .
\end{aligned}
\]
Thus the two required ratios are uniform all the way to \(uT_n=1\).

For $0<z\le1$ the resistance tail satisfies
$n\bar F(a_n z)\le C_{\varepsilon_{\rm tail}} z^{-\alpha-\varepsilon_{\rm tail}}$: above a fixed
unscaled threshold this is Potter and $n\bar F(a_n)=O(1)$;
below it use $\bar F\le1$ and $n\le C_{\varepsilon_{\rm tail}} a_n^{\alpha+\varepsilon_{\rm tail}}$.
Thus, for $0<y=u/(Ch_{\rm LT})\le1$ and $0<\varepsilon_{\rm tail}<1-\alpha$,
\[
 n\mathbb E\min(1,R/(a_n y))
 =y^{-1}\int_0^y n\bar F(a_n z)\,dz
 \le C_{\varepsilon_{\rm tail}} y^{-\alpha-\varepsilon_{\rm tail}}.
\]
This computation covers $a_nu/h_{\rm LT}$ arbitrarily small.

\emph{Combining the two terms of \eqref{eq:cell-maximum}.}
Let \(y=u/(C_0h_{\rm LT})\) and write \(p_{\rm band}\) for the band probability.
Independence at a fresh birth gives
\(\mathbb E w_{\rm gate}=p_{\rm band}\,\mathbb E\min(1,R/(a_n y))\). Hence
\[
 \begin{aligned}
 Cu n d_{\rm blk}\sum_J U_{\rm ren}(T_n J)\,\mathbb E w_{\rm gate}
   &\le C d_{\rm blk} u^{1-\beta-\varepsilon_{\rm tail}}(u/h_{\rm LT})^{-\alpha-\varepsilon_{\rm tail}},\\
 Cu\sum_J(1+D_{\rm succ})\log(2/d_{\rm blk})
   &\le C(u/V_{\rm blk})^{1-\beta-\varepsilon_{\rm tail}}\log(2/d_{\rm blk}).
 \end{aligned}
\]
In the second line \(V_{\rm blk}/u\ge1\). On the joint failure event use the
total horizon \(H\). Thus the variable equal to \(Cu\sum_JM_J\)
on good inputs and to \(H\) otherwise has the required expectation,
and bounds the band for every retained system on that input.

In the cloud the height integral of $\min(1,C_0 rh_{\rm LT}/u)$ is
$(C_0h_{\rm LT}/u)^\alpha/(1-\alpha)$ and the lifetime-band intensity is
$O(u^{-\beta})$. The birth measure summed over the enlarged window
is bounded for $u_0<s/2$. Hence the sum of Poisson cell means gives
the first term at $\varepsilon_{\rm tail}=0$, while $D_{\rm succ}=0$ gives the stated middle term.

\end{proof}

\hypertarget{nt:M:910}{}\label{nt:M:910}\begin{theorem}[Realized short-pulse charge]\label{th:paidfull}
For every $0<\alpha,\beta<1$ there exist $\kappa_d>0$, $\delta_0>0$ and
$C<\infty$ such that the row upper limit of the expected total charge
of the gates $l\le\delta$ is at most $C\delta^{\kappa_d}$ for
$0<\delta\le\delta_0$. The bound is uniform over starts in $\overline I$
and the indicated edits. It holds also at deterministic late ages
$B_n/T_n\to\infty$, with the same form of bound independent of the
age along the tail of the sequence. The Poisson version holds uniformly
over the additional truncations. Constants may depend on the laws,
the fixed window and the box.
\end{theorem}

The choice of block length can now be made after integration over
height. As $a_{\rm blk}$ approaches one, the exponent lost in the mean cell
sum tends to zero, while the maximum over cells still costs a
positive power. This is where the proof uses $\beta<1$.

\begin{proof}
\emph{Choice of exponents.}
In \eqref{eq:band-charge} from Lemma~\ref{step:lifetime-band}, at $\varepsilon_0=\varepsilon_{\rm tail}=0$ the first exponent is $1-\beta-(1-a_{\rm blk})\gamma$,
using $\alpha(1-\gamma)=\gamma$, and the second is
$(1-a_{\rm blk})(1-\beta)$. With the losses restored this
second exponent equals $(1-a_{\rm blk})(1-\beta-\varepsilon_{\rm tail})$.
First choose $a_{\rm blk}<1$ sufficiently close to one,
then $\varepsilon_0,\varepsilon_{\rm tail}>0$ small so that both exponents stay positive.
Explicitly the first becomes
$a_{\rm blk}(\gamma-2\varepsilon_0)+1-\beta-\varepsilon_{\rm tail}-(1-\gamma+3\varepsilon_0)(\alpha+\varepsilon_{\rm tail})$.
Take $\kappa_d$ strictly below both exponents and $m$. The logarithm is bounded by a constant times $u^{-\eta}$ for every $\eta>0$. Choose $\eta$ smaller than the gap between the second exponent and $\kappa_d$.

\hypertarget{nt:M:939}{}\label{nt:M:939}\emph{Dyadic sum through the bottom band.}
Fix \(\delta\) and take the smallest dyadic endpoint \(u_*\)
of the mesh \(u_0 2^{-j}\) with \(u_*\ge\delta\), after shrinking
\(\delta_0\le u_0\). Then \(u_*<2\delta\). For every sufficiently
large row \(u_*T_n\ge1\). Partition all \(0<l\le u_*\) by descending
from \(u_*\) to the unique final endpoint \(u_{\rm last}\) with
\(1\le u_{\rm last}T_n<2\). The final band is the entire interval
\((0,u_{\rm last}]\), so no estimate on thinner microscopic bands
is required. The sum of the common bounds has expectation at most
\(C u_*^{\kappa_d}/(1-2^{-\kappa_d})\), uniformly along these rows. Take the row
upper limit. In the cloud the infinite descending sum gives the
same estimate.

\hypertarget{nt:M:952}{}\label{nt:M:952}One consequence used below concerns common bounds on one Poisson
sample. On each good event the random weighted cell maxima themselves
give one bound simultaneously for all retained systems. On its complement
use $H$. The expectations of these common band bounds are summable,
so their dyadic tails decrease to zero almost surely. The argument
also applies to all solution parts with arbitrary initial calendar
level in $[0,H]$ on a compact operational horizon $S$:
work on $\{P_{\rm per}(S)\le M_{\rm per}\}$, using the same calendar blocks and the
static grid estimates through $M_{\rm per}$, then exhaust integer $M_{\rm per}$.

\emph{Removal of the spatial box.} Fix a deterministic bounded start.
In disjoint slabs of length two on either side of the start, restrict
attention to the middle quarter of each slab. With probability bounded
below by $\eta>0$ independently across slabs there is a covering site
of mass at least one in this quarter: use the positive covering
coefficient above and $n\bar F(a_n)\to1$ on the rows, or the Poisson
void probability in the limit. The lower bound also holds on late rows.
Choose one successful site measurably in each such slab. After
Brownian motion first hits this site, and before it first moves
distance $1/8$ from it, its local time there has exponential law of
mean $1/8$, by the two-sided exit calculation in supplementary \supref{lem:sembed}. These passages finish before any first
hit of the next selected slab in this direction. Conditional on the
environment the strong Markov property thus gives successive independent
such payments, bounded below by half that local time if the slab
is crossed by the deadline. Reaching the far end of $m$ slabs by
level $H$ consequently has probability at most
$e^H(1-\eta+\eta\,\mathbb E e^{-E/2})^m$, where $E$ has this
exponential law. This reasoning bounds all allowed clocks by the
same persistent payments. 

On leaving the box charge is still
bounded by $H$; on staying inside, the boxed estimate applies.
Taking $\delta\downarrow0$ in row upper limit for each fixed box
and then $m\to\infty$ proves vanishing expected short charge on
the line. The power bound stated in the theorem is local in space.
\end{proof}

\subsection*{Cluster clocks on a positive-age window}
\phantomsection\addcontentsline{toc}{subsection}{Cluster clocks on a positive-age window}

Finite lists capture clock increments after removing short lifetimes
and small heights in that order. For a matched gate, the integration
measure and the times at which its activity switches both vary with
the row. The following deterministic fact permits passage to the limit.

\begin{step}[Passage across finitely many switches]
\label{step:finite-switch}
On $[0,S]$ let continuous nondecreasing $A_n,F_n$ converge uniformly
to $A,F$, respectively, with $F_n(0)=0$ and $A$ strictly increasing.
Let $g_n,g$ be bounded activity indicators with finitely many switch
levels such that $g_n\to g$ uniformly on every compact set of levels
disjoint from the finite switch set of $g$. Then the cumulative
integrals $\int_0^\cdot g_n(A_n)\,dF_n$ converge uniformly to
$\int_0^\cdot g(A)\,dF$.
\end{step}
\begin{proof}
Write \(\mu_n=dF_n,\ \mu=dF\), using zero mass at the initial
reading. Uniform convergence of the cumulative functions gives weak
convergence on the compact interval, and continuity of \(F\) makes
\(\mu\) atomless. Each exceptional switch of \(g\) has at most one
preimage under the strictly increasing \(A\). Choose a relative open
neighborhood of their finite union with \(\mu\)-mass less than
\(\varepsilon\) and with \(\mu\)-null boundary. On its compact
complement the levels of \(A\) stay a positive distance from the
switches. Uniform convergence of \(A_n\) preserves half that distance for sufficiently large \(n\), so
\(g_n(A_n)=g(A_n)=g(A)\) there, by uniform convergence of the
indicators on a slightly larger compact set of levels and constancy
between switches.

At a fixed reading \(v\), the integral over the complement up to
\(v\) converges by weak convergence on its finitely many continuity
intervals. The discarded integrals have upper limit at most
\(\varepsilon\) each, since the neighborhood is a \(\mu\)-continuity
set. Send \(\varepsilon\) to zero. The limit cumulative integral is
continuous by atomlessness. A finite partition on which its
increments are arbitrarily small brackets all intermediate
cumulative values by monotonicity, yielding uniform convergence.
\end{proof}

\begin{corollary}[Positive-window cluster clocks and least solutions]
\label{cor:fullpaid}
On every fixed positive-age window and at each prescribed start,
the unedited row clocks, with terminal freezing, are tight jointly
with the marked input, Brownian path and local times. Every limit
satisfies \eqref{eq:rawfull}. On almost every Poisson and Brownian input
there exists a least solution, obtained by adjoining an increasing
finite exhaustion to the persistent atoms. These assertions allow
finite families of windows and drivers and deterministically converging row starts.

\end{corollary}

We localize the Brownian range and control the gates omitted from a
finite list. Persistent gates force each cluster clock to increase
strictly. This permits the passage across its switches. Splicing
successive static clocks constructs a least solution on that input.

\begin{proof}
\emph{Tightness on a positive-age window.}
Fix an operational horizon $S$. The range of the translated
Brownian driver up to $S$ is in the interior of a deterministic
box with arbitrarily high probability, uniformly for converging
starts. Its supremum of local time is likewise tight. Stop at the
box boundary for the charge estimate, then compare with the
unstopped process on the range event. With $\rho>S$ and
$\tfrac12\sup_xL_S^x\le M$, the contribution from any collection of
gates, for which we use a gross estimate, is at most $M$ times the
sum of their original masses (an extra fixed factor suffices if
counting a terminal mark separately). On $A<H$ the total actual
contribution of $l\le\delta$ tends to zero in probability as
$\delta\downarrow0$, uniformly in row upper limit, by Theorem~\ref{th:paidfull}.

The snapshot used after $H$ is the forward right-continuous one at
$s$. If its covering interval has $l\le\delta<s/3$, there was a
renewal in $((s-2\delta)T_n,sT_n]$. The one-site probability has upper
limit at most $1-p_{\rm cov}(s-2\delta,s)$, tending to zero. For a
schedule-selected site event of probability $p$, its snapshot mark
is independent of that event. In a bounded box the probability of
any selected mass $>1$ is at most $C p\,n\bar F(a_n)$, and the
expected sum of the selected masses $\le1$ is at most
$Cp\,n\mathbb E[(R/a_n)\mathbf1_{R\le a_n}]\le C'p$, by the truncated-height calculation of Lemma~\ref{step:lifetime-band}. Thus the omitted frozen short-life mass
vanishes in probability in this same order of limits. In the cloud
the intensity of snapshot marks has spatial and height factor
$dx\,\alpha r^{-1-\alpha}dr$ by the beta integral. The fraction
having $l\le\delta$ goes to zero by monotone convergence applied
to the finite birth-life intensity of the snapshot.

For fixed \(\delta>0\) the expected number per edge of births
before \(tT_n\) with \(l>\delta\) is
\(U_{\rm ren}([0,tT_n])\bar G(\delta T_n)\le C_{\delta,t}\). Their gross mass
at heights \(r\le\eta<1\) in the box has expectation at most
\(C_{\delta,t}\eta^{1-\alpha-\varepsilon_{\rm tail}}\), by independence of a fresh
height and the truncated-height integral in
Lemma~\ref{step:lifetime-band}. Supplementary \supref{lem:scloud} also bounds
the chance of any \(r>N\) at \(l>\delta\), and of any \(l>N\) at
\(r\ge\eta\), by quantities tending to zero in the successive upper
limits. These estimates include terminal-snapshot intervals. In
the cloud all gross mass at \(b\le t,\ l>\delta\) in a box is
finite almost surely, since the birth-life intensity there is finite
and \(\int(1\wedge r)\nu_\alpha(dr)<\infty\), where
\(\nu_\alpha(dr)=\alpha r^{-1-\alpha}dr\). For a fixed band of
positive minimum height and lifetime the expected row count at
birth zero is \(O(n\mathbb P(R\ge\eta a_n)\bar G(\delta T_n))=o(1)\).

A duration edit assigns resistance one to the deleted intervals
in the lattice model. At each dual site \(x_i=(i+1/2)/n\) their
active times, including frozen continuation, are disjoint after
assigning each switch once. Their \emph{aggregate} additional
floor contribution up to \(S\) is therefore at most
\[
 \frac{1}{2a_n}\sum_{x_i\ \mathrm{in\ box}} L_S^{x_i}
 \le C_I\frac{n}{a_n}\sup_x L_S^x.
\]
This goes to zero in probability because \(a_n\in{\rm RV}_{1/\alpha}\)
with \(1/\alpha>1\). The retained intervals carry their full marked
resistances. The limiting cut equation uses just the retained
Poisson masses.

For integer $k$ large enough, restrict to
$|x|\le k$, $0\le b\le t$, $1/k\le l,r\le k$.
These are compact continuity sets in the stated point-measure space.
One can equally choose the spatial and mark bounds separately.
In a coupling with almost sure vague convergence, disjoint relatively compact neighborhoods of the
finitely many limit atoms, with null boundaries, have eventually
the same integer counts. The remainder of the compact band eventually
has count zero. Shrinking these neighborhoods gives a matching with
convergent coordinates. Each recorded edge position coincides with its Brownian cut at $(i+1/2)/n$. Almost surely no
matched limit birth or death equals $s$ or $t$, since these
hyperplanes are null for the intensity. Thus the matching also
preserves covering status and membership in the frozen snapshot.
The preceding estimates imply
that the supremum over $[0,S]$ of the omitted clock contribution
can be made smaller than any prescribed tolerance in probability:
choose first the box and $M$, next $\delta$, then $\eta$ and $N$.
They apply to increments as well since the omitted measures are
positive. 

The finite-list increments are bounded by sums of
$r\,\Delta L^x/2$ on the same operational intervals. Joint
continuity of Brownian local time, its compact uniform modulus,
and tightness of the finite-list size and heights therefore give
the compact-time tightness and equicontinuity in probability of
the clocks. A countable exhaustion of $S$ gives local uniform
tightness. 

Include $B,L$ in the joint convergence, using translated
drivers for converging starts; these inputs are independent of the
environment in each row.

\emph{Identification of a cluster clock.} On a representation of any joint convergent subsequence, compare
increments of the limit $A$ with the finite sums from persistent
matched atoms. Each is dominated by $dA$ in the limit, since each
eventually covers the full window and persists through terminal
freezing. Exhaust them to get $dA\ge dP_{\rm per}$ without stopping on the
full line (first localize in boxes). 

The persistent positions are
dense almost surely. On every nonempty operational interval the
continuous nonnegative local-time increment integrates in space to
the length of that interval, hence is positive on an open set.
It follows that $A$ strictly increases. Local time at any one
persistent site diverges by Brownian recurrence and independence of
the cloud, so $A$ is unbounded.

For each matched atom \(j\), its scaled local time converges
uniformly through \(S\), jointly with its resistance, by continuity
of the local-time field. Away from its limiting birth, death and
terminal levels, its row activity agrees with \(\chi_j\) on
compacts for all large \(n\). Its frozen snapshot membership also
agrees. Lemma~\ref{step:finite-switch}, applied with the strictly
increasing \(A\) and these local times, now gives uniform convergence
of the atom's cumulative charge, including frozen continuation.

\hypertarget{nt:M:1165}{}\label{nt:M:1165}Let \(F_{n,k}\) and \(F_k\) sum the row and limit charges over
the \(k\)-th nested compact band. Positivity and finite-list convergence
make \(A-F_k\) nonnegative and nondecreasing in operational time.
Fix \(z>0\) and \(\varepsilon>0\). Choose the box, the local-time
bound and the three mark cutoffs in the order above so that, in
row upper limit, the probability of more than \(z/2\) omitted
charge is at most \(\varepsilon\). Every sufficiently large nested
band contains the chosen band. On the joint representation,
\[
 \mathbb P\{A(S)-F_k(S)>z\}
 \le \liminf_n \mathbb P\{A_n(S)-F_{n,k}(S)>z/2\}
 \le\varepsilon .
\]
The left remainders decrease as \(k\) grows, so their pathwise limit
vanishes almost surely. For every earlier reading its remainder
is bounded by the terminal remainder. Intersecting over integer
\(S\) and any prescribed finite list of windows proves
\eqref{eq:rawfull} with all sums taken on the given joint input.

\emph{Least solution on the given input.}
With just the persistent measure and finitely many additional atoms
the equation is solved by following the static local-time clock
on each consecutive span of constant activity up to its next
calendar level. Strict increase and divergence of the persistent
clock make all such hitting readings available. Finite splicing
is measurable in the cloud, Brownian path and local times. 

\hypertarget{nt:M:1192}{}\label{nt:M:1192}For comparison write \(\tau_i(v_*)\) for the first reading at level
\(v_*\) of the finite system (\(i=1\)) and of a system containing its
gates (\(i=2\)). Let \([v_-,v_+]\) be a span of constant activity in
system 1. If \(\tau_2(v_-)\le\tau_1(v_-)\) but
\(\tau_2(v_*)>\tau_1(v_*)\) for some \(v_-<v_*\le v_+\), system 2 stays
between \(v_-\) and \(v_*\) from \(\tau_2(v_-)\) to \(\tau_1(v_*)\). All
active gates of the smaller span contribute throughout the
interior of this range. Each clock strictly increases by the
persistent lower bound, so the endpoints have zero mass for each
continuous local-time integrator. Its gain is consequently at least
the static sum on \([\tau_1(v_-),\tau_1(v_*)]\), equal to \(v_*-v_-\).
This contradicts its assumed later first hit. Induction over the
finite schedule and the last frozen span proves
\(\tau_2(v_*)\le\tau_1(v_*)\) at every level. Hence system 2's clock
is at least system 1's at every reading. This applies also to any
full competing solution, without using a stopping property for it.

Increase the finite restrictions to exhaust the other cloud atoms.
On almost every input the common preterminal short-life tails
from Theorem~\ref{th:paidfull} vanish on each stopped box. The gross-finite
remaining masses at fixed lower lifetime and the whole frozen
snapshot have vanishing tails pathwise. 

On a Brownian operational
compact first take a box containing its range. These bounds and
the finite-list local-time moduli give equicontinuity there,
simultaneously for the finite systems. Their values are bounded
by $H$ plus the frozen snapshot mass times the local-time supremum.
Their increasing pointwise limit is thus continuous and convergence
is locally uniform. The switch-preimage argument and the common
tails give \eqref{eq:rawfull} pathwise. Comparison proves minimality.

For a fixed duration cut \(l\ge\delta>0\), including
\(\delta\ge H\), use as persistent submeasure the covering atoms
that pass the cut. Its spatial height coefficient is at least
\[
 c_\beta\int_0^{s/2} b^{\beta-1}
                     \max\{t-b,\delta\}^{-\beta}\,db>0 .
\]
Thus its positions are dense and its local-time clock increases
strictly and diverges. The entire remaining gross mass in a box
through \(b=t\) is finite, by the positive lower lifetime. This
includes every retained interval frozen at \(s\). Finite splicing
and exhaustion with this gross tail give a least cut solution.
On the rows finite matching of cut-passing persistent atoms again
forces strict increase of cluster clocks. Almost surely the
limiting cloud has no atom on the surface \(l=\delta\); hence
the rule \(l\ge\delta\) stabilizes on each matched finite band,
even when a microscopic lifetime can equal \(\delta T_n\).
The residual row floor, including the one in the frozen snapshot,
obeys the \(n/a_n\) estimate above. The finite-switch argument
therefore identifies every fixed-cut cluster clock as a solution
of the cut equation. 

For the later limit $\delta\downarrow0$,
every cut below $H$ retains every covering interval and the common
short-charge estimates apply.
\end{proof}

\section{Extremal clocks and stopping times}\label{sec:selection}
\begin{proposition}\label{prop:extremalselect}
Fix $0<s<t$, a deterministic Brownian start and $0<\alpha,\beta<1$.
Almost every joint input admits a least and a greatest solution of
\eqref{eq:rawfull}, ordered at every operational time. Both have jointly
measurable versions under completion. For almost every fixed cloud their
inverse readings are Brownian stopping times. On one event of full measure
every solution prefix extends, also at an endpoint chosen using the entire
input. These statements hold on the line and with absorption in a fixed box.
\end{proposition}
The stopping-time assertion requires some care. A greatest full
solution is defined using the entire Brownian input. To recover
its value from the past, we first construct a single tail bound valid
for every solution segment. It yields compactness and allows every
prefix to be continued. Optimization over prefixes then gives the
same value as optimization over full solutions.

\subsection*{Construction on a common input}
\phantomsection\addcontentsline{toc}{subsection}{Construction on a common input}

\hypertarget{nt:M:1271}{}\label{nt:M:1271}Write $H=t-s$. In a box $I=(x_-,x_+)$ containing the start $z$, stop local
times at the Brownian exit $\rho$. A clock $A$ is then constant after
$\rho$, and we use
\[
 T_A(v)=\rho\wedge\inf\{q\ge0:A(q)\ge v\},\qquad\inf\varnothing=\infty .
\]
At a boundary start the process is absorbed immediately. The
persistent clock is
\[
 P_{\rm per}(q)=\tfrac12\sum_{j\,{\rm persistent}}r_jL^{x_j}_{q\wedge\rho}.
\]

Continuation needs one negligible tail for every possible prefix, including prefixes chosen after the Brownian path is observed.

\begin{step}[A common tail for all prefixes]\label{step:clocktail}
Almost surely, on each finite operational horizon in the box, the
preterminal charge of gates with $l\le\delta$ tends to zero as
$\delta\downarrow0$, uniformly over solution segments and
subsystems retaining all persistent gates. A segment may start at
any operational reading and any calendar level in $[0,H]$.
\end{step}
\begin{proof}
The persistent speed measure is finite in $I$ and charges every open
subinterval, on the countable event obtained by testing rational
intervals. Indeed its marginal intensity in $(x,r)$ is
$p_{\rm cov}(s,t)\,dx\,\alpha r^{-1-\alpha}dr$ with $0<p_{\rm cov}(s,t)<\infty$.
For $0\le q_1<q_2\le\rho$ the continuous spatial increment
$L^{x}_{q_2}-L^{x}_{q_1}$ is nonnegative and has integral $q_2-q_1$.
It is positive on an open subinterval of $I$. Consequently $P_{\rm per}$
is strictly increasing up to exit. Every retained gate contributes a
nonnegative measure and the persistent gates remain active in the terminal snapshot.
Thus $A(q_2)-A(q_1)\ge P_{\rm per}(q_2)-P_{\rm per}(q_1)$ on the entire domain of any
solution segment.

\hypertarget{nt:M:1305}{}\label{nt:M:1305}Take positive integers $S,M$ and restrict to $\{P_{\rm per}(S)\le M\}$.
If a segment of a candidate clock on $[0,S\wedge\rho]$ gains at most
$u$, then the increment of $P_{\rm per}$ there is at most $u$. Lemma~\ref{step:persistent-aperture}
places this segment in a static grid aperture through level $M+3u$.
Choose the powers $a_{\rm blk},\varepsilon_0$ from Theorem~\ref{th:paidfull}; at a dyadic
scale $u$ put $V_{\rm blk}=u^{a_{\rm blk}}$, $d_{\rm blk}=V_{\rm blk}^{\gamma-2\varepsilon_0}$ and $h_{\rm LT}=u^{\gamma-3\varepsilon_0}$.
Let $G_{M,u}$ be the intersection of the two static aperture events
at scales $u$ and $2V_{\rm blk}$ with endpoint bound $M$, defined on the
whole probability space. On this event the local-time increment at scale $u$
is at most $Ch_{\rm LT}$, and the range at scale $2V_{\rm blk}$ is at most $Cd_{\rm blk}$.

For each block $J$ of the fixed disjoint forward birth partition
of mesh $V_{\rm blk}$ meeting $[s-u,t]$,
use the cell maximum $M_J$ estimated in Lemma~\ref{step:renewal-cell}.
The reverse activity of all its gates with $u/2<l_j\le u$ is contained
in $[t-\sup J-u,t-\inf J]\cap[0,H]$, of width at most $V_{\rm blk}+u\le2V_{\rm blk}$.
Its preimage under the candidate clock on the segment has spatial
range meeting at most a bounded number of $d_{\rm blk}$-cells. Each gate
in those cells contributes at most $u\min(1,Cr_j h_{\rm LT}/u)$.
Consequently the whole band is bounded, on the common event, by
$Cu\sum_J M_J$, independently of the chosen segment or subsystem.
On failure use $H$, the total preterminal calendar budget.

\hypertarget{nt:M:1328}{}\label{nt:M:1328}Define $C_u$ as $Cu\sum_JM_J$ on $G_{M,u}$ and $H$ on
$G_{M,u}^c$. The pathwise domination by $C_u$ holds on
$\{P_{\rm per}(S)\le M\}$. By \eqref{eq:band-charge} and the unconditional aperture failure estimate,
\[
  \mathbb E C_u\le C_{I,M}u^{\kappa_d},\qquad
  \mathbb E\sum_{j\ge0} C_{2^{-j}u_0}
       \le C_{I,M}u_0^{\kappa_d}\sum_{j\ge0}2^{-j\kappa_d}<\infty
\]
for some $\kappa_d>0$. In the first inequality one bounds the cell sum
without the good-event indicator. Tonelli gives a finite sum almost
surely; its tails bound all competitors at once. Intersect over
integer $S,M$ and a countable box exhaustion. Since $P_{\rm per}(S)<\infty$,
this covers every operational compact, including segments selected
after inspection of the input.
\end{proof}

The common bound permits finite-list limits for every initial reading and calendar level. This is the extension needed for selection from the past.

\begin{step}[Compactness and continuation]\label{step:clockextension}
On one event of full measure the solution set from the given start
is nonempty and compact in the topology of local uniform convergence.
Every solution prefix extends on this input. These conclusions hold
in a stopped box and on the line.
\end{step}
\begin{proof}
In each box the gross mass of gates meeting the window with
$l\ge\delta>0$ is finite. The birth--lifetime intensity of this
set is finite, the integral of $r$ over $(0,1]$ against
$\alpha r^{-1-\alpha}dr$ is finite, and larger heights are finite
in number. The complete terminal snapshot has finite mass there since
its birth--lifetime coefficient is proportional to
$\int_0^s u^{\beta-1}(s-u)^{-\beta}du$. No switch occurs at a
deterministic endpoint almost surely, by finite-band exhaustion.

\hypertarget{nt:M:1362}{}\label{nt:M:1362}From any prescribed $(q_0,v_0)$, keep $P_{\rm per}$ and an increasing finite
list of additional preterminal gates. Between consecutive switches,
the static local-time increments of the active measure determine the
clock up to the next level or exit. Strict increase before exit
determines the hitting reading. At or beyond $H$ use the complete
terminal snapshot and its static increments. Start with a finite
list, perform this construction, then exhaust all additional gates.
On every operational compact the resulting clocks are bounded by
$\max(v_0,H)$ plus the snapshot mass times the local-time supremum.
For a given error tolerance first omit the common short-life tail
of Lemma~\ref{step:clocktail},
then approximate the gross-finite longer lives and the snapshot
by finite mass lists. The omitted gross masses multiply the same
local-time supremum. Increments of the fixed lists and of $P_{\rm per}$ are
bounded by their masses times the uniform time modulus of the
stopped local times. This proves equicontinuity both for the
approximants and for arbitrary full solutions from the given start.

Let $A_n\to A$ locally uniformly along a subsequence. The lower bound
on increments by $P_{\rm per}$ passes to the limit. Before exit, the inverse
image under $A$ of any single switching level has at most one point.
Each stopped $dL^{x_j}$ is atomless and gives zero mass after exit.
For a fixed gate, convergence of $\chi_j(A_n)$ therefore holds
$dL^{x_j}$-almost everywhere. Bounded convergence applies to its
charge, uniformly in the upper integration endpoint, since the total
integral of the absolute difference tends to zero. Treat the frozen
snapshot by first retaining finitely many of its gates and then
bounding the omitted contribution by half their total mass times
the local-time supremum on the compact horizon. The omitted mass
decreases to zero.

Here the order of the two limits matters. On a fixed operational compact,
choose a lifetime cutoff and then a finite list so that the common
upper bound for the omitted charge of every $A_n$ is at most
$\varepsilon$. For this fixed list its limiting charge differs from the
increment of $A$ by at most $\varepsilon$. Conversely the charge of
\emph{any} finite list in $A$ is bounded by that increment, by eventual
retention in the exhaustion and positivity. Taking the supremum over
finite lists and then $\varepsilon\downarrow0$ proves the equation,
without assuming the uniform tail bound for the candidate limit in
advance. For a sequence of full solutions all fixed lists are already retained
at every index. The two inequalities just proved then put its uniform
limit on the full equation, proving closedness. Arzel\`a--Ascoli and diagonal extraction now give compactness.
The estimates hold on one input event for all $(q_0,v_0)$ simultaneously:
for each such pair the finite-list construction can be run on that
input. If a prefix ends at $q_0$, choose $v_0=A(q_0)$; additivity of
the local-time integrals glues the new solution to it. No stopping-time
assumption on $q_0$ enters this construction.

On the line, to extend to an integer operational horizon $S$ choose
a box containing the entire Brownian range from zero through $S$.
Extend the given prefix in that box, keep the extension through $S$,
and repeat at subsequent horizons. This proves extension and
nonemptiness. Local equicontinuity, closedness and diagonal extraction
give compactness of the line solution set for local uniform
convergence. A measurably selected persistent site accrues unbounded
local time almost surely by Brownian recurrence, conditionally on
the cloud. Thus $P_{\rm per}$ diverges on the line and every level is reached.
\end{proof}

\subsection*{Extremal solutions measurable from the past}
\phantomsection\addcontentsline{toc}{subsection}{Extremal solutions measurable from the past}

An extremum defined by an entire path is useful for optional sampling only after its inverse is shown to be a stopping time. The following construction uses the stopped prefix equation and the extension just proved.

\begin{step}[Past-measurable extrema]\label{step:clockpast}
For the stopped box and for the line, the solution set has pointwise
greatest and least elements. Their values at every deterministic
operational time are measurable from the joint past under completion.
Joint Borel path versions have Brownian stopping-time inverses for
almost every cloud.
\end{step}
\begin{proof}
Work first on the common event of Lemma~\ref{step:clockextension}.
If $A,C$ solve the equation, the continuous bounded-variation chain
rule for $(A-C)^+$ gives the differential of $A\vee C$: it uses
$dA$ on $\{A>C\}$ and $dC$ on $\{A\le C\}$. On the tie set the
two gate integrands agree for every mark, so either assignment there
gives the right-hand side of \eqref{eq:rawfull} for $A\vee C$.
Applying the negative-part chain rule exchanges the two strict-order sets and proves closure under $A\wedge C$. Enumerate the
nonnegative rationals $q_i$. Compactness realizes the maximum at
$q_i$ in a solution $A_i$. Each finite maximum
$A_1\vee\cdots\vee A_n$ is again a solution, and any subsequential
limit realizes all these maxima. Continuity gives a greatest solution
on the entire operational axis. Finite minima give a least solution.

\hypertarget{nt:M:1448}{}\label{nt:M:1448}\emph{A prefix graph using only the available input.}
Fix $q>0$. The input space is the product of the standard Borel
point-configuration space and $C([0,q])$ for the driver $\omega_B$;
the whole cloud is known initially. In the box use
$\rho_q(\omega_B)=\inf\{u\le q:\omega_B(u)\notin I\}\wedge q$, with
$\inf\varnothing=\infty$, and on the line use $\rho_q=q$.
For a nonnegative smooth compactly supported approximate identity
$\varphi_n$, form the fields
\[
 K_n(u,x)=\int_0^{u\wedge\rho_q}\varphi_n(\omega_B(q')-x)\,dq',
       \qquad 0\le u\le q .
\]
The exit reading is Borel (test the running distance to $I^c$).
The $K_n$ are measurable at each $(u,x)$ and continuous in $(u,x)$.
Their locally uniform Cauchy criterion uses suprema on countable dense
grids. Take their limit if it exists on every compact rectangle, and
the zero field otherwise. This is a Borel map into the space of
continuous fields, nondecreasing in $u$. On Wiener paths with continuous
local time the occupation formula gives spatial convolutions of the
stopped field. Its uniform continuity on each enlarged rectangle proves
locally uniform convergence to $L_{u\wedge\rho_q}^x$.

\hypertarget{nt:M:1470}{}\label{nt:M:1470}Write $K$ for this Borel version. Its Stieltjes kernel in $q'$ is
measurable in $(\omega_B,x)$: on $(a,b]$ it equals
$K(b,x)-K(a,x)$, and a monotone-class argument extends the assertion
to Borel sets. For $C\in C([0,q])$ the integrand
$\chi_p(C(q'))$ is Borel in the mark $p$, the path $C$ and $q'$,
including the convention at $H$. Integrating first against this
kernel and then against the cloud's counting measure shows that the
right-hand side at a fixed reading is a nonnegative extended Borel
function of $(\xi,\omega_B,C)$. Let $\mathcal G_q$ require $C(0)=0$,
monotonicity, and equality with that right-hand side at rational
readings up to $q$ and at $q$ itself. This graph is Borel. Equality
at $q$ makes the sum a finite measure on the prefix. It is atomless
as a countable sum of atomless measures, so the dense tests indeed
give equality everywhere.

The projection of $\mathcal G_q\cap\{C(q)>k\}$ is analytic, hence
measurable for the completion of the past law. Use $C(q)<k$ for the
minimum (\cite{Kechris1995}, Sections 14 and 21). On the common good
input every admissible prefix extends and restriction gives the converse.
Thus the projected events are precisely the strict threshold events
of the full extrema there. To compare the restrictions, extend any prefix to a full competitor
and apply extremality there. Thus the restriction of the full greatest (least) solution dominates
(is dominated by) every solution prefix pointwise. Optimizing the
terminal value alone without extension would not establish that
past-selection property.

\hypertarget{nt:M:1496}{}\label{nt:M:1496}\emph{Versions after fixing the cloud.}
For each rational $q>0$ take a Borel function $a_q(\xi,\omega_B|_{[0,q]})$
representing the completed-measurable extremal value, using its
rational threshold tests; use $a_0=0$. Do this for both extrema.
The set of nondecreasing rational sequences admitting a continuous
extension on every bounded interval is Borel: test boundedness and
uniform continuity on $[0,n]\cap\mathbb Q$ for every $n$. Continuous
extension there, with the zero path elsewhere, is a Borel path map
(the continuous path space has the rational evaluation
$\sigma$-field). On one event of joint probability one the two maps
equal the actual extrema at all rationals, hence everywhere; choose
a Borel null hull for failures. Independence and Fubini give a
single full set of clouds on which this hull has Wiener-null
sections. For each of these clouds and each real $u>0$, values along
a deterministic rational sequence increasing to $u$ are functions
of the Brownian path through $u$. The selected value at $u$ agrees
with their limit outside that same null section. It is therefore
measurable in the usual augmented Brownian filtration. The prefix is a continuous path. Its rational evaluations through
$u$, together with its value at $u$, generate the Borel sigma-field
on $C([0,u])$, which gives the required past-measurable version.

In the box the continuous nondecreasing path gives for every $v,q\ge0$
\[
 \{T_A(v)\le q\}=\{\rho\le q\}\cup\{A(q)\ge v\}.
\]
On the line omit the exit event. This proves simultaneous validity of
the stopping-time assertion for all levels for each of the preceding
clouds. On a good path strict increase up to $\rho$ gives continuity
of the inverse below $A(\rho)$; it tends to $\rho$ as the level
increases to $A(\rho)$ and is constant thereafter. On the line
strict increase and divergence give a continuous ordinary inverse.
At a boundary start the stopped inverse is identically zero.
\end{proof}

\begin{proof}[Proof of Proposition~\ref{prop:extremalselect}]
Lemma~\ref{step:clockextension} extends all prefixes on one event.
Lemma~\ref{step:clockpast} gives the joint extremal selections and
their stopping-time inverses there. Intersect the two events.
\end{proof}

\section{Uniqueness from the contribution at a gate's activation}
\label{sec:newborn}
\begin{theorem}\label{th:newborn}
For each deterministic start, each fixed reversed positive-age window
and $0<\alpha,\beta<1$, equation \eqref{eq:rawfull} has exactly one
solution for almost every joint cloud and Brownian input. Every joint
row cluster point of Corollary~\ref{cor:fullpaid} has that clock.
\end{theorem}
\emph{Proof roadmap.} We first compare the two extrema in a bounded interval. At each
time the curvature of a martingale's absolute-value potential is its
law. The energy difference of the two potentials leaves a term for
atoms activated during the time difference. We estimate that term
with two conditionally independent Brownian paths. Once the two
potentials agree, we return to a single path to identify its ordered
inverse readings. Lemmas~\ref{step:clockenergy}
and~\ref{step:clockremainder} derive \eqref{eq:active-balance}--\eqref{eq:activation-remainder}. Lemmas
\ref{step:clockinsert} and~\ref{step:clockhit} control the effect of
an inserted gate. Lemmas~\ref{step:clockcollision}
and~\ref{step:clocksummation} bound its total contribution after
integrating in position, resistance and lifetime.
Lemma~\ref{step:clockequality} turns the resulting zero energy into
equality on a common driver.

\subsection*{Absolute-value potentials and the activation remainder}
\phantomsection\addcontentsline{toc}{subsection}{Absolute-value potentials and the activation remainder}

\hypertarget{nt:M:1562}{}\label{nt:M:1562}Fix $I=(x_-,x_+)$ and $z\in I$. Given the cloud $\xi$, let $M_v=B_{T_A(v)}$
for either boxed extremal clock. Its inverse is a continuous family
of Brownian stopping times bounded by $\rho$. Thus $M$ is a bounded
continuous martingale, with bracket $T_A(v)$ and local time
$L^{x}_{T_A(v)}(B)$ by continuous time change and occupation
(\cite{RY99}, Chapters V--VI). Denote its potential by
$U(v,x)=\tfrac12\mathbb E_\xi|M_v-x|$ and that of the other extremum
by $V$. Each is continuous in $(v,x)$, convex and $1/2$-Lipschitz in
$x$, and nondecreasing in $v$. Its two boundary values are time
independent since $\mathbb E_\xi M_v=z$. Write
$\mu_v^U=\partial_{xx}U(v,\cdot)$ on $I$, the interior part of
the time-$v$ law. Use $E(f)=\int_I|f'|^2dx$.
In this section $b$ always denotes an activation in elapsed reverse
time. The corresponding forward birth is denoted by $b_{\mathrm f}$,
so an atom of lifetime $l$ has $b_{\mathrm f}=t-b-l$.

In this section $T_A$ always denotes the inverse of the selected
extremal clock $A$. Conditional bounds in a fixed box may depend on
$\alpha,\beta$, its endpoints, the fixed positive ages $s,t$ and the
chosen power loss. A bound with failure exponent $m$ may also depend
on $m$. Uniformity in a tag means uniformity over its location,
activation, lifetime and height in the mark range under consideration.
The bounds \eqref{eq:posthit-occupation}--\eqref{eq:integrated-activation} are used for sufficiently small positive
apertures. No uniformity at the boundary of the parameter square
is used.

\hypertarget{nt:M:1588}{}\label{nt:M:1588}Put $b_j=t-b_{\mathrm f,j}-l_j$ and $I_j=(b_j,b_j+l_j)\cap(0,H)$. We use $\upsilon$ for an elapsed integration time on this physical window.

The time derivative at an active site connects the clock to the spatial energy. This local identity will isolate the contribution from a newly activated gate.

\hypertarget{nt:M:1592}{}\label{nt:M:1592}\begin{step}[Active-site balance and energy]\label{step:clockenergy}
On $I_j$ the trace $U(\cdot,x_j)$ is absolutely continuous, with
density $\dot U_j$. For each extremal potential,
\[
\begin{aligned}
 d_vU(v,x)&=\tfrac12d_v\mathbb E_\xi L^x_{T_A(v)}(B),\\
 \mu_v^U(dx)\,dv&=\sum_j r_j\delta_{x_j}(dx)
                   {\bf1}_{I_j}(v)\dot U_j(v)\,dv,\\
 2\sum_j r_j\int_{I_j}|\dot U_j|^2\,dv&\le E(U(0))=|I|/4 .
\end{aligned}                                                     \tag{N1}\label{eq:active-balance}
\]
\end{step}
\begin{proof}
Fix a cloud on the full set supplied by
Proposition~\ref{prop:extremalselect}. Tanaka's formula from zero
to $T_A(v)$ gives
$U(v,x)=|z-x|/2+\mathbb E_\xi L^x_{T_A(v)}/2$. The stopped stochastic
integral has zero mean since its integrand is bounded and
$\mathbb E_z\rho=(z-x_-)(x_+-z)<\infty$. The stochastic integrals stopped between any two readings bounded by $\rho$ are also integrable, since their second moments are bounded by $\mathbb E_z\rho$.

\hypertarget{nt:M:1612}{}\label{nt:M:1612}For a nonnegative Borel $f$ on $(0,H)\times I$, let
$q_*=\rho\wedge\inf\{q:A(q)\ge H\}$. Before absorption $v=A(q)$
and $q=T_A(v)$ are inverse continuous changes of variable; if exit
comes first the remaining path is at a boundary point. Consequently
the pathwise occupation identity is
\[
 \begin{split}
 \int_0^H{\bf1}_{I}(M_v)f(v,M_v)\,dv
 &=\int_0^{q_*}f(A(q),B_q)\,dA(q)\\
 &=\frac12\sum_jr_j\int_{I_j} f(v,x_j)\,d_vL^{{x_j}}_{T_A(v)} .
 \end{split}
\]
Here extend $f$ by zero at the boundaries. For the first equality,
push $dA$ forward under $A$ and use the inverse before exit. For
the second, substitute \eqref{eq:rawfull} as an equality of measures;
$dL^{x_j}$ is carried by $\{B=x_j\}$ and its pushforward by $A$ is
$d_v L^{x_j}_{T_A(v)}$ on the attained levels. This last statement
follows by testing intervals $(v_1,v_2]$, including an interval
straddling absorption. The finitely many endpoints of each individual
life have zero mass under its continuous local time. Thus the open
active lives in the last integral suffice.

\emph{Conditional balance at a single site.}
The distributional identity $\partial_{xx}(|m-x|/2)=\delta_m$
identifies the expectation of the left side with
$\int_0^H\int_I f(v,x)\,\mu_v^U(dx)\,dv$. Tonelli and Tanaka
identify the right side with $\sum_jr_j\int_{I_j}f(v,x_j)\,d_vU(v,x_j)$.
All cloud sites are distinct on a single event by diffuseness of the
spatial coordinates on countably many finite-intensity bands.
Testing one singleton $\{x_j\}$ on its active life therefore gives
$r_j\,d_vU(v,x_j)=\mu_v^U(\{x_j\})\,dv$. This proves absolute
continuity there and both measure identities in \eqref{eq:active-balance}. We use
$\mu_v^U(\{x_j\})/r_j$ as the density representative on $I_j$.

\emph{Energy identity in space.}
For $u<v$, put $F=U(v,\cdot)-U(u,\cdot)$. This absolutely
continuous spatial function vanishes at both boundary points and
is nonnegative by Tanaka. A spatial derivative of a convex potential
has bounded variation with derivative measure $\mu^U$. Hence
integration by parts gives
\[
 E(U(u))-E(U(v))
  =-\int_I F'(U'(v)+U'(u))\,dx
  =\int_I F\,\big(d\mu^U_u+d\mu^U_v\big)\ \ge0 .
\]
Spatial primes denote weak derivatives. The zero traces of $F$
remove both boundary terms, including any mass of the stopped
process at an endpoint.

\hypertarget{nt:M:1661}{}\label{nt:M:1661}\emph{Two one-sided differences and Fatou.}
Let $0<\varepsilon<H/2$, put $v=u+\varepsilon$ in this identity,
integrate over $0<u<H-\varepsilon$, and divide by $\varepsilon$.
The left side is the average energy on $[0,\varepsilon]$ less its
average on $[H-\varepsilon,H]$, hence at most $E(U(0))$.
On the right retain finitely many sites and compact subintervals
$K_j\Subset I_j$. In the first measure restrict $u$ to $K_j$;
in the second set $\upsilon=u+\varepsilon$ and restrict $\upsilon$ to $K_j$.
For sufficiently small $\varepsilon$ these restrictions\hypertarget{nt:M:exact-10}{}\label{nt:M:exact-10} stay inside
the respective integration domains. With
$D^\pm_\varepsilon U(\upsilon,x)
=\pm[U(\upsilon\pm\varepsilon,x)-U(\upsilon,x)]/\varepsilon$, the retained terms
sum to
\[
 \sum_j r_j\int_{K_j}\dot U_j(\upsilon)
    [D^+_\varepsilon U(\upsilon,x_j)+D^-_\varepsilon U(\upsilon,x_j)]\,d\upsilon .
\]
Both quotients are nonnegative and tend to $\dot U_j(\upsilon)$ almost
everywhere on $K_j$ by absolute continuity on $I_j$ and Lebesgue
differentiation. Fatou gives the bound for twice the sum of squared
densities on these compact intervals. Exhaust each $I_j$ and then
the list of sites by monotone convergence. Since
$U(0,x)=|z-x|/2$, $E(U(0))=|I|/4$. The argument applies to $V$
with the same constant.
\end{proof}

\hypertarget{nt:M:1687}{}\label{nt:M:1687}Let $\Phi=U-V$ and $g_j={\bf1}_{I_j}(\dot U_j-\dot V_j)$, extended
by zero to $\mathbb R$. Write
$\mathcal M_h g(v)=h^{-1}\int_{v-h}^v g(\upsilon)\,d\upsilon$ for the backward average.

We compare the two potentials at consecutive calendar readings. Active trace increments produce a negative square in the limit. A gate born between the readings contributes the remainder.

\hypertarget{nt:M:1693}{}\label{nt:M:1693}\begin{step}[The remainder at an activation]\label{step:clockremainder}
In the time integral of the one-sided energy identity \eqref{eq:energy-increment} over
$[h,v_{\rm end}]$, divided by $h$, the curvature term is bounded above by
\[
 -2\int_h^{v_{\rm end}}\langle g(v),\mathcal M_h g(v)\rangle_r\,dv
             +2{\cal R}_h(U,V)+2{\cal R}_h(V,U),
\]
with the nonnegative activation terms in \eqref{eq:activation-remainder}. The first term
converges in cloud $L^1$ to $-2\int_0^{v_{\rm end}}\|g(v)\|_r^2dv$.
\end{step}
\begin{proof}
The inner product is $\langle f,g\rangle_r=\sum_jr_j f_j g_j$.
By \eqref{eq:active-balance} and $|x-y|^2\le2x^2+2y^2$,
$\|g\|_{L^2(\mathbb R;\ell^2(r))}^2\le |I|/2$.
For $h\le v\le v_{\rm end}\le H$ write $\Delta_h\Phi=\Phi(v)-\Phi(v-h)$.
Expanding the square at its later endpoint gives
$E(\Phi(v))-E(\Phi(v-h))
=2\int_I(\Delta_h\Phi)'\Phi'(v)\,dx-E(\Delta_h\Phi)$.
The zero traces of $\Delta_h\Phi$ permit integration by parts against
$\partial_{xx}\Phi(v)=\mu_v^U-\mu_v^V$, giving
\[
 E(\Phi(v))-E(\Phi(v-h))=
 -2\int_I\Delta_h\Phi\,(d\mu_v^U-d\mu_v^V)-E(\Delta_h\Phi).       \tag{N2}\label{eq:energy-increment}
\]

At almost every $v$ the signed curvature is
$\sum_j r_jg_j(v)\delta_{x_j}$ by \eqref{eq:active-balance}. If $v\in I_j$, the increment
at $x_j$ within the current active life equals
$\int_{v-h}^v g_j(\upsilon)\,d\upsilon$; extension of $g_j$ by zero truncates
the integral at its activation. The contribution of these increments
to the time-integrated curvature term, divided by $h$, is
\[
 -2\int_h^{v_{\rm end}}\langle g(v),\mathcal M_h g(v)\rangle_r\,dv
       \longrightarrow -2\int_0^{v_{\rm end}}\|g(v)\|_r^2\,dv .
\]

Here is the approximation in this weighted space. Truncate $g$ to
its first $n$ coordinates. By summability the squared norm of the
discarded tail tends to zero. Approximate each retained scalar coordinate
in $L^2(\mathbb R)$ by a continuous compactly supported function,
choosing the errors so their weighted squares sum to less than a
prescribed tolerance. Translations of this finite vector are continuous
in $L^2$ by uniform continuity and bounded support. For a finite approximant $g_0$ the translation error of $g$ is
at most $2\|g-g_0\|_2$ plus the translation error of $g_0$, because
translation preserves the norm. Let the time shift and then the
approximation error tend to zero. Jensen and
translation invariance give
\[
 \|\mathcal M_h g\|_2\le\|g\|_2,\qquad
 \|\mathcal M_h g-g\|_2^2\le h^{-1}\int_0^h
                   \|g(\cdot-u)-g\|_2^2du\longrightarrow0 .
\]
Cauchy--Schwarz bounds the replacement error on $[h,v_{\rm end}]$ by
$\|g\|_2\|\mathcal M_h g-g\|_2$. The part of the limiting integral over
$[0,h]$ is $\int_0^h\|g(v)\|_r^2dv\to0$. The deterministic bound
on $\|g\|_2^2$ gives convergence in cloud expectation.

\hypertarget{nt:M:1750}{}\label{nt:M:1750}Write $m^U_j(v)=\mu_v^U(\{x_j\})$ and $m^V_j(v)=\mu_v^V(\{x_j\})$. When
$b_j\in(v-h,v)$ and $v\in I_j$, a preactivation increment also
remains. Put $d_U=U(b_j,x_j)-U(v-h,x_j)\ge0$ and $d_V=V(b_j,x_j)-V(v-h,x_j)\ge0$. Without the factor two its signed contribution at $v$ is
\[
 -(d_U-d_V)(m^U_j-m^V_j)
 =-d_Um^U_j-d_Vm^V_j+d_Vm^U_j+d_Um^V_j .
\]
The first two terms are nonpositive. For the mixed term
$d_Vm^U_j$, the allowed times satisfy
$b_j<v<\min(b_j+h,b_j+l_j,H)$, and
$d_V\le V(b_j,x_j)-V((b_j-h)_+,x_j)$ by time monotonicity. Initial
active atoms have $b_j\le0$ and no preactivation contribution.
Summing the positive upper bound gives
\[
\begin{aligned}
 {\cal R}_h(U,V)&=\frac1h\sum_{0<b_j<H}
 [V(b_j,x_j)-V((b_j-h)_+,x_j)]\\
 &\hspace{12mm}\cdot\int_{b_j}^{(b_j+a_j)\wedge H}
                          \mu_v^U(\{x_j\})\,dv,\qquad a_j=h\wedge l_j .
\end{aligned}                                                     \tag{N3}\label{eq:activation-remainder}
\]
Exchanging $U,V$ bounds the other mixed term. To justify this
algebra for the infinite cloud, first split a finite list.
The unsplit curvature integrals converge absolutely at fixed $h$,
since $\sum_j(m_j^U+m_j^V)\le2$ and $\Delta_h\Phi$ is bounded.
The active products converge by Cauchy--Schwarz in the weighted
space and the nonnegative upper bounds increase under exhaustion.
This gives the asserted inequality in the extended nonnegative range for \eqref{eq:activation-remainder}.
\end{proof}

\subsection*{A newly activated site and its first hit}
\phantomsection\addcontentsline{toc}{subsection}{A newly activated site and its first hit}

The contribution at an activation involves past and future on the same cloud. We first remove the inserted gate from the past term on a common event.

\hypertarget{nt:M:1785}{}\label{nt:M:1785}\begin{step}[Inserting a gate preserves its preactivation prefix]
\label{step:clockinsert}
For intensity-almost every inserted reverse activation $(y,b,l,r)$,
the tagged and untagged versions of the same extremum have identical
stopped paths through calendar level $b$, for almost every untagged
cloud and driver. This also holds for a pair of independent drivers.
\end{step}
\begin{proof}
\emph{Common prefix before the added gate activates.}
Fix two inputs, $\xi$ and $\xi+\delta_p$, on which the common
extension and extremal assertions hold for the driver in question.
The added mark $p=(y,b,l,r)$ acts only after elapsed time $b>0$,
where $b_{\rm f}=t-b-l>0$. Write $A,A^p$ for the two greatest clocks.
For each $q$ before the smaller of their first readings at $b$ or exit,
$A|_{[0,q]}$ solves the tagged prefix equation and extends there.
Thus $A(q)\le A^p(q)$. Transfer the tagged prefix to $\xi$ to obtain
$A^p(q)\le A(q)$. The two least clocks obey the corresponding
reversed comparisons. At the first of the readings, continuity gives
the same value: either both have reached $b$ or both have exited.
Both prescriptions therefore give the same inverse up to $b$, even
if $b$ is never attained in the box. The convention for activity at
$b$ cannot affect the comparison because the stopped local-time
measure has no atom at its single pre-exit preimage.

\hypertarget{nt:M:1809}{}\label{nt:M:1809}\emph{The exceptional set under insertion.}
The preceding comparison is pointwise on two good inputs. To apply
it inside a Poisson integral, let $\mathbf B=(B^1,B^2)$\hypertarget{nt:M:exact-11}{}\label{nt:M:exact-11} have
independent Wiener coordinates independent of $\Xi$. Take a Borel
null hull $N$ for failure of either driver's common extension,
extremal version agreement or the full-cloud conditional stopping
property. Write $\Lambda(dp)$ for the reverse-coordinate image of
\eqref{eq:soup}. On each finite-intensity band $F$ the Mecke identity
(\cite{LastPenrose}, Theorem 4.1) gives
\[
 \int_F\mathbb P((\Xi+\delta_p,\mathbf B)\in N)\,\Lambda(dp)
    =\mathbb E[\Xi(F){\bf1}_{\{(\Xi,\mathbf B)\in N\}}]=0 .
\]
Indeed on a band of finite mass $\lambda$, shifting a Poisson count
uses $n\,\mathbb P(N_F=n)=\lambda\mathbb P(N_F=n-1)$ and
exchangeability of the points conditional on that count. Independent
drivers and the outside configuration can be held fixed in this
calculation. Band exhaustion and Fubini show that for
$\Lambda(dp)\mathbb P(d\xi)$-almost every pair both inputs are good
for Wiener-almost every driver, and the conditional stopping
property holds in the fixed tagged cloud as well. Joint Borel
selection permits integrating the paths, site masses and potentials
against Wiener measure; their resulting versions are measurable
functions of the cloud and the displayed parameters.
\end{proof}

\hypertarget{nt:M:1835}{}\label{nt:M:1835}Apply Mecke to the nonnegative sum \eqref{eq:activation-remainder}. Given the untagged $\xi$
and an inserted mark $p$, take independent Wiener drivers, the
first for the tagged postactivation term of $U$, the second for
the preactivation term of $V$. Denote the corresponding \emph{untagged}
processes by $Y^1,Y^2$. With $a=h\wedge l$, the two factors after
insertion are the conditional means of
\[
 Q_p=\int_b^{(b+a)\wedge H}{\bf1}_{\{M^p_v=y\}}\,dv,\qquad
 \tfrac12\big(L_b^y(Y^2)-L_{(b-h)_+}^y(Y^2)\big).
\]
Here $M^p$ is the tagged first process. The second factor uses Tanaka
and Lemma~\ref{step:clockinsert}; continuous time change identifies
$L_v^y(Y^2)$ with the underlying Brownian local time at its inverse
reading. Taking the conditional product realizes the integrand of
$\mathbb E{\cal R}_h$ with its factor $1/h$. Choose $0<\varepsilon_0<\gamma$ so
that $\sigma=(1+\alpha)\varepsilon_0<1-\beta$, and put $d_a=a^{\gamma-\varepsilon_0/2}$,
$k_a=C_Ia^{\gamma-\varepsilon_0}$. On the tagged first driver let $q_{\rm act}=T_A(b)$.
The next estimate bounds both the chance of reaching the tagged site and the charge after that first hit. The resistance must be retained in both parts of the exceptional-range estimate.

\hypertarget{nt:M:1854}{}\label{nt:M:1854}\begin{step}[The conditional occupation after activation]\label{step:clockhit}
There is an untagged cloud event $\mathcal P_a$ with
$\mathbb P(\mathcal P_a^c)\le C_m a^m$ for each $m>0$.
For $\Lambda(dp)\mathbb P(d\xi)$-almost every pair the conditional
expectation for Wiener-almost every starting history satisfies
\[
 \mathbb E_{\xi,p}[Q_p\mid\mathcal F_{q_{\rm act}}]\le
 \begin{cases}
 C\min(a,r k_a)\big({\bf1}_{\{|Y_b^1-y|\le k_a\}}+C_m a^m\big),
                                            &\mathcal P_a,\\
 C_I\min(a,r),                              &\mathcal P_a^c .
 \end{cases}                                                     \tag{N4}\label{eq:posthit-occupation}
\]
Here $\mathbb E_{\xi,p}$ integrates only the driver in the fixed
tagged environment. The constants are uniform in the inserted mark.
\end{step}
\begin{proof}
In the untagged environment let $\mathcal P_a$ require a persistent
atom of height at least $K a/d_a$ in the middle half of each full
$d_a$-cell in $I$. The mean witness count per such half is
$c_K a^{-\alpha} d_a^{1+\alpha}=c_K a^{-(1+\alpha)\varepsilon_0/2}$.
The void formula and a union bound give
$\mathbb P(\mathcal P_a^c)\le C_m a^m$ for every $m>0$.

\hypertarget{nt:M:1878}{}\label{nt:M:1878}Fix a witnessing cloud. From any Brownian stopping reading $q_{\rm start}\le\rho$
the next passage across a full cell in a specified direction must
hit its witness before the far edge. After that hit the unstopped
Brownian local time at the witness until reaching the far edge has
exponential law with mean twice the distance to that edge, at least
$d_a/2$ (Lemma~\ref{step:persistent-aperture}). Completion before
exit and within persistent budget $a$ requires this local time to be
at most $2a/r_{\rm witness}$. By strong Markov at the hit the
conditional probability of a completed cheap crossing is at most
$C/K\le1/2$, by fixing $K$ sufficiently large. This upper bound
also covers a failed crossing caused by absorption. To cover $j$
successive cells, stop at the ordered witnesses and far edges; each
completed cheap crossing is known by the next witness hit. Iterated
conditioning bounds the probability that all $j$ are cheap by
$2^{-j}$. An entire passage of persistent cost at most $a$ makes
every completed crossing cheap.

In either direction a movement of $(j+3)d_a$ contains at least $j$
full crossed cells; the allowance covers the initial position and
partial endpoint cells. The union over the two directions gives a
geometric upper tail $2^{1-j}$ for the maximal displacement before
exit and before the budget is exceeded. This is a bound conditional
on $\mathcal F_{q_{\rm start}}$, uniform in the starting history and in $p$.
Summing the tail gives an expected maximal displacement at most
$C d_a$. Since $k_a/d_a=C_Ia^{-\varepsilon_0/2}$, the probability of exceeding
$k_a$ is at most $C_m a^m$. Adding $p$ preserves the witnesses and
any tagged calendar increment at most $a$ costs at most $a$ on $P_{\rm per}$.

\hypertarget{nt:M:1906}{}\label{nt:M:1906}\emph{Stopping at the first hit.}
On the tagged driver put $q_{\rm stop}=T_A((b+a)\wedge H)$,
$\tau_y=\inf\{q\ge q_{\rm act}:B_q=y\}$ and $J_{\rm hit}=\tau_y\wedge q_{\rm stop}$. For deterministic
$u$ the event $\{\tau_y\le u\}$ requires $q_{\rm act}\le u$ and that the minimum
of $|B_q-y|$ on $[q_{\rm act},u]$ be zero. This minimum is measurable at $u$:
use the endpoints $q_{\rm act}\wedge u,u$ and the rational times between them,
then use continuity. Hence $q_{\rm act}\le J_{\rm hit}\le q_{\rm stop}\le\rho$ are stopping readings.
The hit event $G=\{\tau_y\le q_{\rm stop}\}$ is known at $J_{\rm hit}$. Indeed
\[
 G\cap\{J_{\rm hit}\le u\}
  =\{\tau_y\le u\}\setminus
    \bigcup_{q'\in[0,u)\cap\mathbb Q}
            \{q_{\rm stop}\le q'<\tau_y\le u\}\in\mathcal F_u .
\]
On $G^c$ one has $Q_p=0$.
On $G$, $B_{J_{\rm hit}}=y$. Diffuseness excludes a second mark at $y$ for
almost every inserted pair. By the pathwise occupation calculation
in \eqref{eq:active-balance}, using the test restricted to that singleton and this
postactivation interval,
\[
 0\le Q_p\le a,\qquad {\bf1}_G Q_p
       ={\bf1}_G\,\tfrac r2(L_{q_{\rm stop}}^y-L_{J_{\rm hit}}^y).
\]
Partial absorption is allowed: it contributes neither interior
occupation nor Brownian local time after exit.

Optional sampling in Tanaka between $J_{\rm hit}$ and $q_{\rm stop}$ yields on $G$
$\mathbb E_{\xi,p}[L_{q_{\rm stop}}^y-L_{J_{\rm hit}}^y\mid\mathcal F_{J_{\rm hit}}]
=\mathbb E_{\xi,p}[|B_{q_{\rm stop}}-y|\mid\mathcal F_{J_{\rm hit}}]$.
At $J_{\rm hit}$ the remaining persistent increment through $q_{\rm stop}$ is at most
$a$. On $\mathcal P_a$ use the preceding conditional displacement
mean, and on $\mathcal P_a^c$ use $|B_{q_{\rm stop}}-y|\le |I|$. Because
$G\in\mathcal F_{J_{\rm hit}}$, combining with the calendar cap \emph{here}
gives
\[
 \mathbb E_{\xi,p}[Q_p\mid\mathcal F_{J_{\rm hit}}]\le
 {\bf1}_G\begin{cases}
      C\min(a,r k_a),&\mathcal P_a,\\
      C_I\min(a,r),&\mathcal P_a^c .
 \end{cases}
\]
\emph{Conditional hitting and occupation.}
Now condition back to $\mathcal F_{q_{\rm act}}$. The cap is multiplied by
$\mathbb P_{\xi,p}(G\mid\mathcal F_{q_{\rm act}})$. In the good cloud this
probability is at most one when $|B_{q_{\rm act}}-y|\le k_a$ and at most
$C_m a^m$ otherwise, by the displacement tail from $q_{\rm act}$. In a bad
cloud use one. The prefix comparison gives $B_{q_{\rm act}}=Y_b^1$. This
proves \eqref{eq:posthit-occupation} and retains a factor depending on $r$ on both exceptional
contributions, before any averaging in the environment.
\end{proof}

\subsection*{Collision local time and summability}
\phantomsection\addcontentsline{toc}{subsection}{Collision local time and summability}

Integration in the inserted position now pairs two martingales in one cloud. Their collision local time provides the spatial factor needed for summability.

\hypertarget{nt:M:1962}{}\label{nt:M:1962}\begin{step}[Collision bound at a time lag]\label{step:clockcollision}
For any $0\le\theta\le h\le H$\hypertarget{nt:M:exact-12}{}\label{nt:M:exact-12}, $k>0$ and the two untagged paths,
\[
 \mathbb E_\xi\int_0^{H-\theta}{\bf1}_{\{|Y^1_{\upsilon+\theta}-Y^2_{\upsilon}|\le k\}}
                              d\langle Y^2\rangle_{\upsilon}\le C_I k .
\]
After integration in the activation location and time against
$dy\,db$, the resulting bound for the mixed term of \eqref{eq:activation-remainder} at fixed
aperture $a$ and height $r$, including its factor $1/h$, is \eqref{eq:integrated-activation}.
\end{step}
\begin{proof}
For fixed $a,r$, apply \eqref{eq:posthit-occupation} at $q_{\rm act}$ to the first Wiener driver and
multiply by the second driver's conditional local-time increment.
The latter is nonnegative and independent of the first driver given
$\xi$. The joint occupation formula for $Y^2$ says, as measures on
$I\times[0,H]$,
\[
 dy\,d_{\upsilon} L_{\upsilon}^y(Y^2)={\bf1}_I(Y^2_{\upsilon})\delta_{Y^2_{\upsilon}}(dy)\,
                         d\langle Y^2\rangle_{\upsilon} .
\]
To obtain one pathwise identity test first spatial intervals and
time intervals with rational endpoints and extend from rectangles.
The test may therefore depend on $Y^1_b$. Drop
$\mathbf1_{\mathcal P_a}$ in the nonnegative near-site term, integrate
over $I\times(0,H)$ in $dy\,db$ and use this formula. The upper
bound including $1/h$ is
\[
 \frac{C\min(a,rk_a)}h\,\mathbb E\int_0^H db\int_{(b-h)_+}^b
 {\bf1}_{\{|Y^1_b-Y^2_{\upsilon}|\le k_a\}}\,d\langle Y^2\rangle_{\upsilon} .       \tag{N5}\label{eq:lagged-bracket}
\]
Absorption stops the bracket, so the interior indicator may be omitted.

\hypertarget{nt:M:1994}{}\label{nt:M:1994}Tonelli changes the integration region to $0\le b-\upsilon\le h$,
$0\le \upsilon\le H-(b-\upsilon)$. For fixed $\theta=b-\upsilon$ consider
$J^\theta_{\upsilon}=Y^1_{\upsilon+\theta}-Y^2_{\upsilon}$ in the product filtration
$\mathcal F^1_{T_{A^1}(\upsilon+\theta)}\vee\mathcal F^2_{T_{A^2}(\upsilon)}$ of the two
untagged time changes, where $A^i$ is the clock of driver $i$. Conditional on $\xi$, each component is a
bounded martingale here. Their product is also a martingale.
On a product of two past events independence factors its expectation
into the two individual martingale identities. Hence their cross
bracket is zero, and the bracket of $J^\theta$ dominates that of
$Y^2$. Occupation and Tanaka now yield
\[
 \begin{aligned}
 \mathbb E_\xi\int_0^{H-\theta}{\bf1}_{\{|J^\theta_{\upsilon}|\le k\}}
                         d\langle Y^2\rangle_{\upsilon}
 &\le \int_{-k}^k \mathbb E_\xi L^x_{H-\theta}(J^\theta)\,dx\\
 &=\int_{-k}^k\mathbb E_\xi
       [|J^\theta_{H-\theta}-x|-|J^\theta_0-x|]\,dx
 \le C_I k .
 \end{aligned}
\]
The initial value $J^\theta_0=Y^1_\theta-z$ may be random. The last
bound follows from the box diameter and the reverse triangle inequality.
The lag integral has length $h$ and cancels $1/h$ in \eqref{eq:lagged-bracket}.

For the two exceptional terms remove the near-site test altogether.
At fixed $\xi$ the remaining integrated local time, after division
by $h$, is at most
\[
 h^{-1}\mathbb E_\xi\int_0^H \big(((\upsilon+h)\wedge H)-\upsilon\big)
                            \,d\langle Y^2\rangle_{\upsilon}
 \le\mathbb E_\xi[(Y_H^2-z)^2]\le |I|^2 .
\]
Here the superscript in $Y^2$ denotes the second driver. In the good
cloud, the far-hit probability in \eqref{eq:posthit-occupation} thus costs at most
$C_m a^m\min(a,rk_a)$. On $\mathcal P_a^c$ apply this deterministic
quenched bracket bound \emph{before} averaging its indicator in
$\xi$, to obtain $C_m a^m\min(a,r)$. Combining with the near-site
integral gives
\[
 C_I\big\{k_a\min(a,rk_a)+C_m a^m\min(a,rk_a)
                        +C_m a^m\min(a,r)\big\}.                  \tag{N6}\label{eq:integrated-activation}
\]
This argument permits dependence between the witness event and the
second driver's occupation.
\end{proof}

The lag estimate concerns a fixed height and lifetime. To remove the activation remainder we integrate in height and distinguish births near forward age zero.

\begin{step}[Integrability in height and lifetime]\label{step:clocksummation}
For either ordering of the potentials, and all sufficiently small
$h>0$, one has
\[
 \mathbb E{\cal R}_h(U,V)\le
 C\big(h^{1-\beta-\sigma}+h^{1-\sigma}\big),\qquad
 \sigma=(1+\alpha)\varepsilon_0<1-\beta .
\]
\end{step}
\begin{proof}
Changing $b_{\rm f}$ to the reverse activation $b=t-b_{\rm f}-l$
has Jacobian one. Apart from a fixed factor the density in
$(y,b,l,r)$ is
\[
 {\bf1}_{\{0<b<H,\ 0<l<t-b\}}
     (t-b-l)^{\beta-1}l^{-1-\beta}\,dy\,db\,dl\,
                    \alpha r^{-1-\alpha}dr .
\]
For $l<s/2$, $t-b-l\ge s/2$ throughout this strip, so the birth
factor is bounded and \eqref{eq:integrated-activation} applies for each such lifetime. For
$l\ge s/2$ and $h<s/2$ one has $a=h$. In this case the untagged
upper bounds obtained from \eqref{eq:posthit-occupation}, including the preactivation
local-time factor, have no remaining $l$ dependence. Before
integrating in $b,y$, integrate the birth singularity in $l$:
\[
 \int_{s/2}^{t-b}l^{-1-\beta}(t-b-l)^{\beta-1}\,dl
 \le(s/2)^{-1-\beta}t^\beta/\beta .
\]
This order allows us to apply \eqref{eq:lagged-bracket}--\eqref{eq:integrated-activation} on the long-life strip.

\emph{Integrating all resistance heights.}
For every $a,k>0$, split the height integral at $r=a/k$:
\[
 \begin{split}
 \int_0^\infty\min(a,rk)\alpha r^{-1-\alpha}dr
 &=\alpha k\int_0^{a/k}r^{-\alpha}dr+
                    \alpha a\int_{a/k}^\infty r^{-1-\alpha}dr\\
 &=k^\alpha a^{1-\alpha}/(1-\alpha).
 \end{split}
\]
In \eqref{eq:integrated-activation} the near-site term becomes $C a^{1-\alpha}k_a^{1+\alpha}
=C'a^{1-\sigma}$ since $(1+\alpha)\gamma=\alpha$.
The other two become $O(a^{m+1-\alpha+\alpha(\gamma-\varepsilon_0)})$ and
$O(a^{m+1-\alpha})$ respectively. The term on the complementary cloud event is
integrable near $r=0$ because its conditional cap is $\min(a,r)$.
Fix $m>2$. All three terms are then bounded by $C a^{1-\sigma}$
for small $a$.

\emph{Summing lifetimes at the cutoff.}
The short-life integral splits where $a=h\wedge l$ changes.
For $p=1-\sigma-\beta>0$,
\[
 \int_0^h l^{-\sigma-\beta}\,dl=h^p/p,\qquad
 h^{1-\sigma}\int_h^{s/2}l^{-1-\beta}\,dl\le h^p/\beta .
\]
The long-life strip already has bounded integrated density and
costs $O(h^{1-\sigma})$. These estimates apply also with $U,V$
interchanged. All mark integrations can be performed on finite
bands and exhausted by Tonelli because \eqref{eq:activation-remainder} and its majorants are
nonnegative. The sum of the two expected remainders tends to zero.
\end{proof}

\subsection*{Identifying the inverse readings}
\phantomsection\addcontentsline{toc}{subsection}{Identifying the inverse readings}

Vanishing of the activation remainder identifies the conditional spatial laws. Ordering then turns equality of the stopped square moments into equality of the two inverse readings.

\begin{step}[Equality of potentials and boxed readings]\label{step:clockequality}
At each $v_{\rm end}\in[0,H]$ the two extremal stopped processes have the
same quenched time-$v_{\rm end}$ law for almost every cloud. On a common
Brownian driver their stopped inverse readings agree almost surely
throughout $[0,H]$.
\end{step}
\begin{proof}
Fix $0<v_{\rm end}\le H$ and $0<h<v_{\rm end}/2$. By bounded convergence for the
continuous stopped $M$,
$\|U(v)-U(\upsilon)\|_\infty\le\tfrac12\mathbb E_\xi|M_v-M_{\upsilon}|\to0$
as $v\to \upsilon$. The difference vanishes at both endpoints and has
distributional second derivative $\mu^U_v-\mu^U_{\upsilon}$. Integration
by parts therefore gives
\[
 \|U'(v)-U'(\upsilon)\|_2^2
 =-\int_I (U(v)-U(\upsilon))\,(d\mu^U_v-d\mu^U_{\upsilon})
 \le2\|U(v)-U(\upsilon)\|_\infty .
\]
The second extremum is also bounded, continuous and has the same time-independent boundary values, so this bound holds with $V$ in place of $U$. Thus $E(\Phi(v))$ is continuous in $v$
and bounded by $|I|$ by the Lipschitz estimates. The integrated
left side of \eqref{eq:energy-increment}, divided by $h$, equals
\[
 \frac1h\int_{v_{\rm end}-h}^{v_{\rm end}} E(\Phi(v))\,dv
        -\frac1h\int_0^h E(\Phi(v))\,dv .
\]
The initial potentials coincide. Consequently this difference
tends to $E(\Phi(v_{\rm end}))$ in cloud expectation. On the right drop the
nonpositive term $-E(\Delta_h\Phi)$, use the weighted-space limit
for the active terms and \eqref{eq:activation-remainder}--\eqref{eq:integrated-activation} for the expected remainder.
The resulting inequality is
\[
 0\le\mathbb E E(\Phi(v_{\rm end}))\le
             -2\mathbb E\int_0^{v_{\rm end}}\|g(v)\|_r^2\,dv\le0 .
\]

\hypertarget{nt:M:2144}{}\label{nt:M:2144}For almost every fixed cloud the zero spatial energy, continuity
and the two zero boundary values imply $\Phi(v_{\rm end},\cdot)=0$ on
$\overline I$. Thus its curvature gives equal interior laws.
To recover the endpoint atoms, if $\nu$ is the common interior
law then their masses $p_-,p_+$ satisfy
$p_-+p_+=1-\nu(I)$ and $x_-p_-+x_+p_+=z-\int_I x\,\nu(dx)$.
Since $x_-<x_+$ this determines both masses. The case $v_{\rm end}=0$ follows
from the deterministic initial point.

\emph{Ordered readings on a single Brownian path.}
Now use one Brownian driver. For the greatest and least
clocks the corresponding inverses at $v_{\rm end}$ satisfy
$T_{\rm greatest}(v_{\rm end})\le T_{\rm least}(v_{\rm end})\le\rho$. For either inverse
$T_A$, optional sampling at $T_A(v_{\rm end})\wedge n$ gives
$\mathbb E_\xi[T_A(v_{\rm end})\wedge n]=
\mathbb E_\xi[(B_{T_A(v_{\rm end})\wedge n}-z)^2]$. On letting $n\to\infty$
the times increase and the stopped positions stay in the bounded
box, hence $\mathbb E_\xi T_A(v_{\rm end})=\mathbb E_\xi[(M_{v_{\rm end}}-z)^2]$.
Equality of the time-$v_{\rm end}$ laws makes the integrable nonnegative
difference of the two inverse readings have conditional mean zero.
They agree Wiener-almost surely. Take the countable intersection
over rational $0<v_{\rm end}<H$ and $v_{\rm end}=H$, using the full sets of clouds
and Wiener paths at these levels. Continuity of the stopped
inverses identifies them on all of $[0,H]$.

For a pre-exit reading $q<\rho$ the supremum of the levels
$v\in[0,H]$ with $T_A(v)\le q$ equals $A(q)\wedge H$.
Thus equality of the inverses identifies the clocks up to reaching
$H$ or exit, including the endpoint by continuity. If exit comes
first both clocks are constant thereafter. If $H$ comes first
their remaining increments are those of the same static frozen
snapshot on the same driver. Every competitor lies between
these two clocks on the common extension event.
\end{proof}

\begin{proof}[Proof of Theorem~\ref{th:newborn}]
\hypertarget{nt:M:2180}{}\label{nt:M:2180}Intersect the good events for a deterministic countable exhaustion
of boxes containing $z$. Boundary starts in an individual box are
absorbed immediately. On the line the persistent clock is continuous,
strictly increasing and unbounded, so its first reading $q_H$ at
$H$ is finite. Since $dA\ge dP_{\rm per}$, every line solution reaches $H$
by $q_H$ on this very input. A box of the exhaustion contains the
compact Brownian range up to $q_H$ in its interior. For every
competitor, stopping its clock at this box exit stops all its
local-time integrals, hence gives a boxed solution. Boxed uniqueness
now identifies all competitors up to $q_H$, with a common first
reading at $H$. Beyond that first reading the static snapshot in
\eqref{eq:rawfull} determines each increment explicitly.
Proposition~\ref{prop:extremalselect} supplies existence, and
Corollary~\ref{cor:fullpaid} puts each joint row cluster point on
the full equation. The pathwise identification therefore applies
to every such limit.
\end{proof}

\section{From dual clocks to conditional path measures}\label{sec:squaretransfer}

\subsection*{Positive-age clocks and reverse-calendar duality}
\phantomsection\addcontentsline{toc}{subsection}{Positive-age clocks and reverse-calendar duality}

The reverse process is on natural scale, so its endpoint can be read
from one Brownian trajectory. Direct transfer to the forward walk
also requires the order of the dual calendar and control of paths
discarded by each approximation.

\hypertarget{nt:M:2208}{}\label{nt:M:2208}\begin{step}[Positive-window clock approximations and duality]
\label{step:positivewindow}
On any fixed window $[s,t]$ with $0<s<t$ and at deterministic grid
starts tending to a fixed start, the full and fixed-lifetime-cut row
dual endpoints converge jointly with the input to the corresponding
Poisson-clock endpoints. Along each deterministic sequence of cutoffs
decreasing to zero, the continuum endpoints converge almost surely
on their common input to the full endpoint. The annealed forward
restart has the law of the negative reverse
dual displacement, with convergence of second moments in each of
these passages. For a Poisson input independently retained with
probability $\phi(b,l)$, the positive-window clock still exists and
is unique whenever the retained covering measure has positive
intensity coefficient.
\end{step}
\begin{proof}
Fix $0<s<t$, write $H=t-s$, and let the row starting midpoints
$z_n$ tend to $z$. Under independent retention with Borel probability
$\phi(b,l)$ the new cloud is Poisson. The coefficient of its measure
of gates covering the whole window is
\[
 p_{{\rm cov},\phi}=c_\beta\int_0^s b^{\beta-1}db
        \int_{t-b}^\infty\phi(b,l)\beta l^{-1-\beta}dl .
\]
This coefficient is positive by hypothesis. The retained persistent
intensity is
\[
       p_{{\rm cov},\phi}\,dx\,\alpha r^{-1-\alpha}dr .
\]
Its void probability gives the two static aperture bounds with this coefficient.

For the common tail use the aperture event of the retained persistent
measure. The cell sums of the retained gates are bounded by the cell
sums of the original cloud. Adding the expectation of that full-cloud
upper bound to $H$ times the failure probability gives \eqref{eq:band-charge} for the
retained systems; this uses neither conditional independence of the
two bounds nor a positive speed density. Sections~\ref{sec:paid-full}--\ref{sec:selection} thus give
compactness, continuation and measurable extrema.

For uniqueness, apply Mecke with the retained intensity. After \eqref{eq:posthit-occupation}
the only paths in the upper bound are untagged paths of the retained
cloud. At reversed activation $b_{\rm rev}$ the forward birth is
$t-b_{\rm rev}-l$, so the mark factor $\phi(t-b_{\rm rev}-l,l)\le1$
can be removed from the
nonnegative bound. For long lifetimes $a=h$ the untagged bound then
has no lifetime dependence. Integrate out that lifetime before
applying \eqref{eq:integrated-activation}, exactly as in Lemma~\ref{step:clocksummation}.
The two untagged paths still have independent drivers conditional
on their retained cloud, so the lagged bracket estimate applies.
This proves uniqueness for the thinning used below.

For retention $l\ge\delta$ with \emph{any} fixed
$\delta>0$, positivity follows, for instance, by taking
$s/3<b<2s/3$ and $D<l<2D$, $D>\max(t,\delta)$.
This also specifies a finite birth--lifetime band of positive
limiting one-edge probability on a renewal row, by \supref{lem:scloud}, which gives the one-edge incidence limit. Such a
retained witness persists over the entire window, also if $H<\delta$.

Couple the marked rows and their limiting cloud by almost sure vague
convergence and use an independent common Brownian motion, translated
to each start, with its continuous local-time field. The point-measure
space is Polish. The input of a given row determines its full
environment at that row index. By Corollary~\ref{cor:fullpaid}, the
clocks are tight and any joint cluster point with the cloud and the
driver solves the full equation. Include in these joint laws the
measurable solution on the limiting input. Its marginal with the
limiting input is fixed and supported on the solution graph.
Samplewise uniqueness forces the two clock coordinates to agree in
every cluster law. Thus their distance in the local uniform topology
tends to zero in probability on this coupling. The argument applies
jointly to finitely many prescribed windows and drivers.

For a fixed $\delta$, graph identification also applies to the edited row with
the retained cloud. More explicitly, retain the finite-band persistent
witnesses just described to pass strict increase to each clock limit.
Above $l=\delta$ all terms on an operational compact can be matched
by finite mark bands, with error bounded by the omitted gross mass
times the local-time supremum, as in Corollary~\ref{cor:fullpaid}.
For fixed $\delta$, a limiting mark lies exactly at $\delta$ with
probability zero. The resistance-one replacement in a box $I$ has
total contribution at most
$\frac1{2a_n}\sum_{x_i\in I}L_S^{x_i}$
through operational time $S$, which tends to zero in probability
since $n/a_n\to0$. These bounds include the frozen terminal snapshot.
As $\delta\downarrow0$, all cuts below $H$ retain the complete
persistent measure. Lemma~\ref{step:clocktail} gives a common almost surely
vanishing tail for short durations for every such cut on operational
compacts. On any fixed longer-duration band the retained terms
eventually agree, with the usual gross-height approximation. The
snapshot at $s$ is locally summable and its omitted mass tends
to zero. Compactness, passage of the finite terms, and uniqueness
give local uniform convergence of the cut continuum clocks to the
full one along each prescribed sequence of cuts, on a common event
for that sequence.

Every limiting clock is continuous, strictly increasing and unbounded
by the persistent submeasure, including after terminal freezing.
For any positive level, operational times immediately below and above
its inverse therefore bracket the row right inverse for all sufficiently
accurate uniform approximations. At level zero use the same upper
bracket and the lower bound zero. A finite physical mesh and continuity
of the inverse give convergence uniformly on compact physical time
sets. Composition with the common continuous Brownian path gives the
dual endpoints and their joint convergence with the input; localization
is justified by the bounded Brownian range on each operational compact.

\hypertarget{nt:M:2314}{}\label{nt:M:2314}\emph{Duality and dispersion.}
In microscopic coordinates let $c_j(\tau)=1/R_j(\tau)$ be the rate
across edge $j$ at time $\tau$, using the edited resistance in a cut
row. Put $F_j(\tau)=\sum_{k\le j}p_k(\tau)$ for the forward probabilities
from $i$. Summation of the forward flux equation
gives $\partial_\tau F_j=c_j(\tau)(F_{j+1}-2F_j+F_{j-1})$, with
$F_j(sT_n)={\bf1}_{j\ge i}$. Flux at the remote end of the summation
vanishes since the rates are bounded and the probabilities summable.
Its integral equation has the time-ordered product with the latest
factor on the left. The reverse-calendar dual expectation has this
same product on the cut variable. For order $k$, each matrix row of the iterated integral is a finite sum
over $k$ successive diagonal or nearest-neighbor entries. Integrate the
measurable scalar products over the ordered time simplex first. The
sum of the absolute entries of every resulting row is at most
$(4T_nH)^k/k!$, by the absolute row-sum bound on each generator.
The series of these kernels therefore converges in operator norm
on bounded sequences. Iterating the scalar integral equation has a
remainder bounded by the same factorial tail for bounded data.
Let $K^n_{s,t}$ be the scaled forward kernel and $\widehat K^n_{t,s}$ the
midpoint kernel run from $t$ back to $s$ in the reversed calendar.
The product identity reads
\begin{equation}\label{eq:v4dual}
 K^n_{s,t}(i/n,(-\infty,j/n])
 =\widehat K^n_{t,s}((j+1/2)/n,(i/n,\infty)).
\end{equation}

\hypertarget{nt:M:2340}{}\label{nt:M:2340}\supref{lem:sembed} realizes this midpoint dual on Brownian motion. By translation of the whole
random environment, the annealed probability on the right for $i=0$
is $\mathbb P(-D^{\rm rev}_n\le j)$, where $D^{\rm rev}_n$ is the reverse-dual
displacement in integer units from $1/(2n)$. The edit commutes with spatial translation, so the identity also holds
with the edited rates. The displacement bounds of \supref{th:walkmom}
and \supref{lem:seditmom} at any $p>2$ give uniform
integrability of squares, uniformly also for all sufficiently small
cuts on the fixed window. For an arbitrary larger fixed cut a
persistent witness on the finite birth--lifetime band above gives
the same fixed-window bound with constants depending on that band:
on each slab keep a witness of height in $[1,2]$ and use the
whole-line slab estimate in the proof of Theorem~\ref{th:paidfull}. The two
successive endpoint limits therefore give limits of normalized second
moments, and their difference tends to zero as in \eqref{eq:goaldisp}.
\end{proof}

\subsection*{From dual endpoints to forward transition operators}
\phantomsection\addcontentsline{toc}{subsection}{From dual endpoints to forward transition operators}

\hypertarget{nt:M:2359}{}\label{nt:M:2359}The dual gives a transition probability for each spatial cut.
Recovering an entire path law requires transition operators that
can be composed in one random environment. Let $L^1=L^1(\mathbb R,dx)$.

\begin{step}[Strong convergence of the forward kernels]\label{step:forwardkernel}
For each prescribed positive window the forward transition operators,
lifted by cell averaging, converge strongly on each $L^1$ input in
probability on the common-cloud coupling of Lemma~\ref{step:positivewindow}.
The limiting operator has a probability kernel preserving Lebesgue measure.
The same conclusions hold for each fixed cut and for removal of that cut.
For any prescribed countable collection of triples of ages the limiting
kernels satisfy the composition law as $L^1$ operators almost surely.
\end{step}
\begin{proof}
View $K^n$ as an operator on $L^1(dx)$, using cell averages as input
and returning a function constant on $[i/n,(i+1)/n)$.\par
On a reflecting finite segment each symmetric instantaneous
generator annihilates constants on both sides, hence the
time-ordered transition matrices have unit row and column sums.
Exhaust by segments increasing to the line. From each fixed source,
the reflected and full walks driven by common arrows agree until
the boundary is reached, an event whose probability tends to zero.
For a fixed target and a source $k$ sites away, either walk must
make at least $k$ jumps to arrive there. The tail of a Poisson
variable of mean $2(t-s)T_n$ dominates this probability and is
summable over source sites. Dominated convergence passes the unit
column sums. The full walk is conservative because the count of proposed jumps is finite on each bounded row interval. Thus $K^n$ contracts
both $L^1$ and $L^\infty$ and preserves the spatial integral.
Directed nearest-neighbor arrows preserve order under a common
coupling. The output for a monotone input is monotone with no
larger range. Jordan decomposition of a bounded variation function,
and the same range observation for cell averaging, give
$\operatorname{TV}(K^nf)\le\operatorname{TV}(f)$.

\hypertarget{nt:M:2393}{}\label{nt:M:2393}For $\psi,f\in C_c^\infty(\mathbb R)$ set $F_\psi(y)=\int_{-\infty}^y \psi(x)dx$.
Integration of \eqref{eq:v4dual} against the grid cell masses of $\psi$
gives the limiting pairing
\begin{equation}\label{eq:v4pair}
 {\cal J}_\Xi(\psi,f)=-\int_{\mathbb R} f'(z)
                         \mathbb E_B F_\psi(Y^{z}_{H})\,dz .
\end{equation}
Indeed write $f(y)=-\int f'(z){\bf1}_{y\le z}dz$ at grid vertices,
round the cut to $(\lfloor nz\rfloor+1/2)/n$, and sum the source
cells to the left of the resulting dual endpoint. Their total $\psi$
mass differs from $F_\psi$ at that endpoint by at most $\|\psi\|_\infty/n$.
Replacing grid values of $f$ by its cell means costs at most
$\|\psi\|_1\|f'\|_\infty/n$. For each fixed cut the two endpoints on
the above coupling converge in probability. Conditioning on the
coupled clouds, the common driver remains independent, so Jensen
bounds the $L^1$ error of the conditional Brownian expectations
by the ordinary expected absolute error of the bounded payoffs.
Integrate this bound against $|f'|$ and use dominated convergence.

For joint measurability, adjoin the starting point with any fixed
probability density positive on the line to the Borel prefix relation
of Lemma~\ref{step:clockpast}. A Borel version under this product law agrees with the
unique-clock construction for almost every start by Fubini. This
suffices in \eqref{eq:v4pair}. Each separately prescribed start has
its own clock assertion.

\hypertarget{nt:M:2419}{}\label{nt:M:2419}For fixed smooth $f$ the outputs have a deterministic $L^\infty$
and total variation bound. Their closure is compact in local $L^1$:
projection onto cell means on a bounded interval of mesh at most
$\Delta_{\rm cell}$ costs at most\hypertarget{nt:M:exact-13}{}\label{nt:M:exact-13} $\Delta_{\rm cell}\operatorname{TV}(f)$, and these vectors are
bounded in finite dimension. Exhaust by integer intervals.
Countably many smooth compact test pairings separate this closure.
Consequently their limits \eqref{eq:v4pair} determine a measurable
$K_{s,t}f$ and $K^n f\to K_{s,t}f$ in probability in local $L^1$.
For instance along every subsequence take a further one on which
all the pairings converge almost surely and use deterministic
compactness and uniqueness on each such sample.

For $f$ supported in $[-L,L]$ and $R>L+2$, summing first over target
cells and using translation invariance of the annealed restart kernel
gives
\[
 \mathbb E\int_{|x|>R}|K^nf(x)|dx
 \le\|f\|_1\,\mathbb P(|D_n|/n>R-L-2/n).
\]
This follows because the source and target cells differ by at least
that distance, and translating both cell indices preserves their
annealed transition probability on the prescribed window.
Fatou on finite annuli and exhaustion transfer the tail bound in
row upper limit to $K_{s,t}f$. Thus the convergence is global in
$L^1$, in probability. All these steps apply to a fixed cut. In
the continuum cut-to-full passage the local pairing converges by the
common Brownian coupling, the bounded variation estimates pass from
the rows, and the corresponding annealed spatial tails are uniform
for small cuts by the maximal displacement bound of \supref{lem:seditmom}. This gives the same global conclusion.

\hypertarget{nt:M:2449}{}\label{nt:M:2449}Choose a countable rational vector space of test functions dense in
$L^1$ and uniformly dense in $C_0$, containing positive tests dense
in its positive cones (for either norm), and smooth cutoffs
$0\le\chi_R\uparrow1$ equal to one on $[-R,R]$. One may include
sets of positive tests dense in the uniform norm on each prescribed
compact with supports in a slightly larger compact. On one event for
this class the limits are linear, contract both norms on tests,
preserve positivity and preserve spatial integrals; these statements
follow by subsequence extraction and global $L^1$ convergence.
They extend to a positive contraction on $L^1$.

To obtain a kernel
take right cell differentiation limits at almost every $x$ of all
test outputs simultaneously. The resulting functionals are uniformly
bounded by the sup norm and positive on the positive tests. Uniform
extension and the Riesz representation theorem give finite positive
measures $K(x,dy)$ of mass at most one. The simultaneous differentiation limits and their countably many
boundedness and positivity conditions specify a measurable set
of $(\Xi,x)$. Values against the countable determining family
give Borel coordinates for the finite positive measures of mass
at most one, so their Borel inverse gives a jointly measurable
kernel there. On the exceptional set take $\delta_x$ as default. Measurable local
representatives can equivalently be obtained by taking limits of
dyadic cell averages of the measurable $L^1$ outputs.

For $R>L+2$ the restart displacement bounds the missing mass,
\[
 \mathbb E\int_{-L}^L (1-K^n\chi_R)(x)\,dx
 \le (2L+2/n)\mathbb P\big(|D_n|/n>R-L-2/n\big).
\]
Pass first to the limit and then increase $R$. Monotone convergence
shows $K(x,\mathbb R)=1$ for almost every $x$, almost surely.
Amend the kernel on the measurable set of nonunit masses to
$\delta_x$ to obtain probability kernels everywhere.
Moreover, on each such cloud, the measure $\int K(x,dy)dx$ is
Lebesgue measure. To see local finiteness test with a cutoff and use
integral preservation; to identify the measure use the determining
positive tests with uniformly bounded supports above. Thus $K$ acts
on every $L^1$ equivalence class, contracts its norm and, by density,
realizes the operator already constructed. This point also covers
functions chosen after the cloud is known.

For a prescribed triple
of ages pass to almost sure global strong convergence along a
subsequence on the countable dense family for all three windows.
The contraction inequality and approximation then give strong
convergence on every realized $L^1$ input. The exact lifted row
composition law therefore gives
\[
 K_{s,u}f=K_{s,t}\big(K_{t,u}f\big)\qquad(f\in L^1).
\]
The statement holds simultaneously for a prescribed countable
collection of triples.
\end{proof}

\subsection*{Point restarts and entrance from physical age zero}
\phantomsection\addcontentsline{toc}{subsection}{Point restarts and entrance from physical age zero}

A transition operator on $L^1(dx)$ has no specified value at the
origin. Ordered walks from the endpoints of a short interval control
the error of replacing the point start by an initial density.

\hypertarget{nt:M:2511}{}\label{nt:M:2511}\begin{step}[Conditional cylinders and entrance from zero]\label{step:pointentrance}
For bounded smooth compact spatial tests at finitely many positive
observation times, the conditional product expectations of the running
row walk converge in probability on the common-cloud coupling to
measurable functions of the limiting input. The same functions arise
from point restarts at a positive age by taking the row limit at fixed
cut, then removing the cut, and then sending the restart age to zero.
These conclusions hold jointly for any finite family of such tests.
\end{step}
\begin{proof}
Fix a positive restart age $a_{\rm ent}<t_1<\cdots<t_m$. Start with a bounded
compactly supported density $g$, using its cell masses on the row.
For smooth compact tests $f_j$ the proposed conditional cylinder
integral is
\[
 \int g\,K_{a_{\rm ent},t_1}\big(f_1 K_{t_1,t_2}(
           f_2\cdots K_{t_{m-1},t_m} f_m)\big)\,dx .
\]
Each $K$ in the display acts backwards on the spatial test to its
right. The density $g$ is integrated against the resulting
function of the starting position.

Choose a further subsequence on which all the finitely many kernels
converge strongly on a countable dense family on one event. On that
event, for a dense-family element $f$,
\[
 \|(K^n-K)u\|_1\le2\|u-f\|_1+\|(K^n-K)f\|_1 .
\]
Thus convergence holds for every realized $u\in L^1$, including a
cloud-dependent one. If also $u_n\to u$ in $L^1$, contraction gives
$\|K^n u_n-Ku\|_1\le\|u_n-u\|_1+\|(K^n-K)u\|_1$.

In the backward recursion replace $f_j$ on the grid by its
left-endpoint step function. The sup-norm error is at most
$\|f'_j\|_\infty/n$. At the last time this also gives a vanishing
$L^1$ error by compact support. At an earlier time the error multiplies
the $L^1$ norm of the incoming function, bounded by contraction,
the last compact test's $L^1$ norm and the intervening sup norms.
Induct back to $a_{\rm ent}$ and apply
$|\int g(u_n-u)|\le\|g\|_\infty\|u_n-u\|_1$. Every subsequence has
such a further subsequence, which proves convergence in probability.
Here the environmental expectations refer to the coupling on which the
operators converge. The product bound $\prod_j\|f_j\|_\infty$ also gives convergence in
environmental $L^1$. This applies in both cutoff passages. For the
held point restart, factors at observation times at or before $a_{\rm ent}$ are
evaluated at zero; constant-one factors can be deleted.

\hypertarget{nt:M:2558}{}\label{nt:M:2558}Use one forward arrow picture, conditional
on the entire row, for the walks from the two extreme sites
$\pm\lceil n\varepsilon_{\rm sm}\rceil$, the walk restarted at zero at $a_{\rm ent}$, the walk
smeared uniformly on $[-\varepsilon_{\rm sm},\varepsilon_{\rm sm}]$ at $a_{\rm ent}$, and the original running walk.
At any observation time the annealed expected distance in scaled units between
the extreme walks is $2\lceil n\varepsilon_{\rm sm}\rceil/n$: their order is preserved
and their annealed expected displacements agree by translation and
integrability. For the product $F$ of bounded Lipschitz spatial tests
at the prescribed times, telescoping gives an expected absolute error
at most $C_F(\varepsilon_{\rm sm}+1/n)$ between the smeared and point restart. The running
walk joins the same sandwich on $\{|X_{a_{\rm ent}T_n}|\le n\varepsilon_{\rm sm}\}$. Drop this event
indicator in the upper bound by extreme separation, and use $2\|F\|_\infty$
on its complement. The running displacement bound of \supref{th:walkmom} therefore bounds the upper limiting $L^1$ difference
of the original and smeared \emph{conditional} integrals by
\[
 C_F\big(\varepsilon_{\rm sm}+a_{\rm ent}^{p\gamma}/\varepsilon_{\rm sm}^p\big),\qquad p>0,
\]
where $C_F$ depends on the sup norms and Lipschitz constants of the
finitely many tests and on the fixed moment and input laws.
Conditional Jensen bounds the distance of the two conditional
integrals by the mean of the coupled distance. No independence between
the running position and its future field enters this estimate.

Fix first a positive $a_{\rm ent}$. For either the raw or fixed-cut restarted
row, or for cut removal, the error $C_F\varepsilon_{\rm sm}$ against the corresponding
smeared limit tends to zero as $\varepsilon_{\rm sm}\downarrow0$. Comparing two smearings
to the \emph{same} point-start row proves that they are Cauchy in
$L^1$ of the limiting environment; this defines the point-start
conditional integrals at $a_{\rm ent}$. Comparing both edits and their
respective limits at fixed $\varepsilon_{\rm sm}$, followed by $\varepsilon_{\rm sm}\downarrow0$, proves
the cut-to-full limit for this restart. This construction uses no
evaluation of an $L^1$ kernel at the special spatial point zero.

Next set $\varepsilon_{\rm sm}=a_{\rm ent}^{\gamma/2}$ for the comparison with the running walk.
For two restart ages compare their smeared row integrals to the same
original conditional integral. Take their joint positive-age limits
on the common-cloud coupling. The displayed bound makes the
continuum integrals Cauchy in $L^1$ as $a_{\rm ent}\downarrow0$; their limit is
a measurable function of $\Xi$. The same inequality shows convergence
of the original conditional integrals to this function on the coupling.
This works along arbitrary deterministic sequences of ages, and gives
the asserted order of limits for paths kept at zero before restart.
\end{proof}

\subsection*{Conditional path laws and independent replicas}
\phantomsection\addcontentsline{toc}{subsection}{Conditional path laws and independent replicas}

The preceding kernel products give conditional probabilities of
individual cylinder events. We now show how these probabilities
and annealed tightness determine a random law on entire paths.

\begin{step}[Reconstruction from conditional cylinders]\label{step:pathreconstruction}
Suppose random path probabilities on local $J_1$ space have $C$-tight
barycentres and are coupled to environmental inputs converging in
distribution to $\Xi$. If each finite family of their rational-time
integrals in a countable determining cylinder class converges jointly
with the environment to measurable functions of $\Xi$, the path
probabilities converge jointly with it to a measurable probability
$\Pi(\Xi)$ on continuous paths. If the joint conditional law of
finitely many samples given the environment and the path probability
is the corresponding product of that probability, the samples converge
jointly with the environment to the conditional product from $\Pi(\Xi)$.
\end{step}
\begin{proof}
If $\Pi_j$ are random path probabilities with
tight barycentres, choose compact path sets $C_k$ with
$\sup_j\mathbb E\Pi_j(C_k^c)\le\varepsilon 2^{-2k}$. With
probability at least $1-\varepsilon$ all masses outside $C_k$
are at most $2^{-k}$. These inequalities define a closed tight
set of probabilities, hence a compact one. The barycentre of a
cluster measure here is supported on continuous paths by the
annealed bounds, so the cluster measure itself is almost surely
supported there.

On these measures integration of a bounded cylinder
at deterministic times is continuous in the sense of the mapping
theorem. A countable family of rational-time products of smooth
compact spatial tests, with constants adjoined, determines a
probability on continuous path space. Its integral-coordinate map
is Borel and injective there, with Borel image and inverse by
Lusin--Souslin. Tightness and the joint convergence of each finite
family of conditional integrals with $\Xi$ put the constructed
coordinates in this image almost surely. Applying its inverse
gives the desired $\Pi(\Xi)$ and identifies every joint cluster law.

For $m$ independent samples with common random measure $\mu_j$,
take bounded continuous path tests $F_i$ and an environmental test
$G$ that is bounded and continuous. Conditioning on the input and
$\mu_j$, the joint expectation of the product has limit
\[
 \mathbb E\!\left[G(\Xi_j)\prod_{i=1}^m\int F_i\,d\mu_j\right]
 \ \longrightarrow\
 \mathbb E\!\left[G(\Xi)\prod_{i=1}^m\int F_i\,d\Pi(\Xi)\right].
\]
Indeed the integrand is bounded and continuous as a function of the
input and the probability measure. Tightness of
the finitely many coordinates and uniqueness of a measure on
rectangles give the asserted joint sample law. No factorization is
made after averaging out the shared environment.
\end{proof}

The age-zero start is singular for the clock equation, and single
endpoints alone do not specify conditional path laws. The preceding
steps give the positive-window comparison, composing kernels, and a
common family of limiting cylinders for a shrinking entrance. To finish
Theorem~\ref{th:mainall} we verify the tightness needed for reconstruction
at each of the three limits.
\begin{proof}[Proof of Theorem~\ref{th:mainall}]
By Lemma~\ref{step:positivewindow} the dispersion assertion
\eqref{eq:goaldisp} holds. Lemmas~\ref{step:forwardkernel}
and~\ref{step:pointentrance} give the joint environmental cylinder
limits for the original walks and the held restarts.

For the unedited rows, \supref{th:walkmom} gives annealed
$C$-tightness. To see tightness first for an arbitrary \emph{fixed}
restart age $a_{\rm ent}$ and cutoff $\delta$, take a finite horizon $[a_{\rm ent},M]$.
Choose $D>\max(M,\delta)$ and retain the witness band
$a_{\rm ent}/3<b<2a_{\rm ent}/3$, $D<l<2D$. Its one-edge covering probability has a
strictly positive row lower limit independently of the edge height.
The same band works on every subwindow of this horizon. The
spatial-block bound in the proof of \supref{th:walkmom} at scale $k(hT_n)$, followed by the
column-sum shift at the subwindow's starting age, gives its maximal
excursion bound for large $hT_n$. At this stage the constants may
depend on $a_{\rm ent},M,\delta$.

To remove the cutoff and then the restart age one needs a uniform
constant. For $\delta<a_{\rm ent}/16$ \supref{lem:seditmom} gives, at each
fixed $a_{\rm ent}>0$ and each fixed interval of length $h$ starting at $b\ge a_{\rm ent}$,
a row upper limit $C_ph^{p\gamma}$ for the $p$th excursion moment,
uniform over these cuts. The constant $C_p$ is independent of $a_{\rm ent}$.
For an interval straddling $a_{\rm ent}$, only the portion after $a_{\rm ent}$
contributes. Use all overlapping doubled intervals
$[jh,(j+2)h]\cap[0,M]$ with $0\le jh\le M$.
Every pair of times at separation at most $h$ belongs
to one of these doubled intervals. Its oscillation is at most twice
its maximal excursion. The union bound and Markov's inequality give
the upper limit $C_{M,p}\epsilon^{-p}h^{p\gamma-1}$ for oscillation
above $\epsilon$. At a fixed mesh only finitely many windows enter.

The first fixed-cut limits have continuous paths by the fixed-cut
estimate. On continuous limits maximal excursion on each fixed
interval is an almost surely continuous functional of the local
$J_1$ path. Apply bounded truncations of its $p$th power, then
monotone convergence, to transfer the uniform moment bound first
to these limits, then to the uncut restart at fixed $a_{\rm ent}$. Its constant
is independent of $a_{\rm ent}$. The same mesh bound with $p>1/\gamma$ now
tends to zero as $h\downarrow0$, giving tightness with continuous
limits in the final entrance passage.

Apply Lemma~\ref{step:pathreconstruction} first to the raw rows, and
then at fixed $(a_{\rm ent},\delta)$ to the held restarts. At the next two
passages all limits use the same Poisson cloud: Lemma~\ref{step:pointentrance}
identifies the coordinates as $\delta\downarrow0$ at fixed $a_{\rm ent}$, and
then as $a_{\rm ent}\downarrow0$. The C-tight bounds just proved apply at each
passage. Joint weak convergence to a measurable graph on this
common-cloud space also implies convergence in probability of the
conditional measures in a metric for weak convergence. Indeed,
adjoin the target measure $\Pi(\Xi)$ to a subsequential joint law:
its pair with $\Xi$ has a fixed graph law, and both measure
coordinates agree there almost surely. At a fixed positive restart the measurable coordinates of Lemma~\ref{step:pointentrance} give the same diagonal-support argument. Finally the product assertion of the lemma gives
all finite replica limits at the same three passages.

The construction uses the intensity \eqref{eq:soup}, the Brownian
clock, duality and the entrance limit. All four are fixed by
$(\alpha,\beta)$ under the stated normalization. This proves
universality of the kernel up to almost-sure equality under its
cloud law.
\end{proof}

\begin{proof}[Proof of Theorem~\ref{th:pathgeometry}]
Let $k(x)=\max\{m:T_m\le x\}$ at large $x$ and fix $c>0$.
By the normalization preceding \supref{lem:scloud}, regular variation of $T_n$ and its inverse
gives $m_n=k(cT_n)\to\infty$, $T_{m_n}/T_n\to c$ and
$m_n/n\to c^\gamma$. For each bounded horizon the two observations
of the same microscopic walk satisfy
\[
 \frac{X(cT_nt)}{n}
 =\frac{m_n}{n}\,
   \frac{X\big(T_{m_n}(cT_n/T_{m_n})t\big)}{m_n}.
\]
By Theorem~\ref{th:mainall} the process on the left converges
to $(Z_{ct})_t$. The time factor on the right tends to one. At a
continuous limit, convergence in local $J_1$ implies uniform
convergence on compact intervals, and composing with these linear
time changes preserves that convergence. The right-hand limit is
$(c^\gamma Z_t)_t$, giving the asserted equality of path laws.

Apply \supref{th:walkmom} to this annealed limit to obtain the
increment density bound. Apply \supref{th:conditionalgeometry} to
the random probability $\Pi(\Xi)$, which is the joint limit's
second coordinate, for the expected squared conditional density.
Both results concern each prescribed deterministic window.
\supref{th:geometry} gives the two image and graph formulas for
each fixed $E$. Simultaneity for intervals requires only the
countable intersection for intervals with rational endpoints:
each nondegenerate interval contains one such interval and lies
in a countable union of bounded rational intervals. Monotonicity
and countable stability of dimension then give both bounds.
\end{proof}

\subsection*{The terminal inverse reading at physical age zero}

The persistent coefficient degenerates when the lower forward age
goes to zero. We patch the already unique positive-age readings;
their annealed means, evaluated by the Brownian square martingale,
bound the terminal reading. The corresponding identity for the
microscopic inverse controls its last, untrimmed segment.

\hypertarget{nt:M:2766}{}\label{nt:M:2766}\begin{corollary}[The reverse clock through forward age zero]
\label{cor:reversezero}
Fix a deterministic forward age $t>0$ and dual start $z$. With
probability one on the joint input the reversed clock in
\eqref{eq:rawfull} has a unique continuous nondecreasing solution
through its first attainment $\tau_t$ of elapsed calendar level $t$.
It is strictly increasing through that reading and
\[
 \tau_t<\infty\ \text{a.s.},\qquad
 \mathbb E\tau_t=\mathbb E Z_t^2<\infty,\qquad
 B_{\tau_t}-z\ \stackrel{\rm law}{=}\ -Z_t .
\]
For zero activity at and beyond elapsed level $t$, its unique
continuation is constant after $\tau_t$. The terminal microscopic
readings converge jointly with their Brownian drivers and marked
environments to $(\tau_t,B,\Xi)$.
\end{corollary}
\begin{proof}
\noindent\textit{Consistent positive-age prefixes.} Choose a deterministic sequence $0<v_j\uparrow t$. Intersect the
positive-window uniqueness events for windows $[t-v_j,t]$ on the
same input. The solution for a longer window through each shorter
level extends by the static snapshot of the shorter problem and
then solves that entire problem. Uniqueness gives consistency of
all prefixes. Their inverse readings $\tau_{v_j}$ increase and
are Brownian stopping times conditional on the cloud. They are also
stopping times after initially adjoining the independent cloud to
Wiener space and completing the right-continuous filtration, by the
completed stopping-time construction in Lemma~\ref{step:clockpast}.

\hypertarget{nt:M:2795}{}\label{nt:M:2795}For each fixed $v=v_j$, the persistent gates of the forward
window $[t-v,t]$ have strictly positive covering coefficient.
In each interval $[z+2i+1/4,z+2i+1/2]$, $i\ge0$, independently
there is probability $p_*>0$ of a persistent height in $[1,2]$.
Select the leftmost such site in each successful interval. To reach
$z+2m+2$, the driver crosses the first $m$ slabs. After its first
hit of a selected site it collects local time until exiting its
radius-$1/8$ neighborhood. The neighborhood lies in its own slab.
Successive costs dominate half of independent exponentials of mean
$1/8$, by the strong Markov property at the ordered hits and the
two-sided local-time exit law of supplementary \supref{lem:sembed}.
With $E$ having that exponential law, exponential Markov bounds
the probability of such a passage before calendar charge $v$ by
$e^v(1-p_*+p_*\mathbb E e^{-E/2})^m$. Reflecting the intervals
gives the opposite tail. Hence $\sup_{q\le\tau_v}|B_q-z|$ has
every finite moment. These tail constants may depend on $t,v,\alpha,\beta$.

\hypertarget{nt:M:2812}{}\label{nt:M:2812}At Brownian
exit $\rho_M$ from $(z-M,z+M)$ stop $(B_u-z)^2-u$ at
$\tau_v\wedge\rho_M$. Optional stopping holds since
$\mathbb E\rho_M=M^2$ and the stopped displacements are bounded.
Monotone convergence of the times and dominated convergence of the
squares identify the inverse mean with the squared dual displacement.
The history-shift identity in the proof of \supref{th:tracebound}
equates running and restarted row increments, while
Lemma~\ref{step:positivewindow} identifies the endpoint of the reversed
dual. By Theorem~\ref{th:mainall} the running row increments converge
in law at the fixed ages, since the limiting paths are continuous.
The bound of \supref{th:walkmom} at any fixed order $p>2$ makes their
squares uniformly integrable. Thus
\[
 \mathbb E\tau_v=\mathbb E(B_{\tau_v}-z)^2
                =\mathbb E(Z_t-Z_{t-v})^2 .
\]
The full age-zero law has finite second moment. For each $a_{\rm ent}>0$ one has $\|Z_{a_{\rm ent}}\|_2=a_{\rm ent}^\gamma\|Z_1\|_2$ by self-similarity in Theorem~\ref{th:pathgeometry} and the second moment bound in \supref{th:walkmom} for deterministic increments. Thus $Z_{t-v_j}\to0$ in
$L^2$ and $\tau_t:=\lim_j\tau_{v_j}$ has mean $\mathbb E Z_t^2<\infty$.
Brownian continuity and the positive-window distributional
identities identify the terminal displacement law. 
The patched clock tends to $t$ at $\tau_t$, since it attains every $v_j$ and is
increasing. It extends there continuously. Monotone convergence in
the nonnegative Stieltjes series proves the equation at $\tau_t$.
Each continuous local time puts zero mass at this one operational
time. The constant continuation now solves the equation with zero
activity at and above $t$.

\noindent\textit{The terminal equation.} Conversely, any global solution must reach every $v_j$. If it
stayed below one of them, a gate persistent throughout that
positive-age window would charge its unbounded Brownian local
time. Such a site may be chosen from the cloud independently of
the driver. The dense persistent measure forces strict increase
up to each $v_j$. On every nonempty operational interval the local-time increment integrates to its positive length, so by continuity it is positive on an open set charged by the persistent measure. Freezing each such
prefix identifies it with the constructed one. Continuity
determines the first attainment of $t$; no increase after that
time is possible, since the equation gives
$\int{\bf1}_{\{A\ge t\}}dA=0$ and, for continuous nondecreasing
$A$ starting at zero, this integral through $u$ is $(A(u)-t)_+$.

\hypertarget{nt:M:2852}{}\label{nt:M:2852}\noindent\textit{Embedding at the terminal snapshot.} For the microscopic assertion use the embedding of the original
row in normalized spatial coordinates of mesh $1/n$, starting at
a deterministic dual midpoint tending to $z$. Run the reversed
row through elapsed level $t$ and, to define the right inverse at
that endpoint, continue with the positive row snapshot at forward
age zero. In the embedding this gives the usual grid position at
each deterministic calendar time. In detail, while at a grid point
the local time needed for a departure to a different grid point
has the two-sided exponential exit law of \supref{lem:sembed}, which derives the midpoint jump rates from local time. Given
the row, physical time is its integral against the deterministic
positive piecewise-constant mass at that site. Hence the next jump
has a continuous calendar-time law with the prescribed
time-inhomogeneous rates. Excursions returning to the same site
preserve the grid position. In particular the embedded position
at the fixed endpoint has the reversed row law. The right inverse of the
continuous adapted clock is a Brownian stopping time in the usual
right-continuous filtration, conditional on the row.

\hypertarget{nt:M:2870}{}\label{nt:M:2870}\noindent\textit{Integrability of the microscopic reading.} For row integrability set $S_0=0$ and let $S_{i+1}$ be the first
Brownian hit after $S_i$ of a grid site different from $B_{S_i}$.
If $J$ jumps occur by elapsed level $t$, then $\tau_t^n\le S_{J+1}$.
For $i\ge1$ the event $\{J\ge i\}$ agrees with
$\{A_n(S_i)<t\}$ up to a null set, because the row has no jump
at the specified deterministic time. It belongs to the completed
$\mathcal F_{S_i}$. The event is certain for $i=0$. The mean
Brownian exit time from an interval of radius $1/n$ about its
starting point is $1/n^2$. Strong Markov at $S_i$ and Tonelli give
\[
 \mathbb E S_{J+1}
 =\sum_{i\ge0}\mathbb E[{\bf1}_{\{J\ge i\}}(S_{i+1}-S_i)]
 =n^{-2}(1+\mathbb E J).
\]
Each of the two row rates per microscopic time is at most one.
The integrated total jump rate gives $\mathbb E J\le2tT_n<\infty$.

\hypertarget{nt:M:2887}{}\label{nt:M:2887}At an integrable Brownian stopping time $\sigma$, the bounded-time
isometry at $u\wedge\sigma$ and $v\wedge\sigma$, $u<v$, gives
\[
 \mathbb E(B_{v\wedge\sigma}-B_{u\wedge\sigma})^2
 =\mathbb E[(v\wedge\sigma)-(u\wedge\sigma)]
 \le\mathbb E(\sigma-u)_+ \longrightarrow 0.
\]
Hence the stopped displacements converge in $L^2$ to $B_\sigma-B_0$.
Taking expectations of their squares yields
$\mathbb E(B_\sigma-B_0)^2=\mathbb E\sigma$. Apply this identity
at each of $\tau_t^n$ and $\tau_{t-a_{\rm ent}}^n$. Apply row duality to $[0,t]$ and $[a_{\rm ent},t]$.
Translation of the whole row identifies the annealed increment with
the restart displacement: shift each summand for the random starting
position to zero and sum the resulting column of the earlier
conservative adjoint kernel, obtaining one. Thus, with
$U=X(tT_n)/n$ and $V=X(a_{\rm ent}T_n)/n$, we get
\[
 0\le\mathbb E(\tau_t^n-\tau_{t-a_{\rm ent}}^n)
   =\mathbb E[U^2-(U-V)^2]
   =2\mathbb E(UV)-\mathbb E V^2
   \le 2\|U\|_2\|V\|_2 .
\]

Fix $0<a_{\rm ent}<t$. The row displacement moment bound in \supref{th:walkmom} and $k(bT_n)/n\to b^\gamma$
at each fixed $b>0$ bound the upper limit of the last expression
by $Ct^\gamma a_{\rm ent}^\gamma$. For a test of the input, driver and
terminal reading with sup norm and Lipschitz constant at most one
(using the usual distance truncated at one in the last coordinate),
replacement of $\tau_t^n$ by $\tau_{t-a_{\rm ent}}^n$ therefore costs at most
$\epsilon+2Ct^\gamma a_{\rm ent}^\gamma/\epsilon$ in row upper limit, by
Markov's inequality. At fixed $a_{\rm ent}$ the positive-window limit gives
joint convergence with the input and driver. Take $a_{\rm ent}=t-v_j\downarrow0$.
Since $\tau_{v_j}\uparrow\tau_t$, bounded convergence passes the
limiting test to $\tau_t$. Letting $\epsilon\downarrow0$ proves
joint convergence at the terminal level.
\end{proof}

\section{Late restarts and paired exit directions}\label{sec:laterestarts}

When the observation horizon has fixed rescaled length and its starting
age diverges, the chance that a fixed edge renews on the window tends
to zero. There are many edges in a spatial box, so this one-edge fact
does not suffice for path-law convergence. We first control all affected
heights and the short-gate charge. We then apply the forward transfer to
the single remaining snapshot.

\hypertarget{nt:M:2933}{}\label{nt:M:2933}\begin{corollary}[Late restarts and increments of the running tracer]
\label{cor:late}
For every deterministic sequence $B_n/T_n\to\infty$, the conditional
law of the rescaled path restarted at the origin at $B_n$ converges
jointly with its resistance snapshot to the conditional static barrier
law in the limiting stable snapshot. For the walk already running at
$B_n$, its annealed rescaled increment process on that same future
time scale has the same static limit.
\end{corollary}
\begin{proof}
Use one Brownian driver for the dynamic row and the walk's
static dual in the resistance snapshot at $B_n$. For finitely
many reversed subwindows of $[B_n,B_n+H T_n]$, including their terminal
continuations, call an edge affected if it renews in $(B_n,B_n+HT_n]$.
Its probability $p_n$\hypertarget{nt:M:exact-14}{}\label{nt:M:exact-14} tends to zero by persistence. For an unaffected
site, the contribution through operational time $q$ is exactly its
constant snapshot mass times $L_q^x/2$ in both clocks. This cancels
pathwise despite the different calendar readings. 

At each affected
site select the mark active at $B_n$, the terminal snapshot marks of
the subwindows, and all marks born in $(B_n,B_n+HT_n]$ of lifetime
$>\delta T_n$. Of these latter intervals all except possibly the last
end by $B_n+HT_n$, and their disjoint interiors give at most
$1+H/\delta$ indices. Conditionally on the schedules, every
selected index carries a fresh-law mark, also when the same mark
is counted under several descriptions. In a fixed box the probability
of any selected normalized mass $>1$ is bounded by
$C_{H,\delta}p_n n\bar F(a_n)$, and the expected sum of smaller
selected masses is bounded by
$C_{H,\delta}p_n n\mathbb E[(R/a_n)\mathbf1_{R\le a_n}]$.
Here the constants also depend on the fixed box and the number
of subwindows: there is at most one selected terminal mark per
subwindow and at most $1+H/\delta$ further long-lived marks.
Both bounds tend to zero at fixed $\delta$, so the selected box mass
vanishes in probability.
Its product with the localized
Brownian local-time maximum bounds the corresponding dynamic and
static contributions. 

All remaining dynamic preterminal
contributions on affected sites are from intervals $l\le\delta$,
computed on the dynamic clock. Theorem~\ref{th:paidfull} bounds them
uniformly for those late subwindows. First let $n\to\infty$, then
$\delta\downarrow0$, and exhaust the box and the localized
local-time bound. The two clocks differ by $o_{\mathbb P}(1)$
uniformly on each compact operational interval, jointly for every
fixed finite list of drivers and subwindows.

The snapshot has iid heights independently of the schedules.
Spatial rare-mark convergence, with its small-height truncation
given in Corollary~\ref{cor:fullpaid}, gives a stable random measure with L\'evy intensity
$dx\,\alpha r^{-1-\alpha}dr$. Indeed
$n(1-\mathbb E e^{-uR/a_n})\to\Gamma(1-\alpha)u^\alpha$
by integration of the tail, yielding its Laplace functional by
the spatial product. Vague convergence of the gross snapshot
measures and continuity of local times give local uniform convergence
of the static clocks, by localization and a finite operational
mesh. The stable snapshot charges every open interval. Every nontrivial Brownian time interval has positive local-time increment on an open set, and Brownian recurrence gives unbounded local time at a fixed snapshot site. Hence the limiting clock is strictly increasing and unbounded,
so uniform inverse bracketing yields joint convergence of all the
dynamic dual endpoints, together with the snapshot, to those of
its static dual.

To transfer this comparison, couple the snapshot measures so they
converge almost surely to the limiting snapshot. Their space is the
standard Borel space of locally finite measures with the vague
topology. Given each snapshot take a regular conditional distribution
of its complete row history, a countable array of lifetimes and marks
in a standard Borel space. Sample these kernels and take fresh
independent Brownian drivers independently of the data. Each row
and driver has its original joint law. Thus its dynamic versus
frozen clock discrepancy still tends to zero in probability. The
frozen pairings against continuous local-time functions converge
on this coupling, uniformly on operational compacts by the finite mesh
argument above. For all members of a finite family of subwindows,
the persistent gates of the entire future horizon are available
simultaneously.

\hypertarget{nt:M:3011}{}\label{nt:M:3011}Lemma~\ref{step:forwardkernel} turns the dual endpoint convergence
into strong convergence on spatial tests. The multiplication and
point-smearing steps of Lemma~\ref{step:pointentrance} apply to the
conditional cylinders here because the endpoint limits use the same
snapshot and satisfy the same displacement bounds. In detail, one
first integrates against a spatial density, applies the strong
$L^1$ convergence at each step to the test passed back from the next
observation, and then bounds the error from replacing the point start by a uniform start on
$[-\varepsilon_{\rm sm},\varepsilon_{\rm sm}]$. Both starts are
sandwiched between two walks from the extreme grid points in one
arrow construction. Their annealed expected separation is their
initial separation, by order and translation invariance. Telescoping
a bounded Lipschitz cylinder product therefore bounds this error by
$C_F(\varepsilon_{\rm sm}+1/n)$, as in
Lemma~\ref{step:pointentrance}. Supplementary
\supref{lem:seditmom} supplies the uniform late-restart excursion
moments and hence tightness on every fixed future time horizon.
Lemma~\ref{step:pathreconstruction} now identifies the conditional
path measure as a measurable function of the limiting snapshot.

For the originally running
tracer the environment translated by its position at $B_n$ has
the original annealed law. For a bounded measurable test $F$
of the entire environment, shift each summand of
$\sum_j\mathbb E[p^\omega_{0,B_n}(0,j)F(\theta_j\omega)]$ to get
$\mathbb E[F(\omega)\sum_jp^\omega_{0,B_n}(-j,0)]=\mathbb E F(\omega)$
by column conservation. Fresh future walk randomness gives the
annealed increment assertion. 

\end{proof}

Two late restarts can share resistance heights even though their walk
randomness is independent given the environment. The joint snapshot
law records which heights persist between the two starting ages.

\hypertarget{nt:M:3046}{}\label{nt:M:3046}\begin{corollary}[Paired exits at two late restarts]\label{cor:latepair-main}
For $B_n/T_n\to\infty$ and $\theta>1$, drive two walks independently
conditional on the same environment and start both at the origin,
at ages $B_n$ and $\theta B_n$, respectively. The indicators of
leaving $(-n,n)$ on the right converge jointly to the static
two-snapshot Bernoulli mixture. With
$p_{\rm pair}=p_{\rm cov}(1,\theta)$, its covariance is
\[
 \frac{(1-\alpha)p_{\rm pair}}4
 \int_0^1\frac{dz}
 {p_{\rm pair}+(1-p_{\rm pair})(z^\alpha+(1-z)^\alpha)} .
\]
\end{corollary}
\begin{proof}
For each restart Corollary~\ref{cor:late} gives the graph of its
conditional law over its corresponding snapshot. Any joint
subsequential limit therefore satisfies both graph identities
almost surely. A shared snapshot height occurs on an edge whose
mark survives from $B_n$ to $\theta B_n$. Its probability tends
to $p_{\rm cov}(1,\theta)$ by supplementary
\supref{lem:scloud}. On edges with distinct indices, conditional on the renewal schedules,
the two sampled resistance marks are independent draws. This
distinction also permits two independent discrete marks to coincide
numerically. The paired snapshot convergence,
the continuity of the exit signs for the limiting laws and the
evaluation of their covariance are precisely the steps of
supplementary \supref{cor:latepair}. That result requires only the
two individual graph identities from Corollary~\ref{cor:late}.
It yields the stated joint mixture and integral.
\end{proof}

\section{Identification from annealed increment second moments}\label{sec:betatracer}

\subsection*{A running increment and its persistent barriers}

A running walk has sampled its environment through its earlier position.
We translate the entire history to recover the annealed restart law,
then compare two stopping times for the same Brownian motion. The
clock of barriers present throughout the window gives an explicit
upper bound on the available Brownian time.

\hypertarget{nt:M:3087}{}\label{nt:M:3087}\begin{proposition}\label{prop:singleconvex}
Let $Z^{\rm frz}$ be the normalized frozen barrier walk of index $\alpha$ and
$m_2=\mathbb E[(Z^{\rm frz}_1)^2]$. For $t_0,H>0$ put
\[
 p_{\rm cov}(t_0,t_0+H)=c_\beta\int_0^{t_0/(t_0+H)}
             z^{\beta-1}(1-z)^{-\beta}\,dz,\qquad
 c_\beta=\frac{1}{\Gamma(\beta)\Gamma(1-\beta)}.
\]
Write $p_{\rm cov}$ for this coefficient on the displayed window. For $0<\alpha,\beta<1$ the annealed increment satisfies
\[
 Z_{t_0+H}-Z_{t_0}\ \preceq_{\rm cx}\
                 H^\gamma p_{\rm cov}^{-1/(1+\alpha)} Z^{\rm frz}_1.
\]
Here convex order means\hypertarget{nt:M:exact-15}{}\label{nt:M:exact-15} that the expectations of all convex test
functions are ordered whenever finite. In particular,
\[
 \limsup_{t_0/H\to\infty}
 \frac{\big(\mathbb E[(Z_{t_0+H}-Z_{t_0})^2]/(m_2H^{2\gamma})-1\big)_+}
      {(H/t_0)^{1-\beta}}
 \le \frac{2c_\beta}{(1+\alpha)(1-\beta)}.
\]
\end{proposition}
\begin{proof}
\noindent\textit{The running increment.} We recall two one-time identities used below. Write $P^{\rm row}_{s,t}$ for a
quenched forward transition matrix on a row\hypertarget{nt:M:exact-16}{}\label{nt:M:exact-16}. For bounded $f$ the
annealed expectation of $f(X_t-X_s)$ is
\[
 \mathbb E\sum_x P^{\rm row}_{0,s}(0,x)\sum_yP^{\rm row}_{s,t}(x,x+y)f(y)
 =\mathbb E\left[\sum_xP^{\rm row}_{0,s}(-x,0)\sum_yP^{\rm row}_{s,t}(0,y)f(y)\right].
\]
The equality translates the entire environment separately in each
summand. The first sum in brackets equals one because the adjoint
evolution has the symmetric instantaneous generators in reverse
calendar order and is conservative. Thus the increment has the
annealed restart law. Spatial order duality then identifies this law
with the negative displacement of the natural-scale dual on the
reversed window. Indeed, on a unit row the probability of exceeding
the cut $j+1/2$ from zero equals the probability for the reversed
dual from that cut to finish to the left of zero. Translation of the
dual start and the integer supports give the asserted law.
For deterministic $s,t$, path convergence in Theorem~\ref{th:mainall}
evaluates the running increment because its limit paths are continuous.
Lemma~\ref{step:positivewindow} evaluates the reverse dual with
the same terminal and initial calendar ages. Hence the annealed
identity holds on every such window. Spatial reflection gives
symmetric annealed laws.

\noindent\textit{Comparison of clock readings.} The coefficient of the persistent speed measure on this window is
\[
 c_\beta\int_0^{t_0} b^{\beta-1}(t_0+H-b)^{-\beta}\,db=p_{\rm cov}.
\]
The substitution $z=b/(t_0+H)$ gives the stated integral. On the same
Brownian motion as the full dual let $P_{\rm per}$ be the static clock of these
gates, with weights $r/2$ as in \eqref{eq:rawfull}. Until the first
reading of $H$, all its terms occur in the full clock $A$, so
$A^{-1}(H)\le P_{\rm per}^{-1}(H)$. Conditional on the cloud both readings are
Brownian stopping times. Stop both also at the first exit from
$(x_-,x_+)=(z-M,z+M)$ about the initial position $z$. A convex payoff of the stopped
Brownian displacement is a submartingale, so optional sampling orders
the expectations. Brownian paths stopped at that exit are bounded,
giving a uniformly integrable stopped submartingale for every
finite convex function on the resulting compact interval.

\noindent\textit{Exhaustion of the line.} For exhaustion one can use the following bound. Translate the dual start to zero. In each
interval $[2j+1/4,2j+1/2]$, $j\ge0$, there is probability
$\eta>0$ of a covering gate of height in $[1,2]$, independently for
different $j$. Choose the leftmost such gate in each successful interval.
After the first hit of the chosen site and before the next exit
from a centered interval of radius $1/8$, its local time has an
exponential law of mean $1/8$. The two-sided exit calculation in supplementary \supref{lem:sembed} applies after the first hit of the selected site, with the radius equal to $1/8$. Successive disjoint slabs give independent copies
conditional on the cloud. To reach $2m+2$ by elapsed time $H$, the
clock must pay at least half this local time at every successful
site among the first $m$. Exponential Markov bounds the probability by
$e^H(1-\eta+\eta\mathbb E e^{-E/2})^m$, where $E$ has that exponential
law. Reflection handles the other direction. This bounds the maxima
of both Brownian prefixes and permits $M\to\infty$ for Lipschitz
convex payoffs. Increasing finite maxima of affine supports after
subtracting one affine minorant extend the result to all finite
convex payoffs with expectations.

\hypertarget{nt:M:3167}{}\label{nt:M:3167}\noindent\textit{Scaling and the covering deficit.} The covering measure has the law of $p_{\rm cov}^{1/\alpha}$ times a
normalized stable speed measure because the map $y\mapsto r=p_{\rm cov}^{1/\alpha}y$ pushes
$\alpha y^{-1-\alpha}dy$ to $p_{\rm cov}\alpha r^{-1-\alpha}dr$.
Indeed $y=p_{\rm cov}^{-1/\alpha}r$ and its Jacobian is
$p_{\rm cov}^{-1/\alpha}$. For a spatial dilation factor $c_{\rm sp}>0$\hypertarget{nt:M:exact-17}{}\label{nt:M:exact-17}, under $x\mapsto c_{\rm sp}x$ the speed masses
scale in law by $c_{\rm sp}^{1/\alpha}$, Brownian local times by $c_{\rm sp}$ and
Brownian operational time by $c_{\rm sp}^2$. The product of mass and local-time scales is $c_{\rm sp}^{1+1/\alpha}$. The frozen spatial scale at calendar time $v$ is consequently $v^\gamma$, with
$\gamma=\alpha/(1+\alpha)$. Multiplication of the speed by
$p_{\rm cov}^{1/\alpha}$ gives the additional displacement factor
$p_{\rm cov}^{-\gamma/\alpha}=p_{\rm cov}^{-1/(1+\alpha)}$.
Frozen duality identifies the symmetric terminal Brownian displacement
with the frozen forward tracer. This proves the convex order.
The slab estimate makes $m_2$ finite. It is positive since the
positive clock reading has strictly positive mean and the Brownian
square isometry applies after stopping at exit from $(x_-,x_+)$ and letting $M$ increase. The
squared stopped positions are dominated by the square of the prefix
maximum, which has every finite moment, and the stopping times
increase to the frozen reading. Finally
\[
 1-p_{\rm cov}\sim \frac{c_\beta}{1-\beta}(H/t_0)^{1-\beta}.
\]
Indeed, the missing beta integral runs from $1-u$ to $1$ with
$u=H/(t_0+H)$. Substituting $z=1-u y$ gives
\[
  1-p_{\rm cov}=c_\beta u^{1-\beta}
          \int_0^1(1-uy)^{\beta-1}y^{-\beta}\,dy .
\]
For $u\le1/2$ the integrand is bounded by $2^{1-\beta}y^{-\beta}$,
which is integrable. The integral tends to $1/(1-\beta)$,
and $u/(H/t_0)\to1$. The convex test $x^2$ gives a variance ratio
at most $p_{\rm cov}^{-2/(1+\alpha)}$. Its positive excess over one,
divided by $1-p_{\rm cov}$, is bounded in upper limit by
$2/(1+\alpha)$ by differentiability at one.
\end{proof}

\subsection*{The distribution of a snapshot in logarithmic time}

\hypertarget{nt:M:3204}{}\label{nt:M:3204}A gate with forward birth $b$ and lifetime $l$ is active in log age
from $s_{\log}=\log b$ to $s_{\log}+\ell_{\log}$, where
$\ell_{\log}=\log((b+l)/b)$. To transform the birth--lifetime law,
write $u=\ell_{\log}$. The inverse change of variables and its
Jacobian are
\[
 b=e^{s_{\log}},\qquad l=e^{s_{\log}}(e^u-1),\qquad
 \left|\frac{\partial(b,l)}{\partial(s_{\log},u)}\right|=e^{2s_{\log}+u}.
\]
The powers of $e^{s_{\log}}$ cancel since $(\beta-1)-(1+\beta)+2=0$.
The remaining lifetime density, per unit log birth time, is
\[
 c_\beta\beta e^u(e^u-1)^{-1-\beta}
       =c_\beta\beta e^{-\beta u}(1-e^{-u})^{-1-\beta},
              \qquad u>0.
\]
To separate the refresh rates, set
\[
 \lambda_k=k+\beta,\qquad w_k=\frac{c_\beta(\beta)_k}{k!(k+\beta)},
 \qquad (\beta)_k=\Gamma(\beta+k)/\Gamma(\beta),\quad k\ge0 .
\]
For $0<y<1$ the coefficient of $y^k$ in $(1-y)^{-1-\beta}$
is $(1+\beta)_k/k!$. Since
$\beta(1+\beta)_k=(k+\beta)(\beta)_k$, substitution of $y=e^{-u}$
gives the lifetime density $\sum_{k\ge0}w_k\lambda_k^2e^{-\lambda_k u}$.
Each term factors into an immigration rate $w_k\lambda_k$ and a
probability density $\lambda_k e^{-\lambda_k u}$. Superposition
of independent Poisson measures adds their intensities.

\hypertarget{nt:M:3233}{}\label{nt:M:3233}Thus,
independently for each $k$, atoms with spatial and height measure
$\nu(dx,dr)=dx\,\alpha r^{-1-\alpha}dr$ immigrate throughout the
log-time line at rate $w_k \lambda_k\,\nu$ and live for independent
exponential times of rate $\lambda_k$.

\hypertarget{nt:M:3239}{}\label{nt:M:3239}At any given log age, a type
$k$ birth made $y$ units earlier is still present with probability
$e^{-\lambda_k y}$. Its snapshot coefficient is therefore
$w_k\lambda_k\int_0^\infty e^{-\lambda_k y}\,dy=w_k$. To compute the
total coefficient insert $(k+\beta)^{-1}=\int_0^1 z^{k+\beta-1}dz$
in $w_k$. Tonelli for the positive series and the beta integral give
\[
 \sum_k w_k=c_\beta\int_0^1 z^{\beta-1}(1-z)^{-\beta}dz=1,\qquad
 p_{\rm cov}(1,e^w)=\sum_k w_ke^{-\lambda_kw}.
\]
The second identity counts all gates present throughout $[0,w]$ in
log time. These are exactly the intervals covering $[1,e^w]$ in
physical age. This identifies the survival sum with the previously
computed covering coefficient. The gamma-ratio form of Stirling's formula gives
\[
 w_k=\frac{c_\beta}{\Gamma(\beta)}
       \frac{\Gamma(k+\beta)}{\Gamma(k+1)}\,\frac1{k+\beta}
 \sim \frac{c_\beta}{\Gamma(\beta)}k^{\beta-2}.
\]
For a frequency $\zeta>0$ define the fast fraction of a complete snapshot\hypertarget{nt:M:exact-18}{}\label{nt:M:exact-18} by
\[
 p_{\rm fast}(\zeta)=\sum_{k:\,\lambda_k\ge\zeta}w_k .
\]

\subsection*{The reversible grid comparison}

The physical window is time-inhomogeneous even after the renewal
field becomes stationary in log time. We compare its variance to a
homogeneous reversible walk on a grid. Its resolvent supplies a
variational cost for changing the frozen corrector, and a separate
projection estimate gives the cost of ignoring the fastest types.
There are three steps. Lemma~\ref{step:gridenergy} converts
the second moment of the homogeneous evolving grid model into a
variational formula. Lemma~\ref{step:fastprojection} bounds its
environmental energy below by the cost of averaging over rapidly
refreshing types. Lemma~\ref{lem:betagrid} passes the inequality
to the original physical tracer in the order mesh, height and baseline,
then type range. The bounded-rate estimates in the first two steps
apply to a fixed grid.

\hypertarget{nt:M:3279}{}\label{nt:M:3279}\noindent\textit{The three grid models.} Fix a largest type $N$, a height cutoff $r_{\min}>0$, a grid spacing
$\Delta>0$ and a baseline density $\rho_{\rm base}>0$. Round every retained point
to the midpoint of its grid edge. Write $m_i$ for the sum of the
active heights on edge $i$ plus $\rho_{\rm base}\Delta$, and
$c_i=1/(\Delta m_i)$. A walker at vertex $i$ crosses its right edge at
rate $c_i$ and its left edge at rate $c_{i-1}$. Its reversed dual
at midpoint $i$ jumps to each neighboring midpoint at rate $c_i$
in the opposite calendar direction.

\hypertarget{nt:M:3288}{}\label{nt:M:3288}In log time the snapshot evolves by the immigration and death
dynamics above. Write $V_{\rm dyn}(w)$ for the annealed second moment of
the walk with snapshot rates $c_i(u)$ at log age $u$, $V_{\rm frz}(w)$ for one with the initial
snapshot held fixed, and $V_{\rm phys}(w)$ for the walk with jump rates
$e^u c_i(u)$ at log time $u\in[0,w]$ in the evolving snapshot. The
environment has its original log-time rates in both evolving models.
Changing variables from $u$ to physical age $e^u$ makes the last
walk the physical restart on $[1,e^w]$.

\hypertarget{nt:M:3297}{}\label{nt:M:3297}Let $\pi$ be the labelled stationary snapshot probability, let
$\mathrm S f=f\circ\theta_{\Delta}$ recenter the snapshot after a right step (the translation $\theta_{\Delta}$ moves the origin to its right neighbor), and
$\nabla=\mathrm S-I$. In real $L^2(\pi)$ put
\[
 -\mathrm L_{\rm walk}=c_0(\mathrm S-I)+c_{-1}(\mathrm S^{-1}-I),\quad
 j=\Delta(c_0-c_{-1}),\quad \mathrm L=\mathrm L_{\rm walk}+\mathrm L_{\rm env} .
\]
Here $\mathrm L_{\rm env}$ is the positive environment generator for $\mathrm{dyn}$ and zero
for $\mathrm{frz}$.
For a model name $\star\in\{\mathrm{dyn},\mathrm{frz}\}$ put $K_\star(\zeta)=\frac12\zeta^2\int_0^\infty e^{-\zeta w}V_\star(w)\,dw$.

The next comparison bounds the homogeneous second moment by the physical one and expresses homogeneous dispersion as a minimum over the stationary snapshot.

\begin{step}[Grid comparison and reversible dispersion]\label{step:gridenergy}
On the above grid, $V_{\rm dyn}(w)\le V_{\rm phys}(w)$ for $w\ge0$, and $V_{\rm dyn},V_{\rm frz}$ are
nondecreasing and concave. With the appropriate $\mathrm L_{\rm env}$ in each model,
\[
 K_\star(\zeta)=\inf_f\left\{\pi[c_0(\Delta+\nabla f)^2]
       +\zeta\|f\|_2^2+\|\mathrm L_{\rm env}^{1/2}f\|_2^2\right\}
 \qquad(\zeta>0).
\]
Here $\|\cdot\|_2$ is the norm of $L^2(\pi)$, and $f$ ranges over the form domain of $\mathrm L_{\rm env}$.
\end{step}
\begin{proof}
\noindent\textit{Midpoint embedding.} The stated midpoint dual can be realized on a common Brownian driver.
By supplementary \supref{lem:sembed}, Brownian motion started at
that point accumulates an exponential local time of mean $\Delta$ before
hitting an adjacent midpoint. The two exit sides are equiprobable
and independent of that local time by reflection. A local-time
weight $m_i/2$ gives rate $1/(\Delta m_i)$ to each side. More explicitly,
in the physical calendar, conditional on arrival at $i$ at age $v_0$
in the chosen direction, survival through additional physical duration $u_{\rm dur}$ requires
an exponential local-time threshold of mean $\Delta$ larger than
$\int_0^{u_{\rm dur}}2/m_i(v_0\mathbin{\pm}u)\,du$. Its two equiprobable exit
sides therefore have the specified rates even across mass switches.
Use the minus sign for a reverse calendar. This calculation also
justifies splicing the static clocks at switch readings. On any
fixed box there are finitely many retained switches on a finite
window at these truncations. Bounded proposal rates remove the box.

\noindent\textit{Monotonicity of crossing masses.} We record the comparison $V_{\rm dyn}(w)\le V_{\rm phys}(w)$. Conditional on the whole
field, use the two forward generators with ordered edge rates $c\le c'$
on $[0,w]$. This is the crossing-mass comparison of \supref{th:orderedcrossings} for these ordered edge rates. On a reflecting box the difference of the crossing
masses from $\{x\le i\}$ to $\{y>j\}$ is, by Duhamel's formula,
\[
 -\int_0^w\sum_x(c'_x-c_x)
 \nabla[(P^c_{0,u})^*{\bf1}_{(-\infty,i]}](x)\,
 \nabla[P^{c'}_{u,w}{\bf1}_{(j,\infty)}](x)\,du .
\]
Nearest-neighbor directed arrows preserve order. The adjoint
evolution uses the reversed rates, so the first gradient is
nonpositive and the second nonnegative. The integral is
nonnegative. As the reflecting box increases, each crossing
probability from a fixed start converges by coupling until first
boundary contact. A source $k$ steps below the target half-line
requires at least $k$ jumps to cross, dominated by a Poisson
proposal tail with mean bounded in terms of the fixed grid and
horizon. Summability over sources passes both crossing masses
to the line. Spatial translation makes
the expected crossing mass $\mathbb E(D-j+i)_+$ for displacement
$D$ in grid steps. Reflection gives symmetric laws. Ordering these
call functions at integer strikes orders them at all real strikes
by linear interpolation. Integrating over nonnegative strikes gives
the second-moment order, also after multiplying by $\Delta^2$.

\noindent\textit{Reversibility on the labelled snapshot.} Translation and a change of origin in the left-step term give
\[
 \langle f,\mathrm L_{\rm walk} f\rangle
          =\pi[c_0(\nabla f)^2].
\] The bound $c_i\le1/(\rho_{\rm base}\Delta^2)$ holds simultaneously on every edge of this fixed grid, so $\mathrm L_{\rm walk}$ is a bounded nonnegative self-adjoint
operator.

The environmental snapshots at times $0,u$ consist of a
shared Poisson process of survivors and two independent, identically
distributed Poisson processes with the complementary intensity.
This pair is exchangeable, so its stationary semigroup is reversible.
On a set of snapshot intensity $m<\infty$ the chance of any change
between the two snapshots is at most $2m(1-e^{-\lambda_Nu})$. Bounded
functions of finitely many such counts are dense in $L^2(\pi)$,
giving strong continuity by contraction. This proves the
semigroup properties needed below.

\hypertarget{nt:M:3379}{}\label{nt:M:3379}Let $M_{\rm prop}$\hypertarget{nt:M:exact-19}{}\label{nt:M:exact-19} be a strictly positive deterministic upper bound on twice the supremum of the
grid rates. At times of a Poisson process of rate $M_{\rm prop}$, make a right or
left step with probabilities $c_0/M_{\rm prop}$ and $c_{-1}/M_{\rm prop}$, otherwise stay.
The snapshot transition at a proposal is the contraction
$\mathrm J=I-\mathrm L_{\rm walk}/M_{\rm prop}$ on $L^2(\pi)$: its Markov kernel preserves $\pi$
by translation, so Jensen's inequality gives the contraction.
Between proposals the environment semigroup preserves $\pi$.
Conditioning on the count and ordered proposal times constructs
a stationary contraction semigroup.

On the operator domain of $\mathrm L_{\rm env}$, over an interval of width $v$,
the zero-proposal term has derivative $-M_{\rm prop}I-\mathrm L_{\rm env}$ at zero.
The one-proposal term divided by $v$ tends strongly to $M_{\rm prop}\mathrm J$
by strong continuity on both sides of the bounded operator $\mathrm J$.
The two-or-more-proposal term has operator norm $O(v^2)$ by contraction
and the Poisson count bound. Hence the generator extends
$-(\mathrm L_{\rm env}+\mathrm L_{\rm walk})$ on this domain. For $\zeta>\|\mathrm L_{\rm walk}\|$,
$\|\mathrm L_{\rm walk}(\zeta+\mathrm L_{\rm env})^{-1}\|\le\|\mathrm L_{\rm walk}\|/\zeta<1$, so
$\zeta+\mathrm L_{\rm env}+\mathrm L_{\rm walk}=(I+\mathrm L_{\rm walk}(\zeta+\mathrm L_{\rm env})^{-1})(\zeta+\mathrm L_{\rm env})$ is onto.
The constructed generator thus has the same resolvent there: apply its
generator identity to $(\zeta+\mathrm L_{\rm env}+\mathrm L_{\rm walk})^{-1}g$ for arbitrary $g$ and
use uniqueness of the contraction semigroup resolvent.
The sum is self-adjoint on the domain of the environmental generator.
Indeed, adding a bounded self-adjoint operator adds it to the adjoint,
with the adjoint domain unchanged. Both quadratic forms are nonnegative.
Its semigroup is therefore $e^{-v(\mathrm L_{\rm env}+\mathrm L_{\rm walk})}$.

\hypertarget{nt:M:3406}{}\label{nt:M:3406}\noindent\textit{Marked time reversal.} Write $\eta_u$ for the environment seen from the walker, $D_u$ for
its signed displacement in spatial units, and start with $\eta_0\sim\pi$.
We establish the marked reversal identity
\[
 (\eta_0,D_w,\eta_w)\ \stackrel{\rm law}{=}\
                       (\eta_w,-D_w,\eta_0).
\]
Use proposal times of a constant rate $M_{\rm prop}$ fixed above. Between proposals evolve the ordinary
environment by its self-adjoint semigroup (the identity for the
frozen model). At a proposal the three marked operators are
$\mathrm J_+=c_0\mathrm S/M_{\rm prop}$, $\mathrm J_-=c_{-1}\mathrm S^{-1}/M_{\rm prop}$, and multiplication by
$1-(c_0+c_{-1})/M_{\rm prop}$ for $\mathrm J_0$.
Translation invariance gives $\mathrm J_+^*=\mathrm J_-$ and $\mathrm J_0^*=\mathrm J_0$. For a fixed
list of proposal times and signs the endpoint pairing is the matrix
element of the alternating product of these operators and the
environmental semigroups. Taking its adjoint reverses the ordered
time gaps, negates the displacement and exchanges the endpoint
tests. The Poisson proposal times on $[0,w]$ have the same law
under this reversal. Summing the marks proves the identity.
Bounded rates justify integrating the displacement and its square.

\noindent\textit{The second moment.} The displacement has predictable drift $j(\eta_u)\,du$, and its
sum of squared jumps has predictable rate $\Delta^2(c_0+c_{-1})(\eta_u)$.
The jump formula for $D^2$, stationarity and marked reversal give
for almost every $w$
\[
 \tfrac12 V_\star'(w)=\Delta^2\pi[c_0]+\mathbb E[D_w j(\eta_w)]
   =\Delta^2\pi[c_0]-\mathbb E[D_w j(\eta_0)]
   =\Delta^2\pi[c_0]-\int_0^w\langle j,e^{-u\mathrm L}j\rangle\,du .
\]
The last equality follows by multiplying the compensated displacement
martingale by the bounded time-zero variable $j(\eta_0)$ and using
the Markov property. Integration yields
\[
 V_\star(w)=2w \Delta^2\pi[c_0]
       -2\int_0^w(w-u)\langle j,e^{-u\mathrm L}j\rangle\,du,
       \qquad \star\in\{\mathrm{dyn},\mathrm{frz}\} .
\]

\noindent\textit{The resolvent and the minimizer.}
The correlation $\langle j,e^{-u\mathrm L}j\rangle=\|e^{-u\mathrm L/2}j\|^2$
lies between zero and $\|j\|^2$. Hence $V_\star$ is concave. Nonnegativity
on the entire half-line excludes a negative secant slope, which
concavity would propagate to infinity.
For $w\le1$, monotonicity gives $V_\star(w)\le V_\star(1)$. For $w\ge1$,
concavity and $V_\star(0)=0$ give $V_\star(w)\le w V_\star(1)$.

\hypertarget{nt:M:3453}{}\label{nt:M:3453}Multiply the variance identity by $\zeta^2e^{-\zeta w}/2$ and
integrate in $w$. The linear term uses
$\int_0^\infty we^{-\zeta w}dw=\zeta^{-2}$. Tonelli applies to
the nonnegative correlation term and
\[
 \zeta^2\int_u^\infty (w-u)e^{-\zeta w}\,dw=e^{-\zeta u},
 \qquad
 \int_0^\infty e^{-\zeta u}\|j\|^2\,du=\|j\|^2/\zeta .
\]
Write $E_{\mathrm L}$ for the spectral resolution of the nonnegative\hypertarget{nt:M:exact-20}{}\label{nt:M:exact-20}
self-adjoint operator $\mathrm L$ and
$m_j(dz)=\langle j,E_{\mathrm L}(dz)j\rangle$. A second use of
Tonelli gives
\[
 \int_0^\infty e^{-\zeta u}\langle j,e^{-u\mathrm L}j\rangle\,du
 =\int_{[0,\infty)}\frac{m_j(dz)}{\zeta+z}
 =\langle j,(\zeta+\mathrm L)^{-1}j\rangle .
\]
Put $g_\zeta=(\zeta+\mathrm L)^{-1}j$\hypertarget{nt:M:exact-21}{}\label{nt:M:exact-21}. Thus
$K_\star(\zeta)=\Delta^2\pi[c_0]-\langle j,g_\zeta\rangle$.
For any $f$ in the form domain, spatial translation gives
$\pi[c_0\Delta\nabla f]=\Delta\pi[(c_{-1}-c_0)f]=-\langle j,f\rangle$.
With $\|\mathrm L_{\rm walk}^{1/2}f\|^2=\pi[c_0(\nabla f)^2]$, expand
\begin{align*}
 &\pi[c_0(\Delta+\nabla f)^2]+\zeta\|f\|^2+\|\mathrm L_{\rm env}^{1/2}f\|^2\\
 &=\Delta^2\pi[c_0]-2\langle j,f\rangle
                              +\|(\zeta+\mathrm L)^{1/2}f\|^2\\
 &=\Delta^2\pi[c_0]-\langle j,g_\zeta\rangle
                         +\|(\zeta+\mathrm L)^{1/2}(f-g_\zeta)\|^2 .
\end{align*}
The last identity uses $(\zeta+\mathrm L)g_\zeta=j$ and
$g_\zeta\in{\rm Dom}(\mathrm L)$. Its last square vanishes at $g_\zeta$
and controls $\zeta\|f-g_\zeta\|^2$. This proves the formula and
uniqueness of the minimizer. The form domain is
$\operatorname{Dom}(\mathrm L_{\rm env}^{1/2})$ because $\mathrm L_{\rm walk}$ is bounded.
\end{proof}

\subsection*{Conditional projection on Poisson chaos}

The frozen minimizer ignores the refresh labels. The next estimate quantifies the energy required when those labels evolve.

\hypertarget{nt:M:3494}{}\label{nt:M:3494}\begin{step}[The cost of the fast types]\label{step:fastprojection}
For $\zeta>0$ let $p_{{\rm fast},N}$ be the fraction of the snapshot intensity
carried by types with refresh rate at least $\zeta$,
\[
 p_{{\rm fast},N}=\frac{\sum_{0\le k\le N:\,\lambda_k\ge\zeta}w_k}
              {\sum_{0\le k\le N}w_k}.
\]
On the grid of Lemma~\ref{step:gridenergy},
\[
 K_{\rm dyn}(\zeta)\ge K_{\rm frz}(\zeta)+\tfrac12p_{{\rm fast},N}\{K_{\rm frz}(2\zeta)-K_{\rm frz}(\zeta)\}.
\]
\end{step}
\begin{proof}
Write the retained snapshot intensity on position, height and label as
$\mu_{\rm lab}=\bar\mu\otimes\rho_N$, where
$\bar\mu=(\sum_{k=0}^N w_k){\bf1}_{\{r\ge r_{\min}\}}\nu$ and
$\rho_N(k)=w_k/\sum_{i=0}^Nw_i$. Keep original spatial coordinates
before rounding. The conductance is a measurable function of this
snapshot. On $L^2(\pi)$ let $\mathrm P_{\rm slow}$ be conditional expectation given
all slow atoms ($\lambda_k<\zeta$), and set $\mathrm P_{\rm fast}=I-\mathrm P_{\rm slow}$. We will prove
\[
 \|\mathrm L_{\rm env}^{1/2}f\|^2\ge\zeta\|\mathrm P_{\rm fast}f\|^2,\qquad
 \|\mathrm P_{\rm fast}g\|^2\ge p_{{\rm fast},N}\operatorname{Var}_\pi g .
\]
The first assertion concerns the evolving form domain. The second
concerns functions $g$ of the snapshot with labels erased.

\hypertarget{nt:M:3521}{}\label{nt:M:3521}\emph{Symmetric Poisson kernels.}
For a real bounded simple test $h$ supported on a finite-$\mu_{\rm lab}$ set, with
$\inf h>-1$, put
\[
 \mathcal E(h)=e^{-\int h\,d\mu_{\rm lab}}\prod_{y\in\eta}(1+h(y)).
\]
Here $\eta$ denotes a snapshot with law $\pi$. Its count on the
support has finite Poisson mean, so the product is finite almost surely. The Poisson generating
functional gives $\mathbb E\mathcal E(h)=1$ and
$\langle\mathcal E(h),\mathcal E(b)\rangle=\exp(\int hb\,d\mu_{\rm lab})$.
To check totality, suppose $U\in L^2(\pi)$ is orthogonal to all
these vectors. For disjoint finite-intensity sets $C_1,\dots,C_m$,
take $1+h=z_i\in(0,1)$ on $C_i$ and one elsewhere. Then
$\sum_{\mathbf n}\mathbb E[U{\bf1}_{\{\eta(C_i)=n_i,\ \forall i\}}]
\prod_i z_i^{n_i}=0$. The coefficient absolute sum is at most
$\mathbb E|U|$, so uniqueness of power series (successively in
each variable) makes each coefficient zero. Finite disjoint
partitions from a countable finite-intensity generating ring
generate the snapshot sigma field. The monotone class theorem gives
$U=0$.

\hypertarget{nt:M:3542}{}\label{nt:M:3542}Let $\mathfrak F$ consist of sequences
$u_m\in L^2_{\mathrm{sym}}(\mu_{\rm lab}^{\otimes m})$ with
$\sum_{m\ge0}\|u_m\|^2/m!<\infty$. Here $u_0$ is a scalar.
Symmetry means invariance under permutations of the $m$ entire
labelled coordinates. Mapping $\mathcal E(h)$ to
$(1,h,h^{\otimes2},\ldots)$ preserves inner products by expansion of
the preceding exponential. This defines an isometry $\mathcal U$ first on
the span (including its linear relations), then on $L^2(\pi)$ by
totality. Its range is closed. For a bounded finite-intensity-support
simple $h$, the image of $\mathcal E(sh)$ is defined for all real
$s$ near zero. Its $m$th derivative at zero in $\mathfrak F$
has only one nonzero coordinate, $m!h^{\otimes m}$ at order $m$.
Indeed after $m$ differentiations the squared norm at order
$j\ge m$ is $(j!/(j-m)!)^2 |s|^{2(j-m)}\|h\|_2^{2j}/j!$,
whose sum converges uniformly on bounded $s$-intervals.
Polarization gives all symmetrized products of $m$ such simple
functions in the range. Rectangular simple tensors are dense
in $L^2(\mu_{\rm lab}^{\otimes m})$ by $\sigma$-finiteness; averaging over
the finite permutation group gives density in its symmetric subspace.
Finite sequences are dense in $\mathfrak F$, proving surjectivity.
The constant coordinate of $\mathcal U f$ equals $\mathbb Ef$, by its pairing
with $\mathcal E(0)=1$.

\hypertarget{nt:M:3565}{}\label{nt:M:3565}\emph{Survival and conditional averaging.}
At log lag $u$ an atom with label $k$ survives independently with
probability $a_u(k)=e^{-\lambda_k u}$. New atoms present at the
later snapshot are independent Poisson with intensity
$(1-a_u)\mu_{\rm lab}$. Conditioning the product defining $\mathcal E(h)$
on the current snapshot gives $\mathcal E(a_u h)$: existing atoms
give factors $1+a_u h$, and the immigrant expectation gives
$\exp(\int(1-a_u)h\,d\mu_{\rm lab})$. Consequently $\mathcal U e^{-u\mathrm L_{\rm env}}\mathcal U^{-1}$
multiplies order $m$ by $\exp(-u\sum_{i=1}^m\lambda_{k_i})$.
The multiplier is symmetric in the $m$ coordinates, real and at
most one. This verifies self-adjointness, contraction and strong
continuity by summing the squared component norms.

The fast and slow restrictions of the snapshot are independent
Poisson processes. Integrating only the fast factors gives
$\mathrm P_{\rm slow}\mathcal E(h)=\mathcal E({\bf1}_{\rm slow}h)$, including the
normalizing exponential. Thus $\mathcal U\mathrm P_{\rm slow}\mathcal U^{-1}$ multiplies each order
by the indicator that every coordinate is slow, and keeps the
constant. These identities extend from the total exponential
span by contraction. With $f_m=(\mathcal U f)_m$, monotone convergence in
$u^{-1}\langle f,(I-e^{-u\mathrm L_{\rm env}})f\rangle$ as $u\downarrow0$ gives
\[
 \|\mathrm L_{\rm env}^{1/2}f\|^2
 =\sum_{m\ge1}\frac1{m!}\int
       \Big(\sum_{i=1}^m\lambda_{k_i}\Big)|f_m|^2\,d\mu_{\rm lab}^{\otimes m}.
\]
The form domain is precisely the set where this sum is finite.
Every tuple retained by $\mathrm P_{\rm fast}$ has total rate at least $\zeta$.

Apply the count-generator totality proof at the start of this lemma on the unlabelled intensity
$\bar\mu$. Its exponential vectors lift to the labelled vectors
with $h$ independent of $k$. Hence for unlabelled $g$ each
$(\mathcal U g)_m$ depends only on the $m$ position-height pairs,
because conditional expectation given all positions and heights is an orthogonal projection, whose range is closed. For such a tuple
the conditional distribution of the labels under $\mu_{\rm lab}^{\otimes m}$
is $\rho_N^{\otimes m}$. Integrating the indicators of discarded tuples therefore gives
\[
 \|\mathrm P_{\rm fast}g\|^2=\sum_{m\ge1}\{1-(1-p_{{\rm fast},N})^m\}
           \frac{\|(\mathcal U g)_m\|^2}{m!}
       \ \ge\ p_{{\rm fast},N}\big(\|g\|^2-|\mathbb Eg|^2\big).
\]
This argument uses snapshot label weights. The label conditioned on
a gate's entire lifetime is computed separately in the approximation
below.

\hypertarget{nt:M:3610}{}\label{nt:M:3610}\noindent\textit{Testing the frozen minimizer.} The unique frozen minimizer is
$f_\zeta=(\zeta+\mathrm L_{\rm walk})^{-1}j$. It is centred since $\mathrm L_{\rm walk}1=0$ and
$\pi j=0$. It ignores labels since shifts and multiplication by
the rates preserve the closed unlabelled subspace, which reduces
the self-adjoint $\mathrm L_{\rm walk}$. Expanding the frozen square at $f_\zeta$
shows that its increase at $f$ is
$\zeta\|f-f_\zeta\|^2+\pi[c_0(\nabla(f-f_\zeta))^2]$.
For $f$ in the evolving form domain add the environmental form,
drop the nonnegative gradient term and apply the two inequalities:
\[
 \zeta\{\|\mathrm P_{\rm fast}(f-f_\zeta)\|^2+\|\mathrm P_{\rm fast}f\|^2\}
 \ \ge\ \tfrac{\zeta}{2}\|\mathrm P_{\rm fast}f_\zeta\|^2
 \ \ge\ \tfrac{\zeta}{2}p_{{\rm fast},N}\|f_\zeta\|^2 .
\]
The first step uses $\|x-y\|^2+\|x\|^2\ge\|y\|^2/2$.
The frozen $2\zeta$ problem can be tested at $f_\zeta$, giving
$K_{\rm frz}(2\zeta)-K_{\rm frz}(\zeta)\le\zeta\|f_\zeta\|^2$. Taking the infimum
over the evolving domain proves
\begin{equation}\label{eq:fastres}
 K_{\rm dyn}(\zeta)\ge K_{\rm frz}(\zeta)+\tfrac12p_{{\rm fast},N}
          \{K_{\rm frz}(2\zeta)-K_{\rm frz}(\zeta)\}.
 \tag{R}
\end{equation}
\end{proof}

\subsection*{Passage to the singular clock}

A uniform bound from type-zero persistent gates controls second moments as the approximations are removed. The resulting resolvent inequality is the lower bound used in Theorem~\ref{th:betatracer}.

\begin{lemma}[A resolvent inequality on log time]\label{lem:betagrid}
For the layer rates $\lambda_k$, snapshot weights $w_k$ and fast fraction
$p_{\rm fast}(\zeta)$ defined above, the frozen scaling in Proposition~\ref{prop:singleconvex} gives
\[
 K_0(\zeta)=\tfrac12\zeta^2\int_0^\infty e^{-\zeta w}\mathbb E[(Z^{\rm frz}_w)^2]\,dw.
\]
For every $\zeta>0$ for which $K_Z(\zeta)$ is finite,
\[
 K_Z(\zeta)\ \ge\ K_0(\zeta)+\tfrac12 p_{\rm fast}(\zeta)\{K_0(2\zeta)-K_0(\zeta)\}.
\]
\end{lemma}

\begin{proof}[Proof of Lemma~\ref{lem:betagrid}]
Fix an observation length $w>0$ in log time. Use physical ages
$[1,e^w]$ for the reversed evolving clock and an interval of
length $w$ for the frozen clock. Freeze the terminal snapshot
after either interval. In each model the successive clock limits
below are uniform on compact operational-time intervals on a
common cloud and Brownian driver. Spatial mesh is removed first
at fixed $(N,r_{\min},\rho_{\rm base})$. At fixed $N$ we then let
$(r_{\min},\rho_{\rm base})\to(0,0)$, along any deterministic pair of
sequences. The last limit is $N\uparrow\infty$. We give separate
bounds for the height and baseline errors in the middle passage.

\emph{A spatial bound uniform in the approximations.}
For $w\le L$ the type-zero gates alive throughout $[0,L]$ in
log time have spatial and height intensity
$w_0e^{-\lambda_0L}\nu$. Every such gate with $1\le r\le2$
is present for every $N\ge0$ and $r_{\min}\le1$. Put the
dual start at a grid midpoint, taken as zero by translation.
For $\Delta\le1/4$ the displacement of a rounded witness is at most
$1/8$. In the spatial slabs used in Proposition~\ref{prop:singleconvex}
the $1/8$-neighborhoods of the rounded witnesses still lie strictly
inside disjoint slabs. The independent success events can be defined
using the original locations. Conditional on these locations the
successive Brownian crossings pay independent exponential local
times at the rounded points, by strong Markov and the two-sided exit
law in supplementary \supref{lem:sembed}. Without rounding the neighborhoods of the chosen atoms already lie in those disjoint slabs. In the frozen snapshot keep the same type-zero atoms that survive the dynamic window, a subset of that snapshot. These choices give the displayed estimate for both models.
Use the physical horizon $e^L-1$ and the frozen horizon $L$.
Thus for positive constants depending on $L,\alpha,\beta$ and the normalized spatial intensity,
$\mathbb P(\sup_{q\le\tau_{\rm end}}|B_q|>R)\le C_L e^{-c_L R}$ in both
cases, uniformly in the cutoffs and mesh. Here $\tau_{\rm end}$ is the
relevant endpoint reading. The full-line duality of
Lemma~\ref{step:positivewindow} transfers this tail to the
forward displacement at each fixed $w$. In particular its squares
are uniformly integrable. Bounded proposals exhaust reflecting
boxes at each fixed grid, and this slab estimate is uniform as the
grid rates subsequently become unbounded.

\emph{Removing the spatial mesh.}
Fix $N\ge0$ and $r_{\min},\rho_{\rm base}>0$.
A bounded box meets finitely many retained intervals on $[0,w]$
in log time: the snapshot mean count is finite there and the
immigration mean is $w\sum_{k\le N}w_k\lambda_k$ times its
truncated spatial-height intensity. On the Brownian range through
any fixed operational time $S$ keep a margin of one before
rounding. Only the finitely many switches in this enlarged box
can change the clock before $S$. On one reverse-calendar segment
starting at Brownian reading $q_0$, the static increment is
\[
 \tfrac12\sum_{j\ {\rm active}} r_j
      (L_q^{x_j^{(\Delta)}}-L_{q_0}^{x_j^{(\Delta)}})
 +\tfrac{\rho_{\rm base}}{2}\sum_i \Delta\,(L_q^{x_i^{(\Delta)}}-L_{q_0}^{x_i^{(\Delta)}}).
\]
Here $x_i^{(\Delta)}$ are all midpoints and $x_j^{(\Delta)}$ is the rounded
coordinate of atom $j$. For all $q_0\le q\le S$ the atom terms
converge uniformly by joint continuity of the field. Its common
compact spatial support and uniform spatial continuity make the
baseline Riemann sums converge uniformly to $\rho_{\rm base}(q-q_0)/2$
by the occupation formula. In particular these assertions allow
converging segment starting readings.

The limiting static segment clock is continuous and increases by
at least $\rho_{\rm base}(q-q_0)/2$. Uniform convergence on a slightly
longer segment brackets the inverse at its endpoint, so successive
switch readings converge. To see that all required brackets are
available, first take $S>2(e^w-1+w+1)/\rho_{\rm base}$. The baseline
sum through $S$ alone eventually exceeds either deadline. On this
Brownian compact one may include all spatially relevant switches
from the enlarged box as extra segment endpoints in every grid,
even when a switch has no local effect. The resulting finite
induction gives uniform clock convergence through either deadline
and the static continuation gives convergence on subsequent
compacts. The frozen clock uses a single segment. The inverse
readings converge at each endpoint, and Brownian continuity gives
convergence of the dual displacements. Their laws equal the
reflected forward displacement laws after annealing, so uniform
integrability passes their second moments.

\hypertarget{nt:M:3727}{}\label{nt:M:3727}\emph{Removing the height cutoff and the baseline at fixed type range.}
For a box $I$ let $M_{N,I}$ be the total height of all type-$\le N$
gates meeting this log window, including its endpoint snapshots.
It is almost surely finite: their height intensity in $I$ is a
finite multiple of $\alpha r^{-1-\alpha}dr$, with finite
$\int(1\wedge r)\alpha r^{-1-\alpha}dr$. On a Brownian compact
with range in $I$, the modulus of any clock after mesh removal is
bounded on $[q_0,q]\subset[0,S]$ by
\[
 \tfrac12 M_{N,I}\sup_{x\in I}(L_q^x-L_{q_0}^x)
                 +\tfrac{\rho_{\rm base}}{2}(q-q_0).
\]
If $M_{N,I}^{<\eta}$ denotes the total height from gates with heights below $\eta$, their entire
charge up to $S$ is at most $\tfrac12 M_{N,I}^{<\eta}\sup_x L_S^x$,
which decreases to zero as $\eta\downarrow0$. The baseline contributes
at most $\rho_{\rm base} S/2$ independently of that estimate. These are bounds
on omitted charges along the actual clock; removing a mark can also
change later activity, so identification of cluster clocks is needed.

The modulus and the value at zero give compactness on $[0,S]$.
For any sequence $r_{\min},\rho_{\rm base}\to0$ every finite list of
type-zero gates covering $[0,w]$ is eventually retained. Taking
limits of increments and exhausting these lists shows that every
cluster clock dominates the entire persistent static clock, also
after terminal freezing. Its sites are dense almost surely because
each open interval has infinite small-height intensity. On every
nontrivial Brownian time interval the continuous nonnegative
increment of local time integrates in space to the length of the
time interval, and hence is positive on some open interval.
This gives strict increase. A cloud-measurable persistent site
accumulates unbounded local time by recurrence, giving divergence.

\hypertarget{nt:M:3759}{}\label{nt:M:3759}For fixed $\eta>0$ there are finitely many terms with $r\ge\eta$
on $I$, all eventually retained. At each switching or freezing
level their limit integrands have at most one operational-time
discontinuity for that level, and continuous local times assign it
zero mass. Lemma~\ref{step:finite-switch} passes each cumulative
finite-list term uniformly. Letting $\eta\downarrow0$ and using
the two preceding omitted-charge bounds proves that the cluster
clock solves \eqref{eq:rawfull} for types $\le N$. To invoke
uniqueness, condition on the entire unlabelled interval cloud. The
conditional probability that a gate of log lifetime $\ell_{\log}$\hypertarget{nt:M:exact-22}{}\label{nt:M:exact-22} has type
$\le N$ is
\[
 \phi_N(\ell_{\log})=
 \frac{\sum_{k\le N}w_k\lambda_k^2e^{-\lambda_k\ell_{\log}}}
      {\sum_{k\ge0}w_k\lambda_k^2e^{-\lambda_k\ell_{\log}}},
 \qquad \ell_{\log}=\log(1+l/b)>0 .
\]
Indeed the numerator and denominator are the respective interval
intensity densities, and the marking kernel assigns labels
independently to distinct gates. Thus Lemma~\ref{step:positivewindow}
applies with the physical birth--lifetime retention
$\phi_N(\log(1+l/b))$ and positive type-zero covering coefficient.
All cluster clocks coincide. For the frozen model local summability
bounds the static sum directly. This proves convergence on every
operational compact for both clocks, for arbitrary relative rates
of height and baseline removal.

\emph{Removing the type cutoff.}
Keep one labelled Poisson cloud for all $N$. Its entire type-zero
persistent measure is retained in every fixed-$N$ limit just
constructed. To control short \emph{physical} lifetimes, run the
proof of Lemma~\ref{step:clocktail} using this persistent clock for
all its spatial aperture and local-time estimates, and use the full
unlabelled cloud for the upper bounds on cell counts and cell
masses. The positive persistent coefficient changes the constants
in Lemma~\ref{step:persistent-aperture}. Each candidate's charge
of a lifetime band can be bounded by exactly the same nonnegative
full-cloud cell maximum on the aperture event, and by the physical
length $e^w-1$ on its complement. No independence between the
cell maxima and the aperture event is required. The summable dyadic bound supplies one
almost surely vanishing tail for all $N$ on each localized
operational compact. Intersect the events over integer compacts
and boxes.

For physical lifetimes $l\ge\delta>0$ and births $0<b\le e^w$,
integrating \eqref{eq:soup} in $b,l$ gives a finite coefficient.
Their total height on $I$ and the full snapshot mass there are
almost surely finite. Each gate has a finite label, so the missing
height of these sets tends to zero as $N\uparrow\infty$. Given
a tolerance, first omit $l<\delta$ \emph{before} terminal
freezing by the common charge bound. Next approximate the
remaining longer gates and the entire frozen snapshot by finite
lists, with error bounded by their omitted gross height times
$\sup_x L_S^x$. Increments of these fixed lists are controlled
by the uniform time modulus of local times. This proves
equicontinuity; the clock values are bounded by $e^w-1$ plus the
frozen snapshot contribution. Every locally uniform limit still
dominates the persistent type-zero clock.

Lemma~\ref{step:finite-switch} passes each fixed list because strict increase makes each switch preimage a singleton of zero local-time measure.
For any finite sublist of the omitted short gates, every gate
eventually occurs in the approximants; taking its limit keeps
its total charge below the same common tail. Taking the supremum
over finite sublists bounds the full limiting positive series.
The two approximations now give \eqref{eq:rawfull} for every
operational reading. Whole-line localization is pathwise: for
each $S$ a box containing the Brownian range through $S$ suffices,
and exhaustion over $S$ identifies every locally uniform cluster
point. Theorem~\ref{th:newborn} makes it the full clock. The frozen
snapshot measures increase to the normalized stable measure and
local summability gives uniform convergence of its static clocks
on the same compacts.

\emph{Endpoints and the Laplace integrals.}
At the last two passages every limit clock is continuous, strictly
increasing and divergent. Bracketing its inverses on a calendar mesh
gives uniform convergence of inverse readings on bounded calendar
intervals. Composition with the common Brownian motion gives
endpoint convergence. The slab estimate passes squares through
each limit. Thus at each fixed $w$ the successive limits of
$V_{\rm phys}(w)$ and $V_{\rm frz}(w)$ are $\mathcal V(w)$ and $m_2w^{2\gamma}$.
For the physical moment one uses the annealed running-increment
identity in Proposition~\ref{prop:singleconvex}; snapshot scaling
gives the second value.

To integrate over all $w$ use the slab at $L=1$, so that
$V_{\rm phys}(1),V_{\rm frz}(1)\le C$ uniformly. Lemma~\ref{step:gridenergy} gives
\[
 V_{\rm dyn}(w)\le\min\{V_{\rm phys}(w),C(1+w)\},\qquad
 V_{\rm frz}(w)\le C(1+w).
\]
On the left of \eqref{eq:fastres} replacing $V_{\rm dyn}$ by its displayed upper bound
preserves the lower inequality. Both the modified left integrand
and each frozen integrand are now dominated by a constant times
$e^{-\zeta w}(1+w)$ (also at frequency $2\zeta$). They are
deterministic functions of $w$, so convergence at each fixed $w$
suffices without a common pathwise exceptional set for all $w$.
Dominated convergence passes the integral first through the mesh,
then through height and baseline at fixed $N$, and finally through
$N\uparrow\infty$. The frozen transforms tend to $K_0$ at the
two indicated frequencies and $p_{{\rm fast},N}\to p_{\rm fast}(\zeta)$ because
$\sum_k w_k=1$. The limiting capped physical integrand is bounded
above by $\mathcal V(w)$. Its transform is thus at most
$K_Z(\zeta)$, proving the asserted inequality.
\end{proof}

\subsection*{High-frequency asymptotics}

The upper estimate compares the physical clock with its persistent gates. For the lower estimate, the resolvent inequality retains the contribution of the fast snapshot types.

\begin{proof}[Proof of Theorem~\ref{th:betatracer}]
\noindent\textit{Upper bound at short log times.}
Theorem~\ref{th:pathgeometry} gives
$\|Z_{e^w}\|_2=e^{\gamma w}\|Z_1\|_2$. Both triangle inequalities in
$L^2$ bound $\mathcal V(w)$ between
$\mathbb E[Z_1^2](e^{\gamma w}-1)^2$ and
$\mathbb E[Z_1^2](e^{\gamma w}+1)^2$.
The one-time second moment is finite by \supref{th:walkmom} and is
positive because $Z_1$ has a density. Thus the extended transform
is finite precisely for $\zeta>2\gamma$. We now bound its excess.

\hypertarget{nt:M:3880}{}\label{nt:M:3880}Proposition~\ref{prop:singleconvex} with $t_0=1$ and $H=e^w-1$ gives
\[
 \mathcal V(w)\le m_2(e^w-1)^{2\gamma}p_{\rm cov}(1,e^w)^{-2/(1+\alpha)} .
\]
The gamma-ratio limit above implies $w_k\le C_\beta(k+1)^{\beta-2}$
after increasing the constant for the finitely many small $k$.
For $0<w\le1$, set $J_w=\lfloor1/w\rfloor\ge1$.
Use $1-e^{-v}\le\min(1,v)$, $\lambda_k=k+\beta\le k+1$,
and compare the resulting positive sums with integrals:
\begin{align*}
 1-p_{\rm cov}(1,e^w)
 &\le C_\beta w\sum_{k=0}^{J_w}(k+1)^{\beta-1}
     +C_\beta\sum_{k>J_w}(k+1)^{\beta-2}\\
 &\le C'_\beta\{w(J_w+1)^\beta+(J_w+1)^{\beta-1}\}
 \le C''_\beta w^{1-\beta}.
\end{align*}
Indeed $\int_1^x u^{\beta-1}du=(x^\beta-1)/\beta$ and
$\int_x^\infty u^{\beta-2}du=x^{\beta-1}/(1-\beta)$. On this
window $p_{\rm cov}(1,e^w)\ge w_0e^{-\beta}>0$.
The derivative of $x^{-2/(1+\alpha)}$ is bounded on
$[w_0e^{-\beta},1]$. Also
$(e^w-1)/w=\int_0^1 e^{uw}du=1+O(w)$ uniformly there.
Since $w\le w^{1-\beta}$, multiplication yields
\[
 \mathcal V(w)\le m_2 w^{2\gamma}(1+C_{\alpha,\beta}w^{1-\beta}).
\]

\hypertarget{nt:M:3907}{}\label{nt:M:3907}\noindent\textit{Integration at high frequency.}
For $w\ge1$ the type-zero survival gives
$p_{\rm cov}(1,e^w)\ge w_0e^{-\beta w}$. The convex-order bound gives
$\mathcal V(w)\le C_{\alpha,\beta}e^{b_*w}$ with
$b_*=2\gamma+2\beta/(1+\alpha)$. Thus the transform is finite
for $\zeta>b_*$. For $\zeta\ge2b_*+1$, subtract the full frozen
transform and discard its nonpositive tail term:
\begin{align*}
 K_Z(\zeta)-K_0(\zeta)
 &\le C_{\alpha,\beta}\zeta^2\!
 \left(\int_0^1 e^{-\zeta w}w^{2\gamma+1-\beta}\,dw+
             \frac{e^{-(\zeta-b_*)}}{\zeta-b_*}\right)\\
 &\le C'_{\alpha,\beta}\zeta^{\beta-2\gamma}.
\end{align*}
The substitution $y=\zeta w$ and enlargement of the upper endpoint
to infinity bound the first integral by
$\Gamma(2+2\gamma-\beta)\zeta^{-(2+2\gamma-\beta)}$.
The exponential in the second term dominates every fixed inverse
power, including when $\beta-2\gamma<0$.

\hypertarget{nt:M:3927}{}\label{nt:M:3927}\noindent\textit{Positive lower bound.}
Put $k_\zeta=\max(0,\lceil\zeta-\beta\rceil)$\hypertarget{nt:M:exact-23}{}\label{nt:M:exact-23}. For each
$0<\eta<1$ and all sufficiently large $k$, Stirling's formula
places $w_k/k^{\beta-2}$ between $(1-\eta)c_\beta/\Gamma(\beta)$
and $(1+\eta)c_\beta/\Gamma(\beta)$. Since $x^{\beta-2}$ decreases,
for $k_\zeta\ge1$
\[
 \int_{k_\zeta}^\infty x^{\beta-2}\,dx
 \le\sum_{k\ge k_\zeta}k^{\beta-2}
 \le k_\zeta^{\beta-2}+\int_{k_\zeta}^\infty x^{\beta-2}\,dx .
\]
The integral equals $k_\zeta^{\beta-1}/(1-\beta)$ and
$k_\zeta/\zeta\to1$. Taking the limit and then $\eta\downarrow0$ gives
\[
 p_{\rm fast}(\zeta)\sim
   \frac{c_\beta}{\Gamma(\beta)(1-\beta)}\zeta^{\beta-1}.
\]
Lemma~\ref{lem:betagrid} yields
\[
 K_Z(\zeta)/K_0(\zeta)-1
       \ge \tfrac12 p_{\rm fast}(\zeta)(2^{1-2\gamma}-1).
\]
The coefficient is positive since $\alpha<1$ implies $\gamma<1/2$.
The upper bound divided by $K_0(\zeta)=c_{\rm frz}\zeta^{1-2\gamma}$
has order $\zeta^{\beta-1}$ as well. Here $c_{\rm frz}>0$ by
Proposition~\ref{prop:singleconvex}.

\noindent\textit{Recovery from moments.}
Since $\beta<1$ the relative excess tends to zero. Taking logarithms
of $K_Z(\zeta)=c_{\rm frz}\zeta^{1-2\gamma}(1+o(1))$
gives the first recovery limit, then
$\zeta^{2\gamma-1}K_Z(\zeta)\to c_{\rm frz}$.
With those observable values inserted into $K_0$, the excess
lies between two positive constants times $\zeta^{\beta-1}$.
Dividing its logarithm by $\log\zeta$ gives the limit $\beta-1$.
\end{proof}

\section{Discussion and limits of the conclusions}
The limit has two observable time scales. Starting the medium at age
zero and dilating the whole path identifies the self-similarity exponent
$\gamma=\alpha/(1+\alpha)$. Starting an observation at positive age
retains information about the residual lifetimes of edges. As the
ratio of restart age to observation length diverges, the walk on the
window sees a frozen stable resistance field. At finite relative age,
Theorem~\ref{th:betatracer} separates different renewal exponents
using the high-frequency excess in the second-moment transform.
Both statements concern distributions of tracers.

The threshold $\alpha+\beta=1$ has a precise role. Above it and on
it, summing capped resistance over all short-lived marks in a spatial
box gives an infinite cost. Only a fraction of those marks can charge
one Brownian path. The estimates in Section~\ref{sec:paid-full} make
that distinction at the level of the original renewals, including
their shortest lattice band. In the uniqueness proof another
restriction arises: the two martingales must come close to the same
newly active site during the appropriate time lag. The bounds obtained
from these two restrictions give strictly positive exponents at each
fixed point of the open square. Constants can deteriorate on
approaching its boundary.

The joint convergence in Theorem~\ref{th:mainall} is weak convergence
of the environment and its random conditional law. Samplewise
uniqueness is a different assertion: for a prescribed start and
window, all solutions on almost every limiting cloud and Brownian
path agree. Countably many prescribed starts and windows can be
handled on one event. The forward entrance from a point is obtained
by comparison with spatial averages; no choice of an arbitrary
pointwise version of a spatial $L^1$ kernel enters its definition.
Likewise the parameter recovery uses the exact annealed law. The
results do not give the accuracy of an estimator based on one
observed trajectory.

\clearpage
\section*{Notation index}
\phantomsection\addcontentsline{toc}{section}{Notation index}
The entries are grouped by use. The last column gives the page of the
defining passage in this paper or the section and page in the
supplement. A row with several symbols defines a family. Bound
integration variables, test functions and finite summation indices
are local to their displayed formulas.

\subsection*{Model, path and forward kernels}
\begingroup\small\renewcommand{\arraystretch}{1.14}
\setlength{\tabcolsep}{0pt}
\begin{longtable}{@{}>{\raggedright\arraybackslash}p{.248\linewidth}@{\hspace{.015\linewidth}}>{\raggedright\arraybackslash}p{.59\linewidth}@{\hspace{.015\linewidth}}>{\raggedright\arraybackslash}p{.13\linewidth}@{}}
\textit{Symbol}&\textit{Meaning}&\textit{Definition}\\ \hline\endhead
$i,\allowbreak{}j$ & Microscopic edge index and renewal index. In cloud sums $j$ enumerates the gates. & p.~\hyperlink{nt:M:83}{\pageref*{nt:M:83}} \\[2pt]
$W,\allowbreak{}R;\allowbreak{}\ W_{ij},\allowbreak{}R_{ij}$ & Generic lifetime and resistance and their independent row copies. & p.~\hyperlink{nt:M:83}{\pageref*{nt:M:83}} \\[2pt]
$\alpha,\allowbreak{}\beta$ & Resistance and renewal-lifetime tail indices, respectively. & p.~\hyperlink{nt:M:83}{\pageref*{nt:M:83}} \\[2pt]
$L_R,\allowbreak{}L_W$ & Slowly varying factors in the two tail hypotheses. & p.~\hyperlink{nt:M:83}{\pageref*{nt:M:83}} \\[2pt]
$S_{ij}$ & Epoch of the $j$th renewal on edge $i$, with $S_{i0}=0$. & p.~\hyperlink{nt:M:96}{\pageref*{nt:M:96}} \\[2pt]
$\tau,\allowbreak{}\ R_i(\tau)$ & Microscopic physical time and the instantaneous resistance of edge $i$. & p.~\hyperlink{nt:M:96}{\pageref*{nt:M:96}} \\[2pt]
$\omega,\allowbreak{}\ X$ & Full microscopic history and the forward walk started at zero. & p.~\hyperlink{nt:M:96}{\pageref*{nt:M:96}} \\[2pt]
$a_n,\allowbreak{}\ T_n$ & Resistance quantile scale and macroscopic time normalization $na_n$. & p.~\hyperlink{nt:M:exact-01}{\pageref*{nt:M:exact-01}} \\[2pt]
$t^{\rm hit}_i,\allowbreak{}J_i$ & For the static traversal calculation, expected remaining hitting time at $i$ and edge current. & S1, p.~\otherpage{nt:S:static-hit} \\[2pt]
$\gamma$ & Spatial exponent $\alpha/(1+\alpha)$. & p.~\hyperlink{nt:M:131}{\pageref*{nt:M:131}} \\[2pt]
$\Xi_n,\allowbreak{}\Xi,\allowbreak{}\xi$ & Row point measure, limiting Poisson configuration and a realization of that configuration. & p.~\hyperlink{nt:M:145}{\pageref*{nt:M:145}} \\[2pt]
$x,\allowbreak{}b_{\mathrm f},\allowbreak{}l,\allowbreak{}r$ & Position, forward birth, physical lifetime and resistance height of one gate. The birth variable in the intensity integral is $b$. & p.~\hyperlink{nt:M:145}{\pageref*{nt:M:145}} \\[2pt]
$c_\beta$ & Normalizer of the renewal birth intensity. & p.~\hyperlink{nt:M:145}{\pageref*{nt:M:145}} \\[2pt]
$\Pi_n,\allowbreak{}\Pi(\xi)$ & Conditional path probabilities given the row or a limiting environmental realization. & p.~\hyperlink{nt:M:169}{\pageref*{nt:M:169}} \\[2pt]
$u_{\mathrm f}$ & Forward macroscopic physical age, $\tau/T_n$. & p.~\hyperlink{nt:M:169}{\pageref*{nt:M:169}} \\[2pt]
$J_1$ & Skorokhod path topology, used locally on bounded time intervals. & p.~\hyperlink{nt:M:169}{\pageref*{nt:M:169}} \\[2pt]
$a_{\rm ent},\allowbreak{}\delta$ & Positive restart age of the held path, and lower lifetime cutoff. & p.~\hyperlink{nt:M:185}{\pageref*{nt:M:185}} \\[2pt]
$D_n(s,\allowbreak{}t),\allowbreak{}D_{n,\allowbreak{}\delta}(s,\allowbreak{}t)$ & Fresh unscaled forward displacement on a fixed window before and after the lifetime edit. & p.~\hyperlink{nt:M:190}{\pageref*{nt:M:190}} \\[2pt]
$Z$ & Forward tracer with the annealed law obtained by averaging the conditional path law. & p.~\hyperlink{nt:M:202}{\pageref*{nt:M:202}} \\[2pt]
$d_E,\allowbreak{}\dim_{\rm H}$ & Hausdorff dimension of a fixed time set and the Hausdorff dimension operator. & p.~\hyperlink{nt:M:exact-02}{\pageref*{nt:M:exact-02}} \\[2pt]
$s,\allowbreak{}t,\allowbreak{}H$ & Lower and upper forward ages of the fixed observation window and its length $H=t-s$. & p.~\hyperlink{nt:M:267}{\pageref*{nt:M:267}} \\[2pt]
$v$ & Elapsed reverse calendar time with forward age $t-v$. & p.~\hyperlink{nt:M:267}{\pageref*{nt:M:267}} \\[2pt]
$B,\allowbreak{}q,\allowbreak{}L_q^x$ & Brownian driver, operational time and occupation-density local time at $x$. & p.~\hyperlink{nt:M:267}{\pageref*{nt:M:267}} \\[2pt]
$b_{\mathrm f,\allowbreak{}j},\allowbreak{}l_j,\allowbreak{}x_j,\allowbreak{}r_j$ & Forward birth, lifetime, position and normalized resistance of gate $j$. & p.~\hyperlink{nt:M:267}{\pageref*{nt:M:267}} \\[2pt]
$\chi_j(v)$ & Activity of gate $j$ in reversed time, including the terminal snapshot convention. & p.~\hyperlink{nt:M:267}{\pageref*{nt:M:267}} \\[2pt]
$A(q),\allowbreak{}Y_v$ & The singular clock and the reverse motion obtained by inverting it. & p.~\hyperlink{nt:M:exact-03}{\pageref*{nt:M:exact-03}} \\[2pt]
$m_{u_{\mathrm f}}$ & Measure of active resistances at a given forward age. & p.~\hyperlink{nt:M:334}{\pageref*{nt:M:334}} \\[2pt]
$C,\allowbreak{}c,\allowbreak{}C_p,\allowbreak{}C_m$ & Positive upper and lower estimate constants; a subscript records an additional dependence such as moment order or failure exponent. & p.~\hyperlink{nt:M:397}{\pageref*{nt:M:397}} \\[2pt]
$\mathbb P,\allowbreak{}\mathbb E,\allowbreak{}\mathcal L$ & Probability, expectation and probability law. Subscripts specify conditioning or the variables integrated. & p.~\hyperlink{nt:M:404}{\pageref*{nt:M:404}} \\[2pt]
$\mathbf1_F,\allowbreak{}\delta_x,\allowbreak{}\Gamma$ & Indicator of event or set $F$, point mass at $x$, and Euler's gamma function. & p.~\hyperlink{nt:M:404}{\pageref*{nt:M:404}} \\[2pt]
$\Longrightarrow,\allowbreak{}\sim,\allowbreak{}\asymp$ & Weak convergence, ratio tending to one, and upper and lower bounds by positive constants, respectively. & p.~\hyperlink{nt:M:exact-04}{\pageref*{nt:M:exact-04}} \\[2pt]
$\wedge,\allowbreak{}\vee,\allowbreak{}\lfloor\cdot\rfloor,\allowbreak{}\lceil\cdot\rceil$ & Minimum and maximum; lower and upper integer parts. & p.~\hyperlink{nt:M:exact-05}{\pageref*{nt:M:exact-05}} \\[2pt]
$\mathcal F_q,\allowbreak{}\mathcal F_\sigma$ & Usual augmented Brownian filtration in a fixed environment and its stopped sigma-field. & p.~\hyperlink{nt:M:exact-06}{\pageref*{nt:M:exact-06}} \\[2pt]
$I,\allowbreak{}\rho$ & Bounded spatial interval used for absorption and first Brownian exit reading from it. & p.~\hyperlink{nt:M:446}{\pageref*{nt:M:446}} \\[2pt]
$z_n,\allowbreak{}z$ & Convergent deterministic row dual starting points and their limit. & p.~\hyperlink{nt:M:2208}{\pageref*{nt:M:2208}} \\[2pt]
$p_{{\rm cov},\allowbreak{}\phi},\allowbreak{}\phi$ & Intensity coefficient of covering gates after independent retention with Borel probability $\phi$ depending on birth and duration. & p.~\hyperlink{nt:M:2208}{\pageref*{nt:M:2208}} \\[2pt]
$c_j,\allowbreak{}\ F_j,\allowbreak{}\ p_j$ & Instantaneous edge rate, cumulative forward site probability and forward site probability in the row duality calculation. & p.~\hyperlink{nt:M:2314}{\pageref*{nt:M:2314}} \\[2pt]
$K^n_{s,\allowbreak{}t},\allowbreak{}\widehat K^n_{t,\allowbreak{}s}$ & Scaled forward transition kernel and the reverse-calendar midpoint kernel. & p.~\hyperlink{nt:M:2314}{\pageref*{nt:M:2314}} \\[2pt]
$D_n^{\rm rev}$ & Reverse midpoint displacement in integer units. & p.~\hyperlink{nt:M:2340}{\pageref*{nt:M:2340}} \\[2pt]
$L^1,\allowbreak{}L^\infty,\allowbreak{}\operatorname{TV}$ & Spatial integrability, essential boundedness and total variation of a real function. & p.~\hyperlink{nt:M:2359}{\pageref*{nt:M:2359}} \\[2pt]
$F_\psi,\allowbreak{}\mathcal J_\Xi$ & Primitive of the compactly supported initial test $\psi$ and the limiting forward kernel pairing. & p.~\hyperlink{nt:M:2393}{\pageref*{nt:M:2393}} \\[2pt]
$\Delta_{\rm cell}$ & Mesh of the finite-dimensional approximation in the local compactness argument. & p.~\hyperlink{nt:M:exact-13}{\pageref*{nt:M:exact-13}} \\[2pt]
$K_{s,\allowbreak{}t}$ & Forward limiting operator acting backwards on a test, defined on $L^1(dx)$. & p.~\hyperlink{nt:M:exact-13}{\pageref*{nt:M:exact-13}} \\[2pt]
$\chi_R$ & Cutoff increasing to one in the forward kernel construction. & p.~\hyperlink{nt:M:2449}{\pageref*{nt:M:2449}} \\[2pt]
$g,\allowbreak{}f_j,\allowbreak{}t_j$ & Initial spatial density, ordered observation tests and their observation times. & p.~\hyperlink{nt:M:2511}{\pageref*{nt:M:2511}} \\[2pt]
$\varepsilon_{\rm sm}$ & Spatial half-width for approximating the point restart by a uniform density. & p.~\hyperlink{nt:M:2558}{\pageref*{nt:M:2558}} \\[2pt]
$k(x)$ & Generalized inverse of the row time scale $T_n$. & S1, p.~\otherpage{nt:S:54} \\[2pt]
\end{longtable}\endgroup
\subsection*{Persistent gates and singular clocks}
\begingroup\small\renewcommand{\arraystretch}{1.14}
\setlength{\tabcolsep}{0pt}
\begin{longtable}{@{}>{\raggedright\arraybackslash}p{.248\linewidth}@{\hspace{.015\linewidth}}>{\raggedright\arraybackslash}p{.59\linewidth}@{\hspace{.015\linewidth}}>{\raggedright\arraybackslash}p{.13\linewidth}@{}}
\textit{Symbol}&\textit{Meaning}&\textit{Definition}\\ \hline\endhead
$B_n$ & Microscopic deterministic starting age of a late observation window. & p.~\hyperlink{nt:M:446}{\pageref*{nt:M:446}} \\[2pt]
$\widetilde r_j$ & Height retained at gate \(j\) under an allowed edit. & p.~\hyperlink{nt:M:467}{\pageref*{nt:M:467}} \\[2pt]
$\mu_j$ & Nonnegative Stieltjes measure contributed by gate \(j\) on an operational interval. & p.~\hyperlink{nt:M:474}{\pageref*{nt:M:474}} \\[2pt]
$\bar F$ & Upper tail of a fresh resistance. & p.~\hyperlink{nt:M:exact-07}{\pageref*{nt:M:exact-07}} \\[2pt]
$\bar G$ & Upper tail of a fresh microscopic lifetime. & p.~\hyperlink{nt:M:exact-07}{\pageref*{nt:M:exact-07}} \\[2pt]
$U_{\rm ren}$ & Ordinary renewal measure on one edge, including its initial birth. & p.~\hyperlink{nt:M:exact-07}{\pageref*{nt:M:exact-07}} \\[2pt]
$P_{\rm per}$ & Persistent clock, equal to half the sum of the persistent heights times their Brownian local times. & p.~\hyperlink{nt:M:489}{\pageref*{nt:M:489}} \\[2pt]
$u$ & Upper width of a tested lifetime band and its persistent-clock aperture in Section 2. & p.~\hyperlink{nt:M:496}{\pageref*{nt:M:496}} \\[2pt]
$\varepsilon_0$ & Positive loss in a small-scale power estimate, chosen separately for the proof in which it occurs. & p.~\hyperlink{nt:M:502}{\pageref*{nt:M:502}} \\[2pt]
$M_{\rm per}$ & Upper bound on clock levels in the persistent-aperture estimate. & p.~\hyperlink{nt:M:502}{\pageref*{nt:M:502}} \\[2pt]
$p_{{\rm cov},\allowbreak{}n}$ & One-edge probability of covering the fixed window in row \(n\). & p.~\hyperlink{nt:M:520}{\pageref*{nt:M:520}} \\[2pt]
$p_{\rm cov}(s,\allowbreak{}t)$ & Limiting persistence probability between the positive forward ages \(s,t\). & p.~\hyperlink{nt:M:520}{\pageref*{nt:M:520}} \\[2pt]
$p_0$ & Eventual positive lower bound for the row covering probabilities. & p.~\hyperlink{nt:M:539}{\pageref*{nt:M:539}} \\[2pt]
$d_{\rm cell}$ & Cell length \(u^{\gamma-\varepsilon_0}\) for the persistent-witness argument. & p.~\hyperlink{nt:M:548}{\pageref*{nt:M:548}} \\[2pt]
$K$ & Witness height multiplier, chosen large enough to make one conditional cheap crossing have probability at most one half. & p.~\hyperlink{nt:M:548}{\pageref*{nt:M:548}} \\[2pt]
$\kappa_R$ & Positive loss in the lower resistance-tail Potter bound for witnesses. & p.~\hyperlink{nt:M:555}{\pageref*{nt:M:555}} \\[2pt]
$\eta$ & Positive power in the lower bound on the mean number of witnesses per complete cell. & p.~\hyperlink{nt:M:exact-08}{\pageref*{nt:M:exact-08}} \\[2pt]
$\sigma(c)$ & Brownian reading at which the persistent clock first reaches level \(c\), capped at the box exit. & p.~\hyperlink{nt:M:579}{\pageref*{nt:M:579}} \\[2pt]
$\tau_d$ & First hit of level \(d>0\) by a Brownian path started at zero. & p.~\hyperlink{nt:M:592}{\pageref*{nt:M:592}} \\[2pt]
$D_u$ & Bound on Brownian range in a persistent-clock bracket of width comparable to \(u\). & p.~\hyperlink{nt:M:627}{\pageref*{nt:M:627}} \\[2pt]
$\tau_{\rm exit}$ & Brownian first exit time from the unit-radius interval in the local-time moment proof. & p.~\hyperlink{nt:M:634}{\pageref*{nt:M:634}} \\[2pt]
$O_E$ & Time spent in a set \(E\) by Brownian motion before the unit-interval exit. & p.~\hyperlink{nt:M:634}{\pageref*{nt:M:634}} \\[2pt]
$p_{\rm LT}$ & Positive moment order for the maximum Brownian local time in a bracket. & p.~\hyperlink{nt:M:669}{\pageref*{nt:M:669}} \\[2pt]
$a_{\rm blk}$ & Power determining the forward birth-block length. & p.~\hyperlink{nt:M:703}{\pageref*{nt:M:703}} \\[2pt]
$V_{\rm blk}$ & Upper bound on forward birth-block length in the short-gate estimate. & p.~\hyperlink{nt:M:703}{\pageref*{nt:M:703}} \\[2pt]
$d_{\rm blk}$ & Spatial cell width for paths observed during a birth block of width \(V_{\rm blk}\). & p.~\hyperlink{nt:M:703}{\pageref*{nt:M:703}} \\[2pt]
$h_{\rm LT}$ & Scale for the maximal local-time increment during one lifetime band. & p.~\hyperlink{nt:M:703}{\pageref*{nt:M:703}} \\[2pt]
$\mathcal B_u$ & Lifetime band, including all smaller lifetimes at the last microscopic scale. & p.~\hyperlink{nt:M:703}{\pageref*{nt:M:703}} \\[2pt]
$w_{\rm gate}$ & Capped height weight of one gate in the tested band. & p.~\hyperlink{nt:M:703}{\pageref*{nt:M:703}} \\[2pt]
$p_{\rm band}$ & Probability that a microscopic lifetime belongs to the scaled band. & p.~\hyperlink{nt:M:703}{\pageref*{nt:M:703}} \\[2pt]
$J$ & Forward birth block of length at most \(V_{\rm blk}\) in the cell-sum estimate. & p.~\hyperlink{nt:M:703}{\pageref*{nt:M:703}} \\[2pt]
$M_J$ & Largest sum of capped weights in a single spatial cell for births in \(J\). & p.~\hyperlink{nt:M:703}{\pageref*{nt:M:703}} \\[2pt]
$D_{\rm succ}$ & Bound on the conditional expected successor count in a birth block. & p.~\hyperlink{nt:M:exact-09}{\pageref*{nt:M:exact-09}} \\[2pt]
$Y_J$ & Sum of capped weights from births in \(J\) on one edge. & p.~\hyperlink{nt:M:741}{\pageref*{nt:M:741}} \\[2pt]
$w_{{\rm gate},\allowbreak{}i}$ & Capped weight for renewal index \(i\) at one edge. & p.~\hyperlink{nt:M:741}{\pageref*{nt:M:741}} \\[2pt]
$M_j$ & Expected sum over products of \(j\) increasing renewal indices in one birth block. & p.~\hyperlink{nt:M:749}{\pageref*{nt:M:749}} \\[2pt]
$S_C$ & Total cell weight to which the exponential-moment maximum bound is applied. & p.~\hyperlink{nt:M:768}{\pageref*{nt:M:768}} \\[2pt]
$\mathcal C$ & Spatial cells in the partition of the stopped interval. & p.~\hyperlink{nt:M:768}{\pageref*{nt:M:768}} \\[2pt]
$Q_u$ & Actual charge from the gates in lifetime band \(\mathcal B_u\). & p.~\hyperlink{nt:M:797}{\pageref*{nt:M:797}} \\[2pt]
$\varepsilon_{\rm tail}$ & Positive upper-tail Potter loss in the row lifetime and height estimates. & p.~\hyperlink{nt:M:797}{\pageref*{nt:M:797}} \\[2pt]
$\kappa_d$ & Positive exponent in the localized estimate for total charge of short-lived gates. & p.~\hyperlink{nt:M:910}{\pageref*{nt:M:910}} \\[2pt]
$u_*$ & Smallest dyadic upper endpoint at least equal to the chosen lifetime cutoff. & p.~\hyperlink{nt:M:939}{\pageref*{nt:M:939}} \\[2pt]
$u_{\rm last}$ & Last dyadic endpoint whose product with \(T_n\) belongs to \([1,2)\). & p.~\hyperlink{nt:M:939}{\pageref*{nt:M:939}} \\[2pt]
$S$ & Finite Brownian operational horizon for compact-time convergence. & p.~\hyperlink{nt:M:952}{\pageref*{nt:M:952}} \\[2pt]
$F_{n,\allowbreak{}k}$ & Total row charge of the matched gates in the \(k\)-th compact mark band. & p.~\hyperlink{nt:M:1165}{\pageref*{nt:M:1165}} \\[2pt]
$F_k$ & Total limiting charge of the matched gates in that band. & p.~\hyperlink{nt:M:1165}{\pageref*{nt:M:1165}} \\[2pt]
$\tau_i(v_*)$ & First operational reading at a fixed level in the finite system or its containing system. & p.~\hyperlink{nt:M:1192}{\pageref*{nt:M:1192}} \\[2pt]
$v_*$ & Intermediate elapsed level whose first readings are compared on that span. & p.~\hyperlink{nt:M:1192}{\pageref*{nt:M:1192}} \\[2pt]
$v_-,\allowbreak{}v_+$ & Elapsed endpoints of one span of constant activity in the finite clock comparison. & p.~\hyperlink{nt:M:1192}{\pageref*{nt:M:1192}} \\[2pt]
$x_-,\allowbreak{}x_+$ & Left and right endpoints of the stopped spatial interval. & p.~\hyperlink{nt:M:1271}{\pageref*{nt:M:1271}} \\[2pt]
$T_A(v)$ & First reading at elapsed level \(v\) for the clock \(A\), capped at exit on a box. & p.~\hyperlink{nt:M:1271}{\pageref*{nt:M:1271}} \\[2pt]
$G_{M,\allowbreak{}u}$ & Simultaneous aperture event for widths \(u,2V_{\rm blk}\), formed on the unconditioned space. & p.~\hyperlink{nt:M:1305}{\pageref*{nt:M:1305}} \\[2pt]
$C_u$ & Common random majorant on the localized event for every eligible prefix at scale \(u\). & p.~\hyperlink{nt:M:1328}{\pageref*{nt:M:1328}} \\[2pt]
$q_0,\allowbreak{}v_0$ & Initial operational reading and elapsed level of a continuation. & p.~\hyperlink{nt:M:1362}{\pageref*{nt:M:1362}} \\[2pt]
$\omega_B$ & Individual Brownian driver path in the Borel prefix construction. & p.~\hyperlink{nt:M:1448}{\pageref*{nt:M:1448}} \\[2pt]
$\rho_q$ & Capped exit reading determined from the driver prefix through operational time \(q\). & p.~\hyperlink{nt:M:1448}{\pageref*{nt:M:1448}} \\[2pt]
$\varphi_n$ & Smooth compact approximate identity used to reconstruct local time measurably. & p.~\hyperlink{nt:M:1448}{\pageref*{nt:M:1448}} \\[2pt]
$K_n(u,\allowbreak{}x)$ & Borel local-time approximant obtained by smoothing the stopped occupation measure. & p.~\hyperlink{nt:M:1448}{\pageref*{nt:M:1448}} \\[2pt]
$K$ & Continuous Borel version of the stopped local-time field on the prefix space. & p.~\hyperlink{nt:M:1470}{\pageref*{nt:M:1470}} \\[2pt]
$\mathcal G_q$ & Borel relation testing whether a candidate solves the clock equation on the prescribed prefix. & p.~\hyperlink{nt:M:1470}{\pageref*{nt:M:1470}} \\[2pt]
$a_q$ & Borel version of an extremal value at rational operational reading \(q\). & p.~\hyperlink{nt:M:1496}{\pageref*{nt:M:1496}} \\[2pt]
$M_v$ & Stopped extremal dual martingale sampled at inverse reading \(T_A(v)\). & p.~\hyperlink{nt:M:1562}{\pageref*{nt:M:1562}} \\[2pt]
$U(v,\allowbreak{}x)$ & Conditional absolute-value potential for one selected extremal clock. & p.~\hyperlink{nt:M:1562}{\pageref*{nt:M:1562}} \\[2pt]
$V(v,\allowbreak{}x)$ & Conditional absolute-value potential of the other extremal clock. & p.~\hyperlink{nt:M:1562}{\pageref*{nt:M:1562}} \\[2pt]
$\mu_v^U$ & Interior law of the stopped martingale, equivalently the spatial curvature of \(U\). & p.~\hyperlink{nt:M:1562}{\pageref*{nt:M:1562}} \\[2pt]
$E(f)$ & Spatial Dirichlet energy on the stopped interval. & p.~\hyperlink{nt:M:1562}{\pageref*{nt:M:1562}} \\[2pt]
$I_j$ & Open reverse activity interval. Its unclipped left endpoint is $b_j$. & p.~\hyperlink{nt:M:1588}{\pageref*{nt:M:1588}} \\[2pt]
$\upsilon$ & Physical elapsed integration time on the reversed observation window. & p.~\hyperlink{nt:M:1588}{\pageref*{nt:M:1588}} \\[2pt]
$\dot U_j,\allowbreak{}\dot V_j$ & Elapsed-time trace densities on the open active life of gate \(j\). & p.~\hyperlink{nt:M:1592}{\pageref*{nt:M:1592}} \\[2pt]
$q_*$ & Operational time of reaching the window horizon or leaving the box, whichever comes first. & p.~\hyperlink{nt:M:1612}{\pageref*{nt:M:1612}} \\[2pt]
$D^\pm_\varepsilon$ & Forward and backward difference quotients on compact parts of the active life. & p.~\hyperlink{nt:M:exact-10}{\pageref*{nt:M:exact-10}} \\[2pt]
$\Phi$ & Difference of the two extremal potentials. & p.~\hyperlink{nt:M:1687}{\pageref*{nt:M:1687}} \\[2pt]
$g_j$ & Difference of active trace densities, extended by zero away from the active life. & p.~\hyperlink{nt:M:1687}{\pageref*{nt:M:1687}} \\[2pt]
$\mathcal M_h$ & Backward average over an elapsed-time interval of length \(h\). & p.~\hyperlink{nt:M:1687}{\pageref*{nt:M:1687}} \\[2pt]
$h$ & Backward time-difference width in the activation remainder. & p.~\hyperlink{nt:M:1687}{\pageref*{nt:M:1687}} \\[2pt]
$v_{\rm end}$ & Elapsed endpoint at which energies and conditional laws are compared. & p.~\hyperlink{nt:M:1693}{\pageref*{nt:M:1693}} \\[2pt]
$\langle\cdot,\allowbreak{}\cdot\rangle_r$ & Inner product of the Hilbert space of gate-coordinate sequences weighted by their heights. & p.~\hyperlink{nt:M:1693}{\pageref*{nt:M:1693}} \\[2pt]
$\Delta_h\Phi$ & Increment of the potential difference over the preceding time interval of width \(h\). & p.~\hyperlink{nt:M:1693}{\pageref*{nt:M:1693}} \\[2pt]
$m_j^U,\allowbreak{}m_j^V$ & Interior masses at gate \(j\) for the two conditional laws. & p.~\hyperlink{nt:M:1750}{\pageref*{nt:M:1750}} \\[2pt]
$d_U,\allowbreak{}d_V$ & Preactivation increments of the two potentials at the inserted site. & p.~\hyperlink{nt:M:1750}{\pageref*{nt:M:1750}} \\[2pt]
$\mathcal R_h(U,\allowbreak{}V)$ & Nonnegative mixed activation remainder for the ordered pair of potentials. & p.~\hyperlink{nt:M:1750}{\pageref*{nt:M:1750}} \\[2pt]
$a_j$ & Clipped time \(h\wedge l_j\) available for occupation after activation of gate \(j\). & p.~\hyperlink{nt:M:1750}{\pageref*{nt:M:1750}} \\[2pt]
$p=(y,\allowbreak{}b,\allowbreak{}l,\allowbreak{}r)$ & Inserted gate with position, reverse activation, physical lifetime and resistance height. & p.~\hyperlink{nt:M:1785}{\pageref*{nt:M:1785}} \\[2pt]
$\mathbf B$ & Pair of independent Brownian drivers independent of the entire cloud. & p.~\hyperlink{nt:M:exact-11}{\pageref*{nt:M:exact-11}} \\[2pt]
$\Lambda$ & Intensity in the reverse activation coordinates of the Mecke calculation. & p.~\hyperlink{nt:M:exact-11}{\pageref*{nt:M:exact-11}} \\[2pt]
$Y^1,\allowbreak{}Y^2$ & Two untagged stopped dual paths, conditionally independent on a fixed cloud. & p.~\hyperlink{nt:M:1835}{\pageref*{nt:M:1835}} \\[2pt]
$a$ & Postactivation aperture \(h\wedge l\) for the inserted gate. & p.~\hyperlink{nt:M:1835}{\pageref*{nt:M:1835}} \\[2pt]
$Q_p$ & Tagged occupation at \(y\) on the clipped interval following activation. & p.~\hyperlink{nt:M:1835}{\pageref*{nt:M:1835}} \\[2pt]
$M^p$ & First stopped dual sampled in the tagged environment. & p.~\hyperlink{nt:M:1835}{\pageref*{nt:M:1835}} \\[2pt]
$\sigma$ & Loss of the height-integrated exponent, equal to \((1+\alpha)\varepsilon_0\). & p.~\hyperlink{nt:M:1835}{\pageref*{nt:M:1835}} \\[2pt]
$d_a$ & Length of the witness cells for a postactivation aperture \(a\). & p.~\hyperlink{nt:M:1835}{\pageref*{nt:M:1835}} \\[2pt]
$k_a$ & Displacement threshold on an aperture of width \(a\) after insertion. & p.~\hyperlink{nt:M:1835}{\pageref*{nt:M:1835}} \\[2pt]
$q_{\rm act}$ & Operational reading of the activation on the tagged driver. & p.~\hyperlink{nt:M:1835}{\pageref*{nt:M:1835}} \\[2pt]
$\mathcal P_a$ & Good event of the untagged cloud that supplies witnesses on the inserted aperture. & p.~\hyperlink{nt:M:1854}{\pageref*{nt:M:1854}} \\[2pt]
$q_{\rm start}$ & Arbitrary Brownian stopping reading from which a conditional crossing estimate is applied. & p.~\hyperlink{nt:M:1878}{\pageref*{nt:M:1878}} \\[2pt]
$q_{\rm stop}$ & Tagged operational deadline at the end of the clipped active interval. & p.~\hyperlink{nt:M:1906}{\pageref*{nt:M:1906}} \\[2pt]
$\tau_y$ & First Brownian hit of the inserted site after its activation reading. & p.~\hyperlink{nt:M:1906}{\pageref*{nt:M:1906}} \\[2pt]
$J_{\rm hit}$ & First hit or the postactivation deadline, whichever comes first. & p.~\hyperlink{nt:M:1906}{\pageref*{nt:M:1906}} \\[2pt]
$G$ & First hit occurs at or before the postactivation deadline. & p.~\hyperlink{nt:M:1906}{\pageref*{nt:M:1906}} \\[2pt]
$\theta$ & Time lag in the product-filtration martingale calculation. & p.~\hyperlink{nt:M:exact-12}{\pageref*{nt:M:exact-12}} \\[2pt]
$J^\theta$ & Displacement difference of the two untagged dual paths at times separated by the lag \(\theta\). & p.~\hyperlink{nt:M:1994}{\pageref*{nt:M:1994}} \\[2pt]
$p_-,\allowbreak{}p_+$ & Endpoint absorption probabilities determined from total mass and the martingale mean. & p.~\hyperlink{nt:M:2144}{\pageref*{nt:M:2144}} \\[2pt]
$q_H$ & First operational reading at physical level \(H\) for the whole-line persistent clock. & p.~\hyperlink{nt:M:2180}{\pageref*{nt:M:2180}} \\[2pt]
$p_n$ & One-edge probability of some renewal during the late comparison window. & p.~\hyperlink{nt:M:exact-14}{\pageref*{nt:M:exact-14}} \\[2pt]
$\varepsilon_{\rm sm}$ & Half-width of a spatial smearing interval for a point restart. & p.~\hyperlink{nt:M:3011}{\pageref*{nt:M:3011}} \\[2pt]
$p_{\rm pair}$ & Persistence probability between the two late restart ages. & p.~\hyperlink{nt:M:3046}{\pageref*{nt:M:3046}} \\[2pt]
\end{longtable}\endgroup
\subsection*{Frozen comparison and the spectral argument}
\begingroup\small\renewcommand{\arraystretch}{1.14}
\setlength{\tabcolsep}{0pt}
\begin{longtable}{@{}>{\raggedright\arraybackslash}p{.248\linewidth}@{\hspace{.015\linewidth}}>{\raggedright\arraybackslash}p{.59\linewidth}@{\hspace{.015\linewidth}}>{\raggedright\arraybackslash}p{.13\linewidth}@{}}
\textit{Symbol}&\textit{Meaning}&\textit{Definition}\\ \hline\endhead
$Z^{\rm frz},\allowbreak{}m_2$ & Normalized tracer in a static barrier environment and its unit-time annealed second moment. & p.~\hyperlink{nt:M:226}{\pageref*{nt:M:226}} \\[2pt]
$w,\allowbreak{}\zeta$ & Logarithmic length of the observation interval starting at physical age one, and its positive Laplace frequency. & p.~\hyperlink{nt:M:226}{\pageref*{nt:M:226}} \\[2pt]
$\mathcal V,\allowbreak{}K_Z$ & Annealed second moment on $[1,e^w]$ and its Laplace transform multiplied by $\zeta^2/2$. & p.~\hyperlink{nt:M:226}{\pageref*{nt:M:226}} \\[2pt]
$c_{\rm frz},\allowbreak{}K_0$ & Leading frozen constant and the corresponding continuum frozen transform in a homogeneous calendar. & p.~\hyperlink{nt:M:226}{\pageref*{nt:M:226}} \\[2pt]
$\zeta_0$ & Lower frequency bound in the two-sided asymptotic estimate. & p.~\hyperlink{nt:M:226}{\pageref*{nt:M:226}} \\[2pt]
$\tau_t,\allowbreak{}\tau_v$ & First hitting reading of the terminal level or an intermediate elapsed level in the continuum clock. & p.~\hyperlink{nt:M:2766}{\pageref*{nt:M:2766}} \\[2pt]
$v_j$ & Deterministic increasing sequence of elapsed levels tending to $t$. & p.~\hyperlink{nt:M:2766}{\pageref*{nt:M:2766}} \\[2pt]
$p_*$ & Probability of a height in $[1,2]$ covering a fixed positive-age terminal subwindow in a prescribed slab. & p.~\hyperlink{nt:M:2795}{\pageref*{nt:M:2795}} \\[2pt]
$a_{\rm ent}$ & Remaining physical age removed when approximating the terminal inverse. & p.~\hyperlink{nt:M:2812}{\pageref*{nt:M:2812}} \\[2pt]
$\tau_v^n$ & Microscopic right inverse at reverse elapsed level $v$ under the terminal continuation. & p.~\hyperlink{nt:M:2852}{\pageref*{nt:M:2852}} \\[2pt]
$S_i,\allowbreak{}J$ & Successive hits of a different dual grid vertex, and number of grid jumps made by the terminal level. & p.~\hyperlink{nt:M:2870}{\pageref*{nt:M:2870}} \\[2pt]
$U,\allowbreak{}V$ & In the terminal inverse estimate, the two scaled endpoint and early-age positions on one row. & p.~\hyperlink{nt:M:2887}{\pageref*{nt:M:2887}} \\[2pt]
$t_0$ & Deterministic forward restart age in the convex-order comparison. & p.~\hyperlink{nt:M:3087}{\pageref*{nt:M:3087}} \\[2pt]
$\preceq_{\rm cx}$ & Convex order on integrable real-valued laws. & p.~\hyperlink{nt:M:exact-15}{\pageref*{nt:M:exact-15}} \\[2pt]
$P^{\rm row}_{s,\allowbreak{}t}$ & Quenched microscopic forward transition matrix used in the running-increment shift identity. & p.~\hyperlink{nt:M:exact-16}{\pageref*{nt:M:exact-16}} \\[2pt]
$c_{\rm sp}$ & Spatial dilation of the static Brownian speed measure. & p.~\hyperlink{nt:M:exact-17}{\pageref*{nt:M:exact-17}} \\[2pt]
$s_{\log},\allowbreak{}\ell_{\log}$ & Logarithmic forward birth age of a gate and its lifetime in the logarithmic calendar. & p.~\hyperlink{nt:M:3204}{\pageref*{nt:M:3204}} \\[2pt]
$\lambda_k,\allowbreak{}w_k$ & Refresh rate of snapshot type $k$ and its share of the stationary snapshot intensity. & p.~\hyperlink{nt:M:3204}{\pageref*{nt:M:3204}} \\[2pt]
$(\beta)_k$ & Rising factorial $\Gamma(\beta+k)/\Gamma(\beta)$ in the type expansion. & p.~\hyperlink{nt:M:3204}{\pageref*{nt:M:3204}} \\[2pt]
$\nu$ & Intensity measure of position and height before adding the type of a gate. & p.~\hyperlink{nt:M:3233}{\pageref*{nt:M:3233}} \\[2pt]
$p_{\rm fast}(\zeta)$ & Fraction of full snapshot intensity in types with refresh rate at least $\zeta$. & p.~\hyperlink{nt:M:exact-18}{\pageref*{nt:M:exact-18}} \\[2pt]
$N,\allowbreak{}r_{\min},\allowbreak{}\Delta,\allowbreak{}\rho_{\rm base}$ & Largest retained type, minimum retained height, grid spacing and temporary continuous speed density in the response comparison. & p.~\hyperlink{nt:M:3279}{\pageref*{nt:M:3279}} \\[2pt]
$m_i,\allowbreak{}c_i$ & Grid edge mass including its baseline and the corresponding jump rate $1/(\Delta m_i)$. & p.~\hyperlink{nt:M:3279}{\pageref*{nt:M:3279}} \\[2pt]
$V_{\rm dyn},\allowbreak{}V_{\rm frz},\allowbreak{}V_{\rm phys}$ & Annealed grid second moments in homogeneous log time, in the frozen initial snapshot and with the physical rate factor $e^u$, respectively. & p.~\hyperlink{nt:M:3288}{\pageref*{nt:M:3288}} \\[2pt]
$\pi,\allowbreak{}\theta_\Delta,\allowbreak{}\mathrm S,\allowbreak{}\nabla$ & Stationary labelled snapshot law, right-step recentering, induced shift on functions and difference $\mathrm S-I$. & p.~\hyperlink{nt:M:3297}{\pageref*{nt:M:3297}} \\[2pt]
$\mathrm L_{\rm walk},\allowbreak{}\mathrm L_{\rm env},\allowbreak{}\mathrm L$ & Positive walk and environmental generators on $L^2(\pi)$ and their sum. & p.~\hyperlink{nt:M:3297}{\pageref*{nt:M:3297}} \\[2pt]
$j,\allowbreak{}\ K_{\rm dyn},\allowbreak{}K_{\rm frz}$ & Predictable signed grid drift and the two homogeneous grid transforms, with the environment evolving or frozen. & p.~\hyperlink{nt:M:3297}{\pageref*{nt:M:3297}} \\[2pt]
$M_{\rm prop},\allowbreak{}\mathrm J$ & Constant proposal rate dominating the grid rates and the snapshot transition at a proposal. & p.~\hyperlink{nt:M:exact-19}{\pageref*{nt:M:exact-19}} \\[2pt]
$\eta_u,\allowbreak{}D_u$ & Snapshot as seen from the homogeneous walker at log time $u$, and its displacement in spatial units. & p.~\hyperlink{nt:M:3406}{\pageref*{nt:M:3406}} \\[2pt]
$\mathrm J_+,\allowbreak{}\mathrm J_-,\allowbreak{}\mathrm J_0$ & Proposal operators marked by a right step, left step or no step. & p.~\hyperlink{nt:M:3406}{\pageref*{nt:M:3406}} \\[2pt]
$E_{\mathrm L},\allowbreak{}m_j$ & Spectral resolution of the positive generator and its scalar spectral measure at the drift. & p.~\hyperlink{nt:M:exact-20}{\pageref*{nt:M:exact-20}} \\[2pt]
$g_\zeta$ & Resolvent minimizer for the selected homogeneous grid model. & p.~\hyperlink{nt:M:exact-21}{\pageref*{nt:M:exact-21}} \\[2pt]
$p_{{\rm fast},\allowbreak{}N}$ & Fast fraction in the snapshot restricted to types $0,\ldots,N$, normalized by the retained intensity. & p.~\hyperlink{nt:M:3494}{\pageref*{nt:M:3494}} \\[2pt]
$\mu_{\rm lab},\allowbreak{}\bar\mu,\allowbreak{}\rho_N$ & Retained labelled intensity, its unlabelled position-height marginal and the independent snapshot type distribution. & p.~\hyperlink{nt:M:3494}{\pageref*{nt:M:3494}} \\[2pt]
$\mathrm P_{\rm slow},\allowbreak{}\mathrm P_{\rm fast}$ & Conditional expectation given the slow labelled atoms and its complementary orthogonal projection. & p.~\hyperlink{nt:M:3494}{\pageref*{nt:M:3494}} \\[2pt]
$\mathcal E(h)$ & Normalized exponential vector of a bounded finite-intensity simple test $h$ with $\inf h>-1$. & p.~\hyperlink{nt:M:3521}{\pageref*{nt:M:3521}} \\[2pt]
$\mathfrak F$ & Hilbert space of symmetric Poisson kernels with squared component norms weighted by $1/m!$. & p.~\hyperlink{nt:M:3542}{\pageref*{nt:M:3542}} \\[2pt]
$\mathcal U$ & Poisson isometry from $L^2(\pi)$ onto the symmetric kernel space. & p.~\hyperlink{nt:M:3542}{\pageref*{nt:M:3542}} \\[2pt]
$a_u(k)$ & Survival probability to a log lag $u$ for a type-$k$ atom. & p.~\hyperlink{nt:M:3565}{\pageref*{nt:M:3565}} \\[2pt]
$f_\zeta$ & Resolvent minimizer for the frozen grid. & p.~\hyperlink{nt:M:3610}{\pageref*{nt:M:3610}} \\[2pt]
$M_{N,\allowbreak{}I},\allowbreak{}M_{N,\allowbreak{}I}^{<\eta}$ & Total height in spatial interval $I$ of type-at-most-$N$ gates meeting the log window, and its restriction to heights below $\eta$. & p.~\hyperlink{nt:M:3727}{\pageref*{nt:M:3727}} \\[2pt]
$\phi_N$ & Independent gate-retention probability conditional on its full log lifetime when retaining types at most $N$. & p.~\hyperlink{nt:M:exact-22}{\pageref*{nt:M:exact-22}} \\[2pt]
$J_w$ & Type threshold used in the short-log-time estimate. & p.~\hyperlink{nt:M:3880}{\pageref*{nt:M:3880}} \\[2pt]
$b_*$ & An exponential growth exponent for the second moment at large log ages. & p.~\hyperlink{nt:M:3907}{\pageref*{nt:M:3907}} \\[2pt]
$k_\zeta$ & First type whose rate is at least $\zeta$. & p.~\hyperlink{nt:M:exact-23}{\pageref*{nt:M:exact-23}} \\[2pt]
\end{longtable}\endgroup
\clearpage
\subsection*{Supplementary constructions and estimates}
\begingroup\small\renewcommand{\arraystretch}{1.14}
\setlength{\tabcolsep}{0pt}
\begin{longtable}{@{}>{\raggedright\arraybackslash}p{.248\linewidth}@{\hspace{.015\linewidth}}>{\raggedright\arraybackslash}p{.59\linewidth}@{\hspace{.015\linewidth}}>{\raggedright\arraybackslash}p{.13\linewidth}@{}}
\textit{Symbol}&\textit{Meaning}&\textit{Definition}\\ \hline\endhead
$i,\allowbreak{}j$ & Microscopic edge index and renewal number, respectively. & S1, p.~\otherpage{nt:S:54} \\[2pt]
$W_{ij},\allowbreak{}R_{ij}$ & Lifetime and resistance carried by renewal number $j$ on edge $i$. & S1, p.~\otherpage{nt:S:54} \\[2pt]
$S_{ij}$ & Microscopic start of the $j$th interval on edge $i$. & S1, p.~\otherpage{nt:S:54} \\[2pt]
$X$ & Forward tracer on the integer line. & S1, p.~\otherpage{nt:S:54} \\[2pt]
$\alpha,\allowbreak{}\beta$ & Resistance and lifetime tail indices, respectively. & S1, p.~\otherpage{nt:S:54} \\[2pt]
$L_R,\allowbreak{}L_W$ & Slowly varying tail factors. & S1, p.~\otherpage{nt:S:54} \\[2pt]
$\bar F,\allowbreak{}\bar G$ & Survival functions of resistance and lifetime, using strict upper tails. & S1, p.~\otherpage{nt:S:54} \\[2pt]
$\nu_\alpha,\allowbreak{}c_\beta$ & Stable height intensity and beta normalization of the renewal potential. & S1, p.~\otherpage{nt:S:54} \\[2pt]
$a_n$ & Characteristic one-in-$n$ resistance height. & S1, p.~\otherpage{nt:S:54} \\[2pt]
$T_n,\allowbreak{}k$ & Microscopic traversal scale and its discrete inverse. & S1, p.~\otherpage{nt:S:54} \\[2pt]
$\gamma$ & Spatial displacement exponent. & S1, p.~\otherpage{nt:S:54} \\[2pt]
$\Xi_n,\allowbreak{}\Xi$ & Row and limiting Poisson gate configurations. & S1, p.~\otherpage{nt:S:92} \\[2pt]
$x,\allowbreak{}b,\allowbreak{}l,\allowbreak{}r$ & Position, forward birth, lifetime and resistance height of a gate. & S1, p.~\otherpage{nt:S:exact-24} \\[2pt]
$p_{\rm cov}(b,\allowbreak{}c)$ & Limiting probability of no renewal on the forward window $(bT,cT]$. & S1, p.~\otherpage{nt:S:exact-24} \\[2pt]
$B,\allowbreak{}H$ & Late microscopic starting age and scaled observation-window length in the persistence estimate. & S1, p.~\otherpage{nt:S:exact-24} \\[2pt]
$U_{\rm ren}$ & Single-edge renewal potential, including the birth at time zero. & S1, p.~\otherpage{nt:S:exact-24} \\[2pt]
$T,\allowbreak{}S_j$ & Diverging microscopic time scale and birth time on one fixed edge in the renewal proof. & S1, p.~\otherpage{nt:S:exact-24} \\[2pt]
$\lambda$ & Positive Laplace parameter for the renewal potential or a local-time demand. & S1, p.~\otherpage{nt:S:exact-24} \\[2pt]
$\varepsilon_{\rm tail}$ & Positive Potter slack, with the integrability restriction stated in its estimate. & S1, p.~\otherpage{nt:S:exact-24} \\[2pt]
$b_{\max}$ & Fixed forward birth horizon in rare-mark counts. & S1, p.~\otherpage{nt:S:178} \\[2pt]
$\eta,\allowbreak{}\epsilon$ & Positive lower lifetime and resistance cutoffs in the marked-renewal calculation. & S1, p.~\otherpage{nt:S:178} \\[2pt]
$w_j$ & One-point Laplace test value, between zero and one. & S1, p.~\otherpage{nt:S:exact-25} \\[2pt]
$B_q,\allowbreak{}L_q^x,\allowbreak{}\sigma$ & Brownian driver, its local time at $x$ and its first exit from the indicated mesh interval. & S1, p.~\otherpage{nt:S:235} \\[2pt]
$\Delta$ & Positive spatial grid spacing, equal to $1/n$ in the row embedding. & S1, p.~\otherpage{nt:S:235} \\[2pt]
$v_0,\allowbreak{}\mathcal R_i(v)$ & Arrival reading and reversed resistance, frozen at the forward snapshot after the endpoint. & S1, p.~\otherpage{nt:S:250} \\[2pt]
$p^\xi_{s,\allowbreak{}t}(x,\allowbreak{}y)$ & Forward kernel in the given history from $x$ at $s$ to $y$ at $t$. & S2, p.~\otherpage{nt:S:290} \\[2pt]
$p_h^{\rm frz}(0,\allowbreak{}0),\allowbreak{}r_{\rm frz}(h)$ & Frozen row return probability and its expectation. & S2, p.~\otherpage{nt:S:290} \\[2pt]
$\mathcal I^\xi_{b,\allowbreak{}h}(z)$ & Conditional probability of displacement $z$ in a microscopic window starting at $b$ and of length $h$. & S2, p.~\otherpage{nt:S:301} \\[2pt]
$N,\allowbreak{}\tau_N(A),\allowbreak{}\|A\|_{r,\allowbreak{}N}$ & Cycle size, normalized trace and normalized Schatten norm. & S2, p.~\otherpage{nt:S:exact-26} \\[2pt]
$K_{{\rm cyc},\allowbreak{}m},\allowbreak{}A_j$ & Product on $m$ time slices and nonnegative instantaneous cycle generators. & S2, p.~\otherpage{nt:S:exact-27} \\[2pt]
$p_1,\allowbreak{}p_2,\allowbreak{}r$ & Schatten exponents with reciprocal indices satisfying the displayed product relation. & S2, p.~\otherpage{nt:S:327} \\[2pt]
$K_{\rm cyc}$ & Exact transition kernel on the cycle. & S2, p.~\otherpage{nt:S:327} \\[2pt]
$S_z$ & Cyclic shift extracting diagonal $z$ of the transition kernel. & S2, p.~\otherpage{nt:S:350} \\[2pt]
$\theta_x$ & Spatial translation viewing the environment from site $x$. & S2, p.~\otherpage{nt:S:371} \\[2pt]
$F_N(\lambda_{\rm eig})$ & Expected fraction of eigenvalues at most the given spectral cutoff. & S2, p.~\otherpage{nt:S:392} \\[2pt]
$m,\allowbreak{}a_m$ & Block size and resistance threshold for spatial crossings and spectral cuts. & S2, p.~\otherpage{nt:S:392} \\[2pt]
$p,\allowbreak{}c_p,\allowbreak{}C_p,\allowbreak{}h_0$ & Moment order, its two comparison constants and the threshold for the large-window bounds. & S2, p.~\otherpage{nt:S:448} \\[2pt]
$Z^*$ & Arbitrary subsequential annealed tracer limit. & S2, p.~\otherpage{nt:S:exact-28} \\[2pt]
$K$ & Fixed multiple of the resistance threshold for a witness in a spatial block. & S2, p.~\otherpage{nt:S:exact-29} \\[2pt]
$G$ & Number of blocks containing the selected persistent edge. & S2, p.~\otherpage{nt:S:513} \\[2pt]
$d_E,\allowbreak{}E$ & Hausdorff dimension and fixed deterministic time set. & S2, p.~\otherpage{nt:S:577} \\[2pt]
$I_{\rm time},\allowbreak{}L_{I_{\rm time}}$ & Finite time interval and the density of the path occupation measure on it. & S2, p.~\otherpage{nt:S:577} \\[2pt]
$\vartheta$ & Energy or Hausdorff-content exponent for the spatial image and graph. & S2, p.~\otherpage{nt:S:577} \\[2pt]
$\sigma_E$ & Order of the finite energy of a deterministic probability on the time set. & S2, p.~\otherpage{nt:S:630} \\[2pt]
$\varepsilon_{\rm sm},\allowbreak{}\varphi_{\varepsilon_{\rm sm}}$ & Width and kernel of the smooth approximate identity. & S2, p.~\otherpage{nt:S:646} \\[2pt]
$M$ & Occupation measure of the selected subsequential path on its finite time interval. & S2, p.~\otherpage{nt:S:646} \\[2pt]
$\Pi_n,\allowbreak{}\Pi,\allowbreak{}g^\Pi_{s,\allowbreak{}t}$ & Row conditional path measure, its subsequential random limit and the limiting conditional increment density. & S2, p.~\otherpage{nt:S:682} \\[2pt]
$K_j$ & Compact path set used for tightness of the conditional path probabilities. & S2, p.~\otherpage{nt:S:exact-30} \\[2pt]
$g_n$ & Density obtained by spreading the row increment over adjacent cells in the conditional-regularity proof. & S2, p.~\otherpage{nt:S:714} \\[2pt]
$a_{\rm start},\allowbreak{}\delta$ & Positive scaled age of the edited restart and its lifetime cutoff. & S2, p.~\otherpage{nt:S:737} \\[2pt]
$c,\allowbreak{}d,\allowbreak{}M$ & Ordered conductance fields and their common finite rate bound in the comparison. & S3, p.~\otherpage{nt:S:788} \\[2pt]
$\tau_-,\allowbreak{}\tau_+,\allowbreak{}P^{c_*},\allowbreak{}D_{c_*}$ & Endpoints of a microscopic comparison window, its kernel and the displacement from zero with rates $c_*$. & S3, p.~\otherpage{nt:S:788} \\[2pt]
$C^{c_*}(i,\allowbreak{}j),\allowbreak{} C_{\rm diff}(i,\allowbreak{}j)$ & Left-to-right crossing mass for two integer cuts, and its difference between the edited and original rates. & S3, p.~\otherpage{nt:S:796} \\[2pt]
$f_n,\allowbreak{}g_n$ & Test functions sampled at grid positions in the operator comparison. & S3, p.~\otherpage{nt:S:811} \\[2pt]
$\operatorname{TV},\allowbreak{}\operatorname{Lip}$ & Total variation of a representative and Lipschitz seminorm used in the test bound. & S3, p.~\otherpage{nt:S:811} \\[2pt]
$\nabla$ & Forward nearest-neighbor spatial difference. & S3, p.~\otherpage{nt:S:811} \\[2pt]
$p_n,\allowbreak{}K$ & One-edge threshold exceedance probability and deterministic bound on eligible long intervals on that edge. & S4, p.~\otherpage{nt:S:959} \\[2pt]
$D_i$ & One-edge Laplace deficit in replica $i$ for the partial-conditioning computation. & S4, p.~\otherpage{nt:S:1004} \\[2pt]
$G_n$ & Conditional expectation of a bounded path test given the shared inputs. & S4, p.~\otherpage{nt:S:1016} \\[2pt]
$x_-,\allowbreak{}x_+,\allowbreak{}d_{\rm sep}$ & Separated two-time test thresholds and distance from the lower threshold to the witnessing interval. & S4, p.~\otherpage{nt:S:1031} \\[2pt]
$B_n,\allowbreak{}\theta$ & Microscopic restart age and multiplier of the second observation age. & S4, p.~\otherpage{nt:S:1082} \\[2pt]
$p_{\rm pair},\allowbreak{}C_\alpha(p_{\rm pair})$ & Persistence between ages with ratio $\theta$ and corresponding limiting covariance of exit indicators. & S4, p.~\otherpage{nt:S:1082} \\[2pt]
$\rho_{j,\allowbreak{}n},\allowbreak{}\rho_j$ & Normalized resistance snapshot at observation $j$ and its stable limit. & S4, p.~\otherpage{nt:S:1082} \\[2pt]
$p_{\rm cov}^{(n)}$ & Finite-row one-edge probability of persistence between the two restart ages. & S4, p.~\otherpage{nt:S:1082} \\[2pt]
$\psi_n$ & Single-edge Laplace transform of the rescaled snapshot resistance. & S4, p.~\otherpage{nt:S:1082} \\[2pt]
$\Pi^{\rm frz}(\rho_j)$ & Conditional frozen path law for the indicated stable snapshot. & S4, p.~\otherpage{nt:S:1117} \\[2pt]
$Z^{\rm frz}$ & Frozen limiting barrier process started from zero. & S4, p.~\otherpage{nt:S:1142} \\[2pt]
$\tau_x(r_{\rm rad}),\allowbreak{}\eta_{\rm rad}$ & First absolute-radius hit for a continuous path and a positive enlargement of the radius. & S4, p.~\otherpage{nt:S:1159} \\[2pt]
$L_j,\allowbreak{}R'_j$ & Left and right total resistances of the limiting snapshot on the unit half-intervals. & S4, p.~\otherpage{nt:S:1185} \\[2pt]
$\phi(u,\allowbreak{}v)$ & Joint Laplace transform of the two normalized resistance sums on either half-interval. & S4, p.~\otherpage{nt:S:1185} \\[2pt]
$S_{[x_-,\allowbreak{}x_+)},\allowbreak{}S$ & Sum of frozen edge resistances between integer endpoints and total resistance of the exit interval. & S4, p.~\otherpage{nt:S:1200} \\[2pt]
$p_{{\rm exit},\allowbreak{}j}$ & Conditional probability of a right exit in the frozen experiment. & S4, p.~\otherpage{nt:S:1200} \\[2pt]
$D_{\rm exit}$ & Angular factor in the radial integral for the exit covariance. & S4, p.~\otherpage{nt:S:1228} \\[2pt]
\end{longtable}\endgroup

\PrintDeclaration{5.7068bp}{7.8239bp}%
  {DECLARATION OF AI USE}%
  {The author used generative AI (ChatGPT, OpenAI) to assist with language polishing and}%
  {literature searches during the preparation of this work. The author takes full responsibility}%
  {for the final content of this work.}
\bibliographystyle{spr-ims-number}
\bibliography{references}
\end{document}

\renewcommand{\thesection}{S\arabic{section}}
\renewcommand{\thesubsection}{\thesection.\arabic{subsection}}
\setcounter{secnumdepth}{2}
\begin{frontmatter}
\title{Universality and Scaling Limits of Random Walks in Dynamically Resampled Heavy-Tailed Resistance Environments}
\runtitle{Supplementary proofs}
\begin{aug}
  \PrintAuthor{Tsan Hsun Weng}
\end{aug}
\begin{abstract}
\textit{Supplementary proofs.}\quad
This supplement proves the marked renewal limit and its grid embedding,
uniform displacement and density bounds, the ordered-conductance comparison,
and the conditional and late-restart consequences of the main theorem.
All environmental and analytic inputs used by the main proof are stated
here or in the paper itself.
\end{abstract}
\begin{keyword}[class=MSC]\kwd{Primary 60K37; Secondary 60F17, 60G52}\end{keyword}
\begin{keyword}\kwd{ordinary renewal}\kwd{random conductance model}\kwd{conditional path law}\end{keyword}
\end{frontmatter}
\makeatletter
% Separate headings from proofs in the expert-reading edition.
\renewcommand\section{\@startsection{section}{1}{\z@}{-2.5ex plus -.4ex}{1ex}
   {\normalfont\bfseries\raggedright}}
\renewcommand\subsection{\@startsection{subsection}{2}{\z@}{-2ex plus -.3ex}{.6ex}
   {\normalfont\itshape\raggedright}}
\makeatother
\AfterAbstract

\section{Marked renewals, persistence and lattice clocks}
\label{sec:sinput}
\hypertarget{nt:S:54}{}\label{nt:S:54}On every edge $i\in\mathbb Z$, independent sequences of lifetimes
$W_{ij}>0$ and resistances $R_{ij}\ge1$ are independent across
edges. The $j$th lifetime and resistance start at
$S_{ij}=\sum_{m<j}W_{im}$, with $S_{i0}=0$. Each array is iid.
The tracer $X$ starts at zero and jumps across each neighboring edge
with rate the reciprocal of its current resistance. We assume
$\mathbb P(R>r)=r^{-\alpha}L_R(r)$ and
$\mathbb P(W>u)=u^{-\beta}L_W(u)$ for all sufficiently large arguments,
with slowly varying $L_R,L_W$. A tail asymptotic gives this form by
absorbing an asymptotically unit factor into the slowly varying function. The fixed parameters satisfy $0<\alpha,\beta<1$. Unless specified,
an unindexed constant can depend on the two microscopic laws and
the choice of $a_n$. A local point-measure estimate can also depend
on its bounded spatial box, birth horizon and fixed positive cutoffs.
Limits with one cutoff tending to zero use the order indicated in
the proof. For continuum integrals with the normalized intensity
displayed below the microscopic laws enter only through the scaling.
Throughout the supplement
$\bar F,\bar G$ are the survival functions of $R,W$, with the strict-tail
convention. Put $\nu_\alpha(dr)=\alpha r^{-1-\alpha}dr$ and
$c_\beta=1/[\Gamma(\beta)\Gamma(1-\beta)]$.
Take $a_n$ to be an asymptotic inverse of $1/\bar F$ at $n$.
The inversion theorem for increasing regularly varying functions of strictly
positive index gives $a_n\in{\rm RV}_{1/\alpha}$ and $n\bar F(a_n)\to1$.
Choose the nondecreasing generalized inverse, with any finite initial
values that keep $T_n$ nondecreasing. The inversion theorem applies
even at jumps. In fact for each
$x>0$, the regular variation ratios of $1/\bar F$ at
$(x^{1/\alpha}\pm\epsilon)a_n$ bracket $x$ strictly for all large
$n$ once $0<\epsilon<x^{1/\alpha}$. Inversion followed by
$\epsilon\downarrow0$ gives $a_{\lfloor nx\rfloor}/a_n\to x^{1/\alpha}$.
In particular replacing a strict inequality at a diverging threshold by a
nonstrict one has relative error $o(1)$: sandwich the new tail by the old
tail at the threshold and at $(1-\epsilon)$ times the threshold, then
let $\epsilon\downarrow0$. With $T_n=na_n$, $k(h)=\max(\{n:T_n\le h\}\cup\{0\})$
has index $\gamma=\alpha/(1+\alpha)$, $T_{k(h)}/h\to1$,
and $k(hT_n)/n\to h^\gamma$ for fixed $h>0$. These statements are
the monotone inversion and uniform convergence theorems of \cite{BGT}.

\hypertarget{nt:S:92}{}\label{nt:S:92}The row cloud $\Xi_n$ places
a unit atom at each scaled position, birth, lifetime and resistance
$((i+1/2)/n,S_{ij}/T_n,W_{ij}/T_n,R_{ij}/a_n)$. Compact test sets
bound position and birth and keep lifetime and resistance away from zero.
The birth times on one edge are dependent. The renewal potential
gives their first moment, while disjointness bounds how many long
intervals a single edge can contribute. These two facts suffice for
the Poisson limit and also control the upper truncations used when
matching finite lists.

\hypertarget{nt:S:102}{}\label{nt:S:102}\begin{lemma}[Cloud and covering probabilities]\label{lem:scloud}
The marked row measures converge in the locally vague topology to the
Poisson configuration of renewal intervals with intensity
\[
 dx\, c_\beta b^{\beta-1}db\,\beta l^{-1-\beta}dl\,\nu_\alpha(dr)
 \qquad(x\in\mathbb R,\ b,l,r>0).
\]
Here $b$ is the forward birth age\hypertarget{nt:S:exact-24}{}\label{nt:S:exact-24}, $l$ is the lifetime and $r$ is
the resistance height. A persistent gate is an interval covering
the entire observation window. On finitely many deterministic
bands with bounded position and birth time, strictly positive lower
lifetime and height, and boundaries of zero intensity, the finite
lists of atoms converge jointly, including their counts. Either upper
mark endpoint may be infinite.
For a single
edge the probability of no renewal in $(bT,cT]$, $0<b<c$, tends to
\[
 p_{\rm cov}(b,c)=c_\beta\int_0^{b/c}u^{\beta-1}(1-u)^{-\beta}du.
\]
On $(B,B+HT_n]$ with $H>0$ fixed and $B/T_n\to\infty$ that
probability tends to one.
\end{lemma}
\begin{proof}
\emph{The renewal potential.} Write \(U_{\rm ren}=\sum_{j\ge0}{\cal L}(S_j)\),
including the birth at zero. Write $T$ for a deterministic, diverging microscopic time scale and $S_j=S_{ij}$ for the epochs on one fixed edge. Its scaled Laplace transform is
\[
 \int e^{-\lambda b}\bar G(T)U_{\rm ren}(T\,db)
 =\frac{\bar G(T)}{1-\mathbb E e^{-\lambda W/T}},\qquad
 \frac{1-\mathbb E e^{-\lambda W/T}}{\bar G(T)}
 =\int_0^\infty\lambda e^{-\lambda y}\frac{\bar G(Ty)}{\bar G(T)}\,dy .
\]
The first identity sums the geometric transform over renewal indices.
For the second use
$1-e^{-\lambda W/T}=\int_0^{W/T}\lambda e^{-\lambda y}dy$
and Tonelli. The bounds hold for every fixed $\lambda>0$.
For \(Ty\ge y_0\), Potter's bound dominates the ratio by
\(C\max(y^{-\beta-\varepsilon_{\rm tail}},y^{-\beta+\varepsilon_{\rm tail}})\), with
\(0<\varepsilon_{\rm tail}<1-\beta\). The integral over \(Ty<y_0\) is
\(O((T\bar G(T))^{-1})=o(1)\). Dominated convergence on the
remaining range gives \(\Gamma(1-\beta)\lambda^\beta\).
The transforms at one positive \(\lambda\) bound local mass.
Along a vaguely convergent subsequence the contribution from
\(b>M\) to the transform is at most \(e^{-\lambda M/2}\) times
the uniformly bounded transform at \(\lambda/2\). Thus all limiting
transforms equal \((\Gamma(1-\beta)\lambda^\beta)^{-1}\).
Laplace uniqueness, using
\(\int_0^\infty e^{-\lambda b} b^{\beta-1}db=\Gamma(\beta)\lambda^{-\beta}\),
identifies the limit as \(c_\beta b^{\beta-1}db\).

In particular the atom from $S_0=0$ disappears. A sum over the last birth
before $bT$ gives persistence exactly as
$\int_{[0,b]}\bar G(T(c-u))U_{\rm ren}(Tdu)$. On $c-u\in[c-b,c]$ the ratios
to $\bar G(T)$ converge uniformly; the integration boundaries have zero
limit mass. This yields the beta integral. For late windows use
$B+HT_n\le(1+\epsilon)B$ eventually, take a lower bound
$p_{\rm cov}(1,1+\epsilon)$ in lower limit, then let $\epsilon\downarrow0$.

\emph{One large interval per contributing edge.}
Fix a nonnegative compact continuous test \(f(x,b,l,r)\) and use
\(1-e^{-f}\) as the one-point test. At a birth, its wait and
resistance have independent fresh laws. Accordingly the first moment
measure of marks on one edge, multiplied by \(n\), factors as
\[
 [\bar G(T)U_{\rm ren}(T\,db)]\,
 [\mathcal L(W/T)(dl)/\bar G(T)]\,
 [n\mathcal L(R/a_n)(dr)] .
\]
The first factor has just been identified. Differences of tails on
intervals away from zero identify the other two limits as
\(\beta l^{-1-\beta}dl\) and \(\nu_\alpha(dr)\). Rectangular simple
functions, with endpoints of zero limiting mass, give convergence
of the products on compact continuity bands. Uniform continuity of
\(f\) in \(x\), and the uniform bound on rescaled mass on its compact
mark support, make this convergence uniform for \(x\) in a bounded
spatial interval. A spatial Riemann sum can therefore be taken.

\hypertarget{nt:S:178}{}\label{nt:S:178}Let $b_{\max}>0$ bound the forward birth coordinate on the support of the test.
Given the schedule, at most $1+\lceil b_{\max}/\eta\rceil$ intervals
born before $b_{\max}T$ can have length at least $\eta T$: all but the
last end by $b_{\max}T$. For each distinct eligible pair, both resistances pass the tests with
conditional probability $O_{b_{\max},\eta,\epsilon}(n^{-2})$ on that edge when
$r\ge\epsilon$. In particular, with $w_j=1-e^{-f_j}$\hypertarget{nt:S:exact-25}{}\label{nt:S:exact-25} on a single edge, the pointwise
Bonferroni bounds for $1-\prod_j(1-w_j)$ differ by at most
$\sum_{j<k}w_jw_k$. The conditional second-order contribution is
at most $\binom{1+\lceil b_{\max}/\eta\rceil}{2}
\mathbb P(R\ge\epsilon a_n)^2$, regardless of the renewal law
between these two births. Summing this error over a bounded spatial
box costs $O(n^{-1})$.
Taking logarithms, summing over independent edges and using the
spatial Riemann sum gives the Poisson Laplace functional. 

The expected count is bounded on each member of a compact
exhaustion, giving local tightness. The resulting Laplace functional
determines the point-process limit. To allow unbounded upper mark
endpoints, on a spatial box of fixed length the expected count with
\(b\le b_{\max},\ r>M,\ l>\eta\) is at most
\(C n U_{\rm ren}([0,b_{\max}T])\bar G(\eta T)\bar F(Ma_n)\), hence
\(O_{b_{\max},\eta}(M^{-\alpha})\) in upper limit. Exchanging the roles of
the moving thresholds gives \(O_{b_{\max},\epsilon}(M^{-\beta})\) for
\(b\le b_{\max},\ r>\epsilon,\ l>M\). The limiting Poisson intensity has
the same vanishing tails. On a compact continuity band, choose
disjoint small neighborhoods of the finite limiting atoms, also
with null boundaries. The integer counts there and on their
complement eventually agree on a vague convergence representation.
Shrinking the neighborhoods matches all coordinates and counts.
Removing the two upper cutoffs by the preceding bounds proves the
claimed finite-list convergence.

For fixed lower lifetime $\eta$, omitted small heights have expected
total mass in a bounded box at most
$C n U_{\rm ren}([0,b_{\max}T])\mathbb P(W\ge\eta T)
\mathbb E[R{\bf1}_{R\le \epsilon a_n}]/a_n$.
The renewal factor preceding the height expectation, apart from $n$,
is bounded. Integration of $\bar F$ up to $\epsilon a_n$ gives
upper limit $C_\eta\epsilon^{1-\alpha}$ by Karamata for fixed
$\epsilon$. For the Poisson cloud the height factor is
$\int_0^\epsilon r\nu_\alpha(dr)
=\alpha\epsilon^{1-\alpha}/(1-\alpha)$, multiplied by the
finite spatial and birth--lifetime intensity on this band.

At a fixed snapshot the marks are iid conditional on the schedules,
so the expected number of marks above $M$ is at most $C n\bar F(Ma_n)$
and the expected mass below $\epsilon$ is at most
$Cn\mathbb E[R\mathbf1_{R\le\epsilon a_n}]/a_n$.
Their successive upper limits are bounded by $CM^{-\alpha}$ and
$C\epsilon^{1-\alpha}$, respectively.
\end{proof}

A switch can occur while the dual is holding at a grid cut. To
identify the resulting chain, measure the holding requirement in
Brownian local time. Its exponential threshold allows the physical
jump rate to change before the next grid visit.

\hypertarget{nt:S:235}{}\label{nt:S:235}\begin{lemma}[Normalization and embedding]\label{lem:sembed}
On a reversed finite window, putting weight $R_i/(2a_n)$ on
the grid cut $(i+1/2)/n$ against Brownian local time gives a chain
with rate $T_n/R_i$ to each neighbor in elapsed macroscopic time.
\end{lemma}
\begin{proof}
Let $q$ denote Brownian operational time. For Brownian motion starting at zero let $\sigma$ be its first exit
from $(-\Delta,\Delta)$, where $\Delta>0$ is the mesh. The bounded piecewise affine function with values one
at the endpoints, slope jump $2\lambda f(0)$ at zero and symmetry
has $f(0)=(1+\lambda\Delta)^{-1}$. It\^o--Tanaka for
$e^{-\lambda L_{q\wedge\sigma}^0} f(B_{q\wedge\sigma})$ gives this
as the Laplace transform of $L_\sigma^0$, by bounded stopping and
$\sigma<\infty$ a.s. Reflection gives independent fair exit sign
conditional on the local time. 

\hypertarget{nt:S:250}{}\label{nt:S:250}At each neighboring grid hit apply strong Markov with \(\Delta=1/n\).
Thus the local-time threshold has mean $\Delta$. Before the next neighboring cut is hit, the starting cut is the
only grid point that can accumulate local time. Let \(v_0\) be
its elapsed macroscopic arrival time and let \(R_i(\tau)\) be the
forward right-continuous microscopic resistance. Fix forward ages
$0\le s<t$, put $H=t-s$, and orient the elapsed coordinate $v$ so
that its forward age is $t-v$ for $0\le v\le H$. In elapsed time use
\[
 \mathcal R_i(v)=
 \begin{cases}
 R_i((T_n(t-v))-),&0\le v<H,\\
 R_i(sT_n),&v\ge H .
 \end{cases}
\]
Here the minus sign denotes the forward left limit, which gives the
right-continuous rate under reversal. The value beyond the terminal
level is frozen at the forward right-continuous snapshot. The
physical clock multiplies local time by \(\mathcal R_i(v)/(2a_n)\).
The local-time demand for holding until \(v\ge v_0\) is therefore
\(\int_{v_0}^v 2a_n/\mathcal R_i(y)\,dy\). The threshold is an
exponential of mean \(\Delta=1/n\), so the conditional holding survival is
\[
 \exp\!\left[-\int_{v_0}^v\frac{2T_n}{\mathcal R_i(y)}\,dy\right].
\]
The independent fair exit sign gives rate \(T_n/\mathcal R_i(v)\)
to each neighbor. After an intermediate switch, the remaining
exponential threshold conditional on survival is again memoryless.

Taking the right inverse of the possibly flat grid clock selects the
new grid site at a jump. A change of rates at isolated calendar times
leaves the integrated hazard unchanged. The snapshot used for the
whole frozen continuation is the one specified above, including when
a microscopic renewal occurs exactly at the terminal age. Total
rate at most \(2T_n\) bounds the jump count on compact scaled
windows by a Poisson proposal count.
\end{proof}

\subsection*{Remark on the static traversal scale}
\phantomsection\label{rem:static-scale}
The scale also has a static interpretation. For $x>0$, the tail
assumption gives $n\mathbb P(R>x a_n)\to x^{-\alpha}$. Thus the
largest resistance among $n$ edges has order $a_n$, regularly
varying with exponent $1/\alpha$. The sum has the same scale:
the chance of any resistance exceeding $K a_n$ is at most
$n\mathbb P(R>K a_n)$, while integration of the truncated tail gives
\[
 \frac{n}{K a_n}\mathbb E[R{\bf1}_{R\le K a_n}]
 \le \frac{n}{K a_n}\int_0^{K a_n}\mathbb P(R>u)\,du,\qquad
 \frac{n}{K a_n}\int_0^{K a_n}\mathbb P(R>u)\,du
 \longrightarrow \frac{K^{-\alpha}}{1-\alpha}.
\]
Here Karamata's integral theorem applies since $-\alpha>-1$.
For the lower tail,
$\mathbb P(\max_{i\le n}R_i\le x a_n)\to\exp(-x^{-\alpha})$ for
independent copies $R_i$. Markov's inequality on the event
that all resistances are at most $K a_n$ gives an upper tail with
limit superior at most $K^{-\alpha}[1+(1-\alpha)^{-1}]$. The sum
dominates the maximum, which gives the lower-tail bound as $x\downarrow0$.

\hypertarget{nt:S:static-hit}{}\label{nt:S:static-hit}In a static interval of $n$ edges, the two mean passage times between
the endpoints add to $(n+1)\sum_{i=0}^{n-1}R_i$. Indeed with reflection
at the left endpoint and absorption at $n$, the difference of the
mean hitting times $t^{\rm hit}_i$ and $t^{\rm hit}_{i+1}$ is $(i+1)R_i$.
The current $J_i=(t^{\rm hit}_i-t^{\rm hit}_{i+1})/R_i$ satisfies $J_0=1$ and
$J_i-J_{i-1}=1$ by the first-step equation at each interior vertex.
Summing the differences with $t^{\rm hit}_n=0$ gives the left-to-right
mean. Reversing the interval gives the weights $n-i$ for the other
mean. Thus the sum of the two means is
$(n+1)\sum_{i=0}^{n-1}R_i$. In probability its characteristic scale
is $T_n=n a_n$. This derivation concerns the static interval.

\section{Transport and path geometry under ordinary renewal}
\label{sec:walkgeometry}

\hypertarget{nt:S:290}{}\label{nt:S:290}Write $\xi$ for a realization of the environment and $p^\xi_{s,t}(x,y)$ for the transition kernel from $x$ at $s$ to $y$ at $t$ in that history. All expectations below include the medium unless
conditioned otherwise. Let $p^{\rm frz}_{h}(0,0)$ denote the return
probability in a fixed, time-independent iid sample of the resistance
field. Its expectation is denoted $r_{\rm frz}(h)$. Put $\gamma=\alpha/(1+\alpha)$.

A product of symmetric time-dependent propagators need not be
symmetric. Its normalized Schatten norms on a finite cycle can
nevertheless be bounded in terms of individual static snapshots.
We then estimate the low eigenvalues of a static chain by cutting it
into segments with bounded resistance.

\hypertarget{nt:S:301}{}\label{nt:S:301}\begin{theorem}[An age-uniform local bound]\label{th:tracebound}
For deterministic $b\ge0$, $h>0$, let
$\mathcal I^\xi_{b,h}(z)=\mathbb P(X_{b+h}-X_b=z\mid\xi)$. Then
\begin{align}
 \sup_{z\in\mathbb Z}\mathbb E \mathcal I^\xi_{b,h}(z)&\le r_{\rm frz}(h),
 &\mathbb E\sum_z \mathcal I^\xi_{b,h}(z)^2&\le r_{\rm frz}(2h).
 \label{eq:tracebound}
\end{align}
There is a constant $C$ depending on the resistance law and scale
convention such that $r_{\rm frz}(h)\le C/k(h)$ for all large $h$. At each deterministic sampling time the proof uses the iid snapshot marginal.
\end{theorem}
\begin{proof}
First restart at zero at time $b$. On the cycle of $N$ sites use\hypertarget{nt:S:exact-26}{}\label{nt:S:exact-26} $N$
independent edge histories with the given law. Set
$\tau_N(A)=N^{-1}\operatorname{Tr}(A)$ and
$\|A\|_{r,N}=\tau_N(|A|^r)^{1/r}$. Approximate the kernel over the
window by the ordered product $K_{{\rm cyc},m}$\hypertarget{nt:S:exact-27}{}\label{nt:S:exact-27} of the matrices
$\exp(-h A_j/m)$ at the left endpoints of $m$ equal pieces, where
$-A_j$ is the instantaneous generator. With the window and cycle
fixed there are finitely many switches almost surely, since iid positive
interarrivals have divergent partial sums. Thus the product converges
in norm to the exact kernel. Indeed the approximated generator differs
only in mesh cells containing switches, has norm at most four, and
the variation-of-constants formula bounds the error by the integral
of the norm difference, since all the propagators are contractions.

\hypertarget{nt:S:327}{}\label{nt:S:327}The following estimate does not require independent snapshots.
The finite-matrix Schatten product inequality \cite{Bhatia}
$\|AB\|_{r,N}\le\|A\|_{p_1,N}\|B\|_{p_2,N}$ for
$1/r=1/p_1+1/p_2$ gives, for $r=1,2$,
\[
  \|K_{{\rm cyc},m}\|_{r,N}^{r}\le
  \prod_{j=1}^m\{\tau_N(\exp(-rhA_j))\}^{1/m}.
\]
For the symmetric matrix $A_j$, the spectral theorem gives
\[
  \|\exp(-h A_j/m)\|_{mr,N}^{r}
      =\tau_N(\exp(-rh A_j))^{1/m}.
\]
Using exponent $mr$ for each of the $m$ factors cancels the normalization
powers. The product on the right is at most
the arithmetic mean of its factors. At each deterministic time $A_j$
has the static iid distribution. All the norms on the left are at
most one. Bounded convergence yields the bound for the exact kernel
$K_{\rm cyc}$,
\[
  \mathbb E\|K_{\rm cyc}\|_{r,N}^r\le \mathbb E\tau_N(\exp(-rhA_1)).
\] 

\hypertarget{nt:S:350}{}\label{nt:S:350}If \(S_z\) is the cyclic shift with the orientation that extracts
the \(z\)-th diagonal, trace duality against this unitary matrix and
the definition of Hilbert--Schmidt norm give
\begin{align*}
 N^{-1}\sum_x K_{\rm cyc}(x,x+z)&=\tau_N(K_{\rm cyc} S_z)
       \le\|K_{\rm cyc}\|_{1,N},\\
 N^{-1}\sum_{x,y}K_{\rm cyc}(x,y)^2&=\|K_{\rm cyc}\|_{2,N}^2 .
\end{align*}
Rotation invariance turns the annealed left sides into the
displacement probability from zero and the two-walk collision
probability from zero, respectively. The right sides are bounded in
expectation by the static returns at \(h\) and \(2h\).

To remove the cycle, couple the environments and walk proposals on
the central interval of radius $\lfloor N/4\rfloor$. Exiting it by
time $h$ requires at least $\lfloor N/4\rfloor$ proposals from a
rate-two Poisson process. Its probability tends to zero, including
for two independent walks given the same medium. The sum of squares
is their endpoint collision probability, which gives the limit in the
second inequality as well.

\hypertarget{nt:S:371}{}\label{nt:S:371}For a walk already run up to $b$, define $\theta_x$ by viewing the
environment from $x$. Symmetry of the instantaneous generators gives
column sums one. On the line this follows by reversing the sequence of
time-inhomogeneous generators, or by the cycle coupling above and the
Poisson bound for paths arriving from outside a finite interval.
Consequently every bounded measurable $F$ of the entire environmental
history satisfies
\[
 \mathbb E F(\theta_{X_b}\xi)
 =\sum_x\mathbb E\{p^\xi_{0,b}(-x,0)F(\xi)\}
 =\mathbb E F(\xi).
\]
Here spatial translation and then the column sum give the two
equalities. Apply the shift identity to the bounded restart probability in the
medium translated to $X_b$. The Markov property in the fixed history
then gives the first comparison in \eqref{eq:tracebound}. For the second, write
$\mathcal I^\xi_{b,h}$ as the mixture of the restarted increment vectors at
the possible positions $X_b$ with weights $p^\xi_{0,b}(0,x)$.
Convexity of the squared $\ell^2$ norm, followed by the shift identity,
gives the same upper bound as for a restarted walker.

\hypertarget{nt:S:392}{}\label{nt:S:392}We prove the required static trace bound. For a spectral cutoff $\lambda_{\rm eig}\ge0$, let $F_N(\lambda_{\rm eig})$ be the
expected fraction of eigenvalues of the nonnegative static cycle
generator at most $\lambda_{\rm eig}$. Given an integer $m\ge1$, first cut the
cycle into paths of at most $m$ vertices; this takes at most
$\lceil N/m\rceil$ components. Within each path, traverse the edges
from the left. Remove the edge which would cause accumulated resistance
to reach or exceed $a_m$, and restart accumulation after this edge.
Assign a resistance cut to the traversed segment including the edge just removed.
Its sum of $R_i\wedge a_m$ is at least $a_m$: prior edges each had
resistance below $a_m$, and the last contributes either its whole
resistance or $a_m$. These segments are disjoint.
Every resulting component has at most $m$ vertices and internal
resistance sum at most $a_m$. On a component of size $s$, subtracting
the average of a function $f$ and applying weighted Cauchy--Schwarz
gives
\[
 \sum_x(f(x)-\bar f)^2
 \le s(\max f-\min f)^2
 \le m a_m\sum_{i\ {\rm internal}} R_i^{-1}(\nabla f(i))^2.
\]

Only the constant eigenvector on each component can have eigenvalue
strictly below \(1/(ma_m)=1/T_m\). The graph after deletions has
smaller quadratic form, hence more eigenvalues below a given
threshold by min--max. The number of extra components created by the
resistance cuts is at most \(a_m^{-1}\sum_i(R_i\wedge a_m)\), because
the assigned segments are disjoint. Taking expectations and dividing by \(N\)
therefore gives, for \(\lambda_{\rm eig}<1/T_m\),
\[
 F_N(\lambda_{\rm eig})\le N^{-1}+m^{-1}+
       a_m^{-1}\mathbb E(R\wedge a_m)\le N^{-1}+C/m.
\]
Here \(\mathbb E(R\wedge a)=\int_0^a\bar F(v)\,dv
\sim a\bar F(a)/(1-\alpha)\) and \(m\bar F(a_m)\to1\).
Take \(m=k(1/(2\lambda_{\rm eig}))\) for small \(\lambda_{\rm eig}\); this choice enforces the
strict spectral inequality. Regular variation of \(k\) then yields
\(\limsup_N F_N(\lambda_{\rm eig})\le C/k(1/\lambda_{\rm eig})\).

Integration of the eigenvalue distribution, the cycle coupling, and
reverse Fatou for functions bounded by $e^{-v}$ give
\[
 r_{\rm frz}(h)=\lim_N\int_0^\infty e^{-v}F_N(v/h)\,dv
 \le\int_0^\infty e^{-v}\limsup_N F_N(v/h)\,dv .
\]
For $v\le1$ use monotonicity of $k$. For $1<v\le h/u_0$,
Potter's bound gives $k(h)/k(h/v)\le C v^{\gamma+\varepsilon_{\rm tail}}$ for
fixed large $u_0$ and any fixed $\varepsilon_{\rm tail}>0$. The remaining
exponential tail is $o(1/k(h))$. This proves the estimate.
\end{proof}

At an age at least as large as the observation window, a positive
fraction of disjoint blocks contain a persistent barrier. Reflection
controls the chance of traversing each such block, even after a
random arrival time. Dyadic subdivision extends this bound to the
initial window where persistence over its whole length can fail.

\hypertarget{nt:S:448}{}\label{nt:S:448}\begin{theorem}[Displacement on renewal windows]\label{th:walkmom}
In the ordinary renewal model, for every $p>0$ there exist positive
$c_p,C_p$ and $h_0$ such that, uniformly in $b\ge0$ and $h\ge h_0$,
\[
 c_p k(h)\le
 (\mathbb E |X_{b+h}-X_b|^p)^{1/p}
 \le \left(\mathbb E\sup_{0\le u\le h}|X_{b+u}-X_b|^p\right)^{1/p}
 \le C_p k(h).
\]
The constants $c_p,C_p,h_0$ may depend on both microscopic laws,
the scale convention and $p$. For $b\ge h$ the maximum divided by $k(h)$ has an exponential upper
tail with constants uniform in $b,h$. The paths $X_{T_n\cdot}/n$ are
$C$-tight on the local Skorokhod space. Every continuous subsequential
limit $Z^*$ satisfies\hypertarget{nt:S:exact-28}{}\label{nt:S:exact-28}, for deterministic $0\le s<t$,
\begin{align}
 \|\mathcal L(Z^*_t-Z^*_s)/dx\|_\infty
       &\le C(t-s)^{-\gamma},\label{eq:limitdensity}\\
 \mathbb E |Z^*_t-Z^*_s|^p
       &\le C_p^p |t-s|^{\gamma p} .\label{eq:limitmoment}
\end{align}
Here the first expression denotes the essential supremum of the
Lebesgue density. In particular the paths almost surely vary on every
nonempty open time interval.
\end{theorem}
\begin{proof}
First suppose $b\ge h$. The probability of no renewal during
$(b,b+h]$ is at least that for $(b,2b]$, which converges to the strictly
positive Dynkin--Lamperti persistence probability $p_{\rm cov}(1,2)$.
Write $m=k(h)$, so $h/(m a_m)\to1$. Partition the positive half-line
into blocks of $3m$ edges. A block is good if its middle $m$ edges
include an edge with resistance exceeding $K a_m$\hypertarget{nt:S:exact-29}{}\label{nt:S:exact-29} throughout the
window. A sufficient event at each of those edges is no renewal during the chosen window and
a mark above the threshold at $b$. That mark is independent of the
schedule, and $m\mathbb P(R>K a_m)\to K^{-\alpha}$. For fixed
$K=8$ the independent block indicators for this sufficient event
therefore have probabilities bounded below by a positive constant
for all large $h$, uniformly in $b\ge h$.

We give the conditional crossing estimate. From a first hit of the
left block boundary, translate that boundary to zero, and let the
selected persistent edge join $j$ to $j+1$, with $j\ge m$.
Reflect at zero by suppressing left exits. The resulting nearest-neighbor
walk dominates the original until passage of $j$, by using the same
arrows at equal sites and preserving order everywhere else.

Suppress also the crossing from $j$ to $j+1$ in the reflected path
until its first such attempted jump. On $\{0,\ldots,j\}$ the doubly
reflected path started at zero lies below a path started from the
uniform distribution under the same ordered coupling. Uniform measure
is preserved by each symmetric generator, even with time dependence.
Apply this ordered coupling conditional on a specified entrance
time and the fixed environment. The upper path starts afresh from
uniform measure, which is invariant on the doubly reflected segment.
At any time its probability of being at the top site is $1/(j+1)$.
Since this is an increasing event, the lower path from zero has
at most that probability. Give the suppressed right arrows at $j$
their original intensity, independently of the reflected path.
The probability of at least one attempted exit is bounded by the
expected integrated intensity
$h/((j+1)K a_m)\le1/2$. Up to its first attempted exit the
one-sided reflected path and the doubly reflected path agree.
Conditioning on the entire environment makes
this bound valid at any entrance time in the window by the strong
Markov property of the walk with its time coordinate.

\hypertarget{nt:S:513}{}\label{nt:S:513}For a restarted walker at zero, reaching the end of $l$ successive
blocks requires traversing every good one. Conditional on the medium,
iterate the crossing estimate at the successive entrance times, giving
the bound $2^{-G}$ for $G$ good blocks. Averaging independent indicators
with success probabilities at least $d>0$ gives $(1-d/2)^l$.
Reflection about zero maps each negative block to a positive block
and preserves the law of all edge histories. The annealed left-tail
bound thus equals the right-tail bound. Combining these two tail bounds with the history-shift
identity of Theorem~\ref{th:tracebound} proves the claimed exponential
upper tail for the actual walk. More explicitly, conditional on the present site and the
entire environment, the future increment functional has the restarted law
in the shifted environment. The shift identity averages this same bounded
path functional for a deterministic restart; truncation handles its powers.

For a walk started at age zero, subdivide \([0,h]\) into pieces
\([h/2^{j+1},h/2^j]\) down to a fixed microscopic length. Each
left endpoint equals the piece length, so the just-proved estimate
and the history shift bound the piece excursion, from its actual
starting position, in \(L^p\) by \(C_p k(h/2^{j+1})\). The residual
initial interval has bounded moments by Poisson domination. For
\(p\ge1\) apply Minkowski to the sum of excursions. Since
\(k(v/2)/k(v)\to2^{-\gamma}<1\), choose \(v_0\) and \(r<1\) such
that this ratio is at most \(r\) for \(v\ge v_0\). The geometric
sum is at most \(C_p k(h)\). This avoids requiring a
uniform-in-\(j\) asymptotic equivalence along the subdivision.

For $b<h$ the window excursion is at most
$2\sup_{v\le 2h}|X_v|$. For $p<1$ Jensen's inequality gives the
upper estimate from $p=1$. By Theorem~\ref{th:tracebound},
the probability of $|X_{b+h}-X_b|\le\eta k(h)$ is at most
$(2\eta k(h)+1)C/k(h)$; fixing small $\eta$ proves every lower bound.

Cover $[0,H]$ by consecutive intervals of length $\delta$ and their
unions with the next interval. Markov's inequality and the excursion
bound on the doubled intervals give a limiting upper bound
$C_{p,H}\varepsilon^{-p}\delta^{\gamma p-1}$ for oscillations over
distances at most $\delta$ to exceed $\varepsilon$. Here
$k(2\delta T_n)/n\to(2\delta)^\gamma$, and twice the excursion
bounds the oscillation on one doubled interval. Choose $p>1/\gamma$.
This modulus estimate gives tightness and continuity of every limit.

On any convergent subsequence the limit is continuous, so the
pair of evaluations at deterministic \(s,t\) converges. Applying
the moment estimate first to bounded truncations and using
\(k((t-s)T_n)/n\to(t-s)^\gamma\) gives
\eqref{eq:limitmoment}. If \(O\) is an open interval of length
\(L\), its count of lattice sites is at most \(nL+1\). Thus
Portmanteau and \eqref{eq:tracebound} give
\[
 \mathbb P(Z^*_t-Z^*_s\in O)
 \le\liminf_n\mathbb P((X_{T_nt}-X_{T_ns})/n\in O)
 \le C L(t-s)^{-\gamma}.
\]
Countable open interval covers give \eqref{eq:limitdensity}. In
particular distinct rational times have distinct values almost
surely, simultaneously over this countable collection. Every open
time interval contains such a pair.
\end{proof}

The increment moments give local H\"older regularity and thus covers
for the image and graph. The matching lower bounds use the density
estimate twice: near zero it controls inverse energies, and along the
time diagonal it controls the second moment of occupation density.

\hypertarget{nt:S:577}{}\label{nt:S:577}\begin{theorem}[Geometry shared by all subsequential limits]\label{th:geometry}
Let $Z^*$ be any subsequential annealed limit in
Theorem~\ref{th:walkmom}. For each fixed nonempty deterministic Borel
set $E$ in a bounded time interval, write $d_E=\dim_{\rm H} E$. Almost surely,
\begin{align}
 \dim_{\rm H}Z^*(E)&=\min\{1,d_E/\gamma\},\nonumber\\
 \dim_{\rm H}\{(t,Z^*_t):t\in E\}
   &=\min\{d_E/\gamma,d_E+1-\gamma\}.\label{eq:dimensions}
\end{align}
In particular the graph dimension on every nondegenerate interval
is $2-\gamma$, simultaneously almost surely. On each deterministic
time interval $I_{\rm time}$ of finite length, the occupation measure
$\int_{I_{\rm time}}\delta_{Z^*_t}\,dt$ has an $L^2(\mathbb R)$ density $L_{I_{\rm time}}$ and
$\mathbb E\|L_{I_{\rm time}}\|_2^2\le C |I_{\rm time}|^{2-\gamma}$.
\end{theorem}
\begin{proof}
For $0<\eta<\gamma$ choose $p>1/(\gamma-\eta)$. Then
$\gamma p>1$ and the Kolmogorov criterion applied to
\eqref{eq:limitmoment} gives a locally $\eta$-H\"older modification.
Both the modification and $Z^*$ are continuous and agree at every rational time
simultaneously almost surely, hence they are indistinguishable. For a countable sequence
$\eta\uparrow\gamma$ this holds simultaneously. Covers of $E$ by
intervals of small lengths $u$ yield image intervals and graph
rectangles of diameter at most $C u^\eta$. Each rectangle of width
$u$ and height at most $C u^\eta$ also admits a cover by at most
$C'(1+u^{\eta-1})$ squares of side $u$. More precisely, if $u_i$ are covering interval lengths, the
$\vartheta$-dimensional image cost is at most
$C\sum_i u_i^{\eta\vartheta}$, which can be made arbitrarily small
for $\eta\vartheta>d_E$. Using squares for the graph instead gives
cost at most $C'\sum_i(u_i^\vartheta+u_i^{\vartheta+\eta-1})$,
which tends to zero along covers when $\vartheta+\eta-1>d_E$.
The diameter bound supplies the first graph exponent as well.
Taking $\eta\uparrow\gamma$ gives both upper bounds.

For \(h=|t-s|>0\) and \(0<\vartheta<1\), split at \(|x|=h^\gamma\)
in the inverse-moment integral. The density bound
\eqref{eq:limitdensity} on the inner interval and the supremum of
the integrand outside give
\[
 \mathbb E|Z^*_t-Z^*_s|^{-\vartheta}
 \le 2C h^{-\gamma}\int_0^{h^\gamma}x^{-\vartheta}\,dx+h^{-\gamma \vartheta}
 \le C_\vartheta h^{-\gamma \vartheta}.
\]
The graph distance is at least the spatial distance. For \(1<\vartheta<2\)
use both coordinates instead, obtaining
\[
 \mathbb E[(h^2+|Z^*_t-Z^*_s|^2)^{-\vartheta/2}]
 \le C h^{-\gamma}\int_{\mathbb R}(h^2+x^2)^{-\vartheta/2}dx
 =C_\vartheta h^{1-\gamma-\vartheta}.
\]
In the last integral put $x=hy$. Its remaining factor
$\int_{\mathbb R}(1+y^2)^{-\vartheta/2}dy$ is finite because $\vartheta>1$.

\hypertarget{nt:S:630}{}\label{nt:S:630}The energy criterion for bounded Borel sets \cite{MatSets} supplies
a deterministic probability on \(E\) with finite \(\sigma_E\)-energy whenever
\(0<\sigma_E<d_E\). A nonzero measure of finite \(\vartheta\)-energy gives its carrier
Hausdorff dimension at least \(\vartheta\). For \(0<\vartheta<\min(1,d_E/\gamma)\)
use \(\sigma_E=\gamma \vartheta\) in the first bound. Tonelli for the random image
of the time measure gives finite expected \(\vartheta\)-energy, hence finite
energy almost surely, both in space and on the graph.

If $d_E>\gamma$, take also
$1<\vartheta<d_E+1-\gamma$ and use a measure of finite $(\vartheta+\gamma-1)$-energy
for the second graph bound. A countable sequence of exponents gives
the lower bounds, including $d_E=\gamma$ by approach from below.
The case $d_E=0$ follows from the upper bounds. Taking rational
subintervals and using monotonicity gives the simultaneous assertion
for all intervals.

\hypertarget{nt:S:646}{}\label{nt:S:646}For a nonnegative smooth compactly supported probability density
$\varphi_{\varepsilon_{\rm sm}}$ forming an approximate identity, put
$M=\int_{I_{\rm time}}\delta_{Z^*_t}\,dt$. By Tonelli and
\eqref{eq:limitdensity}, with $\check\varphi_{\varepsilon_{\rm sm}}(x)=
\varphi_{\varepsilon_{\rm sm}}(-x)$,
\[
 \mathbb E\|M*\varphi_{\varepsilon_{\rm sm}}\|_2^2
 =\int_{I_{\rm time}^2}\mathbb E[(\varphi_{\varepsilon_{\rm sm}}*
       \check\varphi_{\varepsilon_{\rm sm}})(Z^*_t-Z^*_s)]\,ds\,dt
 \le C\int_{I_{\rm time}^2}|t-s|^{-\gamma}\,ds\,dt .
\]

For each path the convolutions converge vaguely to $M$.
The squared $L^2$ norm, taken to be infinite for measures without
an $L^2$ density, is lower semicontinuous under vague convergence:
its variational formula is
$\sup_{g\in C_c(\mathbb R)}(2\int g\,dM-\int g^2\,dx)$.
For a density $g_0\in L^2$ this identity follows by completing the
square and approximating $g_0$ in $L^2$ by compact continuous tests.
Conversely, if the supremum is a finite number $K$, replace each test
$g$ by $vg$ and maximize in real $v$. This gives
$|\int g\,dM|\le\sqrt K\|g\|_2$. Riesz representation in $L^2$
then gives an $L^2$ density for $M$, by equality on compact continuous
tests. The supremum of vague-continuous functionals is lower
semicontinuous. Applying Fatou and evaluating the remaining integral gives
\[
 \int_{I_{\rm time}^2}|t-s|^{-\gamma}\,ds\,dt=
 \frac{2|I_{\rm time}|^{2-\gamma}}{(1-\gamma)(2-\gamma)} .
\]
\end{proof}

The conditional increment law is a random measure. To control its
limiting density one needs a second-moment bound on this measure
itself. Spreading each lattice atom over its cell converts the
two-walk collision bound into precisely the required squared norm.

\hypertarget{nt:S:682}{}\label{nt:S:682}\begin{theorem}[Conditional increment regularity]\label{th:conditionalgeometry}
Set $\Pi_n=\mathcal L(X_{T_n\cdot}/n\mid\xi)$, with the weak
topology on probabilities on local $J_1$ path space. The laws of
$\Pi_n$ are tight. If $\Pi_n$ converges along a subsequence in
distribution to a random probability $\Pi$, then $\Pi$ is supported
on continuous paths almost surely. For any fixed $0\le s<t$ its
increment marginal has a Lebesgue density $g^\Pi_{s,t}$ almost surely
and
\[
 \mathbb E\int_{\mathbb R} (g^\Pi_{s,t})^2\,dx\le C(t-s)^{-\gamma}.
\]
\end{theorem}
\begin{proof}
By tightness of the annealed laws choose for each $j\ge1$ a compact
path set $K_j$\hypertarget{nt:S:exact-30}{}\label{nt:S:exact-30} with
$\sup_n\mathbb E\Pi_n(K_j^c)\le\epsilon\,2^{-2j}$. Markov's
inequality and summation show that with probability at least
$1-\epsilon$ all the inequalities $\Pi_n(K_j^c)\le 2^{-j}$ hold.
The measures satisfying these inequalities form a tight closed set,
hence a compact set, by Prokhorov's theorem. 

The barycentre of
any subsequential $\Pi$ is the annealed subsequential limit
(test against bounded continuous functions), and so is supported
on the continuous paths. Therefore $\Pi$ has this support almost
surely as well.

For fixed $s,t$, the increment pushforwards converge in distribution
as random probabilities: the pushforward map is continuous at every
probability charging only paths continuous at $s,t$, by the mapping
theorem. 

\hypertarget{nt:S:714}{}\label{nt:S:714}Replace each atom of the row increment measure by uniform measure
on the adjacent interval of width \(1/n\) to its right, with the
same mass. This moves the random measure by at most \(1/n\) in
bounded Lipschitz distance. If \(g_n\) is its density, then
\[
 \mathbb E\|g_n\|_2^2
 =n\,\mathbb E\sum_{z\in\mathbb Z}\mathcal I^\xi_{T_ns,T_n(t-s)}(z)^2
 \le n r_{\rm frz}(2(t-s)T_n).
\]
Indeed Theorem~\ref{th:tracebound} bounds the right side by
$Cn/k(2(t-s)T_n)$. At fixed $s<t$ the inverse-scale limit is
$(2(t-s))^{-\gamma}$ after division of $n$ by this inverse. Apply Portmanteau to the nonnegative lower
semicontinuous squared-density functional from
Theorem~\ref{th:geometry}, with value infinity off \(L^2\). Its
finite limiting expectation gives both absolute continuity almost
surely and the stated norm bound.
\end{proof}

A lifetime edit can remove an edge that merely stays unchanged on a
very short observation window. We select a barrier persisting on a
longer interval containing the window, so its lifetime also passes
the cut.

\hypertarget{nt:S:737}{}\label{nt:S:737}\begin{lemma}[Uniformity for lifetime edits and late restarts]\label{lem:seditmom}
Fix a scaled restart age $a_{\rm start}>0$, and consider cuts $\delta<a_{\rm start}/16$.
For fixed $a_{\rm start}\le b<b+h$, after rescaling by $n$, the upper limit of
the $p$th moment of the maximal excursion on $[b,b+h]$ is at most
$C_p h^{p\gamma}$ uniformly in the cut. Here the edited walk starts at zero at age $a_{\rm start}$ and the increments on subsequent pieces use its actual position
at their starting time. The bound also holds for an unedited
deterministic late restart, with these ages measured from the new
starting time, including $b=0$.
\end{lemma}
\begin{proof}
Let \(b,h\) in this proof denote scaled age and duration. For
\(h\le b\) set \(m=k(hT_n)\). In the slab of
Theorem~\ref{th:walkmom}, require no renewal on
\((bT_n/3,3bT_n]\) and a mark greater than \(8a_m\) at \(bT_n\).
By Lemma~\ref{lem:scloud}, applied to the fixed relative window, the persistence tends to
\(p_{\rm cov}(1,9)>0\) as \(bT_n\to\infty\). This single lower bound
holds uniformly for \(bT_n\) above a fixed threshold. The selected
interval covers the whole closed test window \([b,b+h]\) and has
scaled length at least \(8b/3>\delta\), since \(b\ge a_{\rm start}\). Its
height is independent of that schedule event. On the selected edge
the edit keeps its resistance larger than $8a_m$, while reflection at
the block endpoints still preserves uniform measure because the
edited directional rates agree across each edge.
The suppressed-arrow calculation in Theorem~\ref{th:walkmom}
therefore gives a crossing probability at most $1/2$. The column-sum shift identity also applies to their
translation-invariant environment, including the use of the whole
wait to decide each deletion.

In a window starting at $b$ with
$h>b$ subdivide into intervals
$[b+2^{-j-1}h,b+2^{-j}h]$, $j\ge0$. Each left endpoint is at least
its length and at least $a_{\rm start}$, so the persistent-edge construction on $(b'T_n/3,3b'T_n]$
with $b'$ the left endpoint of this piece applies,
also when the walker starts the piece with a random position by the
column-sum shift identity. Stop subdivision once the physical length
is bounded by a fixed microscopic constant and use rate-two proposals
on the remaining initial piece. Choose $v_0$ so $k(v/2)/k(v)$ is
bounded away from one for $v\ge v_0$. Minkowski for $p\ge1$ then
sums the finite geometric series to $C_p k(hT_n)$ plus a bounded
constant, independently of $a_{\rm start},b,\delta$. Jensen covers $p<1$.
For a late restart all uncut estimates apply with the deterministic
age shifted by $B_n/T_n$. Compact physical windows at that restart
eventually have left age at least their maximal duration. This yields
the asserted bounds since $k(hT_n)/n\to h^\gamma$.
Applying a $p$th moment with $p>2$ gives uniform integrability of
squared endpoints on each fixed window. For $p>1/\gamma$, the
overlapping doubled-window union bound in Theorem~\ref{th:walkmom}
gives a vanishing modulus probability on each finite horizon.
\end{proof}

\section{An ordered comparison for the full parameter square}\label{sec:orderedcomparison}
\hypertarget{nt:S:788}{}\label{nt:S:788}This comparison applies to an arbitrary edit which increases edge rates.
Write $c$ for the original rates, $d$ for the edited rates, and assume
$0\le c_i(v)\le d_i(v)\le M$ for every edge $i$ and almost every $v$.
All expectations in this section use the common environment coupling. Here $M<\infty$ may depend on the comparison. Fix
a deterministic microscopic time window $[\tau_-,\tau_+]$. Write $P^{c_*}$ for its
quenched transition operator with rates $c_*\in\{c,d\}$, and $D_{c_*}$ for the position at
$\tau_+$ of the corresponding walk started from zero at $\tau_-$. 

\hypertarget{nt:S:796}{}\label{nt:S:796}For integer cuts
$i,j$ set
\[
 C^{c_*}(i,j)=\sum_{z\le i}P^{c_*}(z,(j,\infty)),\qquad
 C_{\rm diff}(i,j)=C^d(i,j)-C^c(i,j).
\]
The crossing masses are finite. A walk starting $m$ sites from a cut
needs at least $m$ proposals to cross, and the number of proposals is
bounded by a Poisson variable of mean $2M(\tau_+-\tau_-)$.

Changing a conductance has no fixed sign against arbitrary tests.
For the two half-line indicators, order preservation fixes the signs of
both gradients in the variation-of-constants formula. Summation over
cuts then converts this comparison into a difference of dispersions.

\hypertarget{nt:S:811}{}\label{nt:S:811}\begin{theorem}[Crossing masses and dispersion]\label{th:orderedcrossings}
For every deterministic pair of rate fields as above, $C_{\rm diff}(i,j)\ge0$ for
all $i,j$. If the joint field is invariant under spatial translations
and reflections, then
\begin{align*}
 \mathbb E C_{\rm diff}(i,j)&=\mathbb E(D_d-j+i)_+-\mathbb E(D_c-j+i)_+,\\
 \sum_{k\in\mathbb Z}\mathbb E C_{\rm diff}(0,k)&=
 \tfrac12\big(\mathbb E D_d^2-\mathbb E D_c^2\big).
\end{align*}
In particular the edited displacement dominates the original displacement
in convex order. For compactly supported $f,g\colon\mathbb R\to\mathbb R$,
with $f$ Lipschitz and $g$ of bounded variation, put
$f_n(i)=f(i/n)$, $g_n(i)=g(i/n)$, and use counting measure for the
inner product. Here $\operatorname{TV}(g)$ is the pointwise total
variation of the sampled representative. For distributional
$BV(\mathbb R)$ data one may choose the right-continuous representative.
Then
\begin{equation}\label{eq:scalarcrossing}
 \mathbb E\left|n^{-1}\langle g_n,(P^d-P^c)f_n\rangle\right|
 \le \frac{\operatorname{TV}(g)\operatorname{Lip}(f)}{2n^2}
       \big(\mathbb E D_d^2-\mathbb E D_c^2\big).
\end{equation}
\end{theorem}
\begin{proof}
On a finite reflecting interval restrict
\(h=\mathbf1_{(-\infty,i]}\), \(k=\mathbf1_{(j,\infty)}\) to its
vertices. Write \(\nabla f(x)=f(x+1)-f(x)\). Differentiating
\(P^c_{\tau_-,v}P^d_{v,\tau_+}\) in \(v\), integrating from \(\tau_-\) to \(\tau_+\),
and summing the edge forms by parts gives
\[
 \langle h,(P^d-P^c)k\rangle
 =-\int_{\tau_-}^{\tau_+}\sum_x(d_x-c_x)(v)
       \nabla[(P^c_{\tau_-,v})^* h](x)\,\nabla[P^d_{v,\tau_+}k](x)\,dv .
\]
For bounded measurable rates the propagators are absolutely
continuous in the finite matrix space and the derivative is used
almost everywhere. Along directed nearest-neighbor arrows, two
ordered copies coalesce when they meet and cannot cross, so
\(P^d_{v,\tau_+}\) preserves increasing tests. Reversing the ordered
time evolution gives the adjoint because each instantaneous
generator is symmetric. It therefore sends the decreasing test
\(h\) to a decreasing function. The two gradients have opposite
signs. Since the rate difference is nonnegative, so is the displayed
pairing.

Exhaust the line by reflecting intervals. Each
fixed-start kernel converges by coupling up to boundary hitting, and the
Poisson proposal tail uniformly dominates the summands over remote starts.
This proves the pathwise assertion.

Stationarity and summation over starting points give the
call-function identity
\[
 \mathbb E C^{c_*}(i,j)=\sum_{m\ge0}\mathbb P(D_{c_*}>j-i+m)
                  =\mathbb E(D_{c_*}-j+i)_+ .
\]
Reflection makes both displacements symmetric and centered. Thus for
integer \(k>0\), \(\mathbb E(D_{c_*}+k)_+=k+\mathbb E(D_{c_*}-k)_+\).
Subtracting the formulas for the two environments shows that the
expected crossing difference at strike \(-k\) equals that at \(k\).

For \(p\in\{0,1,\dots\}\) one has
\(p+2\sum_{k\ge1}(p-k)_+=p^2\). Apply the identity to
\(p=(D_{c_*})_+\). Counting the zero strike once and every positive
strike twice gives
\[
 \sum_{k\in\mathbb Z}\mathbb E C_{\rm diff}(0,k)
 =\mathbb E(D_d)_+^2-\mathbb E(D_c)_+^2
 =\tfrac12(\mathbb E D_d^2-\mathbb E D_c^2).
\]
Form the differences at each strike before summing. All terms on the
left are nonnegative and the sums of positive-strike calls for each
law are finite by Poisson domination. Finally call functions of
integer-valued laws are linear between integer strikes. Their
pointwise order and equal means imply convex order, by the
representation of a convex function as an affine part and an
integral of call payoffs (or by successive slope differences on
the integers).

For the test-function bound use the finite decompositions
$g_n=-\sum_i\nabla g_n(i)\mathbf1_{(-\infty,i]}$ and
$f_n=\sum_j\nabla f_n(j)\mathbf1_{(j,\infty)}$. The absolute pairing
satisfies
\[
 |\langle g_n,(P^d-P^c)f_n\rangle|
 \le\sum_{i,j}|\nabla g_n(i)|\,|\nabla f_n(j)| C_{\rm diff}(i,j).
\]
Take expectations. Bound the second gradient by $\operatorname{Lip}(f)/n$.
For each $i$, translation invariance and the dispersion identity give
$\sum_j\mathbb E C_{\rm diff}(i,j)=(\mathbb E D_d^2-\mathbb E D_c^2)/2$.
Apply $\sum_i|\nabla g_n(i)|\le\operatorname{TV}(g)$ and divide by $n$.
\end{proof}

For a different positive spacing $\Delta$, multiply both displacements by
$\Delta$, so their squared moments and their difference are multiplied
by $\Delta^2$. In particular the sign of the dispersion comparison in
main \mainref{step:gridenergy}, which compares the physical and homogeneous grid dispersions, is preserved for that grid. If the
positive-age dispersion defect tends to zero, the displayed test
pairing difference tends to zero in mean. The variation compactness
and finite testing argument of main \mainref{step:forwardkernel} then gives convergence
of the difference in local $L^1$, in probability in the specified
iterated limits. The direct dual construction there additionally
identifies its common limiting operator.

\section{Partial conditioning and late-age exit directions}
We first record conditional consequences for the original age-zero law.
In this section write $\Pi$ for the measurable conditional probability
identified in main \mainref{th:mainall}.
For each conditioning, two independent completions share exactly
the observed inputs. The variance of the conditional expectation of
a path test vanishes if their limiting clouds are independent. We check where two rare marks
could coincide, then use a persistent high barrier to show that the
full environmental conditioning retains randomness.

\begin{corollary}[Information retained by the limiting law]\label{cor:initial}
On the full open square the conditional path law converges
in probability, weakly on local $J_1$ path space, to the deterministic annealed
law of $Z$ under either of the following conditionings:
\begin{enumerate}
\item all renewal schedules and all initial resistance marks;
\item the entire array of resistance marks indexed by edge and renewal number,
averaging over the independent schedules.
\end{enumerate}
The conclusion also holds on conditioning on the initial marks alone.
Appending their rescaled spatial snapshot to main \mainref{th:mainall} gives,
in the limit, an initial stable measure independent of $(\Xi,\Pi(\Xi))$.
The full conditional law $\Pi(\Xi)$ is genuinely random.
For each deterministic $0<s<t$ there exists a bounded continuous two-time spatial test
$f\ge0$ of positive annealed mean for which
$\mathbb P\{\Pi(\Xi)f\le u\}\ge c_f u^\alpha$ for all sufficiently small $u>0$.
\end{corollary}
\begin{proof}
On a bounded box the expected number of initial intervals passing fixed
height and length cutoffs $\epsilon,\eta$ is bounded by
$C n\mathbb P(R>\epsilon a_n/2)\mathbb P(W>\eta T_n/2)\to0$.
Dropping the initial intervals therefore changes $\Xi_n$ by a quantity
tending to zero in probability in the vague topology. 

The cloud built from renewal indices $j\ge1$
is independent of the initial marks. The initial snapshot converges vaguely
to the usual positive stable measure with marked intensity
$dx\,\alpha r^{-1-\alpha}dr$: height cutoffs give Poisson convergence by
the iid Laplace product, and the omitted local mass has limiting truncated
first moment $O(\epsilon^{1-\alpha})$. The two environmental limits are
independent. Every subsequential joint limit with the conditional path law
has last coordinate $\Pi(\Xi)$ by main \mainref{th:mainall}. This proves the
joint assertion about the snapshot.

\hypertarget{nt:S:959}{}\label{nt:S:959}For either conditioning take two copies sharing exactly the specified inputs,
independent conditionally on those inputs. We show their clouds converge
to independent Poisson limits. For bounded spatial windows and any two
nonnegative compact continuous tests on the point space, take common lower
cutoffs $\epsilon,\eta$ and upper birth horizon $b_{\max}$. Set
$p_n=\mathbb P(R\ge\epsilon a_n)=O(n^{-1})$. On one edge each schedule
has at most $K=1+\lceil b_{\max}/\eta\rceil$ eligible intervals before the height
test, since their interiors are disjoint. A spatial box contains at
most $C n$ edges. In each copy the height and lifetime of its initial
gate are independent. A union bound over both copies and those edges
therefore gives at most
\[
  2 Cn\,\mathbb P(R\ge\epsilon a_n)\,\mathbb P(W\ge\eta T_n)
      \longrightarrow0 .
\]
The height factor is $O(n^{-1})$ and the lifetime factor tends to
zero. The bound allows arbitrary dependence between the two copies'
initial gates.

In case (1), given the shared schedule all subsequent marks of the two
copies are independent. The probability both contribute a tested point on
this edge is at most $K^2p_n^2$.

In case (2), indices differing in the two copies also contribute at most
$K^2p_n^2$, conditional on the independent schedules, since distinct
indices have independent marks. 

A matching renewal index uses only one rare height. For a fixed
\(j\ge1\), the eligibility probability in each schedule is
\(\mathbb P(S_j\le b_{\max}T_n)\mathbb P(W\ge\eta T_n)\) because the next
wait is independent of the preceding \(j\) waits. The schedules
in the two copies are independent in case (2), even at this same
index. The expected number of simultaneous contributions from
matching indices on one edge is therefore bounded by
\begin{align*}
 &p_n\,\mathbb P(W\ge\eta T_n)^2
          \sum_{j\ge1}\mathbb P(S_j\le b_{\max}T_n)^2\\
 &\quad\le p_n\,\mathbb P(W\ge\eta T_n)^2 U_{\rm ren}([0,b_{\max}T_n])
  \le C_{b_{\max},\eta}p_n\bar G(T_n).
\end{align*}
Lemma~\ref{lem:scloud} gives $U_{\rm ren}([0,b_{\max}T_n])=
O(1/\bar G(T_n))$ by local convergence of the scaled potential.
The strict-to-nonstrict threshold comparison preceding that lemma gives
$\mathbb P(W\ge\eta T_n)=O(\bar G(T_n))$ at this fixed $\eta>0$.

\hypertarget{nt:S:1004}{}\label{nt:S:1004}In both cases the sum of the same-edge errors over $O(n)$ edges
tends to zero. For one edge let $D_i=1-\exp(-\sum f_i)$ in copy
$i=1,2$. The joint one-edge Laplace factor is
$1-\mathbb E D_1-\mathbb E D_2+\mathbb E(D_1D_2)$, where
$\mathbb E D_i=O(1/n)$ and the product term is bounded by the
simultaneous-contribution probability. The independent edge factors
have logarithms whose summed quadratic errors are $O(1/n)$.
The limit therefore factorizes, proving independence of the two
limiting clouds. Marginal tightness gives joint tightness upon
adjoining the two full conditional measures. Each cloud-measure
marginal of any joint limit lies on the measurable graph in main \mainref{th:mainall}, so each limiting conditional path law is a measurable function of its own cloud. The two clouds are independent, hence these functions are independent.

\hypertarget{nt:S:1016}{}\label{nt:S:1016}For a bounded continuous real path test $g$ let $G_n$ be its
expectation given the shared inputs. Conditional independence of
the two completions gives
$\mathbb E G_n^2=\mathbb E[(\Pi_n^{(1)}g)(\Pi_n^{(2)}g)]$.
The first moment is the annealed test expectation. The product of the two bounded test expectations converges in law to a product of independent copies of $\Pi(\Xi)g$. Taking its expectation gives the second-moment limit. Thus the two moments converge to $m$ and $m^2$,
$m=\mathbb E g(Z)$. Conditioning on the initial marks alone also
gives convergence in $L^2$ by the tower property and conditional
Jensen in case (1). Choose a countable bounded real
convergence-determining class $g_k$ for the Polish path space,
normalized by $\|g_k\|_\infty\le1$. The weighted sum of the
test discrepancies, with weights $2^{-k}$, tends to zero in mean
by dominated convergence. Each subsequence has a further one with
convergence on every test almost surely; the determining property
gives convergence in probability in the weak topology of path measures.

\hypertarget{nt:S:1031}{}\label{nt:S:1031}Finally the increment $Z_t-Z_s$ is symmetric by reflection and has a
Lebesgue density by Theorem~\ref{th:walkmom}, so it is positive with
probability $1/2$. Choose rationals $x_-<x_+$ with
$\mathbb P(Z_s<x_-,\ Z_t>x_+)>0$, by a countable union, and a continuous
compactly supported function $0\le f\le1$ on that open subset of the
two spatial coordinates with positive mean. 

Inside $(x_-,x_+)$ choose
a closed interval of positive length at distance $d_{\rm sep}>0$ from $x_-$.
Consider the event that it contains a gate with birth in $(s/4,s/2)$,
length in $(t+1,t+2)$ and height in $(R,2R)$. Its Poisson probability is
$1-\exp(-c R^{-\alpha})$ for a constant $c>0$ depending on the fixed spatial interval, the chosen birth and lifetime bands, and the indices. It is a continuity event
for $\Xi$, including when adjoined to the conditional path law.

For a corresponding row environment, take an integer starting
position below \(nx_-\) at \(sT_n\). A path ending above \(nx_+\)
must hit the left approach to the selected edge. Reflect at the
starting position as in Theorem~\ref{th:walkmom}. The edge is at
least \(nd_{\rm sep}/2\) steps to the right for large \(n\), and its resistance
throughout the window exceeds \(Ra_n\). The suppressed-arrow
estimate on the reflected interval bounds the crossing probability
by
\[
 \frac{(t-s)T_n}{(nd_{\rm sep}/2)Ra_n}
 =\frac{2(t-s)}{d_{\rm sep}R}.
\]
This bound is uniform over all permissible starting positions. The
support of \(f\) excludes other starting positions, so integration
over the conditional position at \(sT_n\) gives the same upper
bound for the quenched expectation of \(f\).

Under the joint convergence of \(\Xi_n\) and the conditional path
law, the gate-event indicator converges together with the conditional
two-time expectation. For the indicator use the null boundary of
the fixed mark box. For the expectation use continuous bounded \(f\)
and almost-sure continuous support of the limiting conditional law.
Their product thus has a distributional limit and lies in the closed
interval \([0,2(t-s)/(d_{\rm sep}R)]\) in every sufficiently large row. Its
limit has the same bound. On the limiting gate event this product is
\(\Pi(\Xi)f\). Taking \(R=2(t-s)/(d_{\rm sep}u)\) gives the asserted positive
multiple of \(u^\alpha\) for all small \(u\). Its positive mean and
small values of positive probability imply genuine randomness.
\end{proof}

Two restart snapshots share the mark of every edge without an
intervening renewal. This determines their joint stable limit.
We pass the exit directions from the dynamic paths to frozen paths
by checking continuity of the exit sign at the limiting law, then
evaluate the frozen exit probabilities by the one-dimensional
resistance formula.

\hypertarget{nt:S:1082}{}\label{nt:S:1082}\begin{corollary}[Exit directions at two late restarts]\label{cor:latepair}
Let $B_n$ be a deterministic microscopic restart age. If $B_n/T_n\to\infty$ and $\theta>1$, run two tracers from the
origin at physical ages $B_n$ and $\theta B_n$ in the same history,
conditionally independently. Their first exit indicators at the
right of $(-n,n)$ converge jointly to two fair Bernoulli variables.
Their limiting covariance equals
\[
  C_\alpha(p_{\rm pair})=\frac{(1-\alpha)p_{\rm pair}}{4}
  \int_0^1\frac{dz}{p_{\rm pair}+(1-p_{\rm pair})(z^\alpha+(1-z)^\alpha)},\qquad
         p_{\rm pair}=p_{\rm cov}(1,\theta).
\]
At fixed $\alpha,\theta$ the covariance strictly decreases with $\beta$.
\end{corollary}
\begin{proof}
Write $\rho_{j,n}$ for the two normalized resistance snapshots,
positive atomic measures on the rescaled line, and let $p_{\rm cov}^{(n)}$ be the
one-edge persistence probability between the observations. Its limit is abbreviated to $p_{\rm pair}=p_{\rm cov}(1,\theta)$ in this proof. Then
Lemma~\ref{lem:scloud} gives $p_{\rm cov}^{(n)}\to p_{\rm pair}$. The limiting pair $(\rho_1,\rho_2)$
is a sum of independent stable random measures: the shared one has
L\'evy intensity $p_{\rm pair}\,dx\,\alpha r^{-1-\alpha}dr$, and each private
one has that intensity with $p_{\rm pair}$ replaced by $1-p_{\rm pair}$. In detail, for
nonnegative compact continuous tests $f_1,f_2$, let
$\psi_n(u)=\mathbb E e^{-uR/a_n}$. The edge with midpoint $x=(i+1/2)/n$ contributes
\[
 p_{\rm cov}^{(n)}\psi_n(f_1(x)+f_2(x))
       +(1-p_{\rm cov}^{(n)})\psi_n(f_1(x))\psi_n(f_2(x)).
\]
This follows by conditioning on whether any renewal separates the two
ages. Different edges are independent. The convergence of
$n(1-\psi_n(u))$ to $\Gamma(1-\alpha)u^\alpha$ is uniform on every
compact subset of $[0,\infty)$ by monotonicity and continuity of the
limit. Taking logarithms of the spatial product and Riemann sums
gives the Laplace functional of the claimed pair. Marginal tightness
gives joint tightness.

\hypertarget{nt:S:1117}{}\label{nt:S:1117}For each age separately, use the \emph{single-restart} part of
main \mainref{cor:late}. Its proof compares the dynamic dual clock with
the frozen dual in the same snapshot, then uses the forward
kernel transfer in main \mainref{step:forwardkernel}, which identifies the backward action on spatial tests. The one-restart comparison is established there before the paired
exit statement. All remaining inputs below are snapshot distributions
and one-dimensional exit calculations. This gives the marginal limit of the snapshot and conditional path law, \((\rho_j,\Pi^{\rm frz}(\rho_j))\)
in both the dynamic and frozen experiments. Marginal tightness
gives joint tightness. In any joint limit the two path laws equal
these specified functions of the already identified snapshot pair,
which determines the joint law. For bounded continuous path tests
\(f_1,f_2\), conditional independence of the two drivers makes the
joint test expectation the mean of
\((\Pi_{1,n}f_1)(\Pi_{2,n}f_2)\). This bounded continuous function
of the two conditional laws passes to their limit. Product tests
identify the joint path law in both experiments.

First define the exit indicator on paths which never exit to be zero.
For each fixed row the annealed chance that a restarted tracer is still
inside $(-n,n)$ without a previous exit at elapsed time $u$ is bounded
by $(2n+1)r_{\rm frz}(u)$, using the deterministic-restart estimate in the
proof of Theorem~\ref{th:tracebound}. This tends to zero as
$u\to\infty$, both dynamically and for a frozen iid snapshot.
Consequently actual exit is finite almost surely in each experiment.

\hypertarget{nt:S:1142}{}\label{nt:S:1142}\emph{Continuity of the exit sign.} For the exit map in the limit we use fixed-scale self-similarity of
the annealed static barrier path \(Z^{\rm frz}\). It follows from
the static row convergence in main \mainref{cor:late}. For \(c>0\), set \(m=\lfloor cn\rfloor\).
Then \(m/n\to c\) and \(T_m/T_n\to c^{1/\gamma}\). Writing the
static path at scale \(m\) as the path at scale \(n\) with this
deterministic spatial and temporal change gives
\((c^{-1}Z^{\rm frz}_{c^{1/\gamma}v})_{v\ge0}\stackrel{d}=Z^{\rm frz}\).
The limit is continuous, so the deterministic changes of time
are continuous under the limiting path law.

Its displacement density at time $u>0$ is bounded by
$C u^{-\gamma}$. Indeed the frozen iid environment has the same
snapshot law as in Theorem~\ref{th:tracebound}, and the trace proof
there specializes to a single time-independent generator. Hence
$\mathbb P(\sup_{v\ge0}|Z^{\rm frz}_v|\le M)\le 2MCu^{-\gamma}$ for all
$u$, and the path is unbounded almost surely.

\hypertarget{nt:S:1159}{}\label{nt:S:1159}For any such continuous path $x$ starting at zero let
$\tau_x(r_{\rm rad})=\inf\{u:|x(u)|\ge r_{\rm rad}\}$ for $r_{\rm rad}>0$. This finite
nondecreasing function of $r_{\rm rad}$ has at most countably many points of
right discontinuity. At a right-continuity point the path reaches
strictly beyond the hit side before it touches the opposite side.
For example, if $x(\tau_x(r_{\rm rad}))=r_{\rm rad}$, compactness and the absence of a prior hit give $\min_{0\le u\le\tau_x(r_{\rm rad})}x(u)>-r_{\rm rad}$. By continuity this remains true a little longer.
For some small $\eta_{\rm rad}>0$, $\tau_x(r_{\rm rad}+\eta_{\rm rad})$ lies in that extended interval
and the path attains $r_{\rm rad}+\eta_{\rm rad}$. Both strict inequalities persist under
sufficiently small uniform perturbations on that compact time
interval, so the sign is a continuity functional there. The argument
also handles paths with vanishing jumps by defining exit as first
attainment or crossing of a boundary. 

For the static law, Fubini
gives zero probability of right discontinuity at Lebesgue-almost
every $r_{\rm rad}$. Self-similarity makes this probability independent of
$r_{\rm rad}>0$: under $x(u)\mapsto r_{\rm rad}^{-1}x(r_{\rm rad}^{1/\gamma}u)$ the hitting-time
function becomes $z\mapsto r_{\rm rad}^{-1/\gamma}\tau_x(r_{\rm rad}z)$. Thus radius
one is a continuity point almost surely. This marginal argument
applies to both components of the pair. Local $J_1$ convergence to
a continuous limit gives local uniform convergence. The exit-sign
mapping therefore gives the same joint limit for dynamic and frozen
paths. In the frozen rows the exact harmonic formula and the paired
snapshot limit yield the Bernoulli mixture and covariance computed
below.

\hypertarget{nt:S:1185}{}\label{nt:S:1185}\emph{Covariance of the frozen exit indicators.} For the frozen experiment let \(L_j,R'_j\) be the limiting
normalized resistance sums on the two halves \([-1,0)\), \([0,1)\)
of snapshot \(j\). The three boundary points have zero mass almost
surely, since the stable measures have diffuse spatial intensity.
Joint vague convergence therefore gives convergence of these four
masses. Independence on disjoint sets and the shared and private
decomposition above show that the pairs \((L_1,L_2)\),
\((R'_1,R'_2)\) are independent, with identical transform
\begin{equation}
 \phi(u,v)=\exp\{-c[(1-p_{\rm pair})(u^\alpha+v^\alpha)+p_{\rm pair}(u+v)^\alpha]\},
 \qquad c=\Gamma(1-\alpha).
 \label{eq:pairLaplace}
\end{equation}
Each half has length one, giving the same scale \(c\) on both.

\hypertarget{nt:S:1200}{}\label{nt:S:1200}The harmonic function for
hitting $+n$ first is $S_{[-n,x)}/S$, where $S_{[x_-,x_+)}$ is the sum of edge resistances from $x_-$ to $x_+-1$ and $S=S_{[-n,n)}$.
Indeed the boundary values are zero and one and all successive
conductance-weighted differences equal $1/S$. The killed finite chain
hits a boundary almost surely (in the frozen finite interval all
rates are positive), so bounded optional stopping identifies the
harmonic function with the exit probability.
Thus the limiting success probabilities are
$p_{{\rm exit},j}=L_j/(L_j+R'_j)$, which are well-defined and each have mean
$1/2$ by exchange of the two half-intervals. Conditional independence
of the proposals gives the limiting Bernoulli pair as the mixture of
the independent Bernoulli laws with parameters $p_{{\rm exit},1},p_{{\rm exit},2}$.

We compute the covariance of the two conditional success probabilities. Substitute
$1/x=\int_0^\infty e^{-ux}\,du$ in
\[
 \frac14\mathbb E
 \frac{(L_1-R'_1)(L_2-R'_2)}
      {(L_1+R'_1)(L_2+R'_2)} .
\]
The integral of the absolute numerator against the exponential kernels
is bounded by one before the factor $1/4$, so Fubini applies. For
$u,v>0$ the tilted moments giving the derivatives of $\phi$ are
finite. Independence of the two pairs makes the integrand
$\frac12(\phi\partial_{uv}\phi-\partial_u\phi\,\partial_v\phi)
=\frac12\phi^2\partial_{uv}\log\phi$. The last factor is
$c p_{\rm pair}\alpha(1-\alpha)(u+v)^{\alpha-2}$. 

\hypertarget{nt:S:1228}{}\label{nt:S:1228}Set \(w=u+v,\ z=u/(u+v)\); the Jacobian is \(w\) and \(0<z<1\).
With \(D_{\rm exit}=p_{\rm pair}+(1-p_{\rm pair})(z^\alpha+(1-z)^\alpha)\) the remaining radial
integral is
\[
 \int_0^\infty w^{\alpha-1} e^{-2cD_{\rm exit} w^\alpha}\,dw
       =(2c\alpha D_{\rm exit})^{-1}.
\]
Multiplication by \(c p_{\rm pair}\alpha(1-\alpha)/2\) leaves the stated
integrand \((1-\alpha)p_{\rm pair}/(4D_{\rm exit})\). For fixed \(z\in(0,1)\) the
derivative of \(p_{\rm pair}/D_{\rm exit}\) is
\((z^\alpha+(1-z)^\alpha)/D_{\rm exit}^2>0\). In particular the formula
extends continuously to zero at \(p_{\rm pair}=0\) and to \((1-\alpha)/4\)
at \(p_{\rm pair}=1\).

Finally $p_{\rm cov}(1,\theta)$ is the
distribution function at $1/\theta$ of a beta $(\beta,1-\beta)$
variable. Increasing $\beta$ multiplies the density by a positive
constant times a strictly increasing power of $z/(1-z)$.
Their density ratio increases continuously from zero to infinity,
so it crosses one exactly once. Before that crossing the integrated
difference of the larger-index density minus the smaller-index density
is negative. After it, this difference of distribution functions
is the negative integral of the strictly positive density difference
up to one. This proves strict decrease at $1/\theta$.
\end{proof}

\section{External results used in the proofs}\label{sec:external-results}

This section gives the versions of the external results used in the paper and
the supplement. Main \mainref{step:clockpast} constructs extrema from the past.
Main \mainref{step:clockhit} gives the conditional occupation estimate~(\OtherNumber{eq:posthit-occupation}).
Main \mainref{step:clockcollision} derives the lagged comparison~(\OtherNumber{eq:lagged-bracket})--(\OtherNumber{eq:integrated-activation}),
which \mainref{step:clocksummation} integrates over heights and lifetimes.
For the log-time grid, \mainref{step:gridenergy} gives the variational formula,
\mainref{step:fastprojection} the two-frequency inequality, and
\mainref{lem:betagrid} the passage to the physical and frozen limits.

\subsection{Renewal measures and regular variation}\label{sec:external-regular-variation}
For an eventually positive measurable function $f$ regularly varying with
index $p$, the ratio $f(tx)/f(t)$ tends to $x^p$ locally uniformly on
$(0,\infty)$. For any $\varepsilon_{\rm tail}>0$ there are $C,t_0$ such that the ratio is
at most $C\max(x^{p-\varepsilon_{\rm tail}},x^{p+\varepsilon_{\rm tail}})$ when both arguments are at
least $t_0$. Interchanging the two arguments gives the reverse bound.
For $p>-1$ the integral of $f$ from a fixed sufficiently large lower
endpoint to $t$ is asymptotic to $tf(t)/(p+1)$. A monotone function of
positive index has a generalized asymptotic inverse of reciprocal index
(\cite{BGT}, Theorems 1.2.1, 1.5.6, 1.5.11 and 1.5.12).
The two survival functions are nonincreasing and their regular-variation indices are strictly
above $-1$. The normalization preceding Lemma~\ref{lem:scloud} applies inversion to the reciprocal resistance tail
and to $T_n$ after monotone interpolation. The bounds below a fixed
unscaled threshold in the last lattice band are proved separately in
main \mainref{step:lifetime-band}. The Laplace transform determines a positive measure on
$[0,\infty)$ when all its positive exponential tilts are finite
(\cite{FellerII}, Ch.~XIII, Section~1, Theorem~1). The uniform bound at half the transform
argument in Lemma~\ref{lem:scloud} controls escape of tilted mass at infinity.

\subsection{Brownian local time and stopping}\label{sec:external-local-times}
For a continuous local martingale $M$ we use the normalization
\[
 \begin{aligned}
 |M_t-x|-|M_0-x|&=\int_0^t {\rm sgn}(M_v-x)\,dM_v+L_t^x(M),\\
 \int f(x)L_t^x(M)\,dx&=\int_0^t f(M_v)\,d\langle M\rangle_v .
 \end{aligned}
\]
for nonnegative Borel $f$. The local time is supported in its time
variable on visits to $x$. Brownian local time has a jointly continuous
version and tends to infinity at every fixed level almost surely.
Post-stopping Brownian increments at a finite stopping time have the
law of fresh Brownian motion independent of the stopped history.
These are the one-dimensional results in \cite{RY99}, Chs.~III and VI.
Main \mainref{step:persistent-aperture} conditions on the cloud to
choose a persistent site before applying the strong Markov property. A continuous increasing family of stopping
times, capped at an integrable box exit, changes the bracket and local
time by composition (Chs.~V--VI of the same reference). This identifies the time-changed bracket and local time used in main
\mainref{step:clockenergy} to derive (\OtherNumber{eq:active-balance}). It also permits Tanaka's
formula after the tagged first hit in \mainref{step:clockhit}.
For a stochastic integral of a bounded integrand stopped no later
than this exit the second moment is finite by the bracket isometry,
so its conditional mean increment between nested stopping readings
vanishes. The martingale maximal inequality
$\mathbb E\sup_{u\le T}|M_u-M_0|^p\le
C_p\mathbb E\langle M\rangle_T^{p/2}$ for $p>0$ applies by localization
(Ch.~IV). Main \mainref{step:persistent-aperture} bounds the required bracket moments by moments of
occupation before a bounded-interval exit. Main \mainref{cor:reversezero} proves
integrability of the unstopped terminal operational reading. Continuous
finite-variation paths have zero local time in Tanaka's positive-part
formula. Main \mainref{step:clockpast} uses this fact for the maximum and minimum rules.

\subsection{Poisson calculations}\label{sec:external-poisson}
On a standard Borel space with $\sigma$-finite intensity $\nu$, a Poisson
measure $\eta$ satisfies
\[
 \mathbb E e^{-\eta f}=\exp\{-\textstyle\int(1-e^{-f})d\nu\},\qquad
 \mathbb E\sum_{p\in\eta}G(p,\eta)
   =\int\mathbb E G(p,\eta+\delta_p)\,\nu(dp)
\]
for nonnegative measurable $f,G$. Independent marking with a Borel
kernel attaches that kernel to the intensity. Restriction to disjoint
mark classes gives independent Poisson measures
(\cite{LastPenrose}, Theorems 3.9, 4.1 and 5.6).
Finite spatial and birth ranges with resistance and lifetime bounded away
from zero give a countable finite-intensity exhaustion of the cloud.
The marked space in Lemma~\ref{lem:scloud} is locally compact and second countable. Compact
count tightness and the Laplace functional on continuous compact
nonnegative tests therefore determine point-process convergence; this
can be seen by testing a countable convergence-determining class, then
using uniqueness of every finite-dimensional Laplace transform. Main \mainref{step:clockinsert}
applies the second identity to Borel versions on a product with two
independent Wiener measures. Main \mainref{lem:betagrid} uses the thinning kernel derived
from the density of log-lifetime conditional on type.

\subsection{Measurability, compactness and conditional laws}\label{sec:external-measurability}
The projection of a Borel subset of a product of standard Borel spaces
is analytic; analytic sets are universally measurable. An injective
Borel map on a standard Borel space has a Borel image and inverse
there (\cite{Kechris1995}, Sections 14--15 and Theorem 21.10).
The prefix path in main \mainref{step:clockpast} lies in $C([0,q])$, and the other
coordinates are the Brownian past and the locally finite point measure.
Each equation at a rational reading is a measurable integral against
the local-time kernel. Thus these projection results apply to the
solution graph. The countably many cylinder integrals used in main \mainref{step:pathreconstruction}
give an injective coordinate map on probabilities on continuous paths.
For random elements of standard Borel spaces a conditional law exists
as a measurable probability kernel, unique almost everywhere for the
conditioning marginal (\cite{Kallenberg3}, Theorem~8.5). In the late-window proof the full
row histories are countable arrays of positive reals and the
conditioning coordinate is their snapshot.

On Polish spaces tight families are relatively weakly compact and a
weakly convergent sequence of laws admits an almost surely convergent
representation. A Borel map continuous outside a limiting null set
preserves weak convergence (\cite{Billingsley}, Ch.~1, Sections 2, 5
and 6). The point-measure, locally uniform clock, and local Skorokhod
path spaces used here are Polish. Convergence in $J_1$ to a continuous
path is uniform on each compact time interval (ibid., Ch.~3). The
proof establishes continuous support before using deterministic-time
cylinders. One-sided differentiation recovers a locally integrable
spatial function almost everywhere. Positive bounded linear functionals
on $C_0(\mathbb R)$ are finite positive regular measures (\cite{FollandReal}, Sections~3.4 and 7.1--7.3). In the
forward construction positivity, norm control and no loss of mass are
verified on a common countable class before passing to the kernel.

\subsection{Finite matrices and the grid resolvent}\label{sec:external-spectral}
For finite matrices the Schatten norms satisfy
$\|AB\|_r\le\|A\|_{p_1}\|B\|_{p_2}$ when $1/r=1/p_1+1/p_2$ and all indices are at
least one. If two symmetric quadratic forms on the same finite space
are ordered, their eigenvalues in increasing order are ordered
(\cite{Bhatia}, Chs.~III--IV). The finite cycle in Theorem~\ref{th:tracebound} has a symmetric
generator at every sampled time; deleting edges decreases its
nonnegative form. In the grid calculation of main \mainref{step:gridenergy} the spectral
theorem for a nonnegative self-adjoint $A$ gives
$\int_0^\infty e^{-sv}e^{-vA}\,dv=(s+A)^{-1}$ for $s>0$ and
$v^{-1}\langle f,(I-e^{-vA})f\rangle\uparrow\|A^{1/2}f\|^2$
as $v\downarrow0$, with infinity allowed off the form domain
(\cite{ReedSimonI}, Chs.~VII--VIII).
A bounded symmetric perturbation of a self-adjoint operator preserves
its operator domain (\cite{ReedSimonII}, Theorem~X.12, bounded case). Ordered bounded
perturbations of a contraction semigroup admit an integral expansion
whose $j$th term in norm is bounded by $(v\|D\|)^j/j!$ for perturbation
$D$ (\cite{EngelNagel}, Theorem~III.1.10).
Only the walk summand is asserted bounded at fixed grid and fixed floor.
The independent survival semigroup of the environment is constructed
and diagonalized at that stage. Main \mainref{step:fastprojection}
proves the finite-grid two-frequency inequality, and \mainref{lem:betagrid}
passes it to the limiting scalar moments.

\subsection{Energy, dimension and gamma factors}\label{sec:external-geometry}
A continuous process with moments
$\mathbb E|Z^*_t-Z^*_s|^p\le C|t-s|^{p\gamma}$, $p\gamma>1$, has local
H\"older exponents less than $\gamma-1/p$ (Kolmogorov's criterion,
\cite{RY99}, Ch.~I). For a bounded Borel set of dimension above
$a>0$ there is a probability carried by it with finite $a$-energy.
A nonzero measure of finite $\vartheta$-energy has carrier dimension at least $\vartheta$ (\cite{MatSets}, Ch.~8). Theorem~\ref{th:geometry} applies the criterion for a countable
sequence of $p$ and applies Tonelli to deterministic finite-energy
time measures before taking the almost-sure lower dimension.
Finally, the Euler beta integral for positive parameters and
$\Gamma(k+c)/\Gamma(k+d)\sim k^{c-d}$ for fixed $c,d$ follow from
Eqs.~5.12.1 and 5.11.12 of \cite{NISTDLMF}. The shapes used for the snapshot
normalization are $\beta,1-\beta$ and the offsets in the layer weights
are $\beta,1$. These uses are for fixed indices in the open square.

\PrintDeclaration{14.65894bp}{16.7760bp}%
  {DECLARATION OF AI USE}%
  {The author used generative AI (ChatGPT, OpenAI) to assist with language polishing and}%
  {literature searches during the preparation of this work. The author takes full responsibility}%
  {for the final content of this work.}
\bibliographystyle{spr-ims-number}
\bibliography{references}

%% file: cross_document_labels.tex
\newcommand{\OtherNumber}[1]{\csname xnumber:#1\endcsname}
\newcommand{\OtherType}[1]{\csname xtype:#1\endcsname}
\newcommand{\otherpage}[1]{\csname xpage:#1\endcsname}
\expandafter\def\csname xnumber:cor:fullpaid\endcsname{2.6}
\expandafter\def\csname xpage:cor:fullpaid\endcsname{13}
\expandafter\def\csname xtype:cor:fullpaid\endcsname{Corollary}
\expandafter\def\csname xnumber:cor:initial\endcsname{S4.1}
\expandafter\def\csname xpage:cor:initial\endcsname{13}
\expandafter\def\csname xtype:cor:initial\endcsname{Corollary}
\expandafter\def\csname xnumber:cor:late\endcsname{6.1}
\expandafter\def\csname xpage:cor:late\endcsname{38}
\expandafter\def\csname xtype:cor:late\endcsname{Corollary}
\expandafter\def\csname xnumber:cor:latepair\endcsname{S4.2}
\expandafter\def\csname xpage:cor:latepair\endcsname{15}
\expandafter\def\csname xtype:cor:latepair\endcsname{Corollary}
\expandafter\def\csname xnumber:cor:latepair-main\endcsname{6.2}
\expandafter\def\csname xpage:cor:latepair-main\endcsname{40}
\expandafter\def\csname xtype:cor:latepair-main\endcsname{Corollary}
\expandafter\def\csname xnumber:cor:reversezero\endcsname{5.5}
\expandafter\def\csname xpage:cor:reversezero\endcsname{36}
\expandafter\def\csname xtype:cor:reversezero\endcsname{Corollary}
\expandafter\def\csname xnumber:eq:activation-remainder\endcsname{N3}
\expandafter\def\csname xpage:eq:activation-remainder\endcsname{23}
\expandafter\def\csname xtype:eq:activation-remainder\endcsname{Equation}
\expandafter\def\csname xnumber:eq:active-balance\endcsname{N1}
\expandafter\def\csname xpage:eq:active-balance\endcsname{21}
\expandafter\def\csname xtype:eq:active-balance\endcsname{Equation}
\expandafter\def\csname xnumber:eq:band-charge\endcsname{P2}
\expandafter\def\csname xpage:eq:band-charge\endcsname{10}
\expandafter\def\csname xtype:eq:band-charge\endcsname{Equation}
\expandafter\def\csname xnumber:eq:cell-maximum\endcsname{P1}
\expandafter\def\csname xpage:eq:cell-maximum\endcsname{10}
\expandafter\def\csname xtype:eq:cell-maximum\endcsname{Equation}
\expandafter\def\csname xnumber:eq:dimensions\endcsname{4}
\expandafter\def\csname xpage:eq:dimensions\endcsname{8}
\expandafter\def\csname xtype:eq:dimensions\endcsname{Equation}
\expandafter\def\csname xnumber:eq:energy-increment\endcsname{N2}
\expandafter\def\csname xpage:eq:energy-increment\endcsname{22}
\expandafter\def\csname xtype:eq:energy-increment\endcsname{Equation}
\expandafter\def\csname xnumber:eq:fastres\endcsname{R}
\expandafter\def\csname xpage:eq:fastres\endcsname{48}
\expandafter\def\csname xtype:eq:fastres\endcsname{Equation}
\expandafter\def\csname xnumber:eq:goaldisp\endcsname{2}
\expandafter\def\csname xpage:eq:goaldisp\endcsname{2}
\expandafter\def\csname xtype:eq:goaldisp\endcsname{Equation}
\expandafter\def\csname xnumber:eq:integrated-activation\endcsname{N6}
\expandafter\def\csname xpage:eq:integrated-activation\endcsname{26}
\expandafter\def\csname xtype:eq:integrated-activation\endcsname{Equation}
\expandafter\def\csname xnumber:eq:lagged-bracket\endcsname{N5}
\expandafter\def\csname xpage:eq:lagged-bracket\endcsname{26}
\expandafter\def\csname xtype:eq:lagged-bracket\endcsname{Equation}
\expandafter\def\csname xnumber:eq:limitdensity\endcsname{2}
\expandafter\def\csname xpage:eq:limitdensity\endcsname{7}
\expandafter\def\csname xtype:eq:limitdensity\endcsname{Equation}
\expandafter\def\csname xnumber:eq:limitmoment\endcsname{3}
\expandafter\def\csname xpage:eq:limitmoment\endcsname{7}
\expandafter\def\csname xtype:eq:limitmoment\endcsname{Equation}
\expandafter\def\csname xnumber:eq:pairLaplace\endcsname{6}
\expandafter\def\csname xpage:eq:pairLaplace\endcsname{16}
\expandafter\def\csname xtype:eq:pairLaplace\endcsname{Equation}
\expandafter\def\csname xnumber:eq:posthit-occupation\endcsname{N4}
\expandafter\def\csname xpage:eq:posthit-occupation\endcsname{24}
\expandafter\def\csname xtype:eq:posthit-occupation\endcsname{Equation}
\expandafter\def\csname xnumber:eq:rawfull\endcsname{3}
\expandafter\def\csname xpage:eq:rawfull\endcsname{4}
\expandafter\def\csname xtype:eq:rawfull\endcsname{Equation}
\expandafter\def\csname xnumber:eq:scalarcrossing\endcsname{5}
\expandafter\def\csname xpage:eq:scalarcrossing\endcsname{11}
\expandafter\def\csname xtype:eq:scalarcrossing\endcsname{Equation}
\expandafter\def\csname xnumber:eq:soup\endcsname{1}
\expandafter\def\csname xpage:eq:soup\endcsname{2}
\expandafter\def\csname xtype:eq:soup\endcsname{Equation}
\expandafter\def\csname xnumber:eq:tracebound\endcsname{1}
\expandafter\def\csname xpage:eq:tracebound\endcsname{4}
\expandafter\def\csname xtype:eq:tracebound\endcsname{Equation}
\expandafter\def\csname xnumber:eq:v4dual\endcsname{4}
\expandafter\def\csname xpage:eq:v4dual\endcsname{30}
\expandafter\def\csname xtype:eq:v4dual\endcsname{Equation}
\expandafter\def\csname xnumber:eq:v4pair\endcsname{5}
\expandafter\def\csname xpage:eq:v4pair\endcsname{31}
\expandafter\def\csname xtype:eq:v4pair\endcsname{Equation}
\expandafter\def\csname xnumber:lem:betagrid\endcsname{7.4}
\expandafter\def\csname xpage:lem:betagrid\endcsname{48}
\expandafter\def\csname xtype:lem:betagrid\endcsname{Lemma}
\expandafter\def\csname xnumber:lem:scloud\endcsname{S1.1}
\expandafter\def\csname xpage:lem:scloud\endcsname{2}
\expandafter\def\csname xtype:lem:scloud\endcsname{Lemma}
\expandafter\def\csname xnumber:lem:seditmom\endcsname{S2.5}
\expandafter\def\csname xpage:lem:seditmom\endcsname{10}
\expandafter\def\csname xtype:lem:seditmom\endcsname{Lemma}
\expandafter\def\csname xnumber:lem:sembed\endcsname{S1.2}
\expandafter\def\csname xpage:lem:sembed\endcsname{3}
\expandafter\def\csname xtype:lem:sembed\endcsname{Lemma}
\expandafter\def\csname xnumber:nt:M:107\endcsname{1}
\expandafter\def\csname xpage:nt:M:107\endcsname{1}
\expandafter\def\csname xtype:nt:M:107\endcsname{Definition}
\expandafter\def\csname xnumber:nt:M:1165\endcsname{2}
\expandafter\def\csname xpage:nt:M:1165\endcsname{15}
\expandafter\def\csname xtype:nt:M:1165\endcsname{Definition}
\expandafter\def\csname xnumber:nt:M:1192\endcsname{2}
\expandafter\def\csname xpage:nt:M:1192\endcsname{15}
\expandafter\def\csname xtype:nt:M:1192\endcsname{Definition}
\expandafter\def\csname xnumber:nt:M:1271\endcsname{3}
\expandafter\def\csname xpage:nt:M:1271\endcsname{16}
\expandafter\def\csname xtype:nt:M:1271\endcsname{Definition}
\expandafter\def\csname xnumber:nt:M:1305\endcsname{3}
\expandafter\def\csname xpage:nt:M:1305\endcsname{17}
\expandafter\def\csname xtype:nt:M:1305\endcsname{Definition}
\expandafter\def\csname xnumber:nt:M:131\endcsname{1}
\expandafter\def\csname xpage:nt:M:131\endcsname{2}
\expandafter\def\csname xtype:nt:M:131\endcsname{Definition}
\expandafter\def\csname xnumber:nt:M:1328\endcsname{3}
\expandafter\def\csname xpage:nt:M:1328\endcsname{17}
\expandafter\def\csname xtype:nt:M:1328\endcsname{Definition}
\expandafter\def\csname xnumber:nt:M:1362\endcsname{3}
\expandafter\def\csname xpage:nt:M:1362\endcsname{18}
\expandafter\def\csname xtype:nt:M:1362\endcsname{Definition}
\expandafter\def\csname xnumber:nt:M:1448\endcsname{3}
\expandafter\def\csname xpage:nt:M:1448\endcsname{19}
\expandafter\def\csname xtype:nt:M:1448\endcsname{Definition}
\expandafter\def\csname xnumber:nt:M:145\endcsname{1}
\expandafter\def\csname xpage:nt:M:145\endcsname{2}
\expandafter\def\csname xtype:nt:M:145\endcsname{Definition}
\expandafter\def\csname xnumber:nt:M:1470\endcsname{3}
\expandafter\def\csname xpage:nt:M:1470\endcsname{19}
\expandafter\def\csname xtype:nt:M:1470\endcsname{Definition}
\expandafter\def\csname xnumber:nt:M:1496\endcsname{3}
\expandafter\def\csname xpage:nt:M:1496\endcsname{19}
\expandafter\def\csname xtype:nt:M:1496\endcsname{Definition}
\expandafter\def\csname xnumber:nt:M:1562\endcsname{4}
\expandafter\def\csname xpage:nt:M:1562\endcsname{20}
\expandafter\def\csname xtype:nt:M:1562\endcsname{Definition}
\expandafter\def\csname xnumber:nt:M:1588\endcsname{4}
\expandafter\def\csname xpage:nt:M:1588\endcsname{20}
\expandafter\def\csname xtype:nt:M:1588\endcsname{Definition}
\expandafter\def\csname xnumber:nt:M:1592\endcsname{4}
\expandafter\def\csname xpage:nt:M:1592\endcsname{21}
\expandafter\def\csname xtype:nt:M:1592\endcsname{Definition}
\expandafter\def\csname xnumber:nt:M:1612\endcsname{4}
\expandafter\def\csname xpage:nt:M:1612\endcsname{21}
\expandafter\def\csname xtype:nt:M:1612\endcsname{Definition}
\expandafter\def\csname xnumber:nt:M:1661\endcsname{4}
\expandafter\def\csname xpage:nt:M:1661\endcsname{21}
\expandafter\def\csname xtype:nt:M:1661\endcsname{Definition}
\expandafter\def\csname xnumber:nt:M:1687\endcsname{4}
\expandafter\def\csname xpage:nt:M:1687\endcsname{22}
\expandafter\def\csname xtype:nt:M:1687\endcsname{Definition}
\expandafter\def\csname xnumber:nt:M:169\endcsname{1}
\expandafter\def\csname xpage:nt:M:169\endcsname{2}
\expandafter\def\csname xtype:nt:M:169\endcsname{Definition}
\expandafter\def\csname xnumber:nt:M:1693\endcsname{4}
\expandafter\def\csname xpage:nt:M:1693\endcsname{22}
\expandafter\def\csname xtype:nt:M:1693\endcsname{Definition}
\expandafter\def\csname xnumber:nt:M:1750\endcsname{4}
\expandafter\def\csname xpage:nt:M:1750\endcsname{23}
\expandafter\def\csname xtype:nt:M:1750\endcsname{Definition}
\expandafter\def\csname xnumber:nt:M:1785\endcsname{4}
\expandafter\def\csname xpage:nt:M:1785\endcsname{23}
\expandafter\def\csname xtype:nt:M:1785\endcsname{Definition}
\expandafter\def\csname xnumber:nt:M:1809\endcsname{4}
\expandafter\def\csname xpage:nt:M:1809\endcsname{23}
\expandafter\def\csname xtype:nt:M:1809\endcsname{Definition}
\expandafter\def\csname xnumber:nt:M:1835\endcsname{4}
\expandafter\def\csname xpage:nt:M:1835\endcsname{24}
\expandafter\def\csname xtype:nt:M:1835\endcsname{Definition}
\expandafter\def\csname xnumber:nt:M:185\endcsname{1.1}
\expandafter\def\csname xpage:nt:M:185\endcsname{2}
\expandafter\def\csname xtype:nt:M:185\endcsname{Definition}
\expandafter\def\csname xnumber:nt:M:1854\endcsname{4}
\expandafter\def\csname xpage:nt:M:1854\endcsname{24}
\expandafter\def\csname xtype:nt:M:1854\endcsname{Definition}
\expandafter\def\csname xnumber:nt:M:1878\endcsname{4}
\expandafter\def\csname xpage:nt:M:1878\endcsname{24}
\expandafter\def\csname xtype:nt:M:1878\endcsname{Definition}
\expandafter\def\csname xnumber:nt:M:190\endcsname{1.1}
\expandafter\def\csname xpage:nt:M:190\endcsname{2}
\expandafter\def\csname xtype:nt:M:190\endcsname{Definition}
\expandafter\def\csname xnumber:nt:M:1906\endcsname{4}
\expandafter\def\csname xpage:nt:M:1906\endcsname{25}
\expandafter\def\csname xtype:nt:M:1906\endcsname{Definition}
\expandafter\def\csname xnumber:nt:M:1962\endcsname{4}
\expandafter\def\csname xpage:nt:M:1962\endcsname{25}
\expandafter\def\csname xtype:nt:M:1962\endcsname{Definition}
\expandafter\def\csname xnumber:nt:M:1994\endcsname{4}
\expandafter\def\csname xpage:nt:M:1994\endcsname{26}
\expandafter\def\csname xtype:nt:M:1994\endcsname{Definition}
\expandafter\def\csname xnumber:nt:M:202\endcsname{1}
\expandafter\def\csname xpage:nt:M:202\endcsname{2}
\expandafter\def\csname xtype:nt:M:202\endcsname{Definition}
\expandafter\def\csname xnumber:nt:M:2144\endcsname{4}
\expandafter\def\csname xpage:nt:M:2144\endcsname{28}
\expandafter\def\csname xtype:nt:M:2144\endcsname{Definition}
\expandafter\def\csname xnumber:nt:M:2180\endcsname{4}
\expandafter\def\csname xpage:nt:M:2180\endcsname{28}
\expandafter\def\csname xtype:nt:M:2180\endcsname{Definition}
\expandafter\def\csname xnumber:nt:M:2208\endcsname{5}
\expandafter\def\csname xpage:nt:M:2208\endcsname{29}
\expandafter\def\csname xtype:nt:M:2208\endcsname{Definition}
\expandafter\def\csname xnumber:nt:M:226\endcsname{1}
\expandafter\def\csname xpage:nt:M:226\endcsname{3}
\expandafter\def\csname xtype:nt:M:226\endcsname{Definition}
\expandafter\def\csname xnumber:nt:M:2314\endcsname{5}
\expandafter\def\csname xpage:nt:M:2314\endcsname{30}
\expandafter\def\csname xtype:nt:M:2314\endcsname{Definition}
\expandafter\def\csname xnumber:nt:M:2340\endcsname{5}
\expandafter\def\csname xpage:nt:M:2340\endcsname{30}
\expandafter\def\csname xtype:nt:M:2340\endcsname{Definition}
\expandafter\def\csname xnumber:nt:M:2359\endcsname{5}
\expandafter\def\csname xpage:nt:M:2359\endcsname{31}
\expandafter\def\csname xtype:nt:M:2359\endcsname{Definition}
\expandafter\def\csname xnumber:nt:M:2393\endcsname{5}
\expandafter\def\csname xpage:nt:M:2393\endcsname{31}
\expandafter\def\csname xtype:nt:M:2393\endcsname{Definition}
\expandafter\def\csname xnumber:nt:M:2419\endcsname{5}
\expandafter\def\csname xpage:nt:M:2419\endcsname{31}
\expandafter\def\csname xtype:nt:M:2419\endcsname{Definition}
\expandafter\def\csname xnumber:nt:M:2449\endcsname{5}
\expandafter\def\csname xpage:nt:M:2449\endcsname{32}
\expandafter\def\csname xtype:nt:M:2449\endcsname{Definition}
\expandafter\def\csname xnumber:nt:M:2511\endcsname{5}
\expandafter\def\csname xpage:nt:M:2511\endcsname{33}
\expandafter\def\csname xtype:nt:M:2511\endcsname{Definition}
\expandafter\def\csname xnumber:nt:M:2558\endcsname{5}
\expandafter\def\csname xpage:nt:M:2558\endcsname{33}
\expandafter\def\csname xtype:nt:M:2558\endcsname{Definition}
\expandafter\def\csname xnumber:nt:M:267\endcsname{1}
\expandafter\def\csname xpage:nt:M:267\endcsname{3}
\expandafter\def\csname xtype:nt:M:267\endcsname{Definition}
\expandafter\def\csname xnumber:nt:M:2766\endcsname{5}
\expandafter\def\csname xpage:nt:M:2766\endcsname{36}
\expandafter\def\csname xtype:nt:M:2766\endcsname{Definition}
\expandafter\def\csname xnumber:nt:M:2795\endcsname{5}
\expandafter\def\csname xpage:nt:M:2795\endcsname{37}
\expandafter\def\csname xtype:nt:M:2795\endcsname{Definition}
\expandafter\def\csname xnumber:nt:M:2812\endcsname{5}
\expandafter\def\csname xpage:nt:M:2812\endcsname{37}
\expandafter\def\csname xtype:nt:M:2812\endcsname{Definition}
\expandafter\def\csname xnumber:nt:M:2852\endcsname{5}
\expandafter\def\csname xpage:nt:M:2852\endcsname{37}
\expandafter\def\csname xtype:nt:M:2852\endcsname{Definition}
\expandafter\def\csname xnumber:nt:M:2870\endcsname{5}
\expandafter\def\csname xpage:nt:M:2870\endcsname{38}
\expandafter\def\csname xtype:nt:M:2870\endcsname{Definition}
\expandafter\def\csname xnumber:nt:M:2887\endcsname{5}
\expandafter\def\csname xpage:nt:M:2887\endcsname{38}
\expandafter\def\csname xtype:nt:M:2887\endcsname{Definition}
\expandafter\def\csname xnumber:nt:M:2933\endcsname{6}
\expandafter\def\csname xpage:nt:M:2933\endcsname{38}
\expandafter\def\csname xtype:nt:M:2933\endcsname{Definition}
\expandafter\def\csname xnumber:nt:M:3011\endcsname{6}
\expandafter\def\csname xpage:nt:M:3011\endcsname{39}
\expandafter\def\csname xtype:nt:M:3011\endcsname{Definition}
\expandafter\def\csname xnumber:nt:M:3046\endcsname{6}
\expandafter\def\csname xpage:nt:M:3046\endcsname{40}
\expandafter\def\csname xtype:nt:M:3046\endcsname{Definition}
\expandafter\def\csname xnumber:nt:M:3087\endcsname{7}
\expandafter\def\csname xpage:nt:M:3087\endcsname{40}
\expandafter\def\csname xtype:nt:M:3087\endcsname{Definition}
\expandafter\def\csname xnumber:nt:M:3167\endcsname{7}
\expandafter\def\csname xpage:nt:M:3167\endcsname{41}
\expandafter\def\csname xtype:nt:M:3167\endcsname{Definition}
\expandafter\def\csname xnumber:nt:M:3204\endcsname{7}
\expandafter\def\csname xpage:nt:M:3204\endcsname{42}
\expandafter\def\csname xtype:nt:M:3204\endcsname{Definition}
\expandafter\def\csname xnumber:nt:M:3233\endcsname{7}
\expandafter\def\csname xpage:nt:M:3233\endcsname{42}
\expandafter\def\csname xtype:nt:M:3233\endcsname{Definition}
\expandafter\def\csname xnumber:nt:M:3239\endcsname{7}
\expandafter\def\csname xpage:nt:M:3239\endcsname{42}
\expandafter\def\csname xtype:nt:M:3239\endcsname{Definition}
\expandafter\def\csname xnumber:nt:M:3279\endcsname{7}
\expandafter\def\csname xpage:nt:M:3279\endcsname{43}
\expandafter\def\csname xtype:nt:M:3279\endcsname{Definition}
\expandafter\def\csname xnumber:nt:M:3288\endcsname{7}
\expandafter\def\csname xpage:nt:M:3288\endcsname{43}
\expandafter\def\csname xtype:nt:M:3288\endcsname{Definition}
\expandafter\def\csname xnumber:nt:M:3297\endcsname{7}
\expandafter\def\csname xpage:nt:M:3297\endcsname{43}
\expandafter\def\csname xtype:nt:M:3297\endcsname{Definition}
\expandafter\def\csname xnumber:nt:M:334\endcsname{1}
\expandafter\def\csname xpage:nt:M:334\endcsname{4}
\expandafter\def\csname xtype:nt:M:334\endcsname{Definition}
\expandafter\def\csname xnumber:nt:M:3379\endcsname{7}
\expandafter\def\csname xpage:nt:M:3379\endcsname{44}
\expandafter\def\csname xtype:nt:M:3379\endcsname{Definition}
\expandafter\def\csname xnumber:nt:M:3406\endcsname{7}
\expandafter\def\csname xpage:nt:M:3406\endcsname{45}
\expandafter\def\csname xtype:nt:M:3406\endcsname{Definition}
\expandafter\def\csname xnumber:nt:M:3453\endcsname{7}
\expandafter\def\csname xpage:nt:M:3453\endcsname{45}
\expandafter\def\csname xtype:nt:M:3453\endcsname{Definition}
\expandafter\def\csname xnumber:nt:M:3494\endcsname{7}
\expandafter\def\csname xpage:nt:M:3494\endcsname{46}
\expandafter\def\csname xtype:nt:M:3494\endcsname{Definition}
\expandafter\def\csname xnumber:nt:M:3521\endcsname{7}
\expandafter\def\csname xpage:nt:M:3521\endcsname{46}
\expandafter\def\csname xtype:nt:M:3521\endcsname{Definition}
\expandafter\def\csname xnumber:nt:M:3542\endcsname{7}
\expandafter\def\csname xpage:nt:M:3542\endcsname{47}
\expandafter\def\csname xtype:nt:M:3542\endcsname{Definition}
\expandafter\def\csname xnumber:nt:M:3565\endcsname{7}
\expandafter\def\csname xpage:nt:M:3565\endcsname{47}
\expandafter\def\csname xtype:nt:M:3565\endcsname{Definition}
\expandafter\def\csname xnumber:nt:M:3610\endcsname{7}
\expandafter\def\csname xpage:nt:M:3610\endcsname{47}
\expandafter\def\csname xtype:nt:M:3610\endcsname{Definition}
\expandafter\def\csname xnumber:nt:M:3727\endcsname{7}
\expandafter\def\csname xpage:nt:M:3727\endcsname{49}
\expandafter\def\csname xtype:nt:M:3727\endcsname{Definition}
\expandafter\def\csname xnumber:nt:M:3759\endcsname{7}
\expandafter\def\csname xpage:nt:M:3759\endcsname{49}
\expandafter\def\csname xtype:nt:M:3759\endcsname{Definition}
\expandafter\def\csname xnumber:nt:M:3880\endcsname{7}
\expandafter\def\csname xpage:nt:M:3880\endcsname{51}
\expandafter\def\csname xtype:nt:M:3880\endcsname{Definition}
\expandafter\def\csname xnumber:nt:M:3907\endcsname{7}
\expandafter\def\csname xpage:nt:M:3907\endcsname{51}
\expandafter\def\csname xtype:nt:M:3907\endcsname{Definition}
\expandafter\def\csname xnumber:nt:M:3927\endcsname{7}
\expandafter\def\csname xpage:nt:M:3927\endcsname{51}
\expandafter\def\csname xtype:nt:M:3927\endcsname{Definition}
\expandafter\def\csname xnumber:nt:M:397\endcsname{1}
\expandafter\def\csname xpage:nt:M:397\endcsname{5}
\expandafter\def\csname xtype:nt:M:397\endcsname{Definition}
\expandafter\def\csname xnumber:nt:M:404\endcsname{1}
\expandafter\def\csname xpage:nt:M:404\endcsname{5}
\expandafter\def\csname xtype:nt:M:404\endcsname{Definition}
\expandafter\def\csname xnumber:nt:M:446\endcsname{2}
\expandafter\def\csname xpage:nt:M:446\endcsname{6}
\expandafter\def\csname xtype:nt:M:446\endcsname{Definition}
\expandafter\def\csname xnumber:nt:M:467\endcsname{2}
\expandafter\def\csname xpage:nt:M:467\endcsname{6}
\expandafter\def\csname xtype:nt:M:467\endcsname{Definition}
\expandafter\def\csname xnumber:nt:M:474\endcsname{2}
\expandafter\def\csname xpage:nt:M:474\endcsname{6}
\expandafter\def\csname xtype:nt:M:474\endcsname{Definition}
\expandafter\def\csname xnumber:nt:M:486\endcsname{2}
\expandafter\def\csname xpage:nt:M:486\endcsname{6}
\expandafter\def\csname xtype:nt:M:486\endcsname{Definition}
\expandafter\def\csname xnumber:nt:M:489\endcsname{2}
\expandafter\def\csname xpage:nt:M:489\endcsname{7}
\expandafter\def\csname xtype:nt:M:489\endcsname{Definition}
\expandafter\def\csname xnumber:nt:M:496\endcsname{2}
\expandafter\def\csname xpage:nt:M:496\endcsname{7}
\expandafter\def\csname xtype:nt:M:496\endcsname{Definition}
\expandafter\def\csname xnumber:nt:M:502\endcsname{2}
\expandafter\def\csname xpage:nt:M:502\endcsname{7}
\expandafter\def\csname xtype:nt:M:502\endcsname{Definition}
\expandafter\def\csname xnumber:nt:M:520\endcsname{2}
\expandafter\def\csname xpage:nt:M:520\endcsname{7}
\expandafter\def\csname xtype:nt:M:520\endcsname{Definition}
\expandafter\def\csname xnumber:nt:M:539\endcsname{2}
\expandafter\def\csname xpage:nt:M:539\endcsname{7}
\expandafter\def\csname xtype:nt:M:539\endcsname{Definition}
\expandafter\def\csname xnumber:nt:M:548\endcsname{2}
\expandafter\def\csname xpage:nt:M:548\endcsname{7}
\expandafter\def\csname xtype:nt:M:548\endcsname{Definition}
\expandafter\def\csname xnumber:nt:M:555\endcsname{2}
\expandafter\def\csname xpage:nt:M:555\endcsname{7}
\expandafter\def\csname xtype:nt:M:555\endcsname{Definition}
\expandafter\def\csname xnumber:nt:M:564\endcsname{2}
\expandafter\def\csname xpage:nt:M:564\endcsname{7}
\expandafter\def\csname xtype:nt:M:564\endcsname{Definition}
\expandafter\def\csname xnumber:nt:M:579\endcsname{2}
\expandafter\def\csname xpage:nt:M:579\endcsname{8}
\expandafter\def\csname xtype:nt:M:579\endcsname{Definition}
\expandafter\def\csname xnumber:nt:M:592\endcsname{2}
\expandafter\def\csname xpage:nt:M:592\endcsname{8}
\expandafter\def\csname xtype:nt:M:592\endcsname{Definition}
\expandafter\def\csname xnumber:nt:M:627\endcsname{2}
\expandafter\def\csname xpage:nt:M:627\endcsname{8}
\expandafter\def\csname xtype:nt:M:627\endcsname{Definition}
\expandafter\def\csname xnumber:nt:M:634\endcsname{2}
\expandafter\def\csname xpage:nt:M:634\endcsname{8}
\expandafter\def\csname xtype:nt:M:634\endcsname{Definition}
\expandafter\def\csname xnumber:nt:M:669\endcsname{2}
\expandafter\def\csname xpage:nt:M:669\endcsname{9}
\expandafter\def\csname xtype:nt:M:669\endcsname{Definition}
\expandafter\def\csname xnumber:nt:M:703\endcsname{2}
\expandafter\def\csname xpage:nt:M:703\endcsname{9}
\expandafter\def\csname xtype:nt:M:703\endcsname{Definition}
\expandafter\def\csname xnumber:nt:M:727\endcsname{2}
\expandafter\def\csname xpage:nt:M:727\endcsname{9}
\expandafter\def\csname xtype:nt:M:727\endcsname{Definition}
\expandafter\def\csname xnumber:nt:M:741\endcsname{2}
\expandafter\def\csname xpage:nt:M:741\endcsname{10}
\expandafter\def\csname xtype:nt:M:741\endcsname{Definition}
\expandafter\def\csname xnumber:nt:M:749\endcsname{2}
\expandafter\def\csname xpage:nt:M:749\endcsname{10}
\expandafter\def\csname xtype:nt:M:749\endcsname{Definition}
\expandafter\def\csname xnumber:nt:M:768\endcsname{2}
\expandafter\def\csname xpage:nt:M:768\endcsname{10}
\expandafter\def\csname xtype:nt:M:768\endcsname{Definition}
\expandafter\def\csname xnumber:nt:M:797\endcsname{2}
\expandafter\def\csname xpage:nt:M:797\endcsname{10}
\expandafter\def\csname xtype:nt:M:797\endcsname{Definition}
\expandafter\def\csname xnumber:nt:M:83\endcsname{1}
\expandafter\def\csname xpage:nt:M:83\endcsname{1}
\expandafter\def\csname xtype:nt:M:83\endcsname{Definition}
\expandafter\def\csname xnumber:nt:M:910\endcsname{2}
\expandafter\def\csname xpage:nt:M:910\endcsname{12}
\expandafter\def\csname xtype:nt:M:910\endcsname{Definition}
\expandafter\def\csname xnumber:nt:M:939\endcsname{2}
\expandafter\def\csname xpage:nt:M:939\endcsname{12}
\expandafter\def\csname xtype:nt:M:939\endcsname{Definition}
\expandafter\def\csname xnumber:nt:M:952\endcsname{2}
\expandafter\def\csname xpage:nt:M:952\endcsname{12}
\expandafter\def\csname xtype:nt:M:952\endcsname{Definition}
\expandafter\def\csname xnumber:nt:M:96\endcsname{1}
\expandafter\def\csname xpage:nt:M:96\endcsname{1}
\expandafter\def\csname xtype:nt:M:96\endcsname{Definition}
\expandafter\def\csname xnumber:nt:M:exact-01\endcsname{1}
\expandafter\def\csname xpage:nt:M:exact-01\endcsname{2}
\expandafter\def\csname xtype:nt:M:exact-01\endcsname{Definition}
\expandafter\def\csname xnumber:nt:M:exact-02\endcsname{1.2}
\expandafter\def\csname xpage:nt:M:exact-02\endcsname{3}
\expandafter\def\csname xtype:nt:M:exact-02\endcsname{Definition}
\expandafter\def\csname xnumber:nt:M:exact-03\endcsname{1}
\expandafter\def\csname xpage:nt:M:exact-03\endcsname{4}
\expandafter\def\csname xtype:nt:M:exact-03\endcsname{Definition}
\expandafter\def\csname xnumber:nt:M:exact-04\endcsname{1}
\expandafter\def\csname xpage:nt:M:exact-04\endcsname{6}
\expandafter\def\csname xtype:nt:M:exact-04\endcsname{Definition}
\expandafter\def\csname xnumber:nt:M:exact-05\endcsname{1}
\expandafter\def\csname xpage:nt:M:exact-05\endcsname{6}
\expandafter\def\csname xtype:nt:M:exact-05\endcsname{Definition}
\expandafter\def\csname xnumber:nt:M:exact-06\endcsname{1}
\expandafter\def\csname xpage:nt:M:exact-06\endcsname{6}
\expandafter\def\csname xtype:nt:M:exact-06\endcsname{Definition}
\expandafter\def\csname xnumber:nt:M:exact-07\endcsname{2}
\expandafter\def\csname xpage:nt:M:exact-07\endcsname{7}
\expandafter\def\csname xtype:nt:M:exact-07\endcsname{Definition}
\expandafter\def\csname xnumber:nt:M:exact-08\endcsname{2}
\expandafter\def\csname xpage:nt:M:exact-08\endcsname{8}
\expandafter\def\csname xtype:nt:M:exact-08\endcsname{Definition}
\expandafter\def\csname xnumber:nt:M:exact-09\endcsname{2.2}
\expandafter\def\csname xpage:nt:M:exact-09\endcsname{10}
\expandafter\def\csname xtype:nt:M:exact-09\endcsname{Definition}
\expandafter\def\csname xnumber:nt:M:exact-10\endcsname{4}
\expandafter\def\csname xpage:nt:M:exact-10\endcsname{22}
\expandafter\def\csname xtype:nt:M:exact-10\endcsname{Definition}
\expandafter\def\csname xnumber:nt:M:exact-11\endcsname{4}
\expandafter\def\csname xpage:nt:M:exact-11\endcsname{24}
\expandafter\def\csname xtype:nt:M:exact-11\endcsname{Definition}
\expandafter\def\csname xnumber:nt:M:exact-12\endcsname{4.6}
\expandafter\def\csname xpage:nt:M:exact-12\endcsname{26}
\expandafter\def\csname xtype:nt:M:exact-12\endcsname{Definition}
\expandafter\def\csname xnumber:nt:M:exact-13\endcsname{5}
\expandafter\def\csname xpage:nt:M:exact-13\endcsname{32}
\expandafter\def\csname xtype:nt:M:exact-13\endcsname{Definition}
\expandafter\def\csname xnumber:nt:M:exact-14\endcsname{6}
\expandafter\def\csname xpage:nt:M:exact-14\endcsname{39}
\expandafter\def\csname xtype:nt:M:exact-14\endcsname{Definition}
\expandafter\def\csname xnumber:nt:M:exact-15\endcsname{7.1}
\expandafter\def\csname xpage:nt:M:exact-15\endcsname{41}
\expandafter\def\csname xtype:nt:M:exact-15\endcsname{Definition}
\expandafter\def\csname xnumber:nt:M:exact-16\endcsname{7}
\expandafter\def\csname xpage:nt:M:exact-16\endcsname{41}
\expandafter\def\csname xtype:nt:M:exact-16\endcsname{Definition}
\expandafter\def\csname xnumber:nt:M:exact-17\endcsname{7}
\expandafter\def\csname xpage:nt:M:exact-17\endcsname{42}
\expandafter\def\csname xtype:nt:M:exact-17\endcsname{Definition}
\expandafter\def\csname xnumber:nt:M:exact-18\endcsname{7}
\expandafter\def\csname xpage:nt:M:exact-18\endcsname{43}
\expandafter\def\csname xtype:nt:M:exact-18\endcsname{Definition}
\expandafter\def\csname xnumber:nt:M:exact-19\endcsname{7}
\expandafter\def\csname xpage:nt:M:exact-19\endcsname{45}
\expandafter\def\csname xtype:nt:M:exact-19\endcsname{Definition}
\expandafter\def\csname xnumber:nt:M:exact-20\endcsname{7}
\expandafter\def\csname xpage:nt:M:exact-20\endcsname{46}
\expandafter\def\csname xtype:nt:M:exact-20\endcsname{Definition}
\expandafter\def\csname xnumber:nt:M:exact-21\endcsname{7}
\expandafter\def\csname xpage:nt:M:exact-21\endcsname{46}
\expandafter\def\csname xtype:nt:M:exact-21\endcsname{Definition}
\expandafter\def\csname xnumber:nt:M:exact-22\endcsname{7}
\expandafter\def\csname xpage:nt:M:exact-22\endcsname{50}
\expandafter\def\csname xtype:nt:M:exact-22\endcsname{Definition}
\expandafter\def\csname xnumber:nt:M:exact-23\endcsname{7}
\expandafter\def\csname xpage:nt:M:exact-23\endcsname{52}
\expandafter\def\csname xtype:nt:M:exact-23\endcsname{Definition}
\expandafter\def\csname xnumber:nt:S:1004\endcsname{S4}
\expandafter\def\csname xpage:nt:S:1004\endcsname{14}
\expandafter\def\csname xtype:nt:S:1004\endcsname{Definition}
\expandafter\def\csname xnumber:nt:S:1016\endcsname{S4}
\expandafter\def\csname xpage:nt:S:1016\endcsname{14}
\expandafter\def\csname xtype:nt:S:1016\endcsname{Definition}
\expandafter\def\csname xnumber:nt:S:102\endcsname{S1}
\expandafter\def\csname xpage:nt:S:102\endcsname{1}
\expandafter\def\csname xtype:nt:S:102\endcsname{Definition}
\expandafter\def\csname xnumber:nt:S:1031\endcsname{S4}
\expandafter\def\csname xpage:nt:S:1031\endcsname{14}
\expandafter\def\csname xtype:nt:S:1031\endcsname{Definition}
\expandafter\def\csname xnumber:nt:S:1082\endcsname{S4}
\expandafter\def\csname xpage:nt:S:1082\endcsname{15}
\expandafter\def\csname xtype:nt:S:1082\endcsname{Definition}
\expandafter\def\csname xnumber:nt:S:1117\endcsname{S4}
\expandafter\def\csname xpage:nt:S:1117\endcsname{15}
\expandafter\def\csname xtype:nt:S:1117\endcsname{Definition}
\expandafter\def\csname xnumber:nt:S:1142\endcsname{S4}
\expandafter\def\csname xpage:nt:S:1142\endcsname{15}
\expandafter\def\csname xtype:nt:S:1142\endcsname{Definition}
\expandafter\def\csname xnumber:nt:S:1159\endcsname{S4}
\expandafter\def\csname xpage:nt:S:1159\endcsname{16}
\expandafter\def\csname xtype:nt:S:1159\endcsname{Definition}
\expandafter\def\csname xnumber:nt:S:1185\endcsname{S4}
\expandafter\def\csname xpage:nt:S:1185\endcsname{16}
\expandafter\def\csname xtype:nt:S:1185\endcsname{Definition}
\expandafter\def\csname xnumber:nt:S:1200\endcsname{S4}
\expandafter\def\csname xpage:nt:S:1200\endcsname{16}
\expandafter\def\csname xtype:nt:S:1200\endcsname{Definition}
\expandafter\def\csname xnumber:nt:S:1228\endcsname{S4}
\expandafter\def\csname xpage:nt:S:1228\endcsname{17}
\expandafter\def\csname xtype:nt:S:1228\endcsname{Definition}
\expandafter\def\csname xnumber:nt:S:178\endcsname{S1}
\expandafter\def\csname xpage:nt:S:178\endcsname{2}
\expandafter\def\csname xtype:nt:S:178\endcsname{Definition}
\expandafter\def\csname xnumber:nt:S:235\endcsname{S1}
\expandafter\def\csname xpage:nt:S:235\endcsname{3}
\expandafter\def\csname xtype:nt:S:235\endcsname{Definition}
\expandafter\def\csname xnumber:nt:S:250\endcsname{S1}
\expandafter\def\csname xpage:nt:S:250\endcsname{3}
\expandafter\def\csname xtype:nt:S:250\endcsname{Definition}
\expandafter\def\csname xnumber:nt:S:290\endcsname{S2}
\expandafter\def\csname xpage:nt:S:290\endcsname{4}
\expandafter\def\csname xtype:nt:S:290\endcsname{Definition}
\expandafter\def\csname xnumber:nt:S:301\endcsname{S2}
\expandafter\def\csname xpage:nt:S:301\endcsname{4}
\expandafter\def\csname xtype:nt:S:301\endcsname{Definition}
\expandafter\def\csname xnumber:nt:S:327\endcsname{S2}
\expandafter\def\csname xpage:nt:S:327\endcsname{5}
\expandafter\def\csname xtype:nt:S:327\endcsname{Definition}
\expandafter\def\csname xnumber:nt:S:350\endcsname{S2}
\expandafter\def\csname xpage:nt:S:350\endcsname{5}
\expandafter\def\csname xtype:nt:S:350\endcsname{Definition}
\expandafter\def\csname xnumber:nt:S:371\endcsname{S2}
\expandafter\def\csname xpage:nt:S:371\endcsname{5}
\expandafter\def\csname xtype:nt:S:371\endcsname{Definition}
\expandafter\def\csname xnumber:nt:S:392\endcsname{S2}
\expandafter\def\csname xpage:nt:S:392\endcsname{6}
\expandafter\def\csname xtype:nt:S:392\endcsname{Definition}
\expandafter\def\csname xnumber:nt:S:448\endcsname{S2}
\expandafter\def\csname xpage:nt:S:448\endcsname{6}
\expandafter\def\csname xtype:nt:S:448\endcsname{Definition}
\expandafter\def\csname xnumber:nt:S:513\endcsname{S2}
\expandafter\def\csname xpage:nt:S:513\endcsname{7}
\expandafter\def\csname xtype:nt:S:513\endcsname{Definition}
\expandafter\def\csname xnumber:nt:S:54\endcsname{S1}
\expandafter\def\csname xpage:nt:S:54\endcsname{1}
\expandafter\def\csname xtype:nt:S:54\endcsname{Definition}
\expandafter\def\csname xnumber:nt:S:577\endcsname{S2}
\expandafter\def\csname xpage:nt:S:577\endcsname{8}
\expandafter\def\csname xtype:nt:S:577\endcsname{Definition}
\expandafter\def\csname xnumber:nt:S:630\endcsname{S2}
\expandafter\def\csname xpage:nt:S:630\endcsname{9}
\expandafter\def\csname xtype:nt:S:630\endcsname{Definition}
\expandafter\def\csname xnumber:nt:S:646\endcsname{S2}
\expandafter\def\csname xpage:nt:S:646\endcsname{9}
\expandafter\def\csname xtype:nt:S:646\endcsname{Definition}
\expandafter\def\csname xnumber:nt:S:682\endcsname{S2}
\expandafter\def\csname xpage:nt:S:682\endcsname{9}
\expandafter\def\csname xtype:nt:S:682\endcsname{Definition}
\expandafter\def\csname xnumber:nt:S:714\endcsname{S2}
\expandafter\def\csname xpage:nt:S:714\endcsname{10}
\expandafter\def\csname xtype:nt:S:714\endcsname{Definition}
\expandafter\def\csname xnumber:nt:S:737\endcsname{S2}
\expandafter\def\csname xpage:nt:S:737\endcsname{10}
\expandafter\def\csname xtype:nt:S:737\endcsname{Definition}
\expandafter\def\csname xnumber:nt:S:788\endcsname{S3}
\expandafter\def\csname xpage:nt:S:788\endcsname{11}
\expandafter\def\csname xtype:nt:S:788\endcsname{Definition}
\expandafter\def\csname xnumber:nt:S:796\endcsname{S3}
\expandafter\def\csname xpage:nt:S:796\endcsname{11}
\expandafter\def\csname xtype:nt:S:796\endcsname{Definition}
\expandafter\def\csname xnumber:nt:S:811\endcsname{S3}
\expandafter\def\csname xpage:nt:S:811\endcsname{11}
\expandafter\def\csname xtype:nt:S:811\endcsname{Definition}
\expandafter\def\csname xnumber:nt:S:92\endcsname{S1}
\expandafter\def\csname xpage:nt:S:92\endcsname{1}
\expandafter\def\csname xtype:nt:S:92\endcsname{Definition}
\expandafter\def\csname xnumber:nt:S:959\endcsname{S4}
\expandafter\def\csname xpage:nt:S:959\endcsname{13}
\expandafter\def\csname xtype:nt:S:959\endcsname{Definition}
\expandafter\def\csname xnumber:nt:S:exact-24\endcsname{S1.1}
\expandafter\def\csname xpage:nt:S:exact-24\endcsname{2}
\expandafter\def\csname xtype:nt:S:exact-24\endcsname{Definition}
\expandafter\def\csname xnumber:nt:S:exact-25\endcsname{S1}
\expandafter\def\csname xpage:nt:S:exact-25\endcsname{3}
\expandafter\def\csname xtype:nt:S:exact-25\endcsname{Definition}
\expandafter\def\csname xnumber:nt:S:exact-26\endcsname{S2}
\expandafter\def\csname xpage:nt:S:exact-26\endcsname{5}
\expandafter\def\csname xtype:nt:S:exact-26\endcsname{Definition}
\expandafter\def\csname xnumber:nt:S:exact-27\endcsname{S2}
\expandafter\def\csname xpage:nt:S:exact-27\endcsname{5}
\expandafter\def\csname xtype:nt:S:exact-27\endcsname{Definition}
\expandafter\def\csname xnumber:nt:S:exact-28\endcsname{S2.2}
\expandafter\def\csname xpage:nt:S:exact-28\endcsname{7}
\expandafter\def\csname xtype:nt:S:exact-28\endcsname{Definition}
\expandafter\def\csname xnumber:nt:S:exact-29\endcsname{S2}
\expandafter\def\csname xpage:nt:S:exact-29\endcsname{7}
\expandafter\def\csname xtype:nt:S:exact-29\endcsname{Definition}
\expandafter\def\csname xnumber:nt:S:exact-30\endcsname{S2}
\expandafter\def\csname xpage:nt:S:exact-30\endcsname{10}
\expandafter\def\csname xtype:nt:S:exact-30\endcsname{Definition}
\expandafter\def\csname xnumber:nt:S:static-hit\endcsname{S1}
\expandafter\def\csname xpage:nt:S:static-hit\endcsname{4}
\expandafter\def\csname xtype:nt:S:static-hit\endcsname{Definition}
\expandafter\def\csname xnumber:prop:extremalselect\endcsname{3.1}
\expandafter\def\csname xpage:prop:extremalselect\endcsname{16}
\expandafter\def\csname xtype:prop:extremalselect\endcsname{Proposition}
\expandafter\def\csname xnumber:prop:singleconvex\endcsname{7.1}
\expandafter\def\csname xpage:prop:singleconvex\endcsname{40}
\expandafter\def\csname xtype:prop:singleconvex\endcsname{Proposition}
\expandafter\def\csname xnumber:rem:static-scale\endcsname{S1}
\expandafter\def\csname xpage:rem:static-scale\endcsname{4}
\expandafter\def\csname xtype:rem:static-scale\endcsname{Remark}
\expandafter\def\csname xnumber:sec:betatracer\endcsname{7}
\expandafter\def\csname xpage:sec:betatracer\endcsname{40}
\expandafter\def\csname xtype:sec:betatracer\endcsname{Section}
\expandafter\def\csname xnumber:sec:external-geometry\endcsname{S5.6}
\expandafter\def\csname xpage:sec:external-geometry\endcsname{19}
\expandafter\def\csname xtype:sec:external-geometry\endcsname{Section}
\expandafter\def\csname xnumber:sec:external-local-times\endcsname{S5.2}
\expandafter\def\csname xpage:sec:external-local-times\endcsname{17}
\expandafter\def\csname xtype:sec:external-local-times\endcsname{Section}
\expandafter\def\csname xnumber:sec:external-measurability\endcsname{S5.4}
\expandafter\def\csname xpage:sec:external-measurability\endcsname{18}
\expandafter\def\csname xtype:sec:external-measurability\endcsname{Section}
\expandafter\def\csname xnumber:sec:external-poisson\endcsname{S5.3}
\expandafter\def\csname xpage:sec:external-poisson\endcsname{18}
\expandafter\def\csname xtype:sec:external-poisson\endcsname{Section}
\expandafter\def\csname xnumber:sec:external-regular-variation\endcsname{S5.1}
\expandafter\def\csname xpage:sec:external-regular-variation\endcsname{17}
\expandafter\def\csname xtype:sec:external-regular-variation\endcsname{Section}
\expandafter\def\csname xnumber:sec:external-results\endcsname{S5}
\expandafter\def\csname xpage:sec:external-results\endcsname{17}
\expandafter\def\csname xtype:sec:external-results\endcsname{Section}
\expandafter\def\csname xnumber:sec:external-spectral\endcsname{S5.5}
\expandafter\def\csname xpage:sec:external-spectral\endcsname{19}
\expandafter\def\csname xtype:sec:external-spectral\endcsname{Section}
\expandafter\def\csname xnumber:sec:laterestarts\endcsname{6}
\expandafter\def\csname xpage:sec:laterestarts\endcsname{38}
\expandafter\def\csname xtype:sec:laterestarts\endcsname{Section}
\expandafter\def\csname xnumber:sec:main\endcsname{1}
\expandafter\def\csname xpage:sec:main\endcsname{1}
\expandafter\def\csname xtype:sec:main\endcsname{Section}
\expandafter\def\csname xnumber:sec:newborn\endcsname{4}
\expandafter\def\csname xpage:sec:newborn\endcsname{20}
\expandafter\def\csname xtype:sec:newborn\endcsname{Section}
\expandafter\def\csname xnumber:sec:orderedcomparison\endcsname{S3}
\expandafter\def\csname xpage:sec:orderedcomparison\endcsname{11}
\expandafter\def\csname xtype:sec:orderedcomparison\endcsname{Section}
\expandafter\def\csname xnumber:sec:paid-full\endcsname{2}
\expandafter\def\csname xpage:sec:paid-full\endcsname{6}
\expandafter\def\csname xtype:sec:paid-full\endcsname{Section}
\expandafter\def\csname xnumber:sec:selection\endcsname{3}
\expandafter\def\csname xpage:sec:selection\endcsname{16}
\expandafter\def\csname xtype:sec:selection\endcsname{Section}
\expandafter\def\csname xnumber:sec:sinput\endcsname{S1}
\expandafter\def\csname xpage:sec:sinput\endcsname{1}
\expandafter\def\csname xtype:sec:sinput\endcsname{Section}
\expandafter\def\csname xnumber:sec:squaretransfer\endcsname{5}
\expandafter\def\csname xpage:sec:squaretransfer\endcsname{29}
\expandafter\def\csname xtype:sec:squaretransfer\endcsname{Section}
\expandafter\def\csname xnumber:sec:walkgeometry\endcsname{S2}
\expandafter\def\csname xpage:sec:walkgeometry\endcsname{4}
\expandafter\def\csname xtype:sec:walkgeometry\endcsname{Section}
\expandafter\def\csname xnumber:step:clockcollision\endcsname{4.6}
\expandafter\def\csname xpage:step:clockcollision\endcsname{25}
\expandafter\def\csname xtype:step:clockcollision\endcsname{Lemma}
\expandafter\def\csname xnumber:step:clockenergy\endcsname{4.2}
\expandafter\def\csname xpage:step:clockenergy\endcsname{21}
\expandafter\def\csname xtype:step:clockenergy\endcsname{Lemma}
\expandafter\def\csname xnumber:step:clockequality\endcsname{4.8}
\expandafter\def\csname xpage:step:clockequality\endcsname{27}
\expandafter\def\csname xtype:step:clockequality\endcsname{Lemma}
\expandafter\def\csname xnumber:step:clockextension\endcsname{3.3}
\expandafter\def\csname xpage:step:clockextension\endcsname{17}
\expandafter\def\csname xtype:step:clockextension\endcsname{Lemma}
\expandafter\def\csname xnumber:step:clockhit\endcsname{4.5}
\expandafter\def\csname xpage:step:clockhit\endcsname{24}
\expandafter\def\csname xtype:step:clockhit\endcsname{Lemma}
\expandafter\def\csname xnumber:step:clockinsert\endcsname{4.4}
\expandafter\def\csname xpage:step:clockinsert\endcsname{23}
\expandafter\def\csname xtype:step:clockinsert\endcsname{Lemma}
\expandafter\def\csname xnumber:step:clockpast\endcsname{3.4}
\expandafter\def\csname xpage:step:clockpast\endcsname{18}
\expandafter\def\csname xtype:step:clockpast\endcsname{Lemma}
\expandafter\def\csname xnumber:step:clockremainder\endcsname{4.3}
\expandafter\def\csname xpage:step:clockremainder\endcsname{22}
\expandafter\def\csname xtype:step:clockremainder\endcsname{Lemma}
\expandafter\def\csname xnumber:step:clocksummation\endcsname{4.7}
\expandafter\def\csname xpage:step:clocksummation\endcsname{27}
\expandafter\def\csname xtype:step:clocksummation\endcsname{Lemma}
\expandafter\def\csname xnumber:step:clocktail\endcsname{3.2}
\expandafter\def\csname xpage:step:clocktail\endcsname{17}
\expandafter\def\csname xtype:step:clocktail\endcsname{Lemma}
\expandafter\def\csname xnumber:step:fastprojection\endcsname{7.3}
\expandafter\def\csname xpage:step:fastprojection\endcsname{46}
\expandafter\def\csname xtype:step:fastprojection\endcsname{Lemma}
\expandafter\def\csname xnumber:step:finite-switch\endcsname{2.5}
\expandafter\def\csname xpage:step:finite-switch\endcsname{13}
\expandafter\def\csname xtype:step:finite-switch\endcsname{Lemma}
\expandafter\def\csname xnumber:step:forwardkernel\endcsname{5.2}
\expandafter\def\csname xpage:step:forwardkernel\endcsname{31}
\expandafter\def\csname xtype:step:forwardkernel\endcsname{Lemma}
\expandafter\def\csname xnumber:step:gridenergy\endcsname{7.2}
\expandafter\def\csname xpage:step:gridenergy\endcsname{44}
\expandafter\def\csname xtype:step:gridenergy\endcsname{Lemma}
\expandafter\def\csname xnumber:step:lifetime-band\endcsname{2.3}
\expandafter\def\csname xpage:step:lifetime-band\endcsname{10}
\expandafter\def\csname xtype:step:lifetime-band\endcsname{Lemma}
\expandafter\def\csname xnumber:step:pathreconstruction\endcsname{5.4}
\expandafter\def\csname xpage:step:pathreconstruction\endcsname{34}
\expandafter\def\csname xtype:step:pathreconstruction\endcsname{Lemma}
\expandafter\def\csname xnumber:step:persistent-aperture\endcsname{2.1}
\expandafter\def\csname xpage:step:persistent-aperture\endcsname{7}
\expandafter\def\csname xtype:step:persistent-aperture\endcsname{Lemma}
\expandafter\def\csname xnumber:step:pointentrance\endcsname{5.3}
\expandafter\def\csname xpage:step:pointentrance\endcsname{33}
\expandafter\def\csname xtype:step:pointentrance\endcsname{Lemma}
\expandafter\def\csname xnumber:step:positivewindow\endcsname{5.1}
\expandafter\def\csname xpage:step:positivewindow\endcsname{29}
\expandafter\def\csname xtype:step:positivewindow\endcsname{Lemma}
\expandafter\def\csname xnumber:step:renewal-cell\endcsname{2.2}
\expandafter\def\csname xpage:step:renewal-cell\endcsname{10}
\expandafter\def\csname xtype:step:renewal-cell\endcsname{Lemma}
\expandafter\def\csname xnumber:th:betatracer\endcsname{1.3}
\expandafter\def\csname xpage:th:betatracer\endcsname{3}
\expandafter\def\csname xtype:th:betatracer\endcsname{Theorem}
\expandafter\def\csname xnumber:th:conditionalgeometry\endcsname{S2.4}
\expandafter\def\csname xpage:th:conditionalgeometry\endcsname{9}
\expandafter\def\csname xtype:th:conditionalgeometry\endcsname{Theorem}
\expandafter\def\csname xnumber:th:geometry\endcsname{S2.3}
\expandafter\def\csname xpage:th:geometry\endcsname{8}
\expandafter\def\csname xtype:th:geometry\endcsname{Theorem}
\expandafter\def\csname xnumber:th:mainall\endcsname{1.1}
\expandafter\def\csname xpage:th:mainall\endcsname{2}
\expandafter\def\csname xtype:th:mainall\endcsname{Theorem}
\expandafter\def\csname xnumber:th:newborn\endcsname{4.1}
\expandafter\def\csname xpage:th:newborn\endcsname{20}
\expandafter\def\csname xtype:th:newborn\endcsname{Theorem}
\expandafter\def\csname xnumber:th:orderedcrossings\endcsname{S3.1}
\expandafter\def\csname xpage:th:orderedcrossings\endcsname{11}
\expandafter\def\csname xtype:th:orderedcrossings\endcsname{Theorem}
\expandafter\def\csname xnumber:th:paidfull\endcsname{2.4}
\expandafter\def\csname xpage:th:paidfull\endcsname{12}
\expandafter\def\csname xtype:th:paidfull\endcsname{Theorem}
\expandafter\def\csname xnumber:th:pathgeometry\endcsname{1.2}
\expandafter\def\csname xpage:th:pathgeometry\endcsname{3}
\expandafter\def\csname xtype:th:pathgeometry\endcsname{Theorem}
\expandafter\def\csname xnumber:th:tracebound\endcsname{S2.1}
\expandafter\def\csname xpage:th:tracebound\endcsname{4}
\expandafter\def\csname xtype:th:tracebound\endcsname{Theorem}
\expandafter\def\csname xnumber:th:walkmom\endcsname{S2.2}
\expandafter\def\csname xpage:th:walkmom\endcsname{6}
\expandafter\def\csname xtype:th:walkmom\endcsname{Theorem}

%% file: print_layout.tex
\newcommand{\PrintWordSpace}{.25em}
\ExplSyntaxOn
\NewDocumentCommand{\PrintLine}{m}
  {
    \str_map_inline:nn {#1}
      { \str_if_eq:nnTF {##1} {~} { \hskip \PrintWordSpace \relax } { ##1 \kern 0pt } }
  }
\ExplSyntaxOff

\newcommand{\PrintAuthor}[1]{%
  \pdfauthor{#1}%
  \nointerlineskip
  \vbox to 24bp{%
    \kern 23.47485bp
    \hbox to \textwidth{\hfil
      \renewcommand{\PrintWordSpace}{\dimexpr.25em+20sp\relax}%
      \smash{\normalfont\fontsize{756491sp}{13bp}\selectfont\PrintLine{#1}}%
      \kern-34sp
      \hfil}%
    \vss}%
}
\newcommand{\AfterAbstract}{%
  \kern\dimexpr 13pt-24bp\relax
  \noindent\vphantom{\textit{Ag}}\par
}

\makeatletter
\newcommand{\PrintDeclaration}[6]{%
  \begingroup
    \let\addcontentsline\@gobblethree
    \section*{\makebox[\linewidth][c]{\kern-29sp\vphantom{Ae}%
      \raisebox{-#1}[0pt][0pt]{\normalfont\PrintLine{#3}}}}%
    \noindent
    \raisebox{-#2}[0pt][0pt]{%
      \vtop{\baselineskip=13pt
        \hbox{\kern 11.955bp\kern-12sp\PrintLine{#4}}%
        \hbox{\kern-12sp\PrintLine{#5}}%
        \hbox{\kern-12sp\PrintLine{#6}}}}%
    \vphantom{Ag}\par
    \kern 52pt
  \endgroup
}
\makeatother